\documentclass[3p,times]{elsarticle}

\usepackage[T1]{fontenc}
\usepackage[utf8]{inputenc}

\usepackage{amssymb}
\usepackage{amsthm}
\usepackage{graphicx}
\usepackage{amsmath,amsbsy}
\usepackage{amsfonts}
\usepackage{mathtools}          % dcases, coloneqq
\usepackage{bm}
\usepackage{empheq}             % boxed multi-line equations
\usepackage{multirow}
\usepackage{cases}
\usepackage{pgfplots}
\pgfplotsset{compat=1.18}
\colorlet{penaltyMark}{orange!85!black} % marks the adopted flux-penalty factor in the parameter-sensitivity plots
\usepackage{subcaption}
\usepackage{tikz}
\usetikzlibrary[patterns]
\usepackage{dsfont}
\usepackage{caption}
\usepackage{array}
\usepackage{enumerate}
\usepackage{float}
\usepgfplotslibrary{fillbetween}
\usetikzlibrary{patterns}
\usetikzlibrary{arrows.meta,calc,positioning,fit,backgrounds,shapes.geometric}
\usetikzlibrary{shapes.geometric, arrows, chains, positioning}
\usepackage{color}
\usepackage{setspace}
\usepackage{textcomp}
\usepackage{soul}
\usepackage[inline]{enumitem}
\usepackage{colortbl}           % Required for \columncolor
\usepackage{placeins}
\biboptions{sort&compress}
\usepackage{dirtytalk}

\pgfplotsset{
/pgfplots/bar cycle list/.style={/pgfplots/cycle list={%
    {blue,fill=blue!30!white,mark=none},%
    {red,fill=red!30!white,mark=none},%
    {brown!60!black,fill=brown!30!white,mark=none},%
    {black,fill=gray,mark=none},%
    {violet!80!black,fill=violet,mark=none},%
    {orange,fill=orange!50!white,mark=none}%
    }
},
}
\usepackage[noend]{algpseudocode}
\usepackage{algorithm}
\usepackage{pgfplotstable}
\pgfplotstableset{
  penalty cell colors/.style 2 args={
    postproc cell content/.append code={
      \ifnum\fpeval{(##1 #1) ? 1 : 0}=1\relax
        \pgfkeysaddvalue{/pgfplots/table/@cell content}{\cellcolor{green!22!white}}{}%
      \else
        \ifnum\fpeval{(##1 #2) ? 1 : 0}=1\relax
          \pgfkeysaddvalue{/pgfplots/table/@cell content}{\cellcolor{red!18!white}}{}%
        \fi
      \fi
    }
  }
}
\usepackage{booktabs}
\usepackage{tabularx}

\usepackage{hyperref}
\hypersetup{
    colorlinks,
    linkcolor={magenta},
    citecolor={blue},
    urlcolor={blue!80!black},
    breaklinks=true,
    plainpages=true
}

\usetikzlibrary{shapes.geometric}

\allowdisplaybreaks

\graphicspath{{./}}
\DeclareGraphicsExtensions{.pdf,.png,.jpg}

\newif\ifcomment
\commentfalse

\newtheorem{proposition}{Proposition}
\newtheorem{lemma}{Lemma}
\newtheorem{assumption}{Assumption}
\newdefinition{rem}{Remark}

\newcommand{\cref}[2]{\hyperref[#2]{#1~\ref*{#2}}}
\newcommand{\colref}[2]{\hyperref[#2]{#1~\ref*{#2}}}
\newcommand{\eqnref}[1]{\colref{Eq.}{#1}}
\newcommand{\figref}[1]{\colref{Figure}{#1}}
\newcommand{\secref}[1]{\colref{Section}{#1}}
\newcommand{\appendixref}[1]{\hyperref[#1]{\ref*{#1}}}  \newcommand{\tabref}[1]{\colref{Table}{#1}}

\newcommand{\propref}[1]{\colref{Proposition}{#1}}
\newcommand{\assumpref}[1]{\colref{Assumption}{#1}}
\newcommand{\conditionref}[1]{\colref{Condition}{#1}}
\newcommand{\lemref}[1]{\colref{Lemma}{#1}}
\newcommand{\Algref}[1]{\hyperref[#1]{Algorithm~\ref*{#1}}}

\newcolumntype{M}[1]{>{\centering\arraybackslash}m{#1}}
\newcolumntype{P}[1]{>{\centering\arraybackslash}p{#1}}
\newcolumntype{C}[1]{>{\centering\arraybackslash}p{#1}}
\newcolumntype{L}[1]{>{\raggedright\arraybackslash}p{#1}}
\newcolumntype{R}[1]{>{\raggedleft\arraybackslash}p{#1}}

\newcommand{\bs}[1]{\boldsymbol{#1}}

\newcommand{\ljump}[1]{\lbrack\!\lbrack #1 \rbrack\!\rbrack}

\newcommand{\G}{\Gamma}
\newcommand{\g}{\gamma}
\newcommand{\Om}{\Omega}

\newcommand{\tn}{{\tilde{\bs{n}}}}

\newcommand{\tF}{\tilde F}

\newcommand{\R}{\mathbb{R}}
\newcommand{\vect}[1]{\bm{#1}}

\newcommand{\ntrue}{\vect{n}}                                  % true-interface unit normal
\newcommand{\surflux}{\tilde{q}}                               % numerical flux on the surrogate facet
\newcommand{\gradGamma}{\nabla_{\Gamma}}                       % surface (tangential) gradient
\newcommand{\bigO}{\mathcal{O}}

\newcommand{\cutfaces}{\tilde{\mathcal F}_{\mathrm{cut}}}         % set of cross-grain surrogate facets
\newcommand{\Ssamegrain}{\mathcal S_{\mathrm{same\text{-}grain}}} % interior nodes whose axis-aligned neighbors share their grain
\newcommand{\EHone}{E_{H^1}^{\mathrm{same\text{-}grain}}}         % restricted volume-normalized discrete H^1-type error

\journal{Journal of Computational Physics}

\begin{document}

% ============================================================================
\begin{frontmatter}

\title{An Efficient FFT--Woodbury Shifted Interface Method for Robin
Interfaces on Unfitted Cartesian Grids}

\author[ANL]{Cheng-Hau Yang\texorpdfstring{\corref{cor}}{}}
\ead{chenghau.yang@anl.gov}
\author[ANL]{Mark C. Messner}
\ead{messner@anl.gov}
\author[ANL]{Tianchen Hu}
\ead{thu@anl.gov}
\cortext[cor]{Corresponding author}
\address[ANL]{Argonne National Laboratory, 9700 S Cass Ave, Lemont, IL 60439, USA}

% Highlights (upload as a separate file at submission; each at most 85 characters).
% \begin{highlights}
% \item Surrogate facets on a Cartesian grid represent off-grid Robin grain interfaces
% \item One-sided quadratic patches evaluate traces and true-normal fluxes at the interface
% \item Interface terms change only interface-adjacent rows of a Cartesian Laplacian
% \item Sine-transform base solve plus GMRES on a reduced interface-sized system
% \item Near second-order nodal error, lower serial cost than fitted FEM in 2D and 3D tests
% \end{highlights}

\begin{abstract}
Voxel-based fast Fourier transform (FFT) methods enable efficient simulations of complex microstructures on structured grids, but conventional formulations cannot readily accommodate discontinuous interface jumps requiring independent one-sided traces. We address this limitation through an FFT-accelerated finite-volume Shifted Interface Method (FFT--Woodbury SIM) for scalar conduction problems on unfitted Cartesian grids. To preserve second-order local flux accuracy under interface shifting, a two-stage, one-sided quadratic patch recovery reconstructs independent field traces and true-normal fluxes at the physical interface, combines them into a weighted shared Robin flux, and transfers the resulting one-sided fluxes to Cartesian surrogate facets through a flux-constrained fit. This construction couples the two grains through a consistent weighted Robin relation without boundary-fitted meshing or variational gap integrals. The nodal finite-volume discretization confines interface modifications to interface-adjacent rows, yielding a structured Cartesian Laplacian with a correction supported only on interface-adjacent rows. A fast discrete sine transform inverts the base operator, while the generalized minimal residual method (GMRES) solves the resulting reduced capacitance system, whose size scales with the interface-adjacent unknowns rather than the total bulk unknowns. In manufactured-solution tests on oblique bicrystals, Voronoi networks with triple junctions, and three-dimensional interfaces, the volume-normalized nodal $L^2$ error decreases at approximately second order under grid refinement. A complex 15-grain polycrystal further demonstrates the method's applicability to complex microstructures, with results validated against an independent interface-fitted finite element method (IFM) reference employing continuous linear basis functions within each grain. Across all two- and three-dimensional benchmarks considered, FFT--Woodbury SIM achieves smaller errors or reference-relative discrepancies at lower serial assembly-plus-solve cost than the IFM discretizations tested.
\end{abstract}


\end{frontmatter}
% ============================================================================

% ============================================================================
\section{Introduction} \label{sec:intro}
% ============================================================================

Polycrystalline materials contain many interfaces, corners, and junctions. When these interfaces are imperfect rather than perfectly bonded, the field can jump from one grain to the next, and the jump must be determined together with the flux that crosses the interface. In steady conduction, the scalar form is an interfacial Kapitza-type resistance, where a grain boundary sustains a jump proportional to the normal flux through a Robin interface condition \citep{hasselman1987effective,hashin2001thin,benveniste2006general,yvonnet2011general}; the vector analogue of this relation is a cohesive traction--separation law. Although body-fitted formulations (such as interface elements or duplicated nodes) can capture this jump, repeatedly regenerating conforming meshes becomes costly as the grain network evolves. Immersed, unfitted, and shifted methods avoid this burden by placing the geometry on an independent background mesh \citep{hansbo2002unfitted,hansbo2004finite,burman2015cutfem,main2018shifteda,li2020shifted}. Beyond decoupling the physical geometry from the computational mesh, a uniform Cartesian grid offers an additional advantage: its constant-coefficient bulk operator can be inverted efficiently by a fast Fourier transform (FFT) \citep{colonius2008fast,chatelin2014hybrid,gillis2018fast}.

\begin{figure}[!t]
\centering
\begin{tikzpicture}[
  x=1cm,y=1cm,font=\footnotesize,
  bulk/.style={blue!55!black},interface/.style={orange!70!black},
  heading/.style={font=\small\bfseries,anchor=west},
  note/.style={font=\footnotesize,anchor=west},
  stepbox/.style={anchor=north west,text width=5.0cm,inner sep=0pt,font=\footnotesize},
  flow/.style={-{Stealth[length=1.6mm]},black!55},
  declare function={boundary(\y)=5.05+1.55*sin(36*\y-55);}]
  % Left: surrogate facets on the Cartesian grid.
  \node[heading] at (0,4.35) {Surrogate facets};
  \begin{scope}[shift={(.1,.75)},x=.32cm,y=.32cm]
    \fill[blue!3] (0,0) rectangle (10,10);
    \draw[step=.32cm,blue!18,thin] (0,0) grid (10,10);
    \begin{scope}
      \clip (0,0) rectangle (10,10);
      % A horizontal cross-grain edge gives a vertical dual facet.
      \foreach \j in {0,...,10}{
        \pgfmathtruncatemacro{\i}{floor(boundary(\j))}
        \draw[interface,thick] (\i+.5,\j-.5) -- (\i+.5,\j+.5);
        \ifnum\j>0\relax\ifnum\j<10\relax
          \foreach \k in {0,1}{\fill[interface] (\i+\k,\j) circle[radius=1.15pt];}
        \fi\fi
      }
      % A change of grain along a vertical edge gives a horizontal dual facet.
      \foreach \j in {0,...,9}{
        \pgfmathtruncatemacro{\lo}{floor(boundary(\j))}
        \pgfmathtruncatemacro{\hi}{floor(boundary(\j+1))}
        \ifnum\lo=\hi\relax\else
          \pgfmathtruncatemacro{\i}{max(\lo,\hi)}
          \draw[interface,thick] (\i-.5,\j+.5) -- (\i+.5,\j+.5);
          \ifnum\j>0\relax\fill[interface] (\i,\j) circle[radius=1.15pt];\fi
          \ifnum\j<9\relax\fill[interface] (\i,\j+1) circle[radius=1.15pt];\fi
        \fi
      }
      \draw[black,densely dashed] plot[domain=0:10,samples=81,variable=\t] ({boundary(\t)},\t);
    \end{scope}
    \draw[bulk] (0,0) rectangle (10,10);
    \node[bulk] at (1.8,7.2) {$\Om_1$};
    \node[bulk] at (8.6,7.2) {$\Om_2$};
    % The enlarged edge shown in the middle panel.
    \draw[black!75,thick,rounded corners=1pt] (5.55,4.5) rectangle (7.45,5.5);
    \coordinate (zoomTop) at (7.45,5.5);
    \coordinate (zoomBottom) at (7.45,4.5);
  \end{scope}
  \draw[densely dashed] (0,.40) -- (.39,.40);
  \node[note] at (.43,.40) {True interface};
  \draw[interface,thick] (0,.02) -- (.39,.02);
  \node[note] at (.43,.02) {Surrogate facets};
  \fill[interface] (.20,-.36) circle[radius=1.15pt];
  \node[note] at (.43,-.36) {Nodes whose balance changes};

  % Middle: one enlarged cross-grain edge.
  \begin{scope}[shift={(4.25,.75)}]
    \node[heading] at (-.15,3.6) {One cross-grain edge};
    \fill[blue!3] (0,0) rectangle (3.2,3.2);
    \draw[black!35] (.55,1.6) -- (2.65,1.6);
    \draw[interface,very thick] (1.6,.45) -- (1.6,2.75);
    \draw[black,densely dashed] (.85,.12) .. controls (1.25,1.05) and (1.25,2.15) .. (.85,3.08);
    \fill[interface] (.55,1.6) circle[radius=1.6pt];
    \fill[interface] (2.65,1.6) circle[radius=1.6pt];
    \draw[-{Stealth[length=1.2mm]},line width=.6pt] (1.53,1.6) -- (1.20,1.6);
    \draw[interface,fill=white,line width=.6pt] (1.6,1.6) circle[radius=1.7pt];
    \fill (1.15,1.6) circle[radius=1.4pt];
    \node[bulk] at (.35,2.85) {$\Om_1$};
    \node[bulk] at (2.85,2.75) {$\Om_2$};
    \draw[black!75,thick,rounded corners=2pt] (0,0) rectangle (3.2,3.2);
    \coordinate (panelTop) at (0,3.2);
    \coordinate (panelBottom) at (0,0);
  \end{scope}
  \draw[black!40] (zoomTop) -- (panelTop);
  \draw[black!40] (zoomBottom) -- (panelBottom);
  \draw[interface,fill=white,line width=.6pt] (4.45,.40) circle[radius=1.7pt];
  \node[note] at (4.68,.40) {Facet midpoint: flux for the balance};
  \fill (4.45,.02) circle[radius=1.4pt];
  \node[note] at (4.68,.02) {Closest interface point:};
  \node[note] at (4.68,-.36) {interface law evaluated here};

  % Right: the FFT--Woodbury solve in words.
  \draw[black!18] (9.35,-.5) -- (9.35,4.55);
  \begin{scope}[xshift=9.65cm]
    \node[heading] at (0,4.35) {FFT--Woodbury solve};
    \node[stepbox] (split) at (0,3.95) {Scaled matrix $=$ \textcolor{blue!55!black}{Cartesian matrix} $+$ \textcolor{orange!70!black}{\mbox{correction} in the marked rows}};
    \node[stepbox,bulk,below=6mm of split.south west,anchor=north west] (s1) {\textbf{1.} Whole grid: solve with the Cartesian matrix by FFT.};
    \node[stepbox,interface,below=5mm of s1.south west,anchor=north west] (s2) {\textbf{2.} Marked rows: solve one small system with one unknown per marked row; each iteration uses one FFT solve.};
    \node[stepbox,bulk,below=5mm of s2.south west,anchor=north west] (s3) {\textbf{3.} Whole grid: one more FFT solve gives the values at all nodes.};
    \draw[flow] ([xshift=1mm,yshift=-1mm]s1.south west) -- ([xshift=1mm,yshift=1mm]s2.north west);
    \draw[flow] ([xshift=1mm,yshift=-1mm]s2.south west) -- ([xshift=1mm,yshift=1mm]s3.north west);
  \end{scope}
\end{tikzpicture}
\caption{The central idea for a two-grain domain (\secref{sec:intro}). Left: each orange surrogate facet bisects a grid edge whose two endpoints lie in different grains, and together these facets replace the true interface (dashed) on the grid. Middle: for the enlarged edge, the flux across the facet is computed from the interface law evaluated at the closest point on the true interface. After each balance equation is multiplied by the ratio of a reference conductivity to its grain conductivity, only the equations at the endpoints of such edges (dots) differ from the constant-coefficient Cartesian stencil that the FFT inverts. Right: we therefore solve one small system for the marked rows, whose iterative solve uses one FFT solve per iteration, and use FFT solves on the whole grid.}
\label{fig:intro-fft-sim}
\end{figure}
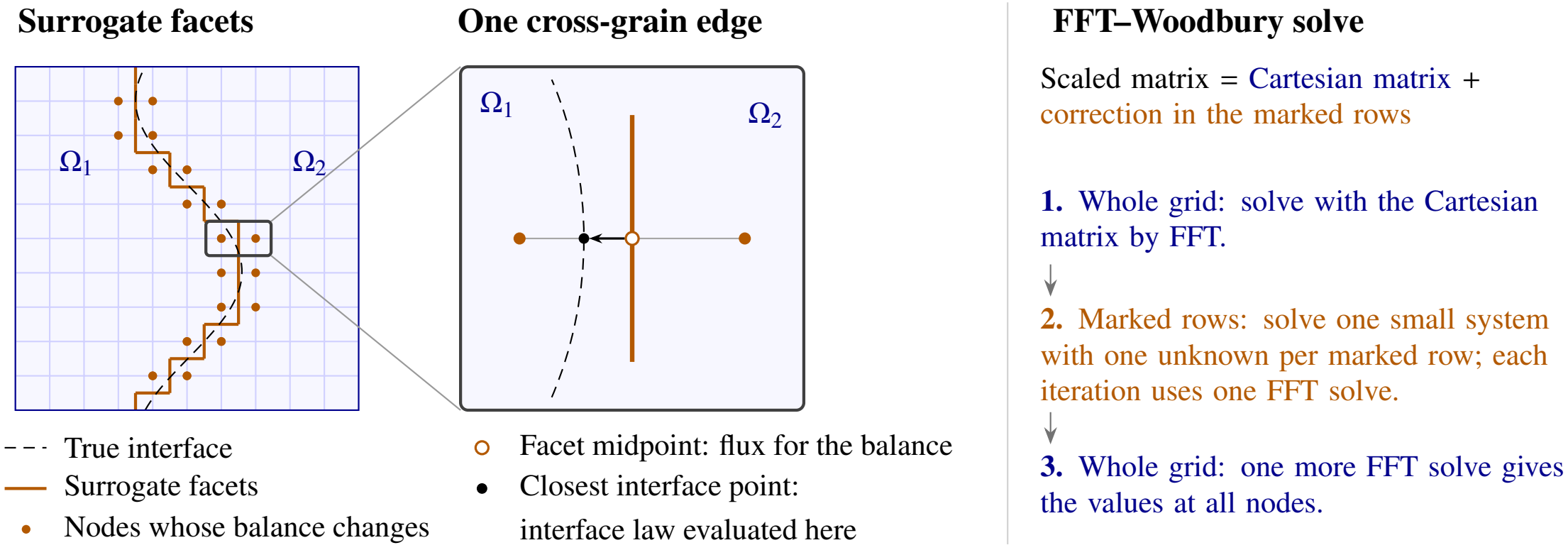

The difficulty is that an interface changes the discrete equations near it, so the assembled matrix is no longer the constant-coefficient matrix that the FFT inverts. \figref{fig:intro-fft-sim} shows the observation on which this work builds: the change is confined to the balance equations of the nodes next to the interface, which are few compared with all grid nodes. We therefore keep one FFT solve for the whole grid and correct only those equations through a small linear system. The rest of this section reviews how existing methods treat interface jumps and fast Cartesian solvers, and then states how we realize this idea.

Voxel-based FFT methods already use the fast Cartesian inverse to analyze complex heterogeneous materials. They sample the microstructure on a regular lattice and accelerate the repeated bulk operations required by fixed-point, FFT--Galerkin, or discrete-Green-operator schemes \citep{moulinec1998numerical,vondrejc2014fft,willot2015fourier}. Conventional globally continuous Fourier representations, however, do not directly provide independent two-sided interface traces across grain boundaries. A standard compatible field has one value at each grid point and naturally describes perfect bonding. Filtered coefficients and composite voxel or boxel models improve how an interface is represented inside a cell, but they still solve for a globally continuous field that does not explicitly resolve an interface jump \citep{gelebart2015filtering,kabel2015use,keshav2023fft}. While a cohesive composite-voxel model introduces a traction--separation law through a local interphase-strain decomposition \citep{chen2021fft}, the jump is recovered inside the composite voxel rather than represented by two independent traces at a zero-thickness interface.

Sharp-interface methods provide the missing two-sided description. Immersed interface methods (IIM) and ghost-fluid methods modify nearby stencils or ghost values to impose prescribed jumps \citep{leveque1994immersed,liu2000boundary,bochkov2020solving,idesman202311,gabbard2024high,gabbard2025high}. Unfitted Nitsche, CutFEM, and extended finite element (XFEM) methods can instead couple two independent traces through a Robin, spring, or cohesive law \citep{hansbo2002unfitted,hansbo2004finite,annavarapu2012robust,burman2018deriving,zhu2011three}. The Shifted Interface Method (SIM) \citep{li2020shifted,yang2026non,riley2027shifted} and Shifted Fracture Method (SFM) \citep{li2021shifted,li2023simple,yang2026shifteda}, developed within the broader Shifted Boundary Method (SBM) framework \citep{main2018shifteda,main2018shiftedb,xu2026weighted,yang2026shiftedb,colomes2026generalized}, transfer interface conditions to nearby mesh-aligned surrogate interfaces. These methods handle sharp jumps and complex geometry, but the cited formulations solve assembled real-space systems rather than directly inverting a Cartesian bulk operator with an FFT.

For sharp interfaces with unknown-dependent jumps, several FFT-based formulations have been developed for periodic composite problems. \citet{monchiet2018fft} enriched the continuous Fourier temperature field with inclusion-supported polynomial functions to represent sharp Kapitza temperature discontinuities, while \citet{to2023boundary} formulated a boundary--volume Lippmann--Schwinger integral equation incorporating Kapitza resistance through surface-supported Dirac distributions and periodic Green operators. Similarly, \citet{taut2023numerical} employed enriched Fourier series to represent spring-type displacement jumps across circular and spherical inclusions, with the enrichment coefficients expressed algebraically in terms of the Fourier coefficients during Krylov iterations. These formulations demonstrate that sharp, unknown-dependent interface jumps can be accommodated within a global FFT-based framework through Fourier enrichment or surface-supported distributions.

A complementary line of work preserves a directly invertible Cartesian Poisson operator. For prescribed interface jump data, whole-domain fast Poisson solvers combined with interface Schur complements were developed in the augmented immersed interface method \citep{li1998fast} and the augmented matched interface and boundary (AMIB) method \citep{feng2019augmented,feng2020fourth}. In these formulations, piecewise-constant bulk conductivity variations can be removed by diagonal row scaling, while Taylor-series interface corrections are incorporated through auxiliary variables, retaining a Cartesian Laplacian that can be inverted using fast transforms. Another family of FFT-based interface methods instead decomposes the domain into subdomains, assigning each an extended Cartesian field and coupling the fields through an interface system \citep{chen2025fft,yang2025augmented,yang2026fft}. A direct grain-by-grain extension of this approach, however, would require separate fields and fast inversions for individual grains (\figref{fig:transform-organization-dd}).

The central technical challenge addressed in this work is how to preserve two independent interface traces for unknown-dependent Robin interface jumps while retaining one global, fast-transform-invertible Cartesian reference Laplacian for the entire grain network (\figref{fig:transform-organization-global}). Building on the whole-domain Cartesian solver architecture, our proposed FFT--Woodbury Shifted Interface Method (SIM) accomplishes this by separating the local interface physics from the global bulk solve. A cell-centered finite-volume scheme, with unknowns at cell centers, can also be inverted via a fast transform (a discrete sine transform of type II for Dirichlet conditions). We instead place the unknowns at the Cartesian grid nodes, a vertex-centered formulation, for two reasons. First, the grid nodes include the physical domain boundary $\partial\Omega$, so the outer Dirichlet values are imposed directly on the unknowns rather than reconstructed. Second, the dual control-volume balance around each node yields the standard Cartesian Laplacian, which a type-I discrete sine transform diagonalizes, and the shifted interface flux on a surrogate facet then replaces the corresponding Cartesian stencil term in place. On each side of an interface, we reconstruct the trace and normal flux using only nodes from the same grain. The Robin interface condition couples the two reconstructed traces through a shared interface flux. On each surrogate facet, these local reconstruction maps express the two surrogate fluxes directly in terms of nearby bulk nodal values, so no interface unknowns enter the global system, and substituting the two-sided fluxes into the adjacent Cartesian balances modifies only the interface-adjacent equations before the global solve.

After scaling the interior balance equations to a common reference conductivity, every interior node whose Cartesian neighbors lie in the same grain recovers the constant-coefficient Laplacian stencil, so the splitting sketched in \figref{fig:intro-fft-sim} takes the matrix form
\begin{equation}
  A_{\mathrm{SIM}}=A_{\mathrm{FFT}}+UV,
  \label{eq:intro-woodbury}
\end{equation}
where $A_{\mathrm{FFT}}$ is the whole-domain Dirichlet Cartesian operator inverted directly via fast discrete sine transforms, $V$ evaluates the one-sided patch flux modifications on the interface-adjacent balance equations, and $U$ injects those modifications into only the corresponding rows of the global system. Eliminating the bulk unknowns through $A_{\mathrm{FFT}}^{-1}$ via the Sherman--Morrison--Woodbury (SMW) reduction reformulates the global problem as a much smaller capacitance system for the modified-row balance corrections alone. Unlike approaches that use a fast Cartesian solver solely as a preconditioner for Krylov iterations on the full grid, this exact reduction confines the generalized minimal residual method (GMRES) to the lower-dimensional interface-adjacent equation space; once GMRES determines those corrections, a single fast Poisson solve and back-substitution recover the entire bulk field, allowing all grains to share one Cartesian reference operator without separate subdomain grids, grain-wise transforms, or domain-decomposition iterations.

\tabref{tab:related-work-map} summarizes the physical and algebraic distinctions among the representative methods discussed above. The principal contributions of the proposed FFT--Woodbury SIM are:

\begin{itemize}[leftmargin=*,itemsep=2pt,topsep=3pt]
  % \item \textit{A nodal finite-volume SBM for sharp cohesive interfaces.} Two independently reconstructed traces represent the unknown jump at the true interface rather than enforcing field continuity (as in standard single-valued voxel FFT schemes) or spreading it across a finite-thickness layer.
  % \item \textit{A quadratic reconstruction for shifted flux conditions.} Separate same-grain patches provide the derivative information needed to transfer Neumann and Robin data to the surrogate facets. For the problems tested here, this reconstruction gives second-order $L^2$ convergence without the variational gap correction used by Gap-SBM~\citep{collins2026gap}.
  \item \textit{A quadratic reconstruction for shifted interface conditions with observed second-order convergence.} Separate same-grain patches reconstruct one-sided traces and normal fluxes to transfer Robin interface conditions to surrogate facets. For the problems tested here, this reconstruction gives second-order $L^2$ convergence without the variational gap correction used by Gap-SBM~\citep{collins2026gap,li2026gap}.
  \item \textit{An FFT--Woodbury solver combining Robin interface jumps with a global Cartesian reference operator.} Direct substitution of the face-local surrogate-flux maps removes the interface variables, and the Woodbury factorization in \eqnref{eq:intro-woodbury} couples the sharp interface jumps with a single transform-diagonalized Cartesian Laplacian shared across all grains. To the best of our knowledge, this provides the first FFT-accelerated solver for the Shifted Interface Method (SIM) and the broader SBM family.
  \item \textit{Tests on increasingly complex grain networks.} The numerical studies cover oblique interfaces, two-dimensional Voronoi networks, corners and triple junctions, three-dimensional bicrystals and polycrystals, and heterogeneous bulk conductivity. They measure accuracy and serial cost against an independent interface-fitted discretization.
\end{itemize}

The remainder of the paper is organized as follows. \secref{sec:preliminaries} defines the Robin interface problem, establishes its continuous well-posedness, and introduces the interface geometry. \secref{sec:Math} derives the finite-volume SIM discretization, assembles it into one linear system for the bulk unknowns, and analyzes its local consistency, \secref{sec:woodbury} develops the FFT--Woodbury reduction, and \secref{sec:implement} describes their computational implementation. \secref{sec:results} presents numerical studies progressing from isolated interfaces to two- and three-dimensional microstructures, followed by accuracy--cost comparisons. Finally, \secref{sec:conclusions} concludes the paper and outlines future directions. The notation used throughout this paper is summarized in \tabref{tab:supplementary-nomenclature}.

\begin{figure}[!t]
\centering
\begingroup

% --- Shared grain geometry and size. Change only this number to resize both main squares. ---
\def\transformMainSize{4.60} % cm; 1.35x the previous 3.40 cm size
\newcommand{\transformNineGrains}[1]{%
  \fill[blue!#1]    (0,0) -- (0.3825,0) -- (0.3283,0.3351) -- (0.3029,0.3578) -- (0,0.3222) -- cycle;
  \fill[orange!#1]  (0.2930,0.6471) -- (0,0.7009) -- (0,0.3222) -- (0.3029,0.3578) -- (0.3210,0.6026) -- cycle;
  \fill[green!#1]   (0.3144,1) -- (0,1) -- (0,0.7009) -- (0.2930,0.6471) -- cycle;
  \fill[purple!#1]  (0.3825,0) -- (0.7165,0) -- (0.6475,0.3642) -- (0.3283,0.3351) -- cycle;
  \fill[teal!#1]    (0.6815,0.7096) -- (0.3210,0.6026) -- (0.3029,0.3578) -- (0.3283,0.3351) -- (0.6475,0.3642) -- (0.6800,0.3934) -- (0.7312,0.6514) -- cycle;
  \fill[red!#1]     (0.6432,1) -- (0.3144,1) -- (0.2930,0.6471) -- (0.3210,0.6026) -- (0.6815,0.7096) -- cycle;
  \fill[brown!#1]   (0.7165,0) -- (1,0) -- (1,0.2895) -- (0.6800,0.3934) -- (0.6475,0.3642) -- cycle;
  \fill[olive!#1]   (1,0.2895) -- (1,0.6429) -- (0.7312,0.6514) -- (0.6800,0.3934) -- cycle;
  \fill[magenta!#1] (1,0.6429) -- (1,1) -- (0.6432,1) -- (0.6815,0.7096) -- (0.7312,0.6514) -- cycle;
}
\newcommand{\transformGrainEdges}{%
  \draw[grainedge]
    (0,0.3222) -- (0.3029,0.3578) -- (0.3283,0.3351) -- (0.3825,0)
    (0,0.7009) -- (0.2930,0.6471) -- (0.3210,0.6026) -- (0.3029,0.3578)
    (0.3144,1) -- (0.2930,0.6471)
    (0.7165,0) -- (0.6475,0.3642) -- (0.3283,0.3351)
    (0.3210,0.6026) -- (0.6815,0.7096) -- (0.6432,1)
    (0.6475,0.3642) -- (0.6800,0.3934) -- (0.7312,0.6514) -- (0.6815,0.7096)
    (1,0.2895) -- (0.6800,0.3934)
    (1,0.6429) -- (0.7312,0.6514);
}
\newcommand{\transformDimensions}{%
  \draw[dimline] (0,1.08) -- (1,1.08);
  \node at (.50,1.16) {$L_x$};
  \draw[dimline] (-.09,0) -- (-.09,1);
  \node[rotate=90] at (-.17,.50) {$L_y$};
}

% =========================================================
% (a) N grain-wise extended fields / N base inversions
% =========================================================
\begin{subfigure}[t]{0.47\linewidth}
\centering
\begin{tikzpicture}[
    x=1cm,y=1cm,font=\scriptsize,
    baseline=(current bounding box.north),
    line join=round,line cap=round]
\tikzset{
  grainedge/.style={draw=black!70,line width=0.45pt},
  domedge/.style={draw=black,line width=0.85pt},
  dimline/.style={-{Latex[length=1.2mm]},line width=0.45pt},
  flowarrow/.style={-{Latex[length=1.35mm]},line width=0.60pt}
}
% Identical canvas in (a) and (b): controls top alignment and captions.
\path[use as bounding box] (0,0) rectangle (6.72,8.56);

% Main square: bottom-left (1.06,3.06), 4.60 cm x 4.60 cm.
\begin{scope}[shift={(1.06,3.06)}]
  \begin{scope}[scale=\transformMainSize]
    \transformNineGrains{14}
    \transformGrainEdges
    \draw[domedge] (0,0) rectangle (1,1);
    \node at (.15,.85) {$g_1$};
    \node at (.16,.53) {$g_2$};
    \node at (.17,.16) {$g_3$};
    \node at (.53,.86) {$g_4$};
    \node at (.50,.52) {$g_5$};
    \node at (.56,.16) {$g_6$};
    \node at (.86,.84) {$g_7$};
    \node at (.86,.51) {$g_8$};
    \node at (.86,.16) {$g_9$};
    \transformDimensions
  \end{scope}
\end{scope}

% Arrow -> brace -> separated arrows; no crossing of the brace curve.
\draw[flowarrow] (3.36,3.00) -- (3.36,2.57);
\draw[decorate,decoration={brace,amplitude=3.6pt},line width=.55pt]
    (0.74,2.43) -- (5.98,2.43);
\foreach \x in {0.96,2.94,5.76}{
  \draw[flowarrow] (\x,2.18) -- (\x,1.83);
}

% Small field D1: g1 in original relative position, rest zero-padded.
\begin{scope}[shift={(0.35,0.52)}]
  \begin{scope}[scale=1.22]
    \fill[gray!8] (0,0) rectangle (1,1);
    \filldraw[fill=green!16,grainedge]
        (0.3144,1) -- (0,1) -- (0,0.7009) -- (0.2930,0.6471) -- cycle;
    \draw[domedge] (0,0) rectangle (1,1);
    \draw[dimline] (0,-.10) -- (1,-.10);
    \node at (.5,-.20) {$L_x$};
    \draw[dimline] (-.10,0) -- (-.10,1);
    \node[rotate=90] at (-.22,.50) {$L_y$};
  \end{scope}
\end{scope}
\node[anchor=south west,inner sep=0pt] at (.37,1.79) {$\bar u_1$};

% Small field D2: g2 in original relative position.
\begin{scope}[shift={(2.33,0.52)}]
  \begin{scope}[scale=1.22]
    \fill[gray!8] (0,0) rectangle (1,1);
    \filldraw[fill=orange!16,grainedge]
        (0.2930,0.6471) -- (0,0.7009) -- (0,0.3222)
        -- (0.3029,0.3578) -- (0.3210,0.6026) -- cycle;
    \draw[domedge] (0,0) rectangle (1,1);
    \draw[dimline] (0,-.10) -- (1,-.10);
    \node at (.5,-.20) {$L_x$};
    \draw[dimline] (-.10,0) -- (-.10,1);
    \node[rotate=90] at (-.22,.50) {$L_y$};
  \end{scope}
\end{scope}
\node[anchor=south west,inner sep=0pt] at (2.35,1.79) {$\bar u_2$};

% Intermediate grain-wise domains are omitted for legibility.
\node at (4.39,1.14) {$\cdots$};

% Small field Dn: last grain g9 in original relative position.
\begin{scope}[shift={(5.15,0.52)}]
  \begin{scope}[scale=1.22]
    \fill[gray!8] (0,0) rectangle (1,1);
    \filldraw[fill=brown!16,grainedge]
        (0.7165,0) -- (1,0) -- (1,0.2895)
        -- (0.6800,0.3934) -- (0.6475,0.3642) -- cycle;
    \draw[domedge] (0,0) rectangle (1,1);
    \draw[dimline] (0,-.10) -- (1,-.10);
    \node at (.5,-.20) {$L_x$};
    \draw[dimline] (-.10,0) -- (-.10,1);
    \node[rotate=90] at (-.22,.50) {$L_y$};
  \end{scope}
\end{scope}
\node[anchor=south west,inner sep=0pt] at (5.17,1.79) {$\bar u_{N_g}$};
\end{tikzpicture}
\caption{Grain-wise zero-padded Cartesian extensions, with one base inversion per grain.}
\label{fig:transform-organization-dd}
\end{subfigure}%
\hfill%
% =========================================================
% (b) Single whole-domain Cartesian field / base inversion
% =========================================================
\begin{subfigure}[t]{0.47\linewidth}
\centering
\begin{tikzpicture}[
    x=1cm,y=1cm,font=\scriptsize,
    baseline=(current bounding box.north),
    line join=round,line cap=round]
\tikzset{
  grainedge/.style={draw=black!70,line width=0.45pt},
  domedge/.style={draw=black,line width=0.85pt},
  dimline/.style={-{Latex[length=1.2mm]},line width=0.45pt}
}
% Exactly the same visual canvas as panel (a); main squares top-aligned.
\path[use as bounding box] (0,0) rectangle (6.72,8.56);

% Exact same position and dimensions as the main square in (a).
\begin{scope}[shift={(1.06,3.06)}]
  \begin{scope}[scale=\transformMainSize]
    \transformNineGrains{18}
    % One Cartesian grid for the full domain.
    \draw[black!35,step=0.0625,line width=0.18pt] (0,0) grid (1,1);
    \transformGrainEdges
    % Retain the ORIGINAL red Woodbury cell-face overlay.
    % This file must exist in your Overleaf project.
    % Generated by Figures/generate_transform_organization_faces.py.
% 69 surrogate control-volume faces on the 17 x 17 node grid.
\draw[red!75!black,line width=1.15pt] (0.0938,0.3438) -- (0.0312,0.3438);
\draw[red!75!black,line width=1.15pt] (0.0938,0.6562) -- (0.0938,0.7188);
\draw[red!75!black,line width=1.15pt] (0.0938,0.7188) -- (0.0312,0.7188);
\draw[red!75!black,line width=1.15pt] (0.1562,0.3438) -- (0.0938,0.3438);
\draw[red!75!black,line width=1.15pt] (0.1562,0.6562) -- (0.0938,0.6562);
\draw[red!75!black,line width=1.15pt] (0.2188,0.3438) -- (0.1562,0.3438);
\draw[red!75!black,line width=1.15pt] (0.2188,0.6562) -- (0.1562,0.6562);
\draw[red!75!black,line width=1.15pt] (0.2812,0.3438) -- (0.2188,0.3438);
\draw[red!75!black,line width=1.15pt] (0.2812,0.3438) -- (0.2812,0.4062);
\draw[red!75!black,line width=1.15pt] (0.2812,0.4062) -- (0.2812,0.4688);
\draw[red!75!black,line width=1.15pt] (0.2812,0.5938) -- (0.2812,0.6562);
\draw[red!75!black,line width=1.15pt] (0.2812,0.6562) -- (0.2188,0.6562);
\draw[red!75!black,line width=1.15pt] (0.2812,0.6562) -- (0.2812,0.7188);
\draw[red!75!black,line width=1.15pt] (0.2812,0.7188) -- (0.2812,0.7812);
\draw[red!75!black,line width=1.15pt] (0.2812,0.7812) -- (0.2812,0.8438);
\draw[red!75!black,line width=1.15pt] (0.2812,0.8438) -- (0.2812,0.9062);
\draw[red!75!black,line width=1.15pt] (0.2812,0.9062) -- (0.2812,0.9688);
\draw[red!75!black,line width=1.15pt] (0.3438,0.0312) -- (0.3438,0.0938);
\draw[red!75!black,line width=1.15pt] (0.3438,0.0938) -- (0.3438,0.1562);
\draw[red!75!black,line width=1.15pt] (0.3438,0.1562) -- (0.3438,0.2188);
\draw[red!75!black,line width=1.15pt] (0.3438,0.2188) -- (0.3438,0.2812);
\draw[red!75!black,line width=1.15pt] (0.3438,0.2812) -- (0.3438,0.3438);
\draw[red!75!black,line width=1.15pt] (0.3438,0.3438) -- (0.2812,0.3438);
\draw[red!75!black,line width=1.15pt] (0.3438,0.4688) -- (0.2812,0.4688);
\draw[red!75!black,line width=1.15pt] (0.3438,0.4688) -- (0.3438,0.5312);
\draw[red!75!black,line width=1.15pt] (0.3438,0.5312) -- (0.3438,0.5938);
\draw[red!75!black,line width=1.15pt] (0.3438,0.5938) -- (0.2812,0.5938);
\draw[red!75!black,line width=1.15pt] (0.3438,0.9688) -- (0.2812,0.9688);
\draw[red!75!black,line width=1.15pt] (0.3438,0.0312) -- (0.4062,0.0312);
\draw[red!75!black,line width=1.15pt] (0.4062,0.3438) -- (0.3438,0.3438);
\draw[red!75!black,line width=1.15pt] (0.4062,0.5938) -- (0.3438,0.5938);
\draw[red!75!black,line width=1.15pt] (0.4062,0.5938) -- (0.4062,0.6562);
\draw[red!75!black,line width=1.15pt] (0.4688,0.3438) -- (0.4062,0.3438);
\draw[red!75!black,line width=1.15pt] (0.4688,0.6562) -- (0.4062,0.6562);
\draw[red!75!black,line width=1.15pt] (0.5312,0.3438) -- (0.4688,0.3438);
\draw[red!75!black,line width=1.15pt] (0.5312,0.6562) -- (0.4688,0.6562);
\draw[red!75!black,line width=1.15pt] (0.5938,0.3438) -- (0.5312,0.3438);
\draw[red!75!black,line width=1.15pt] (0.5938,0.6562) -- (0.5312,0.6562);
\draw[red!75!black,line width=1.15pt] (0.5938,0.6562) -- (0.5938,0.7188);
\draw[red!75!black,line width=1.15pt] (0.6562,0.1562) -- (0.6562,0.2188);
\draw[red!75!black,line width=1.15pt] (0.6562,0.2188) -- (0.6562,0.2812);
\draw[red!75!black,line width=1.15pt] (0.6562,0.2812) -- (0.6562,0.3438);
\draw[red!75!black,line width=1.15pt] (0.6562,0.3438) -- (0.5938,0.3438);
\draw[red!75!black,line width=1.15pt] (0.6562,0.3438) -- (0.6562,0.4062);
\draw[red!75!black,line width=1.15pt] (0.6562,0.7188) -- (0.5938,0.7188);
\draw[red!75!black,line width=1.15pt] (0.6562,0.7188) -- (0.6562,0.7812);
\draw[red!75!black,line width=1.15pt] (0.6562,0.7812) -- (0.6562,0.8438);
\draw[red!75!black,line width=1.15pt] (0.6562,0.8438) -- (0.6562,0.9062);
\draw[red!75!black,line width=1.15pt] (0.6562,0.9062) -- (0.6562,0.9688);
\draw[red!75!black,line width=1.15pt] (0.7188,0.0312) -- (0.7188,0.0938);
\draw[red!75!black,line width=1.15pt] (0.7188,0.0938) -- (0.7188,0.1562);
\draw[red!75!black,line width=1.15pt] (0.7188,0.1562) -- (0.6562,0.1562);
\draw[red!75!black,line width=1.15pt] (0.7188,0.3438) -- (0.7188,0.4062);
\draw[red!75!black,line width=1.15pt] (0.7188,0.4062) -- (0.6562,0.4062);
\draw[red!75!black,line width=1.15pt] (0.7188,0.4062) -- (0.7188,0.4688);
\draw[red!75!black,line width=1.15pt] (0.7188,0.4688) -- (0.7188,0.5312);
\draw[red!75!black,line width=1.15pt] (0.7188,0.5312) -- (0.7188,0.5938);
\draw[red!75!black,line width=1.15pt] (0.7188,0.5938) -- (0.7188,0.6562);
\draw[red!75!black,line width=1.15pt] (0.7188,0.6562) -- (0.7188,0.7188);
\draw[red!75!black,line width=1.15pt] (0.7188,0.7188) -- (0.6562,0.7188);
\draw[red!75!black,line width=1.15pt] (0.7812,0.3438) -- (0.7188,0.3438);
\draw[red!75!black,line width=1.15pt] (0.7812,0.6562) -- (0.7188,0.6562);
\draw[red!75!black,line width=1.15pt] (0.8438,0.3438) -- (0.7812,0.3438);
\draw[red!75!black,line width=1.15pt] (0.8438,0.6562) -- (0.7812,0.6562);
\draw[red!75!black,line width=1.15pt] (0.9062,0.2812) -- (0.9062,0.3438);
\draw[red!75!black,line width=1.15pt] (0.9062,0.3438) -- (0.8438,0.3438);
\draw[red!75!black,line width=1.15pt] (0.9062,0.6562) -- (0.8438,0.6562);
\draw[red!75!black,line width=1.15pt] (0.9688,0.2812) -- (0.9062,0.2812);
\draw[red!75!black,line width=1.15pt] (0.9688,0.6562) -- (0.9062,0.6562);
    \draw[domedge] (0,0) rectangle (1,1);
    \transformDimensions
  \end{scope}
\end{scope}
\end{tikzpicture}
\caption{A single whole-domain Cartesian field and one shared base inversion for all grains.}
\label{fig:transform-organization-global}
\end{subfigure}

\caption{Schematic comparison of grain-wise Cartesian extensions and the proposed single whole-domain formulation (\secref{sec:intro}).
(a) Grain-wise Cartesian extensions. Each grain is represented by a separate field on an identically sized Cartesian domain, with zero padding outside the corresponding grain. Each extended field requires its own FFT-based operator inversion \citep{chen2025fft,yang2025augmented}.
(b) Single whole-domain Cartesian field proposed in the current work (FFT--Woodbury SIM). All grains share one Cartesian base operator, with interface corrections handled through the Woodbury formulation.}
\label{fig:transform-organization}
\endgroup
\end{figure}

\begin{table}[!t]
\centering

\caption{Categorical comparison of representative interface formulations relevant to this work (\secref{sec:intro}).
The two sections distinguish a zero-thickness discrete locus from a cell-distributed or regularized representation. Within each section, methods are grouped by the condition imposed on the solved primary field and by the geometric representation of the interface.
The golden stars mark the three computational attributes targeted simultaneously in this work.
Only combinations represented among the selected references are listed.}

\begingroup

\scriptsize
\setlength{\tabcolsep}{4pt}
\renewcommand{\arraystretch}{1.18}

% Computational-role colors
\definecolor{mapNavy}{RGB}{40,86,112}
\definecolor{mapGold}{RGB}{196,139,45}
\definecolor{mapGray}{RGB}{105,112,118}
\definecolor{mapTeal}{RGB}{30,126,118}

% Table-section colors
\definecolor{mapHeader}{RGB}{226,234,239}
\definecolor{mapSharp}{RGB}{177,207,224}
\definecolor{mapSharpPale}{RGB}{241,247,250}
\definecolor{mapDistributed}{RGB}{231,203,151}
\definecolor{mapDistributedPale}{RGB}{251,247,238}

% Geometric-representation colors
\definecolor{geomVoxel}{RGB}{82,113,135}
\definecolor{geomSubcell}{RGB}{162,105,70}
\definecolor{geomTrue}{RGB}{105,88,145}

% Solid, five-point, golden star (Mario-inspired, without a face).
% Requires \usetikzlibrary{shapes.geometric}.
\newcommand{\targetstar}{%
  \tikz[baseline=-0.43ex]{%
    \node[
      star,
      star points=5,
      star point ratio=2.15,
      minimum size=1.95ex,
      inner sep=0pt,
      fill=yellow!85!orange,
      draw=orange!85!black,
      line width=0.28pt
    ] {};
  }%
}

% Computational-role labels
\newcommand{\fftrole}{%
  \tikz[baseline=-0.55ex]\node[
    draw=mapNavy!80!black,
    fill=mapNavy,
    text=white,
    font=\tiny\bfseries,
    minimum width=2.3em,
    minimum height=1.35em,
    inner sep=0pt
  ]{FFT};\nobreak\hspace{0.2em}\targetstar%
}

\newcommand{\pcrole}{%
  \tikz[baseline=-0.55ex]\node[
    draw=mapGold!80!black,
    fill=mapGold!35,
    font=\tiny\bfseries,
    minimum width=2.3em,
    minimum height=1.35em,
    inner sep=0pt
  ]{PC};%
}

\newcommand{\nofftrole}{%
  \tikz[baseline=-0.55ex]\node[
    draw=mapGray,
    fill=mapGray!10,
    font=\tiny\bfseries,
    minimum width=4.2em,
    minimum height=1.35em,
    inner sep=0pt
  ]{No FFT};%
}

\newcommand{\ourrole}{%
  \tikz[baseline=-0.55ex]\node[
    draw=mapTeal!80!black,
    fill=mapTeal,
    text=white,
    font=\tiny\bfseries,
    minimum width=2.3em,
    minimum height=1.35em,
    inner sep=0pt
  ]{FFT};\nobreak\hspace{0.2em}\targetstar%
}

% Geometric-representation labels
\newcommand{\geommark}[2]{%
  \textcolor{#1}{\rule[-0.25ex]{2.2pt}{2.6ex}}%
  \hspace{0.45em}\textbf{#2}%
}

\newcommand{\voxelgeom}{%
  \geommark{geomVoxel}{Voxel or staircase locus}%
}

\newcommand{\subcellgeom}{%
  \geommark{geomSubcell}{Reconstructed subcell locus}%
}

\newcommand{\truegeom}{%
  \geommark{geomTrue}{True-interface location retained\,\targetstar}%
}

\begin{tabularx}{\linewidth}{@{}
  >{\raggedright\arraybackslash}p{0.22\linewidth}
  >{\raggedright\arraybackslash}p{0.20\linewidth}
  >{\raggedright\arraybackslash}X
@{}}

\toprule

\rowcolor{mapHeader}
\textbf{Condition on solved primary field}
&
\textbf{Geometric representation}
&
\textbf{Representative methods}
\\

\midrule

% ---------------------------------------------------------
% Sharp-locus representation
% ---------------------------------------------------------

\rowcolor{mapSharp}
\multicolumn{3}{@{}l}{%
  \textbf{(a) Sharp-locus representation}}
\\

\rowcolor{mapSharpPale}
Perfect bond or no separate interface law
&
\voxelgeom
&
\fftrole\ Voxel FFT~%
\citep{moulinec1998numerical,vondrejc2014fft,willot2015fourier};
\newline
\fftrole\ GB Robin, voxel-polycrystal example\textsuperscript{\ensuremath{\dagger}}~%
\citep{zecevic2024generalized}
\\

\cmidrule(l){2-3}

\rowcolor{mapSharpPale}
&
\truegeom
&
\fftrole\ Conformal-grid LS-EVPFFT~%
\citep{zecevic2026achieving};
\newline
\pcrole\ Fourier method on boundary-conforming transformed grids~%
\citep{bignonnet2026fourier};
\newline
\pcrole\ X-FFT~%
\citep{gehrig2025x,gehrig2026stable};
\newline
\fftrole\ GB Robin, conformal-laminate example\textsuperscript{\ensuremath{\dagger}}~%
\citep{zecevic2024generalized}
\\

\midrule

\rowcolor{mapSharpPale}
Prescribed or nonconstitutive boundary/jump data
&
\truegeom
&
\fftrole\ Classical capacitance matrix~%
\citep{buzbee1971direct,proskurowski1976on};
\newline
\nofftrole\ IIM/ghost fluid~%
\citep{leveque1994immersed,liu2000boundary,bochkov2020solving};
\newline
\fftrole\ Immersed boundary/interface $+$ SMW~%
\citep{chatelin2014hybrid,gillis2018fast};
\newline
\fftrole\ Fast Poisson augmented IIM~%
\citep{li1998fast};
\newline
\fftrole\ Fast Poisson augmented MIB~%
\citep{feng2019augmented,feng2020fourth};
\newline
\nofftrole\ Difference potentials~%
\citep{ryabenkii2002method};
\newline
\nofftrole\ SBM/SIM~%
\citep{main2018shifteda,li2020shifted};
\newline
\fftrole\ Domain-decomposed augmented IIM/MIB~%
\citep{chen2025fft,yang2025augmented};
\newline
\fftrole\ Sharp-edged-corner iAMIB~%
\citep{yang2026fft}
\\

\midrule

\rowcolor{mapSharpPale}
Unknown-dependent Robin/interface law\,\targetstar
&
\truegeom
&
\nofftrole\ Robin/interface Nitsche, CutFEM, and XFEM~%
\citep{hansbo2004finite,annavarapu2012robust,
       burman2018deriving,zhu2011three};
\newline
\nofftrole\ Shifted cohesive zone method (SCZM)~%
\citep{yang2026shifteda};
\newline
\nofftrole\ Cartesian interface Robin models~%
\citep{leguebe2015second,guittet2017voronoi};
\newline
\fftrole\ Thermal Kapitza FFT homogenization~%
\citep{monchiet2018fft,to2023boundary};
\newline
\fftrole\ Spring-interface FFT~%
\citep{taut2023numerical};
\newline
\ourrole\
\textcolor{mapTeal!75!black}{%
  \textbf{Present FFT--Woodbury SIM}}
\\

\midrule

% ---------------------------------------------------------
% Cell-distributed or regularized representation
% ---------------------------------------------------------

\rowcolor{mapDistributed}
\multicolumn{3}{@{}l}{%
  \textbf{(b) Cell-distributed or regularized representation}}
\\

\rowcolor{mapDistributedPale}
Perfect bond or no separate interface law
&
\subcellgeom
&
\fftrole\ Filtered coefficients and composite voxel/boxel~%
\citep{gelebart2015filtering,kabel2015use,keshav2023fft}
\\

\midrule

\rowcolor{mapDistributedPale}
Unknown-dependent Robin/interface law\,\targetstar
&
\subcellgeom
&
\fftrole\ Cohesive composite voxel~%
\citep{chen2021fft}
\\

\cmidrule(l){2-3}

\rowcolor{mapDistributedPale}
&
\truegeom
&
\nofftrole\ Regularized XFEM~%
\citep{benvenuti2013variationally}
\\

\bottomrule

\end{tabularx}

\par\vspace{0.4em}

\begin{minipage}{\linewidth}
\scriptsize
\raggedright

\targetstar\ = Targeted computational attribute. The three desired attributes are an unknown-dependent Robin/interface law, retention of the true interface location, and an FFT-based primary/base solve; their combination is sought for geometrically faithful and efficient shifted-interface simulations.
\par\smallskip
\fftrole\ = FFT or another fast transform applies the primary/base solve;
\pcrole\ = FFT is confined to a preconditioner;
\nofftrole\ = no FFT use is demonstrated in the cited source. Blank entries in the first column continue the preceding condition. The colored markers in the second column distinguish the three geometric representations.

\par\smallskip
\textsuperscript{\ensuremath{\dagger}}The grain-boundary Robin law acts on an auxiliary plastic velocity gradient; the solved displacement remains single-valued, so both examples belong to the perfect-bond group.
\end{minipage}

\endgroup

\label{tab:related-work-map}
\end{table}

\FloatBarrier

% ============================================================================
\section{Problem Setting and Interface Geometry} \label{sec:preliminaries}
% ============================================================================

This section introduces the governing equations and the geometric framework. We first formulate the multi-grain conduction problem with Robin interface conditions (\secref{sec:problem}), then state its weak form and continuous well-posedness (\secref{sec:weak-form}), and finally introduce the background Cartesian grid, the surrogate facets, and their geometric projection to the true interface (\secref{sec:geom}).

% ----------------------------------------------------------------------------
\subsection{Physical problem and interface quantities} \label{sec:problem}
% ----------------------------------------------------------------------------

Let $\Om\subset\mathbb R^d$, with $d=2$ or $3$, be a bounded Lipschitz domain partitioned into $N_g$ pairwise disjoint open Lipschitz grains $\{\Om_g\}_{g=1}^{N_g}$ such that $\overline{\Om}=\bigcup_{g=1}^{N_g}\overline{\Om}_g$. The conductivity is a positive constant $k_g$ in grain $g$. For distinct grain labels $g$ and $g'$, let $\G_{gg'}\coloneqq\partial\Om_g\cap\partial\Om_{g'}=\G_{g'g}$ denote their shared physical interface. We focus on the pairwise interfaces of positive $(d-1)$-dimensional measure and separate them from the lower-dimensional junction skeleton (corners, triple lines, and multi-grain vertices of zero interface measure) where three or more grains meet. Let $\G\coloneqq\bigcup_{g<g'}\G_{gg'}$ denote the union of all internal interfaces.

On each pairwise interface, we choose a unit normal $\ntrue$ that points from the side called minus to the side called plus. The corresponding one-sided traces are $u^\pm\coloneqq\lim_{\epsilon\downarrow0}u(x\pm\epsilon\ntrue)$, and their jump is
\begin{equation}
  \ljump{u}\coloneqq u^- -u^+.
  \label{eq:jump-convention}
\end{equation}
Given a bulk source $f\in L^2(\Om)$, outer-boundary data $g_D$ that can be lifted grainwise into $\prod_{g=1}^{N_g}H^1(\Om_g)$, an interface Robin parameter $c_{\mathrm{gap}}>0$, and a prescribed flux offset $q_0\in L^2(\G)$ (the interface flux at zero jump), the Dirichlet problem for the grainwise field $u_g\coloneqq u|_{\Om_g}$ is
\begin{subequations}
\label{eq:model-problem}
\begin{align}
  -\nabla\cdot(k_g\nabla u_g)&=f &&\text{in }\Om_g, \label{eq:model-bulk}\\
  u_g&=g_D &&\text{on }\partial\Om_g\cap\partial\Om, \label{eq:model-dirichlet}\\
  -k^-\nabla u^-\cdot\ntrue&=-k^+\nabla u^+\cdot\ntrue=\lambda &&\text{on }\G_{gg'}, \label{eq:model-flux-equilibrium}\\
  \lambda&=c_{\mathrm{gap}}\ljump{u}+q_0 &&\text{on }\G_{gg'}. \label{eq:model-robin-law}
\end{align}
\end{subequations}
The outward normal is $\ntrue$ for the minus grain and $-\ntrue$ for the plus grain. Here $k^\pm$ denotes the conductivity of the minus or plus grain. The shared flux $\lambda=-k^\pm\nabla u^\pm\cdot\ntrue$ is measured along $\ntrue$, so it enters the two outward grain balances with opposite signs. In steady heat conduction, \eqnref{eq:model-robin-law} corresponds to an imperfect interface characterized by an interfacial conductance $c_{\mathrm{gap}}$ (the reciprocal of the Kapitza thermal resistance $R_{\mathrm{th}}=1/c_{\mathrm{gap}}$) \citep{hasselman1987effective,benveniste2006general}; in solid mechanics, its vector counterpart serves as the linear elastic prototype of a cohesive interface law \citep{yang2026shifteda}. Unlike standard Dirichlet or Neumann boundaries with prescribed values or fluxes, the Robin interface condition \eqnref{eq:model-robin-law} couples the shared normal flux to the unknown jump $\ljump{u}$. A discretization must therefore preserve two traces at the same physical interface point and use them to determine one shared true-normal flux.

% ----------------------------------------------------------------------------
\subsection{Continuous weak form and well-posedness} \label{sec:weak-form}
% ----------------------------------------------------------------------------

We first use the continuous weak form to establish that the Robin interface problem has a unique solution. The interface-fitted finite element reference in \appendixref{app:fitted-cg1-reference} discretizes this weak form. Our finite-volume method in \secref{sec:disc} starts from the same grainwise conservation law and derives a flux balance on each Cartesian control volume.

The Robin law allows the field to jump across a grain boundary, so we require $H^1$ regularity within each grain and allow separate traces on the interface. Let $\mathcal H\coloneqq\{v\in L^2(\Om):v|_{\Om_g}\in H^1(\Om_g)\ \text{for every grain } g\}$ denote the broken $H^1$ space with norm $\|v\|_{\mathcal H}^2\coloneqq\sum_{g=1}^{N_g}\|v\|_{H^1(\Om_g)}^2$. We impose the exterior Dirichlet condition strongly through the homogeneous test space $\mathcal H_0\coloneqq\{v\in\mathcal H:v=0\ \text{on }\partial\Om\}$ and the affine trial space $\mathcal H_{g_D}\coloneqq\{v\in\mathcal H:v=g_D\ \text{on }\partial\Om\}$, which contains the grainwise lifting $\tilde g_D$ of $g_D$. For a domain $\mathcal D$ and a surface $S$, define $(a,b)_{\mathcal D}\coloneqq\int_{\mathcal D} ab\,\mathrm dV$ and $\langle a,b\rangle_S\coloneqq\int_S ab\,\mathrm dS$, with the Euclidean dot product for vector arguments.

We multiply \eqnref{eq:model-bulk} by $v\in \mathcal H_0$ and integrate by parts within each grain. The outer-boundary terms vanish because $v=0$ on $\partial\Om$. On each interface, the minus grain contributes $\langle\lambda,v^-\rangle$ and the plus grain contributes $-\langle\lambda,v^+\rangle$, because $\lambda$ enters the two outward grain balances with opposite signs; together they give $\langle\lambda,\ljump{v}\rangle_{\G}$. Substituting the Robin law \eqnref{eq:model-robin-law} for $\lambda$ gives the continuous variational problem: find $u\in \mathcal H_{g_D}$ such that, for all $v\in \mathcal H_0$,
\begin{equation}
  (k\nabla u,\nabla v)_{\Om\setminus\G}
  +\langle c_{\mathrm{gap}}\ljump{u},\ljump{v}\rangle_{\G}
  =(f,v)_{\Om\setminus\G}
  -\langle q_0,\ljump{v}\rangle_{\G},
  \label{eq:broken-weak-form}
\end{equation}
where $k|_{\Om_g}=k_g$. Denote the bilinear form on the left by $a$. For $v\in \mathcal H_0$, $a(v,v)$ is the sum of the grainwise conduction energy and the interface Robin energy.

Assume that the conductivities and the interface conductance are bounded away from zero and infinity, $0<k_{\min}\le k_g\le k_{\max}<\infty$ and $0<c_{\min}\le c_{\mathrm{gap}}\le c_{\max}<\infty$. The bilinear form in \eqnref{eq:broken-weak-form} is then continuous on $\mathcal H$ by the trace theorem in each Lipschitz grain. To see what the energy controls, consider a field $v\in \mathcal H_0$ with $a(v,v)=0$. Both energy terms must vanish. The bulk term gives $\nabla v=\vect 0$ within each grain, so each grain carries a constant. The interface term gives $\ljump{v}=0$ on every interface of positive measure, so neighboring grains carry the same constant. This leaves one constant per connected group of grains. Each group meets $\partial\Om$ on a set of positive measure: its boundary has positive measure, and a positive-measure part shared with a grain outside the group would be an interface connecting that grain to the group. The condition $v=0$ on $\partial\Om$ therefore sets every constant to zero, so $v=0$.

Because $H^1(\Om_g)$ embeds compactly into $L^2(\Om_g)$ on each Lipschitz grain, a standard compactness argument turns this zero-kernel property into the broken Poincar\'e inequality $\|v\|_{\mathcal H}^2\le C_P a(v,v)$ for all $v\in \mathcal H_0$, where $C_P$ depends on the grain geometry, $k_{\min}$, and $c_{\min}$. This inequality is the coercivity of the bilinear form on $\mathcal H_0$. Writing $u=\tilde g_D+u_0$ reduces \eqnref{eq:broken-weak-form} to a coercive problem for $u_0\in \mathcal H_0$, whose right-hand side is continuous because $f\in L^2(\Om)$ and $q_0\in L^2(\G)$. The Lax--Milgram theorem then gives a unique weak solution $u\in \mathcal H_{g_D}$, independent of the chosen lifting. This result gives grainwise $H^1$ regularity. The local flux error estimate in \secref{sec:consistency} instead requires the stronger grainwise $C^3$ extension stated in \conditionref{cond:smooth} of \assumpref{assump:resolved} below, which can fail near junctions.

If a grain has no exterior Dirichlet boundary of positive measure, a field equal to one on that grain and zero elsewhere belongs to $\mathcal H_0$. Its bulk energy vanishes and its interface energy tends to zero as $c_{\mathrm{gap}}\to0$, so the coercivity bound deteriorates in this limit for such geometries.

The fitted Galerkin reference inherits coercivity because its homogeneous test space is a subspace of $\mathcal H_0$. In the finite-volume scheme, the Robin law enters through the shared true-normal flux at $x_{\G}$. On each side of the interface, we use this flux to reconstruct the Cartesian-normal flux at the surrogate-facet midpoint and insert it into the adjacent nodal balance. This assembly requires no quadrature of the Robin term on $\G$. The resulting finite-volume matrix $A_{\mathrm{FV}}$ (\secref{sec:assembled-system}) is generally nonsymmetric, and its stability requires a separate discrete analysis. \secref{sec:capacitance-system} shows that its invertibility is equivalent to that of the capacitance operator, but we prove neither invertibility nor a grid-independent stability bound.

% ----------------------------------------------------------------------------
\subsection{Cartesian and true-interface geometry} \label{sec:geom}
% ----------------------------------------------------------------------------

The polycrystal is embedded in a uniform Cartesian grid of spacing $h$, where each grid node $P$ carries a deterministic label $g(P)$ of a grain containing it. If a grid node falls on an internal interface or junction within the geometric containment tolerance, it is assigned deterministically to the smallest containing grain index so that every node belongs to exactly one grain. We denote by $\partial\Om_h$ the set of grid nodes on $\partial\Om$. We first define two geometric entities illustrated in \figref{subfig:facet-same-grain}:
\begin{itemize}
  \item A \emph{Cartesian bond} $E_{PQ}$ is the line segment of length $h$ joining two neighboring Cartesian nodes $P$ and $Q$. Its midpoint is denoted by $M_{PQ}$.
  \item The corresponding \emph{dual facet} $F_{PQ}$ passes through $M_{PQ}$ and is perpendicular to $E_{PQ}$. Its measure is $|F_{PQ}|=h^{d-1}$: it is a segment of length $h$ in two dimensions and a square of area $h^2$ in three dimensions.
\end{itemize}

When $P$ and $Q$ belong to different grains ($g(P)\ne g(Q)$), $E_{PQ}$ is a \emph{cross-grain bond}. We order its endpoints deterministically as $(P^-,P^+)$ such that $P^-$ is an interior balance node ($P^- \notin \partial\Omega_h$, with $P^- < P^+$ in global node numbering when both are interior), with corresponding grain labels $g^\pm\coloneqq g(P^\pm)$, and define the axis-aligned surrogate unit normal as $\tn\coloneqq (P^+-P^-)/h$. The dual facet is then designated as a \emph{surrogate facet} $\tF_{P^-P^+}$, where the tilde indicates that it receives a shifted interface flux rather than the standard two-point flux (\figref{subfig:facet-cross-grain}). We denote its midpoint by $M_s$. The set of all uniquely oriented surrogate facets is denoted by $\cutfaces$.

For each surrogate facet $\tF_{P^-P^+}\in\cutfaces$, we project its midpoint $M_s$ onto the physical interface $\G_{g^-g^+}$ shared by the two endpoint grains to find the closest interface point $x_{\G}$ and its unit normal $\ntrue$ pointing from $g^-$ to $g^+$:
\begin{equation}
  x_{\G} \in \operatorname*{argmin}_{y\in\G_{g^-g^+}}\lVert y-M_s\rVert,
  \qquad
  \vect d \coloneqq x_{\G}-M_s,
  \label{eq:pair-interface-projection-rule}
\end{equation}
with $\lVert\ntrue\rVert=1$ and $\ntrue\cdot\tn>0$ evaluated at $x_{\G}$. The prescribed flux offset $q_0 = q_0(x_{\G},\ntrue)$ is evaluated with this facet-oriented normal $\ntrue$; because $q_0(x_{\G},-\ntrue) = -q_0(x_{\G},\ntrue)$ is odd under normal reversal, swapping the endpoint roles flips the signs of $\tn$, $\ntrue$, $\ljump{u}$, $\lambda$, and $q_0$ consistently, leaving the physical balance invariant. Restricting the projection search to the grain pair $\G_{g^-g^+}$ prevents the projection from selecting an interface belonging to a third grain near corners and triple junctions.

When $\G_{g^-g^+}$ is represented by flat pieces, namely line segments in two dimensions and planar polygons such as triangles or quadrilaterals in three dimensions, $M_s$ may be equally close to two or more pieces, for example when its closest point lies on an edge or vertex that they share. We then select the piece with the lowest index, and use its closest point and oriented normal; setup aborts if the resulting orientation satisfies $\ntrue\cdot\tn\le 0$. For a locally planar interface crossed once by the bond, $P^-$ and $P^+$ lie on opposite sides of the interface and $\ntrue\cdot\tn>0$ holds automatically. A nonpositive value therefore indicates either that the grid spacing $h$ does not resolve the interface or that its flat pieces are folded or inconsistently oriented relative to the grain labels. In either case we abort setup rather than assemble an interface law with the wrong sign; the remedy is a finer grid in the first case and, in the second, regenerating the flat pieces so that they are consistently oriented and accurately approximate $\G_{g^-g^+}$. Positive interface measure and $\ntrue\cdot\tn>0$ are necessary conditions for a resolved interface, and checking them for each cross-grain bond detects the most severe resolution failures at setup. Because they are not sufficient, \assumpref{assump:resolved} below states the complete requirements.

The local flux error analysis in \secref{sec:consistency} is asymptotic in the grid spacing $h\to 0$: it expands each grainwise solution in a Taylor series around the projected point $x_{\G}$ and bounds the reconstruction error by the Taylor remainder. We list the four geometric and smoothness conditions that this analysis requires in the order of the steps they support: interface projection, local patch reconstruction, and Taylor expansion.
\begin{assumption}[Resolved geometry and regularity]\label{assump:resolved}
As $h\to 0$, the following conditions hold.
\begin{enumerate}[leftmargin=*,itemsep=2pt,topsep=3pt,label=(A\arabic*)]
  \item \label{cond:separation}\textbf{Local separation.} Interfaces are locally separated at scale $\bigO(h)$: each cross-grain bond crosses exactly one pairwise interface, and its projection offset satisfies $\|\vect d\|_2\le C_{\mathrm{off}}h$, so the Taylor shift from $x_{\G}$ to the facet midpoint $M_s$ spans only $\bigO(h)$.
  \item \label{cond:normal}\textbf{Unique normal.} The true-interface normal $\ntrue$ is unique at each projected point $x_{\G}$, so the interface law is evaluated in a well-defined direction.
  \item \label{cond:patches}\textbf{Uniformly stable patches.} Each one-sided patch $\mathcal P^\sigma$, namely the set of same-grain nodes used to fit a local quadratic polynomial on one side of the interface (\secref{sec:surrogate-flux}), lies within a fixed number of grid cells of $x_{\G}$, and its scaled design matrix $M^\sigma$ (\appendixref{app:reconstruction-maps}) has full column rank with $\|(M^\sigma)^\dagger\|_2\le C_M$, where $C_M$ is independent of the facet and of $h$. Full column rank alone gives a finite bound for each patch; the local estimate requires this bound to hold uniformly over all facets and grid spacings, so that the reconstruction error is controlled by the Taylor remainder at the patch nodes.
  \item \label{cond:smooth}\textbf{Smooth extensions.} Each grainwise solution $u_g$ extends to $\bar u_g\in C^3$ on an $\bigO(h)$ neighborhood covering the adjacent control volumes, same-grain bonds, and patches, with third derivatives bounded independently of $h$, so the Taylor remainder is $\bigO(h^3)$ at every patch node.
\end{enumerate}
\end{assumption}
The setup checks the measure and orientation of the selected interface and applies the patch acceptance criteria in \appendixref{app:reconstruction-acceptance}. These criteria enforce \conditionref{cond:patches} whenever setup succeeds: accepted patch radii are at most seven grid cells, and because the constant basis function gives $\sigma_{\max}(M^\sigma)\ge\sqrt{m_\sigma}\ge1$, the full-rank and conditioning guards give $\|(M^\sigma)^\dagger\|_2=\kappa_2(M^\sigma)/\sigma_{\max}(M^\sigma)\le10^8$. This bound is uniform but far from sharp; it ensures that \conditionref{cond:patches} holds, whereas the constants in the local estimate depend on the actual patch norms. \conditionref{cond:patches} therefore reduces to the requirement that an acceptable patch exist within the radius sequence for every facet and every $h$. Near a junction, a bond can pass through a third grain even when its endpoints have different labels and the selected interface passes the orientation check. The single-crossing requirement in \conditionref{cond:separation} therefore remains a hypothesis of the local estimate. Where adjacent flat pieces meet at an angle, selecting a piece determines which normal the implementation uses, but \conditionref{cond:normal} requires a unique geometric normal at the projection. \conditionref{cond:smooth} separately requires a smooth extension of the solution in each grain and can fail at a junction where the solution is singular.

In summary, each cross-grain bond is associated with the geometric data
\begin{equation}
  \left(P^-,P^+,M_s,\tn,x_{\G},\ntrue,\vect{d}\right).
  \label{eq:cross-grain-facet-data}
\end{equation}
This tuple links the physical-interface geometry $(x_{\G},\ntrue)$, where the one-sided traces and Robin condition are evaluated, to the surrogate-facet geometry $(M_s,\tn)$, where the shifted fluxes enter the neighboring Cartesian finite-volume balances.

\begin{figure}[!htbp]

\centering

\begin{subfigure}[t]{0.34\linewidth}
\vspace{0pt}
\centering

\begin{tikzpicture}[x=1.15cm,y=1.15cm,>=Latex,font=\small]

  \coordinate (P) at (1,1);
  \coordinate (Q) at (2,1);
  \coordinate (Ms) at (1.5,1);

  \fill[blue!9] (0,0) rectangle (3,2);

  \foreach \x in {0,1,2,3}{\draw[black!35,line width=0.4pt] (\x,0)--(\x,2);}
  \foreach \y in {0,1,2}{\draw[black!35,line width=0.4pt] (0,\y)--(3,\y);}

  \foreach \x in {0.5,1.5,2.5}{\draw[black!22,densely dashed,line width=0.35pt] (\x,0)--(\x,2);}
  \foreach \y in {0.5,1.5}{\draw[black!22,densely dashed,line width=0.35pt] (0,\y)--(3,\y);}

  \draw[black!80,line width=1.15pt] (P)--(Q);
  \draw[teal!70!black,line width=1.8pt] (1.5,0.5)--(1.5,1.5);

  \fill[blue!75!black] (P) circle (1.9pt);
  \fill[blue!75!black] (Q) circle (1.9pt);
  \fill[teal!70!black] (Ms) circle (1.9pt);

  \node[below left=2pt] at (P) {$P$};
  \node[below right=2pt] at (Q) {$Q$};
  \node[below=5pt,fill=white,inner sep=1pt] at (Ms) {$M_{PQ}$};

  \node[above=4pt,fill=white,inner sep=1pt] at (1.18,1) {$E_{PQ}$};
  \node[above left=1pt,text=teal!55!black] at (1.5,1.5) {$F_{PQ}$};

  \draw[<->,line width=0.7pt] (1,0.22)--node[fill=white,inner sep=1pt] {$h$}(2,0.22);
  \draw[<->,line width=0.7pt] (2.72,0.5)--node[right,fill=white,inner sep=1pt] {$h$}(2.72,1.5);

  \draw[line width=0.65pt] (1.5,1)++(0.11,0)--++(0,0.11)--++(-0.11,0);

\end{tikzpicture}

\caption{Same-grain bond. The dual facet $F_{PQ}$ receives the standard two-point flux.}

\label{subfig:facet-same-grain}

\end{subfigure}
\hfill
\begin{subfigure}[t]{0.62\linewidth}
\vspace{0pt}
\centering

\begin{tikzpicture}[x=1.42cm,y=1.28cm,>=Latex,font=\small]

  \coordinate (Pm) at (1,1);
  \coordinate (Pp) at (2,1);
  \coordinate (Ms) at (1.5,1);
  \coordinate (Xg) at (1.782,0.929);

  \fill[blue!9] (0,0)--(1.55,0)--(2.05,2)--(0,2)--cycle;
  \fill[orange!12] (1.55,0)--(3,0)--(3,2)--(2.05,2)--cycle;

  \foreach \x in {0,1,2,3}{\draw[black!35,line width=0.4pt] (\x,0)--(\x,2);}
  \foreach \y in {0,1,2}{\draw[black!35,line width=0.4pt] (0,\y)--(3,\y);}

  \foreach \x in {0.5,1.5,2.5}{\draw[black!22,densely dashed,line width=0.35pt] (\x,0)--(\x,2);}
  \foreach \y in {0.5,1.5}{\draw[black!22,densely dashed,line width=0.35pt] (0,\y)--(3,\y);}

  \draw[blue!75!black,line width=1.35pt] (1.55,0)--(2.05,2);
  \draw[black!80,line width=1.15pt] (Pm)--(Pp);
  \draw[red!75!black,line width=1.8pt] (1.5,0.5)--(1.5,1.5);

  \fill[blue!75!black] (Pm) circle (2pt);
  \fill[orange!85!black] (Pp) circle (2pt);
  \fill[red!75!black] (Ms) circle (1.9pt);
  \fill[blue!75!black] (Xg) circle (1.9pt);

  \node[below left=3pt] at (Pm) {$P^-$};
  \node[above right=2pt] at (Pp) {$P^+$};

  \node[above=5pt,fill=white,inner sep=1pt] at (1.15,1) {$E_{P^-P^+}$};
  \node[above left=1pt,text=red!70!black] at (1.5,1.5) {$\tF_{P^-P^+}$};

  \node[above left=1pt] at (0.62,1.67) {$\Om^-$};
  \node[above right=1pt] at (2.65,1.67) {$\Om^+$};
  \node[above right=1pt,text=blue!70!black,fill=white,inner sep=1pt] at (1.96,1.58) {$\G_{g^-g^+}$};

  \draw[->,black!80,line width=0.95pt] (Ms)--node[below=1pt,fill=white,inner sep=0.5pt] {$\vect d$}(Xg);
  \draw[->,red!75!black,line width=0.95pt] (Ms)--++(0.22,0) node[above=2pt,text=red!70!black] {$\tn$};
  \draw[->,blue!75!black,line width=0.95pt] (Xg)--++(0.45,-0.1125) node[below right=-1pt,text=blue!70!black] {$\ntrue$};

  \node[below left=7pt,fill=white,inner sep=1pt] at (Ms) {$M_s$};
  \node[below right=7pt,text=blue!70!black,fill=white,inner sep=1pt] at (Xg) {$x_{\G}$};

  \node[draw=red!60!black,fill=white,rounded corners=1.5pt,align=center,text width=2.75cm,inner sep=4pt,font=\footnotesize] (surbox) at (0.48,-0.68) {$\boldsymbol{(M_s,\tn)}$\\fluxes in the two Cartesian balances};

  \node[draw=blue!55!black,fill=white,rounded corners=1.5pt,align=center,text width=2.75cm,inner sep=4pt,font=\footnotesize] (truebox) at (2.60,-0.68) {$\boldsymbol{(x_{\G},\ntrue)}$\\traces and Robin flux};

  \draw[->,red!60!black,line width=0.7pt] (1.5,0.48) to[out=-110,in=90] (surbox.north);
  \draw[->,blue!55!black,line width=0.7pt] (Xg) to[out=-50,in=90] (truebox.north);

\end{tikzpicture}

\caption{Cross-grain bond. The grain-pair projection maps $M_s$ to $x_{\G}\in\G_{g^-g^+}$. The two geometric pairs have distinct roles in the interface treatment.}

\label{subfig:facet-cross-grain}

\end{subfigure}

\caption{Cartesian bonds and their dual facets in two dimensions (\secref{sec:geom}). The solid gray lines form the Cartesian grid, and the dashed gray lines mark dual-control-volume boundaries. Pale blue and orange identify the physical grains. The black segment is the Cartesian bond, the teal or red segment is its dual facet, and the blue line is the true grain interface. In three dimensions, the dual facet is a square of area $h^2$.}

\label{fig:interface-facet-construction}

\end{figure}

\FloatBarrier

% ============================================================================
\section{Shifted Interface Finite-Volume Discretization} \label{sec:Math}
% ============================================================================

The finite-volume balances need a flux on every facet, but on facets that cross a grain boundary the unknowns are stored only at the Cartesian nodes. We therefore first write the grainwise nodal balances on the fixed Cartesian grid (\secref{sec:disc}), then express each surrogate-facet flux as an affine function of the bulk nodal values by two-stage, one-sided quadratic fits (\secref{sec:surrogate-flux}), and finally substitute these fluxes into the balances to obtain one linear system for the bulk unknowns (\secref{sec:assembled-system}). \secref{sec:consistency} analyzes the local consistency of this system.

% ----------------------------------------------------------------------------
\subsection{Finite-volume SIM discretization} \label{sec:disc}
% ----------------------------------------------------------------------------

We use a nodal (vertex-centered) finite-volume formulation so that each reconstructed interface flux replaces a facet flux in the Cartesian stencil. Nodal regular-grid discretizations also support fast-transform bulk solvers \citep{leuschner2018fourier,ladecky2023optimal}. Unlike variational FEM--SIM and FEM--SBM formulations, where shifted conditions enter through weak-form boundary integrals \citep{main2018shifteda,li2020shifted}, we insert the fluxes directly into the nodal balances.

In conventional finite-volume methods, the two cells that share a facet use the same facet flux, so the fluxes cancel in pairs and the scheme is locally conservative. In our formulation, both grains use the single weighted interface flux $\lambda_h$ at $x_{\G}$, so the discrete true-normal interface flux is single-valued there. The surrogate fluxes $\surflux^-$ and $\surflux^+$ at $M_s$, however, are reconstructed from separate grainwise patches and approximate the flux along the Cartesian-facet normal $\tn$ rather than along $\ntrue$. Because the interface conditions constrain only the true-normal flux, $\surflux^-$ and $\surflux^+$ generally differ, and their difference need not vanish under grid refinement; \appendixref{app:flux-balance-diagnostic} shows what controls this difference.

Each Cartesian grid node $P$ owns a dual control volume $\mathcal V_P$, with the bulk unknown $u_P$ located at $P$, and $\mathcal N(P)$ denotes the set of its $2d$ axis-aligned neighbor nodes. In spatial dimension $d$, an interior control volume has measure $|\mathcal V_P|=h^d$, while each dual facet $F_{PQ}$ separating $P$ from a neighbor $Q\in\mathcal N(P)$ has area $|F_{PQ}|=h^{d-1}$, yielding the ratio $|F_{PQ}|/|\mathcal V_P|=1/h$.

Consider a dual control volume $\mathcal V_P$ whose node $P$ lies in grain $g\coloneqq g(P)$. If $\mathcal V_P\cap\Om_g=\mathcal V_P$, that is, the whole cell lies in grain $g$, the physical equation \eqnref{eq:model-bulk} holds on all of $\mathcal V_P$, and integrating it over the cell gives the standard finite-volume balance. If instead an interface $\G$ passes through $\mathcal V_P$, then $\mathcal V_P\cap\Om_g\subsetneq\mathcal V_P$: part of the cell lies in a neighboring grain, where the equation for grain $g$ does not hold. We nevertheless keep the whole cell $\mathcal V_P$ and write a single balance for grain $g$ on it: we do not split $\mathcal V_P$ along $\G$, and we evaluate the source at the centroid $P$ using the source of grain $g$.

To justify this single balance, we need a continuous equation for grain $g$ that holds on all of $\mathcal V_P$. We obtain one by treating grain $g$ as if it filled the whole cell: we use the smooth extension $\bar u_g$ of $u_g$ from \conditionref{cond:smooth} in \assumpref{assump:resolved} and define the extended source
\begin{equation}
  \bar f_g\coloneqq -k_g\Delta\bar u_g\quad\text{in }\mathcal V_P,
  \label{eq:extended-source}
\end{equation}
which equals $f$ inside $\Om_g$ because $\bar u_g=u_g$ there; in the part of $\mathcal V_P$ outside $\Om_g$, $\bar f_g$ is the source required by the extended field of grain $g$, not the physical source of the neighboring grain. By this definition, $-\nabla\cdot(k_g\nabla\bar u_g)=\bar f_g$ holds on all of $\mathcal V_P$, so we can integrate it over the full cell and apply the divergence theorem:
\begin{equation}
  \frac{1}{|\mathcal V_P|}\int_{\partial\mathcal V_P}-k_g\nabla \bar u_g\cdot\tn_{P}\,\mathrm dS
  =\frac{1}{|\mathcal V_P|}\int_{\mathcal V_P}\bar f_g\,\mathrm dV,
  \label{eq:control-volume-integral-form}
\end{equation}
where $\tn_P$ is the outward unit normal on $\partial\mathcal V_P$. When $\mathcal V_P$ lies entirely in grain $g$, $\bar u_g=u_g$ and $\bar f_g=f$ on the whole cell, so \eqnref{eq:control-volume-integral-form} is the standard balance. When an interface cuts $\mathcal V_P$, \eqnref{eq:control-volume-integral-form} balances the extended field of grain $g$ rather than the physical fields on each part, so it is not a cut-cell balance. The extension serves only the analysis: the implementation never constructs $\bar u_g$ or $\bar f_g$.

The discrete system distinguishes outer boundary nodes from interior balance nodes:

\paragraph{Dirichlet boundary nodes}
At boundary nodes $P\in\partial\Omega_h$, whose control volumes are clipped by $\partial\Omega$, we avoid integrating over the truncated cells and directly impose the prescribed value:
\begin{equation}
  u_P=g_D(P),\qquad P\in\partial\Omega_h.
  \label{eq:dirichlet-boundary-condition}
\end{equation}

\paragraph{Interior nodes}
For each interior node $P\notin\partial\Omega_h$, we discretize the control-volume integral (\eqnref{eq:control-volume-integral-form}) by evaluating the outward flux across each of the $2d$ dual facets $F_{PQ}$ separating $P$ from its neighbors $Q\in\mathcal N(P)$. Letting $\mathcal N_g(P)\coloneqq\{Q\in\mathcal N(P):g(Q)=g(P)\}$ collect same-grain neighbors, the flux across $F_{PQ}$ depends on the classification of $Q$:
\begin{itemize}[leftmargin=*,itemsep=2pt,topsep=2pt]
  \item \textbf{Same-grain neighbor ($Q\in\mathcal N_g(P)$):} The outward flux is approximated by the standard two-point difference $k_g(u_P-u_Q)/h$. Because $u_P$ and $u_Q$ are both values of $\bar u_g$, this difference approximates the extended flux across $F_{PQ}$, even when $\G$ passes through $\mathcal V_P$ elsewhere. If $Q\in\partial\Omega_h$, we keep $u_Q$ as an unknown fixed by the Dirichlet identity \eqnref{eq:dirichlet-boundary-condition} instead of moving $(k_g/h^2)g_D(Q)$ to the right-hand side. Both forms give the same solution, but keeping $u_Q$ lets the SIM and Cartesian operators act on the same nodal grid; the fast Dirichlet solve performs the substitution in \eqnref{eq:dirichlet-split-elim}.
  \item \textbf{Cross-grain surrogate ($Q\notin\mathcal N_g(P)$):} The Cartesian bond is cut by the physical interface, so $u_Q$ belongs to a different grain and is not a value of $\bar u_g$; the two-point difference therefore does not approximate the extended flux. Its flux is replaced by the reconstructed one-sided surrogate flux $\surflux_{P,\tF}$ (\secref{sec:surrogate-flux}) on the surrogate facet $\tF\in\cutfaces(P)$:
  \begin{equation}
    \surflux_{P,\tF}\coloneqq
    \begin{cases}
      \surflux^-, & P=P^-,\\
      -\surflux^+, & P=P^+,
    \end{cases}
    \label{eq:surrogate-facet-row-orientation}
  \end{equation}
  where the sign reflects the outward normal relative to $P$.
\end{itemize}
This classification depends only on the grain labels of the two bond endpoints, not on whether $\G$ passes through $\mathcal V_P$. Summing these facet fluxes and equating them to the nodal source $f_P\coloneqq f(P)$ yields the discrete balance equation for $P$:
\begin{equation}
  \frac{k_g}{h^2}\left[|\mathcal N_g(P)|u_P-\sum_{Q\in\mathcal N_g(P)}u_Q\right]
  +\frac{1}{h}\sum_{\tF\in\cutfaces(P)}\surflux_{P,\tF}
  =f_P.
  \label{eq:unified-control-volume-balance}
\end{equation}
Here $f_P$ is the source of grain $g$ at the node $P$, which is also the centroid of $\mathcal V_P$. Because $P\in\Om_g$ gives $\bar f_g(P)=f(P)$, $f_P$ is the midpoint approximation of the cell average of the extended source $\bar f_g$ in \eqnref{eq:control-volume-integral-form}, even when part of $\mathcal V_P$ lies in a neighboring grain. Lipschitz continuity of $\nabla\bar f_g$ on the cell gives second-order midpoint accuracy. This condition holds if the third derivatives of $\bar u_g$ are Lipschitz continuous, which is stronger than the $C^3$ regularity in \conditionref{cond:smooth}. The residual estimate in \secref{sec:consistency} does not use this quadrature, because it compares each balance directly with $f(P)$. For standard interior nodes away from interfaces ($\cutfaces(P)=\emptyset$), \eqnref{eq:unified-control-volume-balance} simplifies to the standard $(2d+1)$-point Laplacian stencil, i.e., the five-point stencil in two dimensions and the seven-point stencil in three dimensions.

% ----------------------------------------------------------------------------
\subsection{Surrogate-facet flux calculation by one-sided patch recovery}
\label{sec:surrogate-flux}
% ----------------------------------------------------------------------------

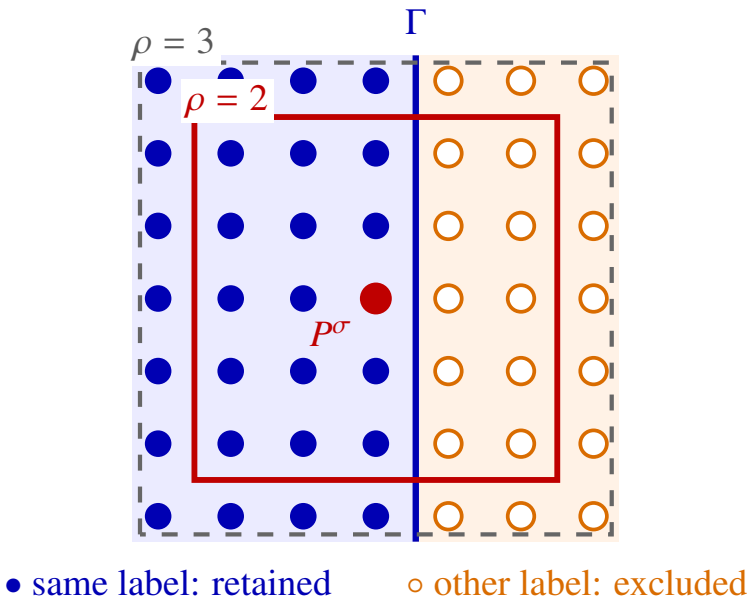
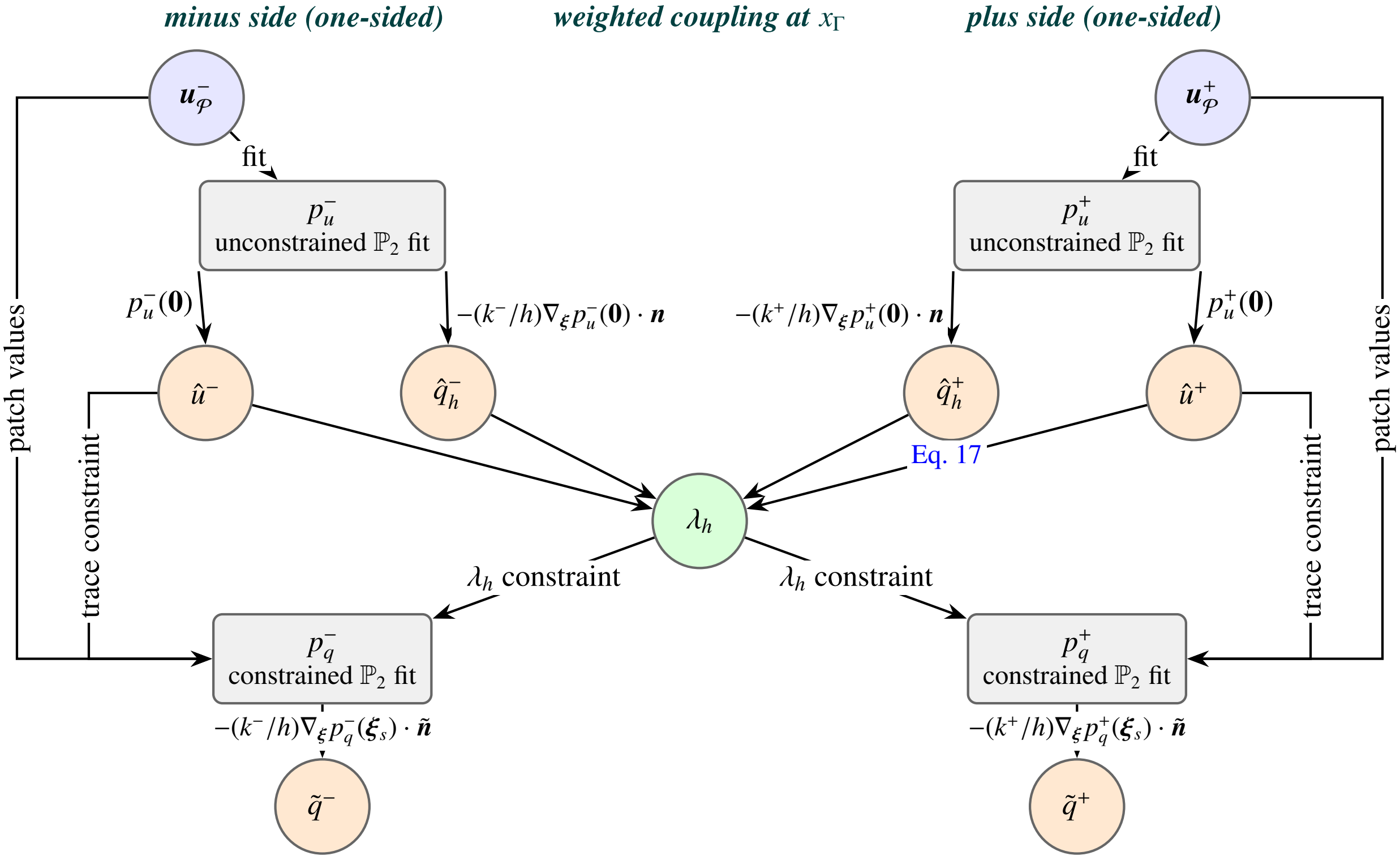
\begin{figure}[!htbp]
\centering
\begin{subfigure}[t]{0.45\linewidth}
\centering
\begin{tikzpicture}[x=0.48cm,y=0.48cm,>=Latex,font=\scriptsize]
  \fill[blue!8] (-3.35,-3.35) rectangle (0.55,3.35);
  \fill[orange!10] (0.55,-3.35) rectangle (3.35,3.35);
  \draw[blue!70!black,line width=1.2pt] (0.55,-3.35)--(0.55,3.35) node[above] {$\G$};
  \foreach \x in {-3,...,0}{\foreach \y in {-3,...,3}{\fill[blue!70!black] (\x,\y) circle (2.5pt);}}
  \foreach \x in {1,...,3}{\foreach \y in {-3,...,3}{\draw[orange!85!black,line width=0.7pt,fill=white] (\x,\y) circle (2.5pt);}}
  \draw[red!75!black,line width=1.1pt] (-2.5,-2.5) rectangle (2.5,2.5);
  \draw[black!60,dashed,line width=0.8pt] (-3.25,-3.25) rectangle (3.25,3.25);
  \fill[red!75!black] (0,0) circle (3.0pt);
  \node[below left=1pt,red!75!black] at (0,0) {$P^\sigma$};
  \node[red!75!black,fill=white,inner sep=1pt] at (-2.05,2.72) {$\rho=2$};
  \node[black!65,fill=white,inner sep=1pt] at (-2.78,3.50) {$\rho=3$};
  \node[anchor=north,align=center] at (0,-3.48) {\textcolor{blue!70!black}{$\bullet$ same label: retained}\qquad\textcolor{orange!85!black}{$\circ$ other label: excluded}};
\end{tikzpicture}
\caption{Cartesian patch filtered by grain label.}
\label{subfig:patch-filter}
\end{subfigure}
\vspace{0.6em}

\begin{subfigure}[t]{\linewidth}
\centering

\begin{tikzpicture}[
    x=1.05cm,
    y=1.15cm,
    bulk/.style={
        circle,
        draw=black!60,
        fill=blue!10,
        thick,
        minimum size=1.10cm,
        inner sep=2pt,
        font=\normalsize
    },
    trace/.style={
        circle,
        draw=black!60,
        fill=orange!18,
        thick,
        minimum size=1.10cm,
        inner sep=2pt,
        font=\normalsize
    },
    shared/.style={
        circle,
        draw=black!60,
        fill=green!15,
        thick,
        minimum size=1.10cm,
        inner sep=2pt,
        font=\normalsize
    },
    rec/.style={
        rectangle,
        rounded corners=3pt,
        draw=black!60,
        fill=black!6,
        thick,
        align=center,
        inner sep=5pt,
        font=\normalsize
    },
    op/.style={
        thick,
        -{Stealth[length=2.5mm]}
    },
    lbl/.style={
        midway,
        font=\normalsize,
        fill=white,
        inner sep=1.5pt
    },
    mathlbl/.style={
        midway,
        font=\small,
        fill=white,
        inner sep=1.5pt
    },
    hdr/.style={
        font=\normalsize\bfseries\itshape,
        teal!50!black
    }
]

% =========================================================
% Headers
% =========================================================

\node[hdr] at (-4.4,0.8)
    {minus side (one-sided)};

\node[hdr] at (0,0.8)
    {weighted coupling at $x_{\G}$};

\node[hdr] at (4.4,0.8)
    {plus side (one-sided)};

% =========================================================
% Stage 1: Patch values
% =========================================================

\node[bulk] (um) at (-5.6,0)
    {$\vect u_{\mathcal P}^{-}$};

\node[bulk] (up) at (5.6,0)
    {$\vect u_{\mathcal P}^{+}$};

% =========================================================
% Stage 2: Unconstrained P2 reconstruction
% =========================================================

\node[rec] (pum) at (-4.2,-1.3)
    {$p_u^{-}$\\[-1pt]
     {\small unconstrained $\mathbb P_2$ fit}};

\node[rec] (pup) at (4.2,-1.3)
    {$p_u^{+}$\\[-1pt]
     {\small unconstrained $\mathbb P_2$ fit}};

% =========================================================
% Stage 3: One-sided trace quantities
% =========================================================

\node[trace] (uhm) at (-5.5,-3.0)
    {$\hat{u}^{-}$};

\node[trace] (qhm) at (-2.8,-3.0)
    {$\hat q_h^{-}$};

\node[trace] (qhp) at (2.8,-3.0)
    {$\hat q_h^{+}$};

\node[trace] (uhp) at (5.5,-3.0)
    {$\hat{u}^{+}$};

% =========================================================
% Stage 4: Weighted coupling
% =========================================================

\node[shared] (lam) at (0,-4.3)
    {$\lambda_h$};

% =========================================================
% Stage 5: Constrained P2 reconstruction
% =========================================================

\node[rec] (pqm) at (-4.2,-5.7)
    {$p_q^{-}$\\[-1pt]
     {\small constrained $\mathbb P_2$ fit}};

\node[rec] (pqp) at (4.2,-5.7)
    {$p_q^{+}$\\[-1pt]
     {\small constrained $\mathbb P_2$ fit}};

% =========================================================
% Stage 6: Reconstructed surface fluxes
% =========================================================

\node[trace] (qm) at (-4.2,-7.2)
    {$\surflux^{-}$};

\node[trace] (qp) at (4.2,-7.2)
    {$\surflux^{+}$};

% =========================================================
% Arrows: Patch values -> Unconstrained fits
% =========================================================

\draw[op] (um) -- (pum)
    node[lbl] {fit};

\draw[op] (up) -- (pup)
    node[lbl] {fit};

% =========================================================
% Arrows: Unconstrained fits -> Trace quantities
% =========================================================

\draw[op]
    (pum.south west) -- (uhm.north)
    node[lbl, pos=0.45, left=1pt]
    {$p_u^{-}(\vect 0)$};

\draw[op]
    (pum.south east) -- (qhm.north)
    node[mathlbl, pos=0.62, right=1pt]
    {$-(k^{-}/h)
      \nabla_{\vect \xi}p_u^{-}(\vect 0)
      \cdot\ntrue$};

\draw[op]
    (pup.south west) -- (qhp.north)
    node[mathlbl, pos=0.62, left=1pt]
    {$-(k^{+}/h)
      \nabla_{\vect \xi}p_u^{+}(\vect 0)
      \cdot\ntrue$};

\draw[op]
    (pup.south east) -- (uhp.north)
    node[lbl, pos=0.45, right=1pt]
    {$p_u^{+}(\vect 0)$};

% =========================================================
% Arrows: Trace quantities -> Weighted coupling
% =========================================================

\draw[op] (uhm) -- (lam);

\draw[op] (qhm) -- (lam);

\draw[op] (qhp) -- (lam);

\draw[op] (uhp) -- (lam)
    node[mathlbl, pos=0.50]
    {\eqnref{eq:weighted-flux}};

% =========================================================
% Arrows: Trace constraints
% =========================================================

\draw[op]
    (uhm.west)
    -- (-6.8,-3.0)
    -- node[lbl,rotate=90]
       {trace constraint}
       (-6.8,-5.7)
    -- (pqm.west);

\draw[op]
    (uhp.east)
    -- (6.8,-3.0)
    -- node[lbl,rotate=90]
       {trace constraint}
       (6.8,-5.7)
    -- (pqp.east);

% =========================================================
% Arrows: Lambda constraints
% =========================================================

\draw[op]
    (lam) -- (pqm)
    node[lbl, pos=0.50]
    {$\lambda_h$ constraint};

\draw[op]
    (lam) -- (pqp)
    node[lbl, pos=0.50]
    {$\lambda_h$ constraint};

% =========================================================
% Arrows: Patch values -> Constrained fits
% =========================================================

\draw[op]
    (um.west)
    -- (-7.6,0)
    -- node[lbl,rotate=90]
       {patch values}
       (-7.6,-5.7)
    -- (pqm.west);

\draw[op]
    (up.east)
    -- (7.6,0)
    -- node[lbl,rotate=90]
       {patch values}
       (7.6,-5.7)
    -- (pqp.east);

% =========================================================
% Arrows: Constrained fits -> Surface fluxes
% =========================================================

\draw[op]
    (pqm) -- (qm)
    node[mathlbl]
    {$-(k^{-}/h)
      \nabla_{\vect \xi}p_q^{-}(\vect \xi_s)
      \cdot\tn$};

\draw[op]
    (pqp) -- (qp)
    node[mathlbl]
    {$-(k^{+}/h)
      \nabla_{\vect \xi}p_q^{+}(\vect \xi_s)
      \cdot\tn$};

\end{tikzpicture}

\caption{Two-stage reconstruction dependency flow.}
\label{subfig:reconstruction-dag}

\end{subfigure}
\caption{Overview of one-sided patch recovery for surrogate-facet fluxes (\secref{sec:surrogate-flux}). Panel (a) illustrates same-grain filtering within Cartesian windows centered at bond endpoint $P^\sigma$. Panel (b) shows the two-stage dependency flow: unconstrained fits $p_u^\pm$ produce traces $\hat u^\pm$ and true-normal fluxes $\hat q_h^\pm$, which determine the shared interface flux $\lambda_h$, followed by constrained fits $p_q^\pm$ evaluating surrogate fluxes $\surflux^\pm$.}
\label{fig:reconstruction-overview}
\end{figure}

For each cross-grain surrogate facet, the finite-volume equations require the one-sided fluxes $\surflux^-$ and $\surflux^+$, whereas the discrete unknowns are stored only at the bulk Cartesian nodes. We express these fluxes in terms of the bulk nodal values by a two-stage, one-sided patch recovery (\figref{fig:reconstruction-overview}). The Robin law relates the jump between the two one-sided traces to a single true-normal flux. On each side, an unconstrained polynomial $p_u^\sigma$ first recovers the trace $\hat u^\sigma$ and true-normal flux $\hat q_h^\sigma$ from same-grain nodal values (\figref{subfig:patch-filter}). We use both recovered traces and true-normal fluxes to compute the weighted shared flux $\lambda_h$. We then fit $p_q^\sigma$ to the same patch, imposing the recovered trace $\hat u^\sigma$ and the shared true-normal flux $\lambda_h$ at $x_{\G}$. We use this constrained polynomial to evaluate the flux $\surflux^\sigma$ along the Cartesian-facet normal $\tn$ at the midpoint $M_s$ (\figref{subfig:reconstruction-dag}). The coefficient-level construction is given in \appendixref{app:reconstruction-maps}.

Local polynomial flux reconstruction has precedent in Cartesian finite-volume embedded-boundary methods \citep{johansen1998cartesian,oevermann2006cartesian}. For conjugate heat transfer with imperfect contact, \citet{costa2019very} approximate the curved interface by polygonal mesh edges and use reconstruction for off-site data to impose the physical interface conditions. In our method, each cross-grain Cartesian bond defines a surrogate facet. The second fit $p_q^\sigma$ enforces the shared true-normal flux $\lambda_h$ at $x_{\G}$ and supplies the Cartesian-normal flux at the facet midpoint $M_s$.

\subsubsection{Local coordinates and one-sided patch selection}

We center the reconstruction at the true-interface point $x_{\G}$ and normalize distances by the Cartesian grid spacing $h$:
\begin{equation}
  \vect\xi\coloneqq\frac{x-x_{\G}}{h},
  \qquad
  \vect\xi_m\coloneqq\frac{x_m-x_{\G}}{h},
  \qquad
  \vect\xi_s\coloneqq\frac{M_s-x_{\G}}{h} = -\frac{\vect d}{h}.
  \label{eq:reconstruction-local-coordinates}
\end{equation}

For $\sigma\in\{-,+\}$, we form candidate patches from Cartesian windows centered at the bond endpoint $P^\sigma$. A window of integer radius $\rho$ extends $\rho$ grid intervals in each coordinate direction, so its physical half-width is $\rho h$. We start at $\rho=2$ and remove nodes outside the grain $g(P^\sigma)$.

We accept the first candidate that passes the population, rank, conditioning, polynomial-reproduction, and amplification checks as $\mathcal P^\sigma$. If a candidate fails, we increase the radius; if no candidate passes, setup stops. \appendixref{app:reconstruction-acceptance} gives the radius sequences and acceptance thresholds. Across the microstructures and grid resolutions tested here, every accepted patch uses $\rho=2$ or $3$. Let $m_\sigma$ be the number of accepted patch nodes and let $\vect u_{\mathcal P}^\sigma\in\R^{m_\sigma}$ collect their bulk unknowns.

\subsubsection{Unconstrained recovery of the independent traces}

The first reconstruction is an unconstrained quadratic least-squares fit to the bulk values on side $\sigma$:

\begin{equation}
  p_u^\sigma
  \coloneqq
  \operatorname*{argmin}_{\pi\in\mathbb P_2}
  \sum_{x_m\in\mathcal P^\sigma}
  \left|\pi(\vect\xi_m)-u_m\right|^2.
  \label{eq:unconstrained-p2-fit}
\end{equation}

Its value at the local origin gives the one-sided trace at the true interface:

\begin{equation}
  \hat u^\sigma
  \coloneqq
  p_u^\sigma(\vect 0)
  =
  \vect w_u^\sigma\vect u_{\mathcal P}^\sigma,
  \qquad
  \vect w_u^\sigma\in\R^{1\times m_\sigma}.
  \label{eq:one-sided-trace-readout}
\end{equation}

This relation maps the bulk nodal values directly to the interface trace; no Taylor extrapolation from the bond endpoint is used. The two sides are reconstructed independently, so no condition is imposed between $\hat u^-$ and $\hat u^+$.

The true-normal derivative of the same polynomial gives the recovered one-sided flux

\begin{equation}
  \hat q_h^\sigma
  \coloneqq
  -\frac{k^\sigma}{h}
  \nabla_{\vect\xi}p_u^\sigma(\vect 0)\cdot\ntrue.
  \label{eq:unconstrained-normal-flux}
\end{equation}

Both sides use the same normal $\ntrue$, oriented from $\Om^-$ to $\Om^+$. The quantities $\hat q_h^\pm$ are evaluated at $x_{\G}$ along $\ntrue$ and are used only to construct the shared interface flux mentioned in \secref{subsub:weighted_robin_flux}. They are not the Cartesian fluxes required at the surrogate facet ($\surflux_{P,\tF}$ in \eqnref{eq:unified-control-volume-balance}).

\subsubsection{Weighted Robin interface flux}\label{subsub:weighted_robin_flux}

The independent traces define the discrete jump $J_h\coloneqq\hat u^- -\hat u^+$. Motivated by the stabilized Robin--Nitsche interface weighting \citep{juntunen2009nitsche,ghosh2019stabilized}, we define

\begin{equation}
\begin{gathered}
  \langle\hat q_h\rangle_F
  \coloneqq
  \omega^-\hat q_h^-+\omega^+\hat q_h^+,
  \qquad
  \omega^-\coloneqq\frac{k^+}{k^-+k^+},\quad\omega^+\coloneqq\frac{k^-}{k^-+k^+},
  \\
  k_F\coloneqq\frac{2k^-k^+}{k^-+k^+},
  \qquad
  \beta_F\coloneqq\gamma_\lambda\frac{k_F}{h},
  \qquad
  S_F\coloneqq\frac{\beta_F}{c_{\mathrm{gap}}+\beta_F}.
\end{gathered}
  \label{eq:weighted-flux-parameters}
\end{equation}

The conductivity weighting $\omega^\pm$ is invariant under exchanging the two sides and reduces to the arithmetic mean when $k^-=k^+$. Here $k_F$ is the harmonic mean conductivity across the interface, $\gamma_\lambda>0$ is a dimensionless flux-penalty factor, $\beta_F$ is the interface stabilization parameter, and $S_F\in[0,1]$ is the Robin weighting factor. The discrete shared interface flux is

\begin{equation}
  \lambda_h
  =
  (1-S_F)\langle\hat q_h\rangle_F
  +
  S_F\left(c_{\mathrm{gap}}J_h+q_0\right).
  \label{eq:weighted-flux}
\end{equation}

The Robin--Nitsche formulations motivate only the form of this weighting: their stability analysis is variational, and we do not apply it to the present finite-volume scheme. Subtracting the exact Robin target $c_{\mathrm{gap}}J_h+q_0$ from \eqnref{eq:weighted-flux} reveals the discrete interface residual:
\begin{equation}
  \lambda_h - c_{\mathrm{gap}}J_h - q_0
  =
  (1 - S_F)\left(\langle\hat q_h\rangle_F - c_{\mathrm{gap}}J_h - q_0\right).
  \label{eq:weighted-flux-robin-residual}
\end{equation}
Although the subsequent constrained fits enforce flux continuity ($\lambda_h^- = \lambda_h^+ = \lambda_h$) identically, the Robin law \eqnref{eq:model-robin-law} is satisfied through this consistent weighted combination rather than pointwise at finite $h$. The weight $S_F=\beta_F/(c_{\mathrm{gap}}+\beta_F)$ compares the interface Robin parameter $c_{\mathrm{gap}}$ with the penalty scale $\beta_F$, and its two limits give the two limiting forms of \eqnref{eq:weighted-flux}:
\begin{equation}
  \lambda_h \approx
  \begin{dcases}
    c_{\mathrm{gap}}J_h+q_0, & S_F\to 1\ \ (c_{\mathrm{gap}}\ll\beta_F),\\
    \langle\hat q_h\rangle_F+\beta_F\left(J_h+q_0/c_{\mathrm{gap}}\right), & S_F\to 0\ \ (c_{\mathrm{gap}}\gg\beta_F).
  \end{dcases}
  \label{eq:weighted-flux-limits}
\end{equation}
The two lines of \eqnref{eq:weighted-flux-limits} arise differently and have different consequences:
\begin{itemize}[leftmargin=*,itemsep=2pt,topsep=3pt]
  \item \textbf{Compliant interface ($S_F\to 1$, $c_{\mathrm{gap}}\ll\beta_F$):} By \eqnref{eq:weighted-flux-robin-residual}, $\lambda_h$ differs from the Robin flux $c_{\mathrm{gap}}J_h+q_0$ by a term proportional to $1-S_F$, so the scheme enforces the Robin law directly as $S_F\to 1$. Refinement leads to this regime: $\beta_F=\gamma_\lambda k_F/h$ grows as $h\to 0$, so every fixed $c_{\mathrm{gap}}$ eventually satisfies $c_{\mathrm{gap}}\ll\beta_F$. In the limit $c_{\mathrm{gap}}\to 0$, $\lambda_h\to q_0$, so each grain sees a prescribed interface flux and the grains decouple. A grain that does not touch the Dirichlet boundary would then have a solution only if its data are compatible, and only up to a constant. The assumption $c_{\mathrm{gap}}\ge c_{\min}>0$ in \secref{sec:weak-form} excludes this case: every interface then couples its two grains, so each grain connects to the Dirichlet boundary through its neighbors.
  \item \textbf{Stiff interface ($S_F\to 0$, $c_{\mathrm{gap}}\gg\beta_F$):} To obtain the second line, we factor $c_{\mathrm{gap}}$ out of the Robin term in \eqnref{eq:weighted-flux}:
  \begin{equation}
    \lambda_h
    =
    \underbrace{(1-S_F)}_{\text{flux-average weight}}\langle\hat q_h\rangle_F
    +
    \underbrace{S_Fc_{\mathrm{gap}}}_{\text{jump coefficient}}\left(J_h+\frac{q_0}{c_{\mathrm{gap}}}\right).
    \label{eq:weighted-flux-jump-form}
  \end{equation}
  Multiplying the definition of $S_F$ in \eqnref{eq:weighted-flux-parameters} by $c_{\mathrm{gap}}+\beta_F$ gives $S_F(c_{\mathrm{gap}}+\beta_F)=\beta_F$. Hence, because $0\le S_F\le 1$,
  \begin{equation}
    S_F\,c_{\mathrm{gap}} = (1-S_F)\,\beta_F \le \beta_F .
    \label{eq:stiff-limit-weight}
  \end{equation}
  At fixed $h$, $S_F\to 0$ as $c_{\mathrm{gap}}\to\infty$. The weight $1-S_F$ on $\langle\hat q_h\rangle_F$ then tends to one. Although $S_F\to 0$, the jump coefficient ($S_Fc_{\mathrm{gap}}$) does not vanish, because $c_{\mathrm{gap}}\to\infty$ at the same time; by \eqnref{eq:stiff-limit-weight}, it increases to $\beta_F$ but never exceeds it. The second line of \eqnref{eq:weighted-flux-limits} therefore treats the jump condition as a penalty rather than as a constraint, as in Nitsche's method. Rearranging it gives $J_h+q_0/c_{\mathrm{gap}}\approx(\lambda_h-\langle\hat q_h\rangle_F)/\beta_F$. The left-hand side is the deviation of the computed jump from its stiff-limit value $-q_0/c_{\mathrm{gap}}$. Because $\beta_F$ appears in the denominator, a larger $\beta_F$ gives a smaller deviation for the same flux difference $\lambda_h-\langle\hat q_h\rangle_F$. At fixed $h$, $\beta_F$ is finite, so the deviation is generally nonzero; refinement increases $\beta_F=\gamma_\lambda k_F/h$, which reduces the deviation for a given flux difference. The price of the bound $S_Fc_{\mathrm{gap}}\le\beta_F$ is therefore that the jump condition holds only approximately at fixed $h$. For $q_0=0$, the limiting flux $\langle\hat q_h\rangle_F+\beta_F J_h$ is the classical penalty form of a perfect bond \citep{juntunen2009nitsche}.
\end{itemize}
In both regimes, $\lambda_h$ depends on the patches of both grains through $J_h$ and $\langle\hat q_h\rangle_F$, so it couples the neighboring grains while enforcing a single shared flux at $x_{\G}$.

Although \eqnref{eq:stiff-limit-weight} bounds the jump coefficient ($S_Fc_{\mathrm{gap}}$) by $\beta_F$ for every $c_{\mathrm{gap}}$, this bound alone does not determine the conditioning or invertibility of the assembled matrix $A_{\mathrm{FV}}$ (\secref{sec:assembled-system}). We therefore examine these properties numerically in \appendixref{app:parameter-sensitivity}. For the bicrystal at $n=128$, \appendixref{app:stiffness-regimes} reports the number of exact applications of the capacitance operator in the reduced solve (\secref{sec:capacitance-system}) for sampled values of $c_{\mathrm{gap}}/\beta_F$ up to $2.15$. We use $\gamma_\lambda=5$ in the main results. \appendixref{app:penalty-sensitivity} shows that, at moderate $c_{\mathrm{gap}}$, the dependence of the nodal error on $\gamma_\lambda\in[0.5,20]$ decreases under refinement on two- and nine-grain problems. For the bicrystal with stiff interfaces ($c_{\mathrm{gap}}=10^4,10^6$, $n=256$), $\gamma_\lambda=5$ gives the smallest sampled nodal error. Reducing $\gamma_\lambda$ to $2$ increases that error by less than $2\%$ in both cases (\appendixref{app:penalty-limits}).

\subsubsection{Flux-constrained one-sided reconstruction}

Using $\hat u^\sigma$ and $\lambda_h$ as the two interface constraints, we define a second quadratic polynomial on the same one-sided patch:

\begin{equation}
  p_q^\sigma
  \coloneqq
  \operatorname*{argmin}_{
    \substack{
      \pi\in\mathbb P_2\\
      \pi(\vect 0)=\hat u^\sigma\\
      -(k^\sigma/h)\nabla_{\vect\xi}\pi(\vect 0)\cdot\ntrue=\lambda_h
    }
  }
  \sum_{x_m\in\mathcal P^\sigma}
  \left|\pi(\vect\xi_m)-u_m\right|^2.
  \label{eq:p2-interface-constraints}
\end{equation}

By construction, each constrained polynomial keeps the trace $\hat u^\sigma$ recovered from its own grain, and both polynomials enforce the same true-normal flux $\lambda_h$ along $\ntrue$. The traces $\hat u^-$ and $\hat u^+$ can therefore differ, as the Robin law requires.

Forming the normal equations squares the spectral condition number of the full-rank patch matrix. We compute the unconstrained map by SVD-truncated least squares and the constrained map by a null-space least-squares solve, which avoids forming the Karush--Kuhn--Tucker inverse. \appendixref{app:reconstruction-maps} gives both coefficient maps explicitly, including the null-space form of the constrained fit.

\subsubsection{Surrogate-facet flux and bulk coupling map}

The constraints on $p_q^\sigma$ are imposed at $x_{\G}$ along $\ntrue$, but the finite-volume balance requires the outward normal flux at the surrogate-facet midpoint $M_s$ along the Cartesian facet normal $\tn$. Recall the local coordinate $\vect\xi_s\coloneqq(M_s-x_{\G})/h=-\vect d/h$ (\eqnref{eq:reconstruction-local-coordinates}).
The surrogate-facet flux is defined by directly evaluating the outward normal derivative of the constrained polynomial $p_q^\sigma$ at $M_s$:
\begin{equation}
  \surflux^\sigma
  \coloneqq
  -\frac{k^\sigma}{h}\nabla_{\vect\xi}p_q^\sigma(\vect\xi_s)\cdot\tn.
  \label{eq:quadratic-shifted-flux}
\end{equation}
We represent the polynomial using a complete set of monomials of degree up to two, $p_q^\sigma(\vect\xi) = \vect\psi(\vect\xi)^{\mathsf T}\vect c_q^\sigma$. For example, in two dimensions, the basis vector is $\vect\psi(\vect\xi)\coloneqq[1,\xi_1,\xi_2,\xi_1^2,\xi_1\xi_2,\xi_2^2]^{\mathsf T}$ ($n_b=6$ terms, and $n_b=10$ in three dimensions; \appendixref{app:reconstruction-maps}). Differentiating this basis along the surrogate normal $\tn$ yields
\begin{equation}
  \surflux^\sigma
  =
  \left[-\frac{k^\sigma}{h}\nabla_{\vect\xi}\vect\psi(\vect\xi_s)\cdot\tn\right]^{\mathsf T}\vect c_q^\sigma.
  \label{eq:surrogate-flux-basis-inner-product}
\end{equation}
Equivalently, expanding the gradient of the quadratic polynomial $p_q^\sigma$ in a Taylor series about $\vect\xi=\vect 0$ gives $\nabla_{\vect\xi}p_q^\sigma(\vect\xi_s) = \nabla_{\vect\xi}p_q^\sigma(\vect 0) - \nabla_{\vect\xi}^2 p_q^\sigma(\vect 0)\frac{\vect d}{h}$. Because third- and higher-order derivatives of $p_q^\sigma\in\mathbb P_2$ vanish identically, this two-term Taylor shift is exact for the polynomial itself. This exact shift of the reconstructed polynomial is distinct from the approximation error of the underlying physical field $u_{g^\sigma}$, which we analyze in \propref{prop:local-approx}. The Hessian term shifts the gradient from $x_{\G}$ to $M_s$. Taking the dot product of the shifted gradient with $\tn$ then selects the flux direction required by the Cartesian balance.

Because the constrained least-squares fit determines the coefficient vector $\vect c_q^\sigma$ linearly from the patch values $\vect u_{\mathcal P}^\sigma$, the recovered interface trace $\hat u^\sigma$, and the shared interface flux $\lambda_h$ (\appendixref{app:reconstruction-maps}), substituting $\vect c_q^\sigma$ into \eqnref{eq:surrogate-flux-basis-inner-product} yields the explicit linear relation
\begin{equation}
  \surflux^\sigma
  =
  \vect w_q^\sigma\vect u_{\mathcal P}^\sigma
  +
  w_{q,\hat u}^\sigma\hat u^\sigma
  +
  w_{q,\lambda}^\sigma\lambda_h.
  \label{eq:surrogate-flux-linear-map}
\end{equation}

Here $\vect w_q^\sigma\in\R^{1\times m_\sigma}$ maps the same-side patch values to the surrogate flux, while $w_{q,\hat u}^\sigma,w_{q,\lambda}^\sigma\in\R$ give the responses to the imposed trace and flux. These coefficients depend only on the patch geometry, conductivity, and the true and surrogate directions. Substituting \eqnref{eq:one-sided-trace-readout} and \eqnref{eq:weighted-flux} into \eqnref{eq:surrogate-flux-linear-map} produces the final bulk-to-flux coupling map

\begin{equation}
  \surflux^\sigma
  =
  \vect c_{\sigma,-}\vect u_{\mathcal P}^-
  +
  \vect c_{\sigma,+}\vect u_{\mathcal P}^+
  +
  c_{\sigma,0}q_0.
  \label{eq:surrogate-flux-bulk-map}
\end{equation}

The row vectors $\vect c_{\sigma,-}$ and $\vect c_{\sigma,+}$ are the coupling coefficients between the surrogate-facet flux on side $\sigma$ and the bulk nodal unknowns in the two grains. These coefficients include the one-sided recovery maps, the weighted Robin condition, and the constrained flux evaluation. The final relation is linear in the bulk unknowns, with an additional prescribed flux-offset term when $q_0\neq0$. The stable coefficient maps used to assemble these rows are recorded in \appendixref{app:reconstruction-maps}.

Let $N$ denote the number of Cartesian grid nodes, including those on $\partial\Om_h$, and let $\vect u\in\R^N$ collect the bulk nodal unknowns. For each surrogate facet $\tF$, the matrix $R_{\tF}^\sigma\in\{0,1\}^{m_\sigma\times N}$ selects the nodes of the patch $\mathcal P^\sigma$, so that $\vect u_{\mathcal P}^\sigma=R_{\tF}^\sigma\vect u$. Substituting these patch values into \eqnref{eq:surrogate-flux-bulk-map} and writing one row for each side gives
\[
  \begin{aligned}
    \surflux^- &= \bigl(\vect c_{-,-}R_{\tF}^-+\vect c_{-,+}R_{\tF}^+\bigr)\vect u+c_{-,0}q_0,\\
    \surflux^+ &= \bigl(\vect c_{+,-}R_{\tF}^-+\vect c_{+,+}R_{\tF}^+\bigr)\vect u+c_{+,0}q_0.
  \end{aligned}
\]
Each row uses nodal values from both patches. Collecting the two fluxes in $\vect q_{\tF}\coloneqq[\surflux^-\ \surflux^+]^{\mathsf T}$ and factoring out the common patch extraction gives $\vect q_{\tF}=\Phi_{\tF}\vect u+\vect r_{q,\tF}$, with
\begin{equation}
  \Phi_{\tF}\coloneqq
  \begin{bmatrix}
    \vect c_{-,-} & \vect c_{-,+}\\
    \vect c_{+,-} & \vect c_{+,+}
  \end{bmatrix}
  \begin{bmatrix} R_{\tF}^-\\ R_{\tF}^+ \end{bmatrix}
  \in\R^{2\times N},
  \qquad
  \vect r_{q,\tF}\coloneqq
  \begin{bmatrix} c_{-,0}\\ c_{+,0}\end{bmatrix} q_0,
  \label{eq:facet-flux-map}
\end{equation}
where the coefficients and $q_0=q_0(x_{\G})$ are those of facet $\tF$. Let $N_F\coloneqq|\cutfaces|$ denote the number of surrogate facets. Stacking \eqnref{eq:facet-flux-map} over these facets yields the global interface flux map
\begin{equation}
  \vect q\coloneqq[\vect q_{\tF}]_{\tF\in\cutfaces}=\Phi\vect u+\vect r_q,
  \qquad
  \Phi\coloneqq[\Phi_{\tF}]_{\tF\in\cutfaces}\in\R^{2N_F\times N},
  \qquad
  \vect r_q\coloneqq[\vect r_{q,\tF}]_{\tF\in\cutfaces}\in\R^{2N_F}.
  \label{eq:stacked-surrogate-flux-map}
\end{equation}
Each row of $\Phi$ has nonzero entries only in the columns of the two one-sided patches of its facet, and $\vect r_q$ contains only the prescribed flux offset. Because the trace and flux maps are already composed into $\Phi$ and $\vect r_q$, no interface unknown enters $\vect q$.

% ----------------------------------------------------------------------------
\subsection{Assembled finite-volume system} \label{sec:assembled-system}
% ----------------------------------------------------------------------------

The interior balances \eqnref{eq:unified-control-volume-balance} and the Dirichlet identities \eqnref{eq:dirichlet-boundary-condition} involve the bulk unknowns $\vect u$ and the surrogate fluxes $\vect q$. We first write them in matrix form and then use the flux map \eqnref{eq:stacked-surrogate-flux-map} to obtain one linear system for $\vect u$ alone. Ordering the equations by node gives
\begin{equation}
  A_{uu}\vect u+A_{uq}\vect q=\vect f.
  \label{eq:assembled-balance-system}
\end{equation}
Here $A_{uu}\in\R^{N\times N}$ contains the same-grain terms of \eqnref{eq:unified-control-volume-balance}, omits the Cartesian two-point couplings across cross-grain bonds, and has identity rows on $\partial\Om_h$. The block $A_{uq}\in\R^{N\times 2N_F}$ inserts the oriented surrogate fluxes of \eqnref{eq:surrogate-facet-row-orientation} with the facet-area-to-volume factor $1/h$: $\surflux^-$ enters the row of $P^-$ with coefficient $+1/h$, and $\surflux^+$ enters the row of $P^+$ with coefficient $-1/h$, whenever that row is an interior balance. A row of a node on $\partial\Om_h$ remains the Dirichlet identity, so $A_{uq}$ vanishes on these rows. The vector $\vect f$ contains the nodal sources $f_P$ on interior rows and the Dirichlet data $g_D(P)$ on boundary rows.

Because \eqnref{eq:stacked-surrogate-flux-map} gives $\vect q$ explicitly in terms of $\vect u$, we substitute it directly into \eqnref{eq:assembled-balance-system}. No interface unknown remains, and no separate equation is solved for $\vect q$. The result is the finite-volume SIM system
\begin{equation}
  A_{\mathrm{FV}}\vect u=\vect b_{\mathrm{FV}},
  \qquad
  A_{\mathrm{FV}}\coloneqq A_{uu}+A_{uq}\Phi,
  \qquad
  \vect b_{\mathrm{FV}}\coloneqq\vect f-A_{uq}\vect r_q.
  \label{eq:bulk-flux-elimination}
\end{equation}
The map $\Phi$ enters the operator through $A_{uq}\Phi$, which couples each interface-adjacent row to the nodes of the one-sided patches $\mathcal P^\pm$ of its surrogate facets, whereas the prescribed flux offset $\vect r_q$ enters only the right-hand side. Every interior row without a surrogate facet keeps the $(2d+1)$-point stencil with its own grain conductivity $k_g$. \eqnref{eq:bulk-flux-elimination} is the complete discrete problem: the consistency analysis below and the numerical results in \secref{sec:results} refer to its solution. The FFT--Woodbury solver does not explicitly assemble $A_{\mathrm{FV}}$. In \secref{sec:woodbury}, we apply diagonal row scaling and express the scaled operator as a constant-coefficient Cartesian operator plus a correction confined to the interface-adjacent rows.

% ----------------------------------------------------------------------------
\subsection{Consistency of the assembled system} \label{sec:consistency}
% ----------------------------------------------------------------------------

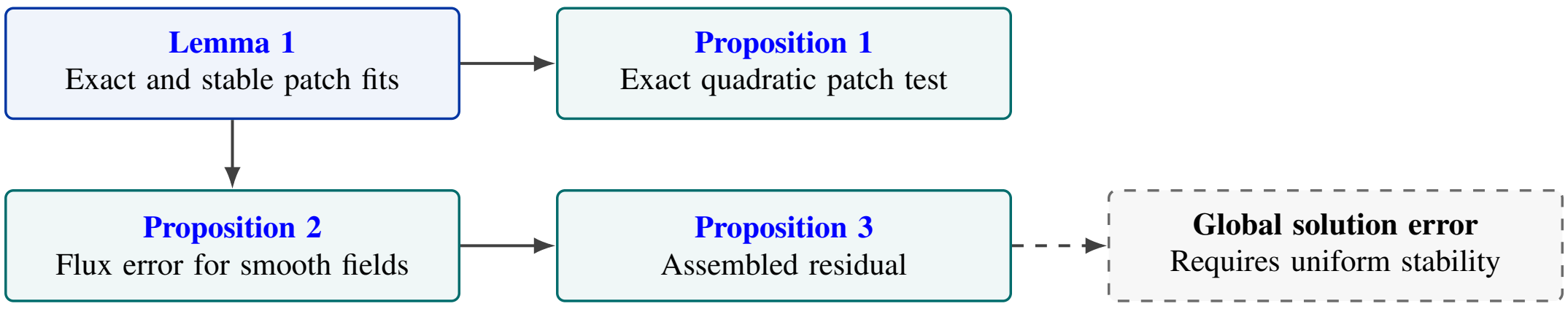
\begin{figure}[!htb]
\centering
\begin{tikzpicture}[
  box/.style={draw=#1!85!black, fill=#1!6, rounded corners=2pt, line width=.65pt, align=center, font=\footnotesize, text width=3.9cm, minimum height=1.0cm, inner sep=3pt},
  link/.style={-{Latex[length=2mm]},draw=black!75,line width=.75pt}]
  \node[box=blue!50!teal] (fit) at (0,0) {\textbf{\lemref{lem:patch-stability}}\\Exact and stable patch fits};
  \node[box=teal] (exact) at (5.0,0) {\textbf{\propref{prop:quadratic-reproduction}}\\Exact quadratic patch test};
  \node[box=teal] (flux) at (0,-1.65) {\textbf{\propref{prop:local-approx}}\\Flux error for smooth fields};
  \node[box=teal] (row) at (5.0,-1.65) {\textbf{\propref{prop:truncation-residual}}\\Assembled residual};
  \node[box=gray,dashed] (error) at (10.0,-1.65) {\textbf{Global solution error}\\Requires uniform stability};
  \draw[link] (fit) -- (exact);
  \draw[link] (fit) -- (flux);
  \draw[link] (flux) -- (row);
  \draw[link,dashed] (row) -- (error);
\end{tikzpicture}
\caption{From a one-sided quadratic fit to consistency of the finite-volume equations (\secref{sec:consistency}). The upper branch tests exact reproduction. The lower branch bounds the flux and residual for smooth fields. The dashed arrow marks the additional stability estimate needed to bound the solution error.}
\label{fig:consistency-roadmap}
\end{figure}

We test consistency by sampling the exact solution at the Cartesian nodes and asking how closely those samples satisfy the assembled equations. The exact solution $u$ is a function, whereas the assembled equations act on vectors of nodal values, so we first turn $u$ into such a vector. We write $I_h u\in\R^N$ for the vector of exact values at the nodes, $(I_h u)_P=u_{g(P)}(P)$, where $g(P)$ is the grain label of node $P$. We keep $I_h u$ separate from the discrete solution $\vect u$ of \eqnref{eq:bulk-flux-elimination}: $I_h u$ contains no discretization error, whereas $\vect u$ does, and their difference $I_h u-\vect u$ is the nodal error. \figref{fig:consistency-roadmap} shows two uses of the same patch fit. If the exact solution is a quadratic polynomial in each grain, the patch fits reproduce it exactly and the residual is zero. For a smooth field, differentiating the fit introduces one factor of $1/h$, and dividing the net outward flux by the grid spacing introduces another.
\[
  \underbrace{\bigO(h^3)}_{\text{scaled patch coefficients}}
  \xrightarrow{\div h}
  \underbrace{\bigO(h^2)}_{\text{facet flux}}
  \xrightarrow{\div h}
  \underbrace{\bigO(h)}_{\text{interface-row residual}} .
\]
The last estimate applies to interior nodes next to surrogate facets. Their number determines how much they contribute to the residual over the whole grid. Passing from that residual to a solution error requires a separate stability estimate for the assembled system.

\begin{lemma}[Exactness and stability of the patch fits]
\label{lem:patch-stability}
Fix a side $\sigma$ and suppose the scaled patch matrix $M^\sigma$ has full column rank. For any quadratic with scaled coefficients $\vect\theta$, the unconstrained fit satisfies
\[
  \|\vect a^\sigma-\vect\theta\|_2
  \le \sqrt{m_\sigma}\,\|(M^\sigma)^\dagger\|_2\,
       \|\vect u_{\mathcal P}^\sigma-M^\sigma\vect\theta\|_\infty .
\]
Thus the fit reproduces exact quadratic data. The constrained fit reproduces the same quadratic when its trace and true-normal flux are imposed. Under \conditionref{cond:separation} and \conditionref{cond:patches}, both the factor multiplying the sample error and the weight $|w_{q,\lambda}^\sigma|$ mapping a true-normal flux perturbation to the surrogate flux are bounded uniformly over facets and grid spacings.
\end{lemma}
\begin{proof}
\emph{1. Unconstrained fit.} Full column rank gives $(M^\sigma)^\dagger M^\sigma=I$, so the coefficient error is $(M^\sigma)^\dagger(\vect u_{\mathcal P}^\sigma-M^\sigma\vect\theta)$. The stated inequality follows by bounding the Euclidean norm of the $m_\sigma$ sample errors by $\sqrt{m_\sigma}$ times their maximum. For exact samples the error vanishes, and imposing the polynomial's own trace and flux leaves zero correction in \eqnref{eq:constrained-as-unconstrained-correction}.

\emph{2. Constrained fit.} The columns of the null-space basis $Z^\sigma$ are orthonormal. Hence $\|M^\sigma Z^\sigma\vect z\|_2\ge\sigma_{\min}(M^\sigma)\|\vect z\|_2$, so $M^\sigma Z^\sigma$ has full column rank and its pseudoinverse norm is at most $\|(M^\sigma)^\dagger\|_2$. In the correction matrix $H^\sigma=I-Z^\sigma(M^\sigma Z^\sigma)^\dagger M^\sigma$, this gives
\[
  \|H^\sigma\|_2\le 1+\|(M^\sigma)^\dagger\|_2\|M^\sigma\|_2,
  \qquad
  |w_{q,\lambda}^\sigma|\le\|\nabla_{\vect\xi}\vect\psi(\vect\xi_s)\|_2\|H^\sigma\|_2 .
\]
The second inequality follows by applying the surrogate derivative row in \eqnref{eq:surrogate-flux-selector} to the correction. The factors $k^\sigma/h$ and $h/k^\sigma$ cancel, and the flux row of $E^\sigma$ has unit norm.

\emph{3. Uniform bounds.} \conditionref{cond:patches} bounds the patch size, scaled node coordinates, and pseudoinverse norm. \conditionref{cond:separation} bounds the scaled evaluation point $\vect\xi_s$, giving uniform bounds in both inequalities.
\end{proof}

\begin{proposition}[Exact piecewise-quadratic reproduction]
\label{prop:quadratic-reproduction}
Suppose each grainwise extension $\bar u_g\in\mathbb P_2$ solves the bulk PDE \eqnref{eq:model-bulk} in its grain. Suppose the interface conditions \eqnref{eq:model-flux-equilibrium}--\eqnref{eq:model-robin-law} hold at every projected point $x_{\G}$, every patch matrix has full column rank, and the source, boundary, and flux-offset data are sampled from these fields. Then the exact nodal samples $I_h u$ satisfy $A_{\mathrm{FV}}I_h u=\vect b_{\mathrm{FV}}$. If $A_{\mathrm{FV}}$ is nonsingular, its unique solution is $I_h u$.
\end{proposition}
\begin{proof}
\emph{1. Fluxes on surrogate facets.} By \lemref{lem:patch-stability}, the first fit on each side gives the exact trace and true-normal flux at $x_{\G}$. Flux equilibrium and the Robin law then make both estimates in \eqnref{eq:weighted-flux} equal to $\lambda(x_{\G})$. Imposing this shared flux preserves each quadratic, so the constrained fit gives its exact Cartesian-normal flux at $M_s$.

\emph{2. Interior balance rows.} On a same-grain bond, the two-point difference of a quadratic also gives its exact normal derivative at the midpoint. In direction $\vect e_i$, the flux component $-k_g\partial_i\bar u_g$ of a quadratic is a linear function of position, so its difference between two points divided by their distance is exact. With the outward signs of \eqnref{eq:surrogate-facet-row-orientation}, the two opposite facets therefore contribute exactly $-k_g\partial_{ii}\bar u_g(P)$ to the balance after division by $h$. Summing over the coordinate directions gives $-k_g\Delta\bar u_g(P)=f(P)$ in every interior row. The boundary samples satisfy the Dirichlet identities, completing the proof.
\end{proof}

\appendixref{app:quadratic-patch-test} tests this identity across an arbitrarily oriented planar interface after the nonsingular row scaling of \secref{sec:diagonal-row-scaling}. For a general smooth solution, the two grainwise Taylor quadratics at $x_{\G}$ preserve the values and derivatives there, including the traces and normal derivatives in the interface law. Away from that point they need not solve the prescribed problem. We therefore compare each patch fit directly with its local Taylor polynomial.

\begin{proposition}[Local approximation on a surrogate facet]
\label{prop:local-approx}
Under \assumpref{assump:resolved}, reconstruct from exact nodal samples on both sides and evaluate $q_0$ at $x_{\G}$. At the true interface, the trace errors are $\bigO(h^3)$ and both the one-sided and shared true-normal flux errors are $\bigO(h^2)$. At the surrogate midpoint $M_s$, each reconstructed Cartesian-normal flux has error $\bigO(h^2)$. The constants depend on the offset and patch bounds, the grain conductivities, $\gamma_\lambda$, and the grainwise third-derivative bounds. For solution families with these quantities fixed, the shared-flux estimate is uniform in $c_{\mathrm{gap}}>0$. For fixed finite $c_{\mathrm{gap}}$ it improves to $\bigO(h^3)$.
\end{proposition}
\begin{proof}
\emph{1. Unconstrained polynomial reconstruction.} Let $T_2^\sigma$ be the Taylor quadratic of $\bar u_{g^\sigma}$ at $x_{\G}$, with coefficients $\vect\theta^\sigma$ in the scaled coordinate $\vect\xi=(x-x_{\G})/h$. All patch nodes lie within $\bigO(h)$ of $x_{\G}$ by \conditionref{cond:patches}. The third-derivative bound in \conditionref{cond:smooth} and \lemref{lem:patch-stability} give
\[
  \underbrace{\|\vect u_{\mathcal P}^\sigma-M^\sigma\vect\theta^\sigma\|_\infty}_{\text{Taylor remainder on the patch}}=\bigO(h^3)
  \quad\Longrightarrow\quad
  \underbrace{\|\vect a^\sigma-\vect\theta^\sigma\|_2}_{\text{scaled coefficient error}}=\bigO(h^3).
\]
At $\vect\xi=0$, evaluating the polynomial selects its constant coefficient. Evaluating the physical flux differentiates the polynomial in $\vect\xi$ and multiplies by $-k^\sigma/h$. At $x_{\G}$, $T_2^\sigma$ matches the exact value and gradient, and flux equilibrium gives $-k^\sigma\nabla\bar u_{g^\sigma}(x_{\G})\cdot\ntrue=\lambda(x_{\G})$ on each side. Thus \eqnref{eq:p2-trace-stable-map} gives
\[
  \hat u^\sigma-\bar u_{g^\sigma}(x_{\G})=\bigO(h^3),
  \qquad
  \hat q_h^\sigma-\lambda(x_{\G})=\bigO(h^2).
\]

\emph{2. Weighted shared Robin flux.} The Robin law gives a second expression for the shared flux at $x_{\G}$, namely $\lambda=c_{\mathrm{gap}}\ljump{u}+q_0$. Subtracting this identity from the weighted flux in \eqnref{eq:weighted-flux} cancels $q_0$ and gives
\begin{equation}
  \lambda_h-\lambda
  =(1-S_F)\underbrace{\big(\langle\hat q_h\rangle_F-\lambda\big)}_{\text{mean flux error }\bigO(h^2)}
   +S_Fc_{\mathrm{gap}}\underbrace{\big(J_h-\ljump{u}\big)}_{\text{jump error }\bigO(h^3)} .
  \label{eq:lambda-consistency-identity}
\end{equation}
The first error is a weighted average of the two one-sided flux errors. The second is the difference of the two trace errors. Since $0<S_F<1$ and $S_Fc_{\mathrm{gap}}\le\beta_F=\gamma_\lambda k_F/h$, their combined contribution is $\bigO(h^2)$ uniformly in $c_{\mathrm{gap}}$. For fixed finite $c_{\mathrm{gap}}$, \eqnref{eq:stiff-limit-weight} gives $1-S_F\le c_{\mathrm{gap}}h/(\gamma_\lambda k_F)$ and $S_Fc_{\mathrm{gap}}\le c_{\mathrm{gap}}$. Each term is then $\bigO(h^3)$.

\emph{3. Constrained surrogate-flux reconstruction.} The second fit imposes $\lambda_h$ at $x_{\G}$ and evaluates the Cartesian-normal flux at $M_s$. Using \eqnref{eq:surrogate-flux-correction-form} to compare this flux with the exact flux of the grainwise extension gives
\begin{equation}
\begin{aligned}
  \surflux^\sigma+k^\sigma\nabla\bar u_{g^\sigma}(M_s)\cdot\tn
    &=\underbrace{(\vect s^\sigma)^{\mathsf T}(\vect a^\sigma-\vect\theta^\sigma)}_{\text{derivative of the fit error}}
      +\underbrace{k^\sigma\big[\nabla\bar u_{g^\sigma}(M_s)-\nabla T_2^\sigma(M_s)\big]\cdot\tn}_{\text{Taylor gradient remainder at }M_s}\\
    &\quad+\underbrace{w_{q,\lambda}^\sigma(\lambda_h-\hat q_h^\sigma)}_{\text{correction from the shared flux}} .
\end{aligned}
\label{eq:surrogate-flux-error-split}
\end{equation}
The derivative row $\vect s^\sigma$ is $\bigO(h^{-1})$ at the bounded scaled offset, so the first term is $\bigO(h^2)$. The gradient remainder is $\bigO(\|M_s-x_{\G}\|_2^2)=\bigO(h^2)$ by \conditionref{cond:separation} and \conditionref{cond:smooth}. Finally, $\lambda_h$ and $\hat q_h^\sigma$ each approximate $\lambda$ to order $h^2$, and \lemref{lem:patch-stability} bounds the weight on their difference. All three terms therefore contribute at most $\bigO(h^2)$, including when the shared flux itself is third-order accurate.
\end{proof}

To see how facet errors enter the assembled equations, insert the exact nodal values $I_h u$ into \eqnref{eq:bulk-flux-elimination}. This gives the truncation residual $\vect\tau_h=A_{\mathrm{FV}}I_h u-\vect b_{\mathrm{FV}}$. Its Dirichlet entries vanish. On the interior nodes we use the volume-weighted norms
\[
  \|\vect v\|_{L^p_h}=\Big(\sum_{P\notin\partial\Om_h}h^d|v_P|^p\Big)^{1/p}
  \quad(p=1,2),\qquad
  \|\vect v\|_{L^\infty_h}=\max_{P\notin\partial\Om_h}|v_P| .
\]
Two additional hypotheses control how many rows use a surrogate flux and how accurately the remaining rows approximate the Laplacian.

\begin{assumption}[Residual hypotheses]\label{assump:residual}
As $h\to 0$, the following conditions hold.
\begin{enumerate}[leftmargin=*,itemsep=2pt,topsep=3pt,label=(B\arabic*)]
  \item \label{cond:interface-size}\textbf{Interface size.} The number of surrogate facets satisfies $N_F\le C_{\G}h^{1-d}$. This holds when $\G$ has finite $(d-1)$-dimensional upper Minkowski content, for example a finite union of compact Lipschitz curves in two dimensions or surfaces in three, because each cross-grain bond intersects $\G$ and its midpoint therefore lies within $h/2$ of $\G$.
  \item \label{cond:standard-rows}\textbf{Standard-row regularity.} On the $(2d+1)$-point stencil of every interior row with $\cutfaces(P)=\emptyset$, the grainwise solution has Lipschitz-continuous third derivatives with a constant $L$ independent of $h$; $C^4$ regularity suffices.
\end{enumerate}
\end{assumption}

\begin{proposition}[Truncation residual]
\label{prop:truncation-residual}
Under \assumpref{assump:resolved} and \assumpref{assump:residual}, $\tau_{h,P}=\bigO(h)$ on every interior row with $\cutfaces(P)\ne\emptyset$ and $\tau_{h,P}=\bigO(h^2)$ on every other interior row. Consequently, $\|\vect\tau_h\|_{L^\infty_h}=\bigO(h)$, $\|\vect\tau_h\|_{L^1_h}=\bigO(h^2)$, and $\|\vect\tau_h\|_{L^2_h}=\bigO(h^{3/2})$.
\end{proposition}
\begin{proof}
\emph{1. Standard rows.} When $\cutfaces(P)=\emptyset$, the two-point fluxes on opposite facets combine into the centered second difference $\delta_i^2\bar u_g(P)$ in each direction $\vect e_i$. By \conditionref{cond:standard-rows}, each second difference approximates $\partial_{ii}\bar u_g(P)$ with error at most $Lh^2/12$. Comparing directly with $f(P)=-k_g\Delta\bar u_g(P)$ gives $|\tau_{h,P}|\le dk_gLh^2/12$. The added regularity matters here. With only H\"older-continuous third derivatives of exponent $\alpha\in(0,1)$, the same expansion gives $\bigO(h^{1+\alpha})$, and $C^3$ alone gives $o(h)$. For instance, at the origin the centered Laplacian of $u(x)=\|x\|_2^{3+\alpha}$ equals $2d\,h^{1+\alpha}$ while $\Delta u(0)=0$.

\emph{2. Interface rows.} When $\cutfaces(P)\ne\emptyset$, compare each numerical outward flux $\hat{\mathcal F}_{PQ}$ in the row with the exact outward flux of the same grain extension at the bond midpoint $M_{PQ}$, namely $\mathcal F_{PQ}=-k_g\nabla\bar u_g(M_{PQ})\cdot(Q-P)/h$. Adding and subtracting the exact midpoint fluxes separates the facet approximation error from the error in differencing the exact fluxes.
\[
  \tau_{h,P}
  =\underbrace{\frac1h\sum_{Q\in\mathcal N(P)}(\hat{\mathcal F}_{PQ}-\mathcal F_{PQ})}_{\text{facet flux errors divided by }h}
   +\underbrace{\left(\frac1h\sum_{Q\in\mathcal N(P)}\mathcal F_{PQ}+k_g\Delta\bar u_g(P)\right)}_{\text{midpoint flux divergence error}} .
\]
On a same-grain bond, the centered first difference gives the midpoint flux with error $\bigO(h^2)$ under \conditionref{cond:smooth}. On a cross-grain bond, \propref{prop:local-approx} gives the same order after orienting the surrogate flux outward as in \eqnref{eq:surrogate-facet-row-orientation}. Dividing the sum of $2d$ such errors by $h$ bounds the first term by $\bigO(h)$. In the second term, the flux difference along $\vect e_i$ uses $\partial_i\bar u_g$ at $P\pm h\vect e_i/2$. Expanding this derivative about $P$ under \conditionref{cond:smooth} leaves a remainder of order $h^2$ at each midpoint, hence at most $\bigO(h)$ after division by $h$. This comparison uses the extension up to the facet midpoint and the source at $P$ directly. It requires no value of the extension at a cross-grain neighbor and no cell-average source quadrature.

\emph{3. Volume-weighted norms.} Each surrogate facet touches at most two interior rows, so \conditionref{cond:interface-size} bounds the total weight $h^d$ times the number of interface rows by $2C_{\G}h$. The standard rows have total weight $\bigO(1)$ on the bounded domain. Multiplying the respective pointwise bounds by these weights for $L^1_h$, or by their square roots for $L^2_h$, gives \tabref{tab:consistency-rows}. In each column, the larger of the two contributions gives the global bound in \propref{prop:truncation-residual}: $\|\vect\tau_h\|_{L^1_h}=\bigO(h^2)$ and $\|\vect\tau_h\|_{L^2_h}=\bigO(h^{3/2})$.
\end{proof}

\begin{table}[!htb]
\centering
\caption{Contributions of standard and interface rows to the truncation residual under \assumpref{assump:resolved} and \assumpref{assump:residual} (\secref{sec:consistency}). The $L^1_h$ and $L^2_h$ columns use nodal weight $h^d$ on the indicated rows. Dirichlet rows have zero residual.}
\label{tab:consistency-rows}
\begin{tabular}{@{}lcccc@{}}
\toprule
Interior rows & Row count & $\max_P |\tau_{h,P}|$ & $L^1_h$ contribution & $L^2_h$ contribution \\
\midrule
Standard  & $\bigO(h^{-d})$  & $\bigO(h^2)$ & $\bigO(h^2)$ & $\bigO(h^2)$ \\
Interface & $\bigO(h^{1-d})$ & $\bigO(h)$   & $\bigO(h^2)$ & $\bigO(h^{3/2})$ \\
\bottomrule
\end{tabular}
\end{table}

\emph{From residual to solution error.} Subtracting the discrete equations from the equations for the exact samples gives $A_{\mathrm{FV}}(I_h u-\vect u)=\vect\tau_h$. If $A_{\mathrm{FV}}$ is nonsingular on each grid, a mesh-independent inverse bound translates the corresponding residual estimate into an error estimate. For example, on data with homogeneous Dirichlet entries,
\[
  \|A_{\mathrm{FV}}^{-1}\vect v\|_{L^2_h}\le C\|\vect v\|_{L^2_h}
  \quad\Longrightarrow\quad \|I_h u-\vect u\|_{L^2_h}=\bigO(h^{3/2}).
\]
This is only an upper bound, so it does not contradict the faster $\bigO(h^2)$ decay observed in \secref{sec:results}. A uniform bound with $\|\vect v\|_{L^1_h}$ on the right would instead give $\bigO(h^2)$ by \propref{prop:truncation-residual}. Neither mesh-uniform bound has been proved. A standard way to obtain such a bound is an energy estimate: take the inner product of the error equation with the error $\vect e=I_h u-\vect u$, which gives $\vect e^{\mathsf T}A_{\mathrm{FV}}\vect e=\vect e^{\mathsf T}\vect\tau_h$. Because $A_{\mathrm{FV}}$ is nonsymmetric, we split it into its symmetric part $(A_{\mathrm{FV}}+A_{\mathrm{FV}}^{\mathsf T})/2$ and its antisymmetric part $(A_{\mathrm{FV}}-A_{\mathrm{FV}}^{\mathsf T})/2$. Since $\vect e^{\mathsf T}B\vect e=0$ for every antisymmetric matrix $B$, that is, $B^{\mathsf T}=-B$, only the symmetric part enters the left-hand side. The estimate therefore needs this symmetric part to bound the chosen discrete norm of $\vect e$ from below, uniformly in $h$, on vectors with zero Dirichlet entries. The continuous coercivity estimate in \secref{sec:weak-form} does not provide this discrete lower bound. The one-sided fits can also produce positive off-diagonal entries, so a maximum-principle argument would require a separate proof.

On each grid, $A_{\mathrm{FV}}$ is nonsingular exactly when the capacitance operator is nonsingular (\secref{sec:capacitance-system}). The reduced solves in the spatial convergence tests reached the prescribed residual tolerance, which indicates that $A_{\mathrm{FV}}$ is nonsingular on the tested grids. The second-order global solution convergence observed in those tests (\secref{sec:results}) remains an empirical result. Proving that rate requires a discrete stability argument beyond the residual estimates of \propref{prop:truncation-residual}.

% ----------------------------------------------------------------------------
\section{FFT--Woodbury Reduction}
\label{sec:woodbury}

\secref{sec:Math} reduced the discretization to the finite-volume SIM system $A_{\mathrm{FV}}\vect u=\vect b_{\mathrm{FV}}$ in \eqnref{eq:bulk-flux-elimination} for the bulk unknowns $\vect u\in\R^N$. The discrete sine transform diagonalizes the constant-coefficient Cartesian interior stencil. The grain conductivities and surrogate-facet fluxes enter the finite-volume stencil, so we first isolate the part to which this transform applies. Away from cross-grain bonds, scaling each interior balance equation to one reference conductivity gives such an operator, the Cartesian operator $A_{\mathrm{FFT}}\in\R^{N\times N}$. Only the balance equations of the $r$ interior nodes next to cross-grain bonds, which contain the surrogate-facet fluxes, still differ from $A_{\mathrm{FFT}}$; we collect these rows in the index set $\mathcal I$ defined in \eqnref{eq:modified-row-set}. We therefore write the row-scaled SIM operator $A_{\mathrm{SIM}}$ (\eqnref{eq:scaled-sim-system}) as $A_{\mathrm{SIM}}=A_{\mathrm{FFT}}+UV$, as in \eqnref{eq:intro-woodbury}, where $U\in\R^{N\times r}$ marks the rows in $\mathcal I$ and $V\in\R^{r\times N}$ contains their differences. The Sherman--Morrison--Woodbury identity then replaces the solve with $N$ unknowns by fast solves with $A_{\mathrm{FFT}}$ and one $r\times r$ system, with one unknown per modified row.

\begin{figure}[!t]
  \centering
  \includegraphics[width=\linewidth]{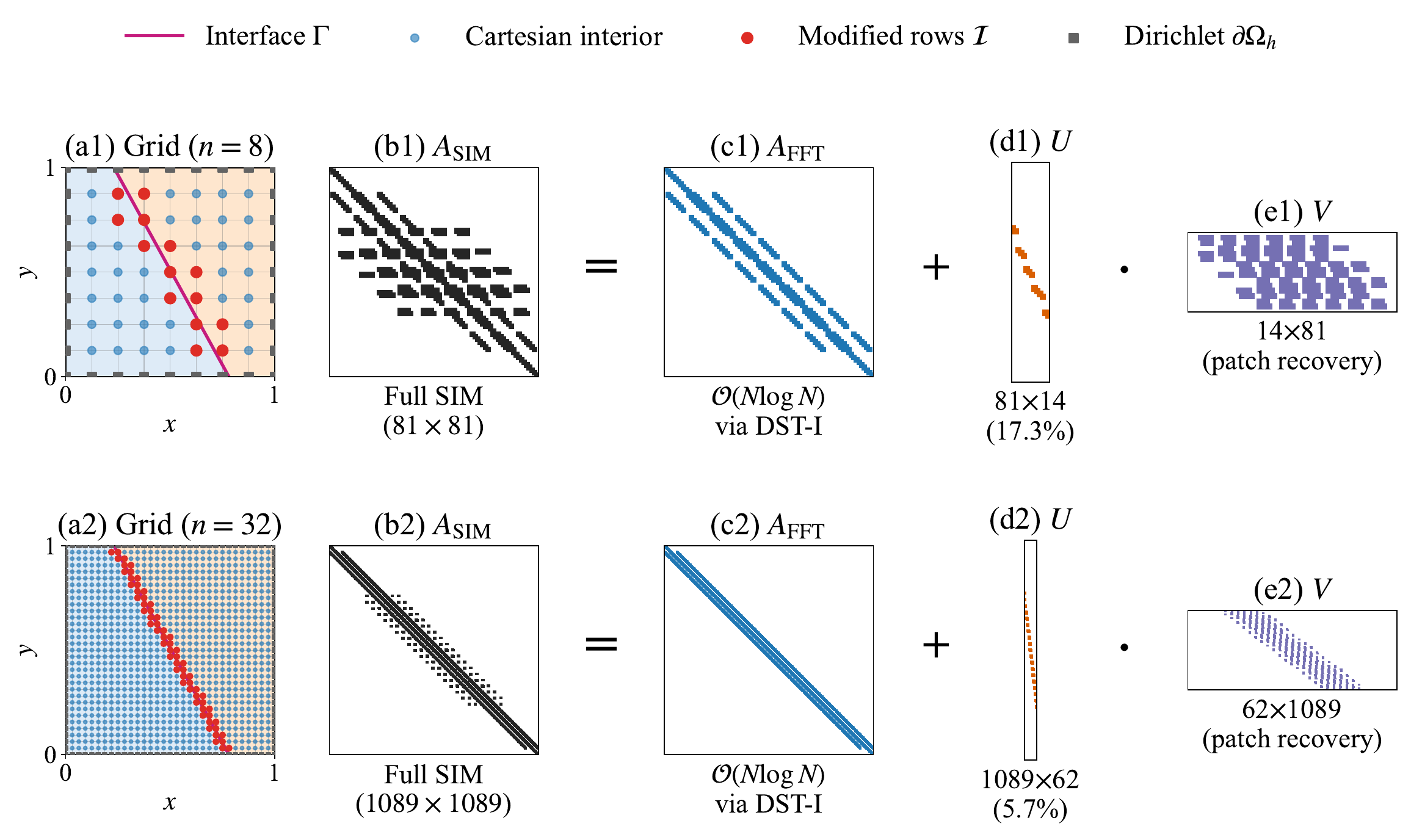}
  \vspace{0.3em}
  \caption{Sparsity structure of the FFT--Woodbury splitting $A_{\mathrm{SIM}}=A_{\mathrm{FFT}}+UV$ (\secref{sec:woodbury}). The matrices are assembled for the two-grain benchmark of \secref{sec:res-twograin} with quadratic reconstruction on $(n+1)^2$ nodal grids with spacing $h=1/n$: $n=8$ in the top row ($N=81$, $r=14$, $r/N=17.3\%$) and $n=32$ in the bottom row ($N=1089$, $r=62$, $r/N=5.7\%$). Column~(a) shows the Cartesian grid, the true interface $\G$, and the node classification: interior nodes whose balance rows equal those of $A_{\mathrm{FFT}}$ (blue), interior nodes in the modified-row set $\mathcal I$ (red), and outer Dirichlet boundary nodes on $\partial\Om_h$ (gray squares). Columns~(b) and (c) show the row-scaled SIM operator $A_{\mathrm{SIM}}$, which equals $A_{\mathrm{FV}}$ here because the uniform conductivity $k=1$ gives $D=I$, and the constant-coefficient Cartesian base operator $A_{\mathrm{FFT}}$, whose inverse is applied in $\bigO(N\log N)$ operations by the type-I discrete sine transform. Columns~(d) and (e) show the Woodbury factors: $U\in\R^{N\times r}$ has one unit entry per modified row, and $V=U^{\mathsf T}(A_{\mathrm{SIM}}-A_{\mathrm{FFT}})\in\R^{r\times N}$ contains the modified rows, whose wider column support comes from the one-sided reconstruction patches. The two operators differ only in the rows in $\mathcal I$, and $r/N$ decreases under refinement because $r$ scales with the interface length whereas $N$ scales with the domain area.}
  \label{fig:matrix-structure-spy}
\end{figure}

\figref{fig:matrix-structure-spy} shows these matrices for the two-grain benchmark of \secref{sec:res-twograin} on two grids; this benchmark has uniform conductivity, so the row scaling is the identity and $A_{\mathrm{SIM}}=A_{\mathrm{FV}}$. The sparsity patterns of $A_{\mathrm{SIM}}$ and $A_{\mathrm{FFT}}$ differ only in the rows of the interface-adjacent nodes marked in red, which form $\mathcal I$. $U$ contains one unit entry per modified row, whereas $V$ stores the modified coefficients of these rows. The wider column support of $V$ comes from the one-sided reconstruction patches $\mathcal P^\pm$ that define the surrogate fluxes; it increases the number of nonzeros in $V$ but not the reduced dimension $r$. The fraction $r/N$ decreases from $17.3\%$ at $n=8$ to $5.7\%$ at $n=32$ because $r$ grows with the interface length whereas $N$ grows with the domain area: for a fixed resolved interface under uniform refinement, $r=\bigO(h^{-(d-1)})$ and $N=\bigO(h^{-d})$, so $r/N=\bigO(h)$.

\secref{sec:twotrace-woodbury} obtains $A_{\mathrm{SIM}}$ from $A_{\mathrm{FV}}$ by diagonal row scaling and derives the factors $U$ and $V$ shown in \figref{fig:matrix-structure-spy} from the modified balance rows. \secref{sec:capacitance-system} applies the Sherman--Morrison--Woodbury identity to the scaled right-hand side to compute the unperturbed Cartesian field, solve for the modified-row corrections, and recover the SIM solution (\figref{fig:woodbury-solution-procedure}). \secref{sec:base-inverses} describes the fast Dirichlet Poisson solve used in these steps.

\subsection{Row scaling and the localized operator difference}
\label{sec:twotrace-woodbury}
% ----------------------------------------------------------------------------

\begin{figure}[!ht]
\centering
\begin{tikzpicture}[
    x=1cm,y=1cm,
    >=Latex,
    font=\footnotesize,
    opbox/.style={
      rectangle,
      rounded corners=3pt,
      draw=#1!75!black,
      fill=#1!10,
      line width=0.8pt,
      minimum width=1.55cm,
      minimum height=0.85cm,
      inner sep=3pt,
      align=center
    },
    optag/.style={
      font=\scriptsize,
      align=center,
      text=black!82,
      inner sep=1.5pt
    },
    region/.style={
      rounded corners=5pt,
      draw=#1!60,
      dashed,
      fill=#1!4,
      line width=0.6pt
    },
    regionlbl/.style={
      font=\scriptsize\bfseries,
      text=black!70,
      inner sep=4pt
    },
    mathsym/.style={
      font=\large,
      text=black!80,
      inner sep=1pt
    },
    flow/.style={-{Latex[length=2.2mm,width=1.55mm]},line width=0.8pt,draw=black!72}
  ]

  % Section 3 region: discretization
  \begin{scope}[on background layer]
    \filldraw[region=gray] (-1.35,1.55) rectangle (10.85,-1.55);
    \filldraw[region=blue] (-1.35,-2.05) rectangle (10.85,-5.0);
  \end{scope}
  \node[regionlbl,anchor=north east] at (10.85,1.55) {Section~\ref*{sec:Math}: discretization};
  \node[regionlbl,anchor=north west] at (-1.35,-2.05) {Section~\ref*{sec:woodbury}: operator decomposition};

  \node[opbox=gray] (blocks) at (0.0,0.62) {$A_{uu},\ A_{uq}$};
  \node[optag,anchor=south] at (blocks.north) {finite-volume balances};
  \node[opbox=gray] (phi) at (0.0,-0.62) {$\Phi$};
  \node[optag,anchor=north] at (phi.south) {surrogate-flux map};

  \coordinate (join) at (1.45,0.0);
  \fill[black!72] (join) circle (1.6pt);
  \draw[line width=0.8pt,draw=black!72] (blocks.east) -- (join);
  \draw[line width=0.8pt,draw=black!72] (phi.east) -- (join);

  \node[opbox=blue] (afv) at (4.4,0.0) {$A_{\mathrm{FV}}$};
  \draw[flow] (join) --
    node[optag,above=2pt] {direct substitution}
    node[optag,below=2pt] {$\vect q=\Phi\vect u+\vect r_q$} (afv.west);
  \node[optag,anchor=west] at ($(afv.east)+(0.15,0)$)
    {$A_{\mathrm{FV}}=A_{uu}+A_{uq}\Phi$\\[-0.5pt]grainwise conductivities $k_g$};

  % Section 4 region: operator decomposition
  \node[opbox=blue] (asim) at (4.4,-3.45) {$A_{\mathrm{SIM}}$};
  \node[optag,anchor=north] at (asim.south) {row-scaled SIM};
  \node[mathsym] at (5.7,-3.45) {$=$};
  \node[opbox=teal] (afft) at (7.0,-3.45) {$A_{\mathrm{FFT}}$};
  \node[optag,anchor=north,text=teal!60!black] at (afft.south)
    {$DA_{uu}+W$\\[-0.5pt]uniform $k_{\mathrm{ref}}$};
  \node[mathsym] at (8.3,-3.45) {$+$};
  \node[opbox=red] (da) at (9.6,-3.45) {$\Delta A$};
  \node[optag,anchor=north,text=red!65!black] at (da.south)
    {$DA_{uq}\Phi-W$\\[-0.5pt]$=UV$};

  \draw[flow] (afv.south) --
    node[optag,left=3pt,pos=0.5] {diagonal row scaling}
    node[optag,right=3pt,pos=0.5] {$A_{\mathrm{SIM}}=DA_{\mathrm{FV}}$} (asim.north);
\end{tikzpicture}
\caption{Roadmap of the discrete operators on $\R^{N\times N}$ (\secref{sec:twotrace-woodbury}). The upper region summarizes \secref{sec:Math}: the finite-volume balance blocks $(A_{uu},A_{uq})$ and the surrogate-flux map $\Phi$ are combined by direct substitution of $\vect q=\Phi\vect u+\vect r_q$ into the finite-volume SIM operator $A_{\mathrm{FV}}=A_{uu}+A_{uq}\Phi$. The lower region summarizes \secref{sec:twotrace-woodbury}: the diagonal row scaling gives $A_{\mathrm{SIM}}=DA_{\mathrm{FV}}$, which splits exactly into the Cartesian base operator $A_{\mathrm{FFT}}=DA_{uu}+W$ with the single reference conductivity $k_{\mathrm{ref}}$ and the localized correction $\Delta A=DA_{uq}\Phi-W=UV$, which is nonzero only in the modified rows $\mathcal I$. Arrows denote algebraic transformations, whereas $=$ and $+$ denote exact matrix identities. Blue marks the SIM operators, teal the Cartesian base operator, and red the localized correction.}
\label{fig:operator-decomposition}
\end{figure}
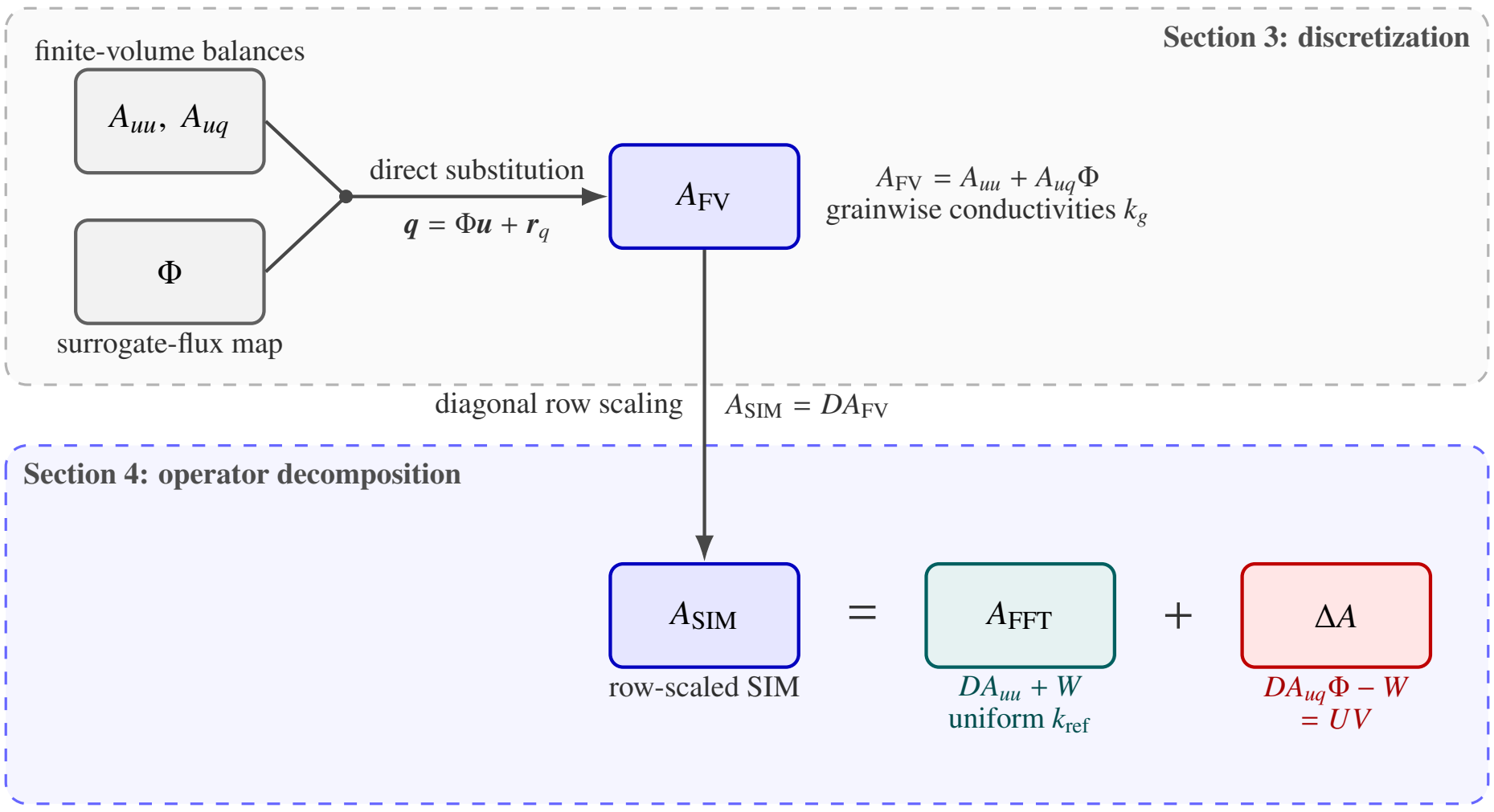

\figref{fig:operator-decomposition} summarizes how the matrices of \secref{sec:Math} lead to the splitting $A_{\mathrm{SIM}}=A_{\mathrm{FFT}}+UV$. In \secref{sec:assembled-system}, the finite-volume blocks and the surrogate-flux map were combined into $A_{\mathrm{FV}}$. \secref{sec:diagonal-row-scaling} defines the Cartesian base operator $A_{\mathrm{FFT}}$ and the diagonal row scaling that turns $A_{\mathrm{FV}}$ into $A_{\mathrm{SIM}}$, and \secref{sec:operator-correction} derives the operator difference $\Delta A=A_{\mathrm{SIM}}-A_{\mathrm{FFT}}$ and its factorization $\Delta A=UV$.

\subsubsection{Cartesian base operator and diagonal row scaling}
\label{sec:diagonal-row-scaling}

In $A_{\mathrm{FV}}$, the conductivity $k_g$ may vary between grains. Even when all grains have the same conductivity, the surrogate-facet fluxes modify the interface-adjacent rows. To use the discrete sine transform for the interior solve, we isolate a constant-coefficient Cartesian stencil. We define the Cartesian base operator $A_{\mathrm{FFT}}\in\R^{N\times N}$ by identity rows on $\partial\Om_h$ and, on every interior row, the standard $(2d+1)$-point Laplacian stencil with a single reference conductivity $k_{\mathrm{ref}}>0$:
\begin{equation}
  (A_{\mathrm{FFT}}\vect u)_P=\frac{k_{\mathrm{ref}}}{h^2}\sum_{Q\in\mathcal N(P)}\left(u_P-u_Q\right),
  \qquad P\notin\partial\Om_h.
  \label{eq:cartesian-base-operator}
\end{equation}
Its interior block is the standard discrete Laplacian with Dirichlet boundary conditions, so a fast sine transform (the type-I discrete sine transform) inverts it in $\bigO(N\log N)$ operations (\secref{sec:base-inverses}).

An interior row of $A_{\mathrm{FV}}$ without surrogate facets has the same stencil, but with the grain conductivity $k_{g(P)}$ in place of $k_{\mathrm{ref}}$ (\eqnref{eq:unified-control-volume-balance}). Because each two-point term $k_{g(P)}(u_P-u_Q)/h^2$ contributes $k_{g(P)}/h^2$ to the diagonal and $-k_{g(P)}/h^2$ to column $Q$, multiplying such a row by $k_{\mathrm{ref}}/k_{g(P)}$ turns it exactly into the corresponding row of $A_{\mathrm{FFT}}$. We therefore define the diagonal row-scaling matrix $D$ by its entry in the row of node $P$:
\[
  D_{PP}
  =
  \begin{cases}
    k_{\mathrm{ref}}/k_{g(P)}, & \text{if } P\notin\partial\Omega_h \text{ (interior balance row)},\\
    1,                         & \text{if } P\in\partial\Omega_h \text{ (outer Dirichlet boundary)}.
  \end{cases}
\]
Rows with surrogate facets use the same factor $k_{\mathrm{ref}}/k_{g(P)}$, so they need no separate scaling rule. After scaling, however, these rows still differ from the corresponding rows of $A_{\mathrm{FFT}}$, and \secref{sec:operator-correction} collects these differences into the localized correction $\Delta A$. Because $D$ only multiplies each equation by a positive number, every choice of $k_{\mathrm{ref}}>0$ gives the same solution (\secref{sec:capacitance-system} shows that the reduced solve is also unaffected). We choose $k_{\mathrm{ref}}\coloneqq \min_g k_g$ so that every $D_{PP}\le 1$; when all grains have the same conductivity, this gives $D=I$. Multiplying \eqnref{eq:bulk-flux-elimination} on the left by $D$ gives the row-scaled SIM system
\begin{equation}
  A_{\mathrm{SIM}}\vect u=\vect b_{\mathrm{SIM}},
  \qquad
  A_{\mathrm{SIM}}\coloneqq DA_{\mathrm{FV}},
  \qquad
  \vect b_{\mathrm{SIM}}\coloneqq D\vect b_{\mathrm{FV}}.
  \label{eq:scaled-sim-system}
\end{equation}
The entries of $D$ are positive, lie in $[k_{\min}/k_{\max},1]$, and do not depend on $h$. The scaling therefore leaves the solution $\vect u$ unchanged, and residual norms and inverse bounds of $A_{\mathrm{SIM}}$ and $A_{\mathrm{FV}}$ differ at most by the conductivity contrast $k_{\max}/k_{\min}$, so the statements of \secref{sec:consistency} apply to either system.

This reduction requires each grain to have an isotropic, piecewise-constant conductivity $k_g$, so that one scalar per row maps the same-grain coefficients onto the reference stencil. If the conductivity of a grain were anisotropic, that is, a tensor rather than a scalar, the coefficients of one row would differ between the coordinate directions, and a single scalar per row could not map them all onto the reference stencil. The bulk rows would then differ from those of $A_{\mathrm{FFT}}$ throughout each grain, so the difference $\Delta A$ would no longer be confined to the interface-adjacent rows.

\subsubsection{Localized operator difference and its factorization}
\label{sec:operator-correction}

The scaled operator $A_{\mathrm{SIM}}$ and the base operator $A_{\mathrm{FFT}}$ differ only through the terms that the surrogate facets change. To isolate these terms, we split $A_{\mathrm{FFT}}$ into the scaled same-grain part and the cross-grain two-point terms that $A_{uu}$ omits:
\begin{equation}
  A_{\mathrm{FFT}}=DA_{uu}+W,
  \qquad
  (W\vect u)_P=\frac{k_{\mathrm{ref}}}{h^2}\sum_{Q\in\mathcal N(P)\setminus\mathcal N_{g(P)}(P)}\left(u_P-u_Q\right),
  \qquad P\notin\partial\Om_h.
  \label{eq:cartesian-cross-grain-split}
\end{equation}
The rows of $W$ on $\partial\Om_h$ vanish because $DA_{uu}$ and $A_{\mathrm{FFT}}$ both have identity rows there. Each cross-grain neighbor $Q$ of an interior node $P$ is the opposite endpoint of exactly one surrogate facet $\tF\in\cutfaces(P)$, so $W$ is nonzero only in interior rows with $\cutfaces(P)\ne\emptyset$. Subtracting \eqnref{eq:cartesian-cross-grain-split} from $A_{\mathrm{SIM}}=D(A_{uu}+A_{uq}\Phi)$ cancels the scaled same-grain part $DA_{uu}$ and gives the operator difference
\begin{equation}
  \Delta A
  \coloneqq A_{\mathrm{SIM}}-A_{\mathrm{FFT}}
  = D\left(A_{uu}+A_{uq}\Phi\right)-\left(DA_{uu}+W\right)
  = DA_{uq}\Phi-W.
  \label{eq:operator-correction}
\end{equation}
Using the facet orientation \eqnref{eq:surrogate-facet-row-orientation} and $D_{PP}=k_{\mathrm{ref}}/k_{g(P)}$, row $P\notin\partial\Om_h$ of \eqnref{eq:operator-correction} reads
\begin{equation}
  (\Delta A\,\vect u)_P
  =
  \frac{k_{\mathrm{ref}}}{k_{g(P)}}\,\frac{1}{h}
  \sum_{\tF\in\cutfaces(P)}
  \left[
    \surflux_{P,\tF}[\Phi\vect u]
    -\frac{k_{g(P)}}{h}\left(u_P-u_Q\right)
  \right],
  \label{eq:nodal-row-difference}
\end{equation}
where $Q$ is the opposite endpoint of the cross-grain bond supporting $\tF$, $\surflux_{P,\tF}[\Phi\vect u]$ denotes the oriented surrogate flux \eqnref{eq:surrogate-facet-row-orientation} evaluated from the linear part $\Phi\vect u$ of the flux map \eqnref{eq:stacked-surrogate-flux-map}, and $1/h$ is the facet-area-to-volume ratio $|F_{PQ}|/|\mathcal V_P|$. Each bracket is the reconstructed outward surrogate flux minus the Cartesian two-point flux that it replaces in the balance of grain $g(P)$. The prescribed offset $\vect r_q$ does not appear in $\Delta A$, because it enters only $\vect b_{\mathrm{SIM}}=D(\vect f-A_{uq}\vect r_q)$: $\Delta A$ is the linear part of the interface modification, which is affine when $q_0\ne0$.

\eqnref{eq:nodal-row-difference} shows that $\Delta A$ is nonzero only in the rows of interior nodes with surrogate facets: if $\cutfaces(P)=\emptyset$, the sum is empty, and on $\partial\Om_h$ both operators have the same identity row. Because each surrogate flux depends on all nodes of the patches $\mathcal P^\pm$, a modified row has many nonzero columns, but the patches do not add modified rows. We collect the nonzero rows in the index set
\begin{equation}
  \mathcal I\coloneqq\left\{i:\Delta A_{i,:}\ne\vect 0^{\mathsf T}\right\}=\left\{i_1,\ldots,i_r\right\}
  \subseteq
  \left\{P\in\Om_h\setminus\partial\Om_h:\cutfaces(P)\ne\emptyset\right\},
  \qquad
  r\coloneqq|\mathcal I|\le 2N_F.
  \label{eq:modified-row-set}
\end{equation}
The bound $r\le2N_F$ holds because each surrogate facet enters at most two rows. We write $\subseteq$ because a row with surrogate facets is left out of $\mathcal I$ when its bracketed terms happen to cancel exactly; such a row already equals the row of $A_{\mathrm{FFT}}$.

The Sherman--Morrison--Woodbury identity in \secref{sec:capacitance-system} reduces the inverse of $A_{\mathrm{FFT}}+\Delta A$ to an $r\times r$ system, but only if the correction is written as a product $UV$ with inner dimension $r$. Because $\Delta A$ has only $r$ nonzero rows, we obtain this product by separating where these rows are ($U$) from what they contain ($V$):
\begin{equation}
  U\coloneqq\begin{bmatrix}\vect e_{i_1}&\cdots&\vect e_{i_r}\end{bmatrix}\in\R^{N\times r},
  \qquad
  V\coloneqq U^{\mathsf T}\Delta A = \Delta A_{\mathcal I,:}\in\R^{r\times N}.
  \label{eq:changed-row-factors}
\end{equation}
The product $UV$ puts each row of $V$ back into its row in $\mathcal I$ and leaves all other rows zero. Since the rows of $\Delta A$ outside $\mathcal I$ are zero anyway, the factorization is exact (\figref{fig:matrix-structure-spy}):
\begin{equation}
  \Delta A = UV,
  \qquad
  A_{\mathrm{SIM}} = A_{\mathrm{FFT}} + UV.
  \label{eq:fft-woodbury-factorization}
\end{equation}
All conductivities, $1/h$ factors, and patch reconstruction weights are in $V$, whereas $U$ contains only zeros and ones. The size $r$ of the reduced problem in \secref{sec:capacitance-system} is therefore set by the number of modified balance rows, not by the patch size.

% ----------------------------------------------------------------------------
\subsection{Reduced solve and recovery of the bulk field} \label{sec:capacitance-system}

The base operator $A_{\mathrm{FFT}}$ is nonsingular because its interior block is the discrete Dirichlet Laplacian and its boundary rows are identities. The Sherman--Morrison--Woodbury identity then writes the inverse of $A_{\mathrm{SIM}}=A_{\mathrm{FFT}}+UV$ through $A_{\mathrm{FFT}}^{-1}$ and the inverse of a small $r\times r$ matrix $\mathcal C$, usually called the capacitance matrix \citep{buzbee1971direct,proskurowski1976on}, provided that $\mathcal C$ is nonsingular. Applying this identity to $\vect b_{\mathrm{SIM}}$ gives
\begin{equation}
\begin{aligned}
  \vect u
  &= A_{\mathrm{SIM}}^{-1}\vect b_{\mathrm{SIM}}
   = (A_{\mathrm{FFT}}+UV)^{-1}\vect b_{\mathrm{SIM}}\\[3pt]
  &= \underbrace{A_{\mathrm{FFT}}^{-1}\vect b_{\mathrm{SIM}}}_{\vect u_{\mathrm{unperturbed}}}
     - A_{\mathrm{FFT}}^{-1}U
       \underbrace{
         \overbrace{\bigl(I_r+VA_{\mathrm{FFT}}^{-1}U\bigr)^{-1}}^{\mathcal C^{-1}}
         \;\overbrace{VA_{\mathrm{FFT}}^{-1}\vect b_{\mathrm{SIM}}}^{\vect g}
       }_{\vect y}.
\end{aligned}
\label{eq:unperturbed-base-solution}
\end{equation}
The braces in \eqnref{eq:unperturbed-base-solution} show how the identity splits the solve. Computing $\vect u_{\mathrm{unperturbed}}$ and $\vect g$ needs only $A_{\mathrm{FFT}}^{-1}$, which fast transforms apply (\secref{sec:base-inverses}). The only coupled solve that remains is for $\vect y=\mathcal C^{-1}\vect g$, which has one unknown per modified row. We therefore compute $\vect u$ in three steps.

First, one Cartesian Poisson solve gives $\vect u_{\mathrm{unperturbed}}=A_{\mathrm{FFT}}^{-1}\vect b_{\mathrm{SIM}}$. Its right-hand side already includes the scaled bulk sources, the prescribed boundary values, and any prescribed interface-flux offset $q_0$. Applying $V$ to this field gives $\vect g$.

Second, we compute $\vect y$ from the capacitance system
\begin{subequations}
\begin{align}
  \mathcal C\vect y &= \vect g, \label{eq:woodbury-capacitance}\\
  \mathcal C &\coloneqq I_r+VA_{\mathrm{FFT}}^{-1}U\in\R^{r\times r},
  \qquad \vect g\coloneqq V\vect u_{\mathrm{unperturbed}}\in\R^r.
  \label{eq:capacitance-matrix-def}
\end{align}
\end{subequations}
GMRES solves \eqnref{eq:woodbury-capacitance} with vectors of length $r=|\mathcal I|$ and never forms $\mathcal C$. Each application $\mathcal C\vect v=\vect v+VA_{\mathrm{FFT}}^{-1}U\vect v$ places the entries of $\vect v$ in the modified grid rows ($U$), computes the response on the full grid with one Cartesian Poisson solve, and evaluates its contribution to the $r$ modified balances ($V$).

\begin{figure}[H]
\centering
\begin{tikzpicture}[
  x=1cm,y=1cm,font=\small,
  bulk/.style={draw=teal!65!black,fill=teal!5,rounded corners=2pt,line width=.65pt,minimum height=9mm,inner xsep=5pt},
  reduced/.style={bulk,draw=red!65!black,fill=red!6},
  flow/.style={-{Latex[length=2mm]},line width=.75pt,draw=black!80},
  rflow/.style={flow,draw=red!65!black},
  note/.style={font=\scriptsize,inner sep=2pt}
]
  \node[bulk] (b) at (0,2) {$\vect b_{\mathrm{SIM}}\in\R^N$};
  \node[bulk] (ref) at (3.8,2) {$\vect u_{\mathrm{unperturbed}}\in\R^N$};
  \node[circle,draw,minimum size=6mm,inner sep=0pt] (sum) at (10.2,2) {$\Sigma$};
  \node[bulk] (u) at (12.1,2) {$\vect u\in\R^N$};
  \node[reduced] (g) at (3.8,0) {$\vect g\in\R^r$};
  \node[reduced] (y) at (7,0) {$\vect y\in\R^r$};
  \node[bulk] (response) at (10.2,0) {$A_{\mathrm{FFT}}^{-1}U\vect y$};
  \begin{scope}[on background layer]
    \filldraw[rounded corners=3pt,fill=red!3,draw=red!30] (2.85,-1.05) rectangle (7.95,.64);
  \end{scope}
  \draw[flow] (b) -- node[above] {$A_{\mathrm{FFT}}^{-1}$} node[note,below] {Poisson solve} (ref);
  \draw[flow] (ref) -- node[note,above] {unperturbed Cartesian field} node[above,pos=.92] {$+$} (sum);
  \draw[rflow] (ref) -- node[left] {$V$} (g);
  \draw[rflow] (g) -- node[above] {$\mathcal C\vect y=\vect g$} node[note,below] {GMRES} (y);
  \node[note,text=red!65!black] at (5.4,-.73) {One unknown per modified row ($r=|\mathcal I|$)};
  \draw[flow] (y) -- node[above] {$A_{\mathrm{FFT}}^{-1}U$} node[note,below] {Poisson solve} (response);
  \draw[flow] (response) -- node[right,pos=.83] {$-$} (sum);
  \draw[flow] (sum) -- (u);
\end{tikzpicture}
\caption{FFT--Woodbury solution of the scaled SIM system (\secref{sec:capacitance-system}). The upper branch carries the unperturbed Cartesian field $\vect u_{\mathrm{unperturbed}}=A_{\mathrm{FFT}}^{-1}\vect b_{\mathrm{SIM}}$ to the final subtraction. On the lower branch, $V$ evaluates the reduced right-hand side and GMRES solves for the $r$ modified-row corrections (red). Each application of $\mathcal C$ uses one full-grid Poisson solve. A final Poisson solve maps $U\vect y$ to the field subtracted from the unperturbed field.}
\label{fig:woodbury-solution-procedure}
\end{figure}
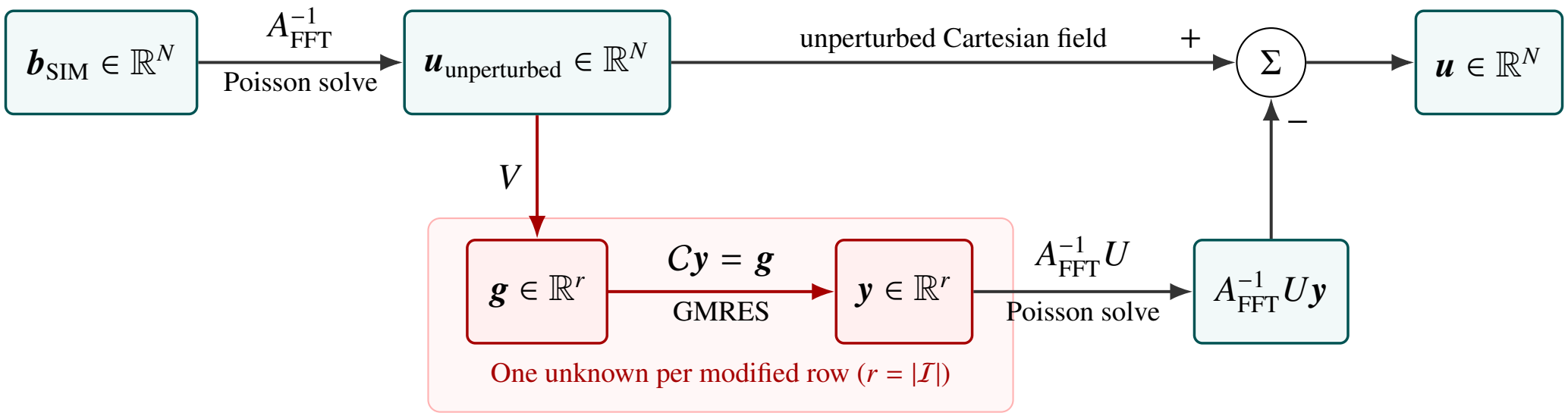

Third, substituting $\vect y$ into \eqnref{eq:unperturbed-base-solution} gives the recovery formula
\begin{equation}
  \boxed{\vect u=\vect u_{\mathrm{unperturbed}}-A_{\mathrm{FFT}}^{-1}U\vect y}.
  \label{eq:woodbury-reconstruction}
\end{equation}
One final Cartesian Poisson solve maps $U\vect y$ to the full grid, and we subtract this response from the unperturbed field (\figref{fig:woodbury-solution-procedure}).

The reduced unknown $\vect y$ also has a direct meaning. Applying $V$ to \eqnref{eq:woodbury-reconstruction} and using $\mathcal C\vect y=\vect g$ gives $V\vect u=\vect y$. Thus $y_\alpha=(\Delta A\,\vect u)_{i_\alpha}$ is the change in the balance of row $i_\alpha\in\mathcal I$ when the reconstructed interface fluxes replace the cross-grain Cartesian stencil terms; the prescribed offsets stay in $\vect b_{\mathrm{SIM}}$.

We assumed above that $\mathcal C$ is nonsingular. This adds no new requirement beyond solvability of the SIM system: the matrix determinant lemma gives $\det A_{\mathrm{SIM}}=\det(A_{\mathrm{FFT}})\det\mathcal C$, so $\mathcal C$ is nonsingular exactly when $A_{\mathrm{SIM}}$ is, and hence, because $D$ is nonsingular, exactly when $A_{\mathrm{FV}}$ is. This equivalence does not prove that $A_{\mathrm{FV}}$ is nonsingular and gives no bound on either inverse; it only moves the question to $\mathcal C$.

In this procedure, neither $A_{\mathrm{FFT}}^{-1}$ nor $\mathcal C^{-1}$ is formed as a dense matrix. The fast transforms are part of the solution procedure itself, not a preconditioner for an iteration on all $N$ unknowns: GMRES iterates only on the $r$ modified rows, and $A_{\mathrm{FFT}}^{-1}$ recovers the full field.

Finally, the choice of $k_{\mathrm{ref}}$ does not change the reduced solve. Replacing $k_{\mathrm{ref}}$ by $\alpha k_{\mathrm{ref}}$ with $\alpha>0$ multiplies the interior rows of $A_{\mathrm{FFT}}$, $A_{\mathrm{SIM}}$, and $\vect b_{\mathrm{SIM}}$ by $\alpha$, so $V$ scales by $\alpha$ and $A_{\mathrm{FFT}}^{-1}U$ by $\alpha^{-1}$. Hence $\mathcal C$ and $\vect u$ do not change, whereas $\vect g$, $\vect y$, and the reduced residuals all scale by the same factor $\alpha$.

\subsubsection{Relation between the reduced and full residuals}
\label{sec:woodbury-residual}

GMRES measures the residual on the $r$ modified rows. To see what this tells us about all $N$ equations, consider any reduced iterate $\vect y^{(m)}\in\R^r$ and the Cartesian field $\vect u^{(m)}=A_{\mathrm{FFT}}^{-1}(\vect b_{\mathrm{SIM}}-U\vect y^{(m)})$ recovered from it by \eqnref{eq:woodbury-reconstruction}. Inserting the definitions of $\mathcal C$ and $\vect g$ from \eqnref{eq:capacitance-matrix-def} into the unpreconditioned reduced residual and collecting the terms that act on $\vect b_{\mathrm{SIM}}-U\vect y^{(m)}$ gives
\[
\begin{aligned}
  \vect r_{\mathcal C}^{(m)}\coloneqq\vect g-\mathcal C\vect y^{(m)}
  &=VA_{\mathrm{FFT}}^{-1}\vect b_{\mathrm{SIM}}-\vect y^{(m)}-VA_{\mathrm{FFT}}^{-1}U\vect y^{(m)}\\
  &=VA_{\mathrm{FFT}}^{-1}\bigl(\vect b_{\mathrm{SIM}}-U\vect y^{(m)}\bigr)-\vect y^{(m)}
   =V\vect u^{(m)}-\vect y^{(m)}.
\end{aligned}
\]
Thus each component measures how much the correction evaluated from the current field differs from the corresponding entry of the iterate.

To obtain the residual of the full row-scaled SIM system, we write $A_{\mathrm{SIM}}=A_{\mathrm{FFT}}+UV$, replace $A_{\mathrm{FFT}}\vect u^{(m)}$ by $\vect b_{\mathrm{SIM}}-U\vect y^{(m)}$ from the recovery step, and use the reduced residual above:
\begin{equation}
\begin{aligned}
  \vect r_{\mathrm{SIM}}^{(m)}\coloneqq\vect b_{\mathrm{SIM}}-A_{\mathrm{SIM}}\vect u^{(m)}
  &=\vect b_{\mathrm{SIM}}-A_{\mathrm{FFT}}\vect u^{(m)}-UV\vect u^{(m)}\\
  &=U\vect y^{(m)}-UV\vect u^{(m)}
   =-U\bigl(V\vect u^{(m)}-\vect y^{(m)}\bigr)
   =-U\vect r_{\mathcal C}^{(m)}.
\end{aligned}
\label{eq:exact-residual-identity}
\end{equation}
Since $U$ inserts one entry into each modified row and zeros elsewhere, every unmodified equation is satisfied at every iterate, up to rounding errors. Moreover, $U^{\mathsf T}U=I_r$, so \eqnref{eq:exact-residual-identity} gives $\|\vect r_{\mathrm{SIM}}^{(m)}\|_2=\|\vect r_{\mathcal C}^{(m)}\|_2$. The reduced solve therefore gives the absolute Euclidean residual norm of the full row-scaled system directly. The corresponding relative residuals use different normalizations, $\|\vect g\|_2$ for the reduced system and $\|\vect b_{\mathrm{SIM}}\|_2$ for the full system. These statements concern the row-scaled system. The residual of the unscaled finite-volume system \eqnref{eq:bulk-flux-elimination} is $D^{-1}\vect r_{\mathrm{SIM}}^{(m)}$, and because $k_{\mathrm{ref}}=\min_g k_g$ gives $\min_g k_g/\max_g k_g\le D_{PP}\le1$, its Euclidean norm lies between $\|\vect r_{\mathrm{SIM}}^{(m)}\|_2$ and $(\max_g k_g/\min_g k_g)\|\vect r_{\mathrm{SIM}}^{(m)}\|_2$. A small residual also does not by itself imply a small algebraic error. If $A_{\mathrm{SIM}}$ is nonsingular, \eqnref{eq:exact-residual-identity} and the Sherman--Morrison--Woodbury identity give $\vect u-\vect u^{(m)}=A_{\mathrm{SIM}}^{-1}\vect r_{\mathrm{SIM}}^{(m)}=-A_{\mathrm{FFT}}^{-1}U\mathcal C^{-1}\vect r_{\mathcal C}^{(m)}$, so the algebraic error is controlled by the reduced residual only through the norm of $A_{\mathrm{FFT}}^{-1}U\mathcal C^{-1}$. This algebraic error is distinct from the discretization error $I_h u-\vect u$ considered in \secref{sec:consistency}; the total nodal error $I_h u-\vect u^{(m)}$ is their sum.
\subsection{Fast-transform base inverse} \label{sec:base-inverses}

\subsubsection{Cartesian base operator under Dirichlet boundary conditions} \label{sec:dirichlet-base-system}

We now describe how fast transforms apply $A_{\mathrm{FFT}}^{-1}$ to a grid vector $\vect w\in\R^N$. We partition the Cartesian system $A_{\mathrm{FFT}}\vect u=\vect w$ into interior nodes ($P\notin\partial\Omega_h$, subscript $\mathrm{int}$) and boundary nodes ($P\in\partial\Omega_h$, subscript $\partial$). Because the boundary rows are identity equations, the reordered system is block triangular:
\begin{equation}
  \underbrace{\begin{bmatrix}
    A_{\mathrm{int},\mathrm{int}} & A_{\mathrm{int},\partial}\\
    0 & I_{\partial}
  \end{bmatrix}}_{\text{reordered } A_{\mathrm{FFT}}}
  \begin{bmatrix}
    \vect u_{\mathrm{int}}\\
    \vect u_{\partial}
  \end{bmatrix}
  =
  \begin{bmatrix}
    \vect w_{\mathrm{int}}^{\mathrm{full}}\\
    \vect w_{\partial}
  \end{bmatrix},
  \label{eq:dirichlet-interior-reduction}
\end{equation}
which immediately yields
\begin{equation}
  \vect u_{\partial}=\vect w_{\partial},
  \qquad
  A_{\mathrm{int},\mathrm{int}}\vect u_{\mathrm{int}}=\underbrace{\vect w_{\mathrm{int}}^{\mathrm{full}}-A_{\mathrm{int},\partial}\vect w_{\partial}}_{\vect w_{\mathrm{int}}}.
  \label{eq:dirichlet-split-elim}
\end{equation}
Here, $\vect w_{\mathrm{int}}$ is the interior right-hand side after the prescribed boundary values $\vect w_\partial$ are moved into the neighboring interior equations through the coupling block $A_{\mathrm{int},\partial}$. When we compute $\vect u_{\mathrm{unperturbed}}=A_{\mathrm{FFT}}^{-1}\vect b_{\mathrm{SIM}}$, $\vect w_{\partial}$ holds the boundary data $g_D$. When we compute $A_{\mathrm{FFT}}^{-1}U\vect v$, $\vect w_{\partial}=\vect 0$ because no modified row lies on $\partial\Omega_h$ ($\mathcal I \cap \partial\Omega_h = \emptyset$), so only the interior solve remains. In both cases, the interior problem $A_{\mathrm{int},\mathrm{int}}\vect u_{\mathrm{int}}=\vect w_{\mathrm{int}}$ is the standard discrete Laplacian on a uniform Cartesian grid with homogeneous Dirichlet boundary conditions.

\subsubsection{Spectral diagonalization via discrete sine transform} \label{sec:dst-diagonalization}

The type-I discrete sine transform (DST-I) diagonalizes the interior block $A_{\mathrm{int},\mathrm{int}}$; the boundary rows are handled by \eqnref{eq:dirichlet-split-elim}. On a rectangular Cartesian grid of uniform spacing $h$ with $n_j$ grid intervals along coordinate direction $j\in\{1,\ldots,d\}$ ($n_j=n$ on square or cubic domains), the full grid contains $\prod_{j=1}^d(n_j+1)$ nodes and $A_{\mathrm{int},\mathrm{int}}$ acts on the $\prod_{j=1}^d(n_j-1)$ interior unknowns indexed by $\vect i=(i_1,\ldots,i_d)\in\prod_{j=1}^d\{1,\ldots,n_j-1\}$. Its orthonormal tensor-product DST-I eigenbasis is
\begin{equation}
  \phi_{\vect p}(\vect i)=\prod_{j=1}^d\sqrt{\frac{2}{n_j}}\sin\left(\frac{\pi p_j i_j}{n_j}\right),
  \qquad
  \vect p=(p_1,\ldots,p_d)\in\prod_{j=1}^d\{1,\ldots,n_j-1\},
  \label{eq:dst-eigenbasis}
\end{equation}
so that the forward and inverse orthonormal DST-I transforms are identical involutions applied successively along each coordinate axis. The interior block $A_{\mathrm{int},\mathrm{int}}$ multiplies mode $\phi_{\vect p}$ by the explicit eigenvalue
\begin{equation}
  \mu_{\vect p}^D=\frac{2k_{\mathrm{ref}}}{h^2}\sum_{j=1}^d\left[1 - \cos\left(\frac{\pi p_j}{n_j}\right)\right].
  \label{eq:dirichlet-dst-eigenvalues}
\end{equation}
Let $w_{\vect p}^{(s)}$ and $u_{\vect p}^{(s)}$ denote the orthonormal DST-I coefficients of $\vect w_{\mathrm{int}}$ and $\vect u_{\mathrm{int}}$, respectively. In modal space, the interior system uncouples into independent scalar equations:
\begin{equation}
  \mu_{\vect p}^D u_{\vect p}^{(s)}=w_{\vect p}^{(s)},
  \qquad\text{so}\qquad
  u_{\vect p}^{(s)}=\frac{w_{\vect p}^{(s)}}{\mu_{\vect p}^D}.
  \label{eq:dirichlet-base-inverse}
\end{equation}
Thus, the interior solve follows the three-step sequence
\begin{equation}
  \vect w_{\mathrm{int}}
  \xrightarrow{\;\mathrm{DST\text{-}I}\;}
  \{w_{\vect p}^{(s)}\}
  \xrightarrow{\;u_{\vect p}^{(s)}=w_{\vect p}^{(s)}/\mu_{\vect p}^D\;}
  \{u_{\vect p}^{(s)}\}
  \xrightarrow{\;\mathrm{inverse\ DST\text{-}I}\;}
  \vect u_{\mathrm{int}}.
  \label{eq:dirichlet-base-inverse-flow}
\end{equation}
Concatenating the interior values $\vect u_{\mathrm{int}}$ with the boundary values $\vect u_{\partial}=\vect w_{\partial}$ from \eqnref{eq:dirichlet-split-elim} completes the application of $A_{\mathrm{FFT}}^{-1}$ to $\vect w$ in $\bigO(N\log N)$ operations. Because $\mu_{\vect p}^D>0$ for every $\vect p$, each modal equation in \eqnref{eq:dirichlet-base-inverse} can be divided by its eigenvalue, so $A_{\mathrm{int},\mathrm{int}}$ is symmetric positive definite and the solve needs no inner iteration. Unlike the periodic problems in \appendixref{app:flux-balance-diagnostic}, the Dirichlet rows fix the additive constant of the solution, so no extra constraint is needed.

% ============================================================================
\section{Computational implementation}
\label{sec:implement}
% ============================================================================

We now translate the discretization of \secref{sec:Math} and the FFT--Woodbury reduction of \secref{sec:woodbury} into a concrete computational pipeline. The computation separates the one-time setup from the linear solve and has three stages:
\begin{enumerate}[leftmargin=*,itemsep=2pt,topsep=3pt]
  \item \textbf{Geometry, reconstruction, and correction assembly:} We classify the Cartesian nodes, identify the surrogate facets, and form the one-sided patches that define the surrogate-flux map $(\Phi,\vect r_q)$. Substituting this map into the neighboring balances and removing the cross-grain couplings gives the sparse correction factor $V$, the modified-row index set $\mathcal I$, and the scaled right-hand side $\vect b_{\mathrm{SIM}}$ (\Algref{alg:assemble-correction}).
  \item \textbf{Matrix-free reduced solve:} We compute the unperturbed field $\vect u_{\mathrm{unperturbed}}=A_{\mathrm{FFT}}^{-1}\vect b_{\mathrm{SIM}}$ and the reduced right-hand side $\vect g=V\vect u_{\mathrm{unperturbed}}$, and then solve the capacitance system $\mathcal C\vect y=\vect g$ for the reduced unknowns $\vect y$ by GMRES without forming $\mathcal C$ (\secref{sec:impl-woodbury}).
  \item \textbf{Bulk field reconstruction:} One final Cartesian solve recovers the bulk solution $\vect u=\vect u_{\mathrm{unperturbed}}-A_{\mathrm{FFT}}^{-1}\operatorname{scatter}_{\mathcal I}(\vect y)$ (\Algref{alg:woodbury-solve}).
\end{enumerate}
We never assemble the full SIM operator or the dense capacitance matrix.

% ----------------------------------------------------------------------------
\subsection{Geometry, reconstruction, and correction assembly}
\label{sec:impl-assembly}
% ----------------------------------------------------------------------------

The setup uses the following geometry queries and assembly rules:
\begin{itemize}[leftmargin=*,itemsep=3pt,topsep=3pt]
  \item \textbf{Geometry queries:} Point-in-grain queries assign labels to Cartesian nodes \citep{hormann2001point,borazjani2008curvilinear,yang2026shifteda}. Cross-grain bonds define surrogate facets, with endpoint ordering, projection, and normal orientation given in \secref{sec:geom}.
  \item \textbf{Local maps:} Each facet uses two accepted same-grain patches. The coefficient maps in \appendixref{app:reconstruction-maps} give its two rows of $\Phi$ and two entries of $\vect r_q$ in \eqnref{eq:stacked-surrogate-flux-map}. These maps are computed once during setup.
  \item \textbf{Boundary rows:} Each ordered bond $(P,Q)=(P^-,P^+)$ has an interior node $P$. Both rows receive the flux replacement when $Q$ is also interior. If $Q\in\partial\Omega_h$, its row remains the Dirichlet identity equation, so only row $P$ is updated.
  \item \textbf{Sparse assembly:} Only surrogate facets contribute entries, so a row without surrogate facets never enters $\Delta A$. In two dimensions, we scale the facet contributions by $D$, sum entries with the same row and column indices, and discard exact zeros. In three dimensions, after summing duplicate entries we also discard any correction entry whose absolute value is at most $10^{-12}\max_i |(A_{\mathrm{FFT}})_{ii}|$. The rows with at least one remaining entry form $\mathcal I$, and $V$ contains those rows as in \eqnref{eq:changed-row-factors}.
\end{itemize}
\Algref{alg:assemble-correction} gives the assembly operations, including the orientation signs and row conductivities.

\begin{algorithm}[!htbp]
\caption{\textsc{AssembleCorrection:} Removal of cross-grain Cartesian couplings, substitution of the reconstructed surrogate-flux map into the Cartesian balances, row scaling, and construction of $U$, $V$, and $\vect b_{\mathrm{SIM}}$ (\secref{sec:impl-assembly}).}
\label{alg:assemble-correction}
\begin{algorithmic}[1]
  \Require $\cutfaces$; $\Phi$ and $\vect r_q$ from \eqnref{eq:stacked-surrogate-flux-map}; unscaled right-hand side $\vect f\in\R^N$; Cartesian conductivities $\{k_g\}$; diagonal row scaling $D$
  \Ensure $U \in \R^{N\times r}$, $V \in \R^{r\times N}$, $\vect b_{\mathrm{SIM}} \in \R^N$
  \State $\Delta A \gets 0$;\quad $A_{uq}\gets 0$
  \For{$\tF_j = (P, Q) \in \cutfaces$} \Comment{$P\coloneqq P^-\notin\partial\Omega_h$, $Q\coloneqq P^+$}
    \State $(A_{uq})_{:,\{2j-1,2j\}} \gets h^{-1}\vect e_P\begin{bmatrix}1&0\end{bmatrix}$ \Comment{$+1/h$ for $\surflux^-$}
    \If{$Q \notin \partial\Omega_h$}
      \State $(A_{uq})_{:,\{2j-1,2j\}} \gets (A_{uq})_{:,\{2j-1,2j\}}-h^{-1}\vect e_Q\begin{bmatrix}0&1\end{bmatrix}$ \Comment{$-1/h$ for $\surflux^+$}
    \EndIf
    \State $\Delta A_{PP} \gets \Delta A_{PP} - k_{g(P)}/h^2$;\quad $\Delta A_{PQ} \gets \Delta A_{PQ} + k_{g(P)}/h^2$ \Comment{remove cross-grain Cartesian coupling}
    \If{$Q \notin \partial\Omega_h$}
      \State $\Delta A_{QQ} \gets \Delta A_{QQ} - k_{g(Q)}/h^2$;\quad $\Delta A_{QP} \gets \Delta A_{QP} + k_{g(Q)}/h^2$
    \EndIf
  \EndFor
  \State $\Delta A \gets \Delta A+A_{uq}\Phi$;\quad $\vect b_{\mathrm{FV}} \gets \vect f-A_{uq}\vect r_q$ \Comment{substitute flux map}
  \State $\Delta A \gets D\Delta A$;\quad $\vect b_{\mathrm{SIM}} \gets D\vect b_{\mathrm{FV}}$ \Comment{apply row scaling}
  \State $\mathcal I \gets \{i : \Delta A_{i,:} \ne 0\}$ \Comment{identify modified rows}
  \State \Return $U \gets [\vect e_i]_{i\in\mathcal I}$, $V \gets \Delta A_{\mathcal I,:}$, and $\vect b_{\mathrm{SIM}}$ \Comment{construct correction factors}
\end{algorithmic}
\end{algorithm}

The implementation does not explicitly form the injection matrix $U$. Instead, the modified-row indices $\mathcal I$ are stored as an integer array, and $\operatorname{scatter}_{\mathcal I}(\vect v)\coloneqq U\vect v$ scatters the entries of $\vect v\in\R^r$ to the corresponding bulk rows. The correction map $V$ is stored as a compressed sparse matrix.

% ----------------------------------------------------------------------------
\subsection{Matrix-free reduced solve}
\label{sec:impl-woodbury}
% ----------------------------------------------------------------------------

\subsubsection{Operator application and GMRES solve}
\label{sec:impl-reduced-operator}

Once setup is complete, the base solve evaluates the unperturbed solution $\vect u_{\mathrm{unperturbed}}=A_{\mathrm{FFT}}^{-1}\vect b_{\mathrm{SIM}}$ (\eqnref{eq:unperturbed-base-solution}), yielding the reduced right-hand side $\vect g=V\vect u_{\mathrm{unperturbed}}$ (\eqnref{eq:capacitance-matrix-def}). The reduced capacitance system $\mathcal C\vect y=\vect g$ (\eqnref{eq:woodbury-capacitance}) is then solved without forming the dense $r\times r$ matrix $\mathcal C$. At each Krylov iteration, the action of $\mathcal C$ is evaluated matrix-free via
\begin{equation}
  \mathcal C(\vect v)=\vect v+VA_{\mathrm{FFT}}^{-1}\operatorname{scatter}_{\mathcal I}(\vect v),
  \label{eq:impl-capacitance-apply}
\end{equation}
which requires one fast Cartesian solve with $A_{\mathrm{FFT}}$ and one sparse matrix-vector product with $V$.

We solve the reduced capacitance system by restarted GMRES with a restart length of $m_{\mathrm{rs}}=\min(r,400)$ in two dimensions and $m_{\mathrm{rs}}=\min(r,200)$ in three dimensions. The inner iteration monitors the preconditioned residual. At restart boundaries, convergence requires the unpreconditioned residual $\vect r_{\mathcal C}^{(m)}=\vect g-\mathcal C\vect y^{(m)}$ to satisfy $\|\vect r_{\mathcal C}^{(m)}\|_2\le 10^{-10}\|\vect g\|_2$. By \eqnref{eq:exact-residual-identity}, this test bounds the absolute residual norm of the full row-scaled SIM system by $10^{-10}\|\vect g\|_2$, up to rounding errors. Because $\vect r_{\mathcal C}^{(m)}$ and $\vect g$ scale by the same factor when $k_{\mathrm{ref}}$ changes (\secref{sec:capacitance-system}), this relative test does not depend on the choice of $k_{\mathrm{ref}}$.

The reduced solve saves Krylov storage and orthogonalization work, but it does not reduce the number of fast transforms; we count both costs. Under bounded patch radii (\conditionref{cond:patches} in \assumpref{assump:resolved}), $\operatorname{nnz}(V)=\bigO(r)$, so each application of $\mathcal C$ costs one fast DST-I solve and one sparse product with $V$, that is, $\bigO(N\log N+r)=\bigO(N\log N)$ operations. Over $m$ GMRES iterations with restart length $m_{\mathrm{rs}}$, GMRES stores Krylov vectors of length $r$ instead of $N$, so the basis storage is $\bigO(\min(m,m_{\mathrm{rs}})\,r)$ instead of $\bigO(\min(m,m_{\mathrm{rs}})\,N)$, and Arnoldi orthogonalization takes $\bigO(m\min(m,m_{\mathrm{rs}})\,r)$ operations. Because $r/N=\bigO(h)$ for a fixed resolved interface (\secref{sec:woodbury}), this saving grows under refinement. The initial base solve, the $m$ applications of $\mathcal C$, and the final reconstruction still require $\bigO((m+2)N\log N)$ operations, so the total runtime depends on the iteration count $m$, which we measure in \secref{sec:capacitance-conditioning} rather than bound theoretically.

\subsubsection{Reduced-system preconditioning}
\label{sec:impl-preconditioner}

Because $A_{\mathrm{FFT}}^{-1}$ couples all grid nodes, $\mathcal C$ is dense and cannot be factored cheaply. To reduce the number of GMRES iterations, we build a sparse left preconditioner $C_R\in\R^{r\times r}$ from two approximations: (i) we replace $A_{\mathrm{FFT}}^{-1}$, whose response depends on the distance to the boundary, by a translation-invariant approximation $\tilde{\mathcal B}$ built from a single centered point-source response $\mathcal G\coloneqq A_{\mathrm{FFT}}^{-1}\vect e_c$, setting $(\tilde{\mathcal B}\vect e_k)_{\vect x}\approx\mathcal G(\vect x-\vect x_k+\vect x_c)$ by grid offsets; and (ii) we drop interactions beyond a cutoff radius of $R=3$ grid intervals:
\begin{equation}
  (C_R)_{ij}\coloneqq
  \begin{cases}
    \delta_{ij}+\left(V\tilde{\mathcal B}U\right)_{ij}, & \|\vect x_i-\vect x_j\|_2\le R,\\
    0, & \|\vect x_i-\vect x_j\|_2>R,
  \end{cases}
  \label{eq:near-field-preconditioner-def}
\end{equation}
where $\vect x_i,\vect x_j\in\mathbb Z^d$ are the integer grid coordinates of the nodes of rows $i$ and $j$, so the retained offsets form a Euclidean ball of radius $R$ grid intervals. A retained offset contributes only if it lands on a modified row: offsets that leave the grid are discarded, and under periodic boundary conditions they wrap across the periodic boundaries. Because $\tilde{\mathcal B}$ omits the reflections of the point-source response from the Dirichlet boundary, $C_R$ is least accurate for modified rows near $\partial\Om$. We factor $C_R$ once during setup using sparse LU factorization. Because left-preconditioned GMRES evaluates the exact operator \eqnref{eq:impl-capacitance-apply} and measures convergence against the true residual, $C_R$ accelerates convergence without altering the discrete solution. If the grid cannot accommodate the point-source window or factorization fails, the solver falls back to unpreconditioned GMRES. In three dimensions, the solver also skips $C_R$ when $r>8192$, because the sparse factorization then costs more than the fast-transform solves it saves. \secref{sec:capacitance-conditioning} examines the resulting performance, and \appendixref{app:capacitance-conditioning-diagnostic} provides matrix diagnostics.

% ----------------------------------------------------------------------------
\subsection{Bulk field reconstruction}
\label{sec:impl-reconstruction}
% ----------------------------------------------------------------------------

After GMRES determines $\vect y$, one final Cartesian solve recovers the bulk solution through \eqnref{eq:woodbury-reconstruction}. \Algref{alg:woodbury-solve} summarizes the complete solve and reconstruction.

\begin{algorithm}[!htbp]
\caption{\textsc{FFTWoodburySolve:} Base solve, matrix-free reduced solve, and bulk field reconstruction (\secref{sec:impl-reconstruction}).}
\label{alg:woodbury-solve}
\begin{algorithmic}[1]
  \Require right-hand side $\vect b_{\mathrm{SIM}}\in\R^N$; fast Cartesian solve $\vect w\mapsto A_{\mathrm{FFT}}^{-1}\vect w$; modified-row indices $\mathcal I$; sparse correction $V\in\R^{r\times N}$; optional preconditioner operation $C_R^{-1}$
  \Ensure bulk field $\vect u\in\R^N$
  \State $\vect u_{\mathrm{unperturbed}}\gets A_{\mathrm{FFT}}^{-1}\vect b_{\mathrm{SIM}}$
  \If{$r=0$}
    \State \Return $\vect u_{\mathrm{unperturbed}}$
  \EndIf
  \State $\vect g\gets V\vect u_{\mathrm{unperturbed}}$ \Comment{reduced right-hand side}
  \State $\vect y\gets\operatorname{GMRES}(\mathcal C,\vect g;C_R^{-1})$ \Comment{matrix-free solve of $\mathcal C\vect y=\vect g$}
  \State $\vect u\gets\vect u_{\mathrm{unperturbed}}-A_{\mathrm{FFT}}^{-1}\operatorname{scatter}_{\mathcal I}(\vect y)$ \Comment{bulk reconstruction}
  \State \Return $\vect u$
\end{algorithmic}
\end{algorithm}

% ============================================================================
\section{Numerical Results and Computational Performance} \label{sec:results}
% ============================================================================

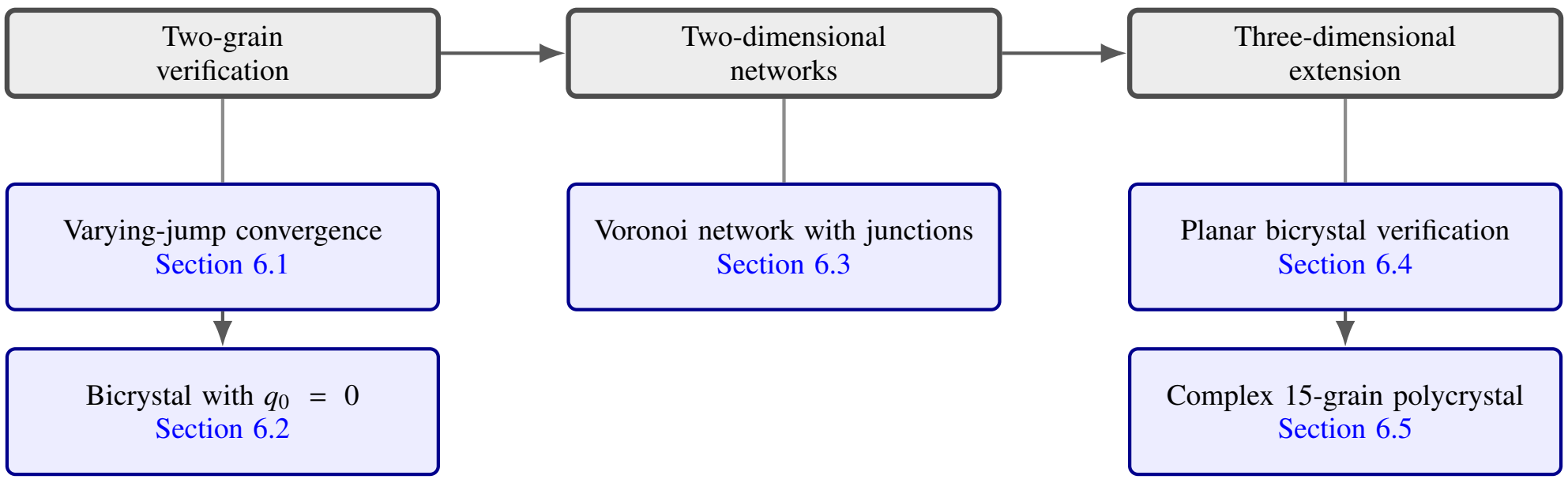
\begin{figure}[!htbp]
\centering
\begin{tikzpicture}[
  font=\scriptsize,
  >=Latex,
  stage/.style={rounded corners=2pt,draw=black!70,very thick,fill=black!7,text width=3.4cm,minimum height=0.72cm,align=center,inner sep=3pt},
  study/.style={rounded corners=2pt,draw=blue!55!black,thick,fill=blue!7,text width=3.4cm,minimum height=1.05cm,align=center,inner sep=3pt},
  flow/.style={-{Latex[length=2.2mm]},thick,draw=black!65},
  branch/.style={thick,draw=black!45}
]
  \node[stage] (interface-stage) at (-4.7,0) {Two-grain\\verification};
  \node[stage] (network-stage) at (0,0) {Two-dimensional\\networks};
  \node[stage] (three-d-stage) at (4.7,0) {Three-dimensional\\extension};
  \node[study,below=7mm of interface-stage] (twograin) {Varying-jump convergence\\\secref{sec:res-twograin}};
  \node[study,below=3mm of twograin] (homogeneous) {Bicrystal with $q_0=0$\\\secref{sec:res-homogeneous}};
  \node[study,below=7mm of network-stage] (polycrystal) {Voronoi network with junctions\\\secref{sec:res-polycrystal}};
  \node[study,below=7mm of three-d-stage] (bicrystal) {Planar bicrystal verification\\\secref{sec:res-three-dimensional}};
  \node[study,below=3mm of bicrystal] (realistic-three-d) {Complex 15-grain polycrystal\\\secref{sec:res-three-dimensional-realistic}};

  \draw[flow] (interface-stage) -- (network-stage);
  \draw[flow] (network-stage) -- (three-d-stage);
  \draw[branch] (interface-stage) -- (twograin);
  \draw[branch] (network-stage) -- (polycrystal);
  \draw[branch] (three-d-stage) -- (bicrystal);
  \draw[flow] (twograin) -- (homogeneous);
  \draw[flow] (bicrystal) -- (realistic-three-d);
\end{tikzpicture}
\caption{Roadmap of the numerical validation and performance studies (\secref{sec:results}). The sequence proceeds from two-grain verification through two-dimensional interface networks to three-dimensional interfaces and the complex 15-grain polycrystal. Arrows between the three stage headings indicate increasing geometric and algebraic complexity; vertically connected boxes give the progression within each stage.}
\label{fig:results-roadmap}
\end{figure}

This section presents a systematic numerical validation of the proposed FFT--Woodbury Shifted Interface Method, evaluating spatial discretization accuracy, robust handling of multi-interface junctions, and algebraic solver efficiency across problems of increasing geometric and physical complexity (\figref{fig:results-roadmap}). The numerical investigation addresses three central questions: first, whether one-sided quadratic patch recovery gives second-order spatial convergence for shifted Robin interface conditions in the tested problems; second, whether the solver can handle complex geometric features such as oblique cut cells, non-conforming grain junctions, and triple lines while preserving stability and convergence; and third, how the computational runtime of the FFT--Woodbury solver compares against the interface-fitted finite element method (IFM) employing continuous linear basis functions per grain.

To provide unambiguous evidence, the numerical studies are organized into two complementary phases:
\begin{itemize}[leftmargin=*,itemsep=2pt,topsep=3pt]
  \item \textit{Spatial convergence verification (\secref{sec:res-twograin}--\secref{sec:res-three-dimensional-realistic}):} All convergence tests solve the discrete equations using the proposed FFT--Woodbury solver (\Algref{alg:woodbury-solve}) with a relative residual tolerance of $10^{-10}$ on the reduced capacitance system \eqnref{eq:woodbury-capacitance}. To verify that the algebraic error of this solver is negligible relative to the discretization error, we compare its solution against solving the full, unseparated finite-volume system directly with a sparse direct solver. On the two-dimensional grids of \secref{sec:performance-two-dimensional}, the nodal $L^2$ errors of the two solutions differ by less than $10^{-5}$ in relative terms, so the fast solver does not alter the observed spatial convergence rates. We use the method of manufactured solutions (MMS) across all smooth convergence tests, prescribing the bulk source $f$ and flux offset $q_0$ from analytical fields, whereas the one-sided traces $\hat u^\pm$ and interface flux $\lambda_h$ are reconstructed entirely from the discrete bulk unknowns rather than prescribed. All finite-volume calculations use dimensionless flux-penalty factor $\gamma_\lambda=5$ (\eqnref{eq:weighted-flux-parameters}) and satisfy the reconstruction acceptance policy (\appendixref{app:reconstruction-acceptance}). The sensitivity of this fixed penalty and the response across $c_{\mathrm{gap}}/\beta_F$ are reported in \appendixref{app:parameter-sensitivity}.
  \item \textit{Computational performance and scaling (\secref{sec:capacitance-conditioning}--\secref{sec:performance-three-dimensional}):} To assess solution efficiency on resolved microstructures, we evaluate the iterative FFT--Woodbury solver using the fast discrete sine transform (DST-I). The two-dimensional benchmarks use the radius-three near-field preconditioner $C_R$, whereas the three-dimensional benchmarks use unpreconditioned GMRES. End-to-end assembly and solution runtimes are compared directly against an IFM baseline solved via BoomerAMG. All timing results use three independent serial runs without numerical-state reuse; \appendixref{app:computational-platform} gives the complete environment, timed regions, and exclusions, and \appendixref{app:fitted-cg1-reference} specifies the IFM solver.
\end{itemize}

We evaluate numerical accuracy and convergence rates using the following shared conventions:
\begin{itemize}[leftmargin=*,itemsep=3pt,topsep=3pt]
  \item \textit{Pointwise and localized subset error:} For any Cartesian node $x_i$ belonging to grain $g_i$, the nodal error is defined against the exact grainwise analytical field, $e_i\coloneqq u_i-u_{g_i}(x_i)$. To evaluate localized behavior near geometric features such as cut cells or triple lines, we report the absolute nodal root-mean-square (RMS) error over an index subset $\mathcal S$:
  \begin{equation}
    E_{\mathrm{node}}(\mathcal S)\coloneqq\left(|\mathcal S|^{-1}\sum_{P\in\mathcal S}e_P^2\right)^{1/2}. \label{eq:subset-node-rms}
  \end{equation}
  For the set $\mathcal S_{\G}$ of Cartesian nodes that are endpoints of at least one cross-grain bond, we write $E_{\G,\mathrm{node}}\coloneqq E_{\mathrm{node}}(\mathcal S_{\G})$.
  \item \textit{Volume-normalized nodal $L^2$ error ($E_{L^2}$):} Global solution accuracy is measured by the volume-normalized absolute nodal RMS error weighted by the dual control volumes $|\mathcal V_i|$ (\secref{sec:disc}) rather than a relative error normalized by $\lVert u\rVert$:
  \begin{equation}
    E_{L^2}\coloneqq\frac{\lVert e\rVert_{L^2_h(\Om)}}{\sqrt{|\Om|}}=\left(\frac{\sum_i |\mathcal V_i|e_i^2}{\sum_i |\mathcal V_i|}\right)^{1/2}, \label{eq:discrete-l2-error}
  \end{equation}
  where $|\mathcal V_i|=h^d/2^k$ for a node lying on the intersection of $k$ external boundary faces ($k=0$ in the interior, up to $k=d$ at domain corners). The sum includes all outer-boundary nodes. For SIM, $e_i=0$ at these nodes because we impose the exact Dirichlet values there.
  \item \textit{Restricted volume-normalized discrete $H^1$-type error ($\EHone$):} To measure the gradient error within each grain, we take centered differences of the nodal error $e$ only where all stencil nodes have the same grain label. The eligible stencil centers form the set
  \begin{equation}
    \Ssamegrain\coloneqq\left\{P\notin\partial\Om_h:\ \mathcal N_g(P)=\mathcal N(P)\right\}, \label{eq:same-grain-node-set}
  \end{equation}
  that is, the interior nodes whose $2d$ axis-aligned neighbors all belong to the grain of $P$, so that no bond of $P$ is a cross-grain bond. This set is defined by the grain labels of the stencil nodes; it does not require the control volume $\mathcal V_P$ to be geometrically disjoint from $\G$. Every node of $\Ssamegrain$ is an interior node with $|\mathcal V_P|=h^d$, so the volume-weighted average over $\Ssamegrain$ reduces to an arithmetic mean:
  \begin{equation}
    \EHone\coloneqq\left(\frac{1}{|\Ssamegrain|}\sum_{P\in\Ssamegrain}\left[e_P^2+L_\Om^2\sum_{j=1}^d(D_{x_j} e)_P^2\right]\right)^{1/2}, \label{eq:discrete-h1-error}
  \end{equation}
  where $L_\Om\coloneqq|\Om|^{1/d}$ denotes the characteristic domain length (which reduces to the side length $L_\Om=1$ for our unit square domain) and $D_{x_j}$ denotes standard centered finite differences along coordinate direction $j$ on the Cartesian grid. Because $\Ssamegrain$ excludes every node with a cross-grain bond, $\EHone$ omits the interface-adjacent nodes, whose errors $E_{\G,\mathrm{node}}$ measures separately. It is therefore not a full broken $H^1(\Om\setminus\G)$ error, and its observed order does not represent the convergence order of such a norm.
  \item \textit{Observed convergence rate ($p$):} The observed spatial order between grid spacings $h_a$ and $h_b$ is evaluated from the values $E(h_a)$ and $E(h_b)$ of any error measure $E\in\{E_{\mathrm{node}}(\mathcal S),E_{L^2},\EHone\}$ as
  \begin{equation}
    p\coloneqq\frac{\log(E(h_a)/E(h_b))}{\log(h_a/h_b)}. \label{eq:observed-order}
  \end{equation}
  \item \textit{Reference-relative discrepancy ($\Delta_{\mathrm{ref}}$):} For the 15-grain polycrystal lacking an analytical solution, $\Delta_{\mathrm{ref}}$ denotes the relative $L^2$ difference from an independent high-resolution IFM reference solution (\appendixref{app:reference-error}). Unlike the absolute errors $E_{L^2}$ and $\EHone$, $\Delta_{\mathrm{ref}}$ quantifies the discrepancy between two distinct numerical methods rather than error against an exact field. Applying \eqnref{eq:observed-order} with $E=\Delta_{\mathrm{ref}}$ defines the successive discrepancy slope $p_{\Delta}$, which reflects relative agreement rather than an absolute convergence rate.
\end{itemize}

% ----------------------------------------------------------------------------
\subsection{Two-grain varying-jump benchmark and mesh convergence} \label{sec:res-twograin}
% ----------------------------------------------------------------------------

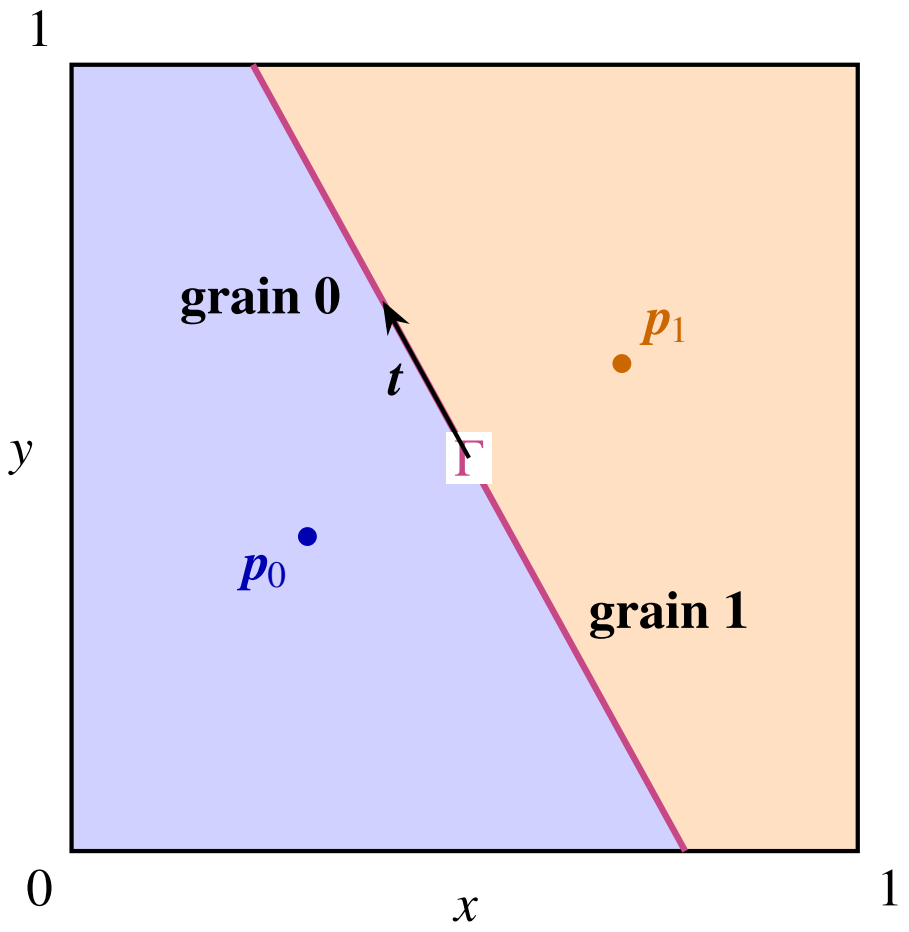
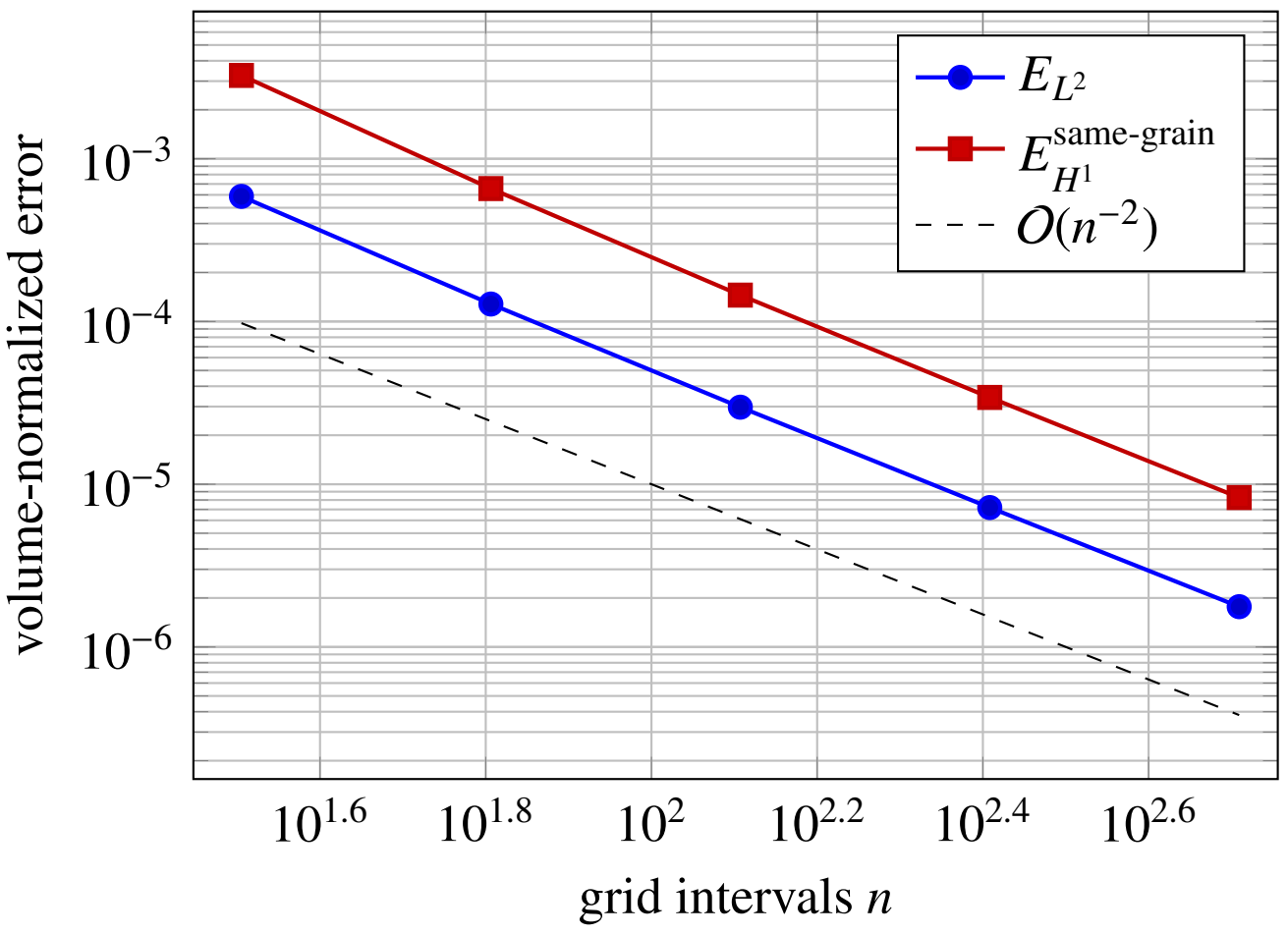
\begin{figure}[!htbp]
\centering
\begin{subfigure}[t]{0.42\linewidth}
\centering
\begin{tikzpicture}[x=5.2cm,y=5.2cm]
  \fill[blue!18] (0,0) -- (0.7805,0) -- (0.2305,1) -- (0,1) -- cycle;
  \fill[orange!24] (0.7805,0) -- (1,0) -- (1,1) -- (0.2305,1) -- cycle;
  \draw[thick] (0,0) rectangle (1,1);
  \draw[magenta!80!black,very thick] (0.7805,0) -- (0.2305,1);
  \fill[blue!70!black] (0.30,0.40) circle (0.012);
  \fill[orange!80!black] (0.70,0.62) circle (0.012);
  \node[blue!70!black,anchor=north east] at (0.30,0.40) {$\vect p_0$};
  \node[orange!80!black,anchor=south west] at (0.70,0.62) {$\vect p_1$};
  \node[font=\bfseries] at (0.24,0.70) {grain 0};
  \node[font=\bfseries] at (0.76,0.30) {grain 1};
  \node[magenta!80!black,fill=white,inner sep=1.5pt] at (0.5055,0.50) {$\G$};
  \draw[-{Stealth[length=2.2mm]},thick] (0.5055,0.50) -- (0.3955,0.70) node[midway,left] {$\vect t$};
  \node[anchor=north] at (0.5,-0.035) {$x$};
  \node[anchor=east] at (-0.025,0.5) {$y$};
  \node[anchor=north east] at (0,0) {$0$};
  \node[anchor=north west] at (1,0) {$1$};
  \node[anchor=south east] at (0,1) {$1$};
\end{tikzpicture}
\caption{Two-grain domain and interface.}
\label{fig:two-grain-domain}
\end{subfigure}\hfill
\begin{subfigure}[t]{0.54\linewidth}
\centering
\begin{tikzpicture}
\begin{loglogaxis}[
  width=\linewidth,
  height=0.76\linewidth,
  xlabel={grid intervals $n$},
  ylabel={volume-normalized error},
  xmin=28,xmax=570,
  grid=both,
  legend pos=north east,
  legend cell align=left]
\addplot+[blue,thick,mark=*] table[x=n,y=l2_error,col sep=comma] {two_trace_convergence.csv};
\addlegendentry{$E_{L^2}$}
\addplot+[red!75!black,thick,mark=square*] table[x=n,y=h1_error,col sep=comma] {two_trace_convergence.csv};
\addlegendentry{$\EHone$}
\addplot+[black,dashed,mark=none,domain=32:512,samples=2] {0.1*x^(-2)};
\addlegendentry{$\bigO(n^{-2})$}
\end{loglogaxis}
\end{tikzpicture}
\caption{Spatial error convergence.}
\label{fig:two-grain-convergence}
\end{subfigure}
\caption{Two-grain varying-jump benchmark domain and spatial convergence (\secref{sec:res-twograin}). Panel (a) shows the Voronoi interface $\G$ as the perpendicular bisector of the segment joining seeds $\vect p_0$ and $\vect p_1$; the blue and orange regions are grain 0 and grain 1, respectively. The tangent $\vect t$ defines the coordinate $s=\vect t\cdot\vect x$ used by the sinusoidal jump in \eqnref{eq:two-grain-mms}. Panel (b) shows spatial convergence of the volume-normalized errors $E_{L^2}$ and $\EHone$ for the separate quadratic trace and flux reconstructions on the two sides approaching the dashed $\bigO(n^{-2})$ reference under refinement of the $(n+1)^2$ nodal grid.}
\label{fig:two-grain-mms}
\end{figure}

This test assesses whether the two-trace reconstruction recovers second-order spatial accuracy for an off-grid oblique interface carrying a tangentially varying jump. On $\Om=[0,1]^2$, two Voronoi seeds $\vect p_0=(0.30,0.40)$ and $\vect p_1=(0.70,0.62)$ define the oblique interface $\G\coloneqq\{(x,y):0.8x+0.44y=0.6244\}$ with unit tangent $\vect t$ and tangential coordinate $s\coloneqq\vect t\cdot\vect x$. Setting $b(x,y)\coloneqq\sin(\pi x)\sin(\pi y)$, $k=1$, and $c_{\mathrm{gap}}=10$, the exact grainwise field is
\begin{equation}
  u_g=
  \begin{cases}
    u_0=b, & \text{in }\Om_0\ (g^-),\\
    u_1=b+0.3\sin(3s), & \text{in }\Om_1\ (g^+).
  \end{cases}
  \label{eq:two-grain-mms}
\end{equation}
With the interface normal $\ntrue$ oriented from grain 0 to grain 1, the true-interface jump is $\ljump{u}=u_0-u_1=-0.3\sin(3s)$. \figref{fig:two-grain-domain} depicts the domain geometry, interface orientation, and tangent vector. Because $\vect t\cdot\ntrue=0$, this tangential jump does not alter the common normal flux $-k\nabla b\cdot\ntrue$. We evaluate the bulk sources $f_g=-k\Delta u_g$, enforce Dirichlet data $g_D=u_g$ on $\partial\Om_g\cap\partial\Om$, and prescribe
\begin{equation}
  q_0\coloneqq-k\nabla b(x_{\G})\cdot\ntrue-c_{\mathrm{gap}}\left(u_0(x_{\G})-u_1(x_{\G})\right)
  \label{eq:mms-interface-source}
\end{equation}
at each true-interface point $x_{\G}$. This choice ensures that \eqnref{eq:two-grain-mms} satisfies flux continuity and the Robin interface condition while leaving the one-sided traces $\hat u^-$, $\hat u^+$ and interface flux $\lambda_h$ to be reconstructed from the bulk unknowns rather than prescribed.

\begin{figure}[!htbp]
  \centering
  \includegraphics[width=0.49\linewidth,trim=420 45 300 45,clip]{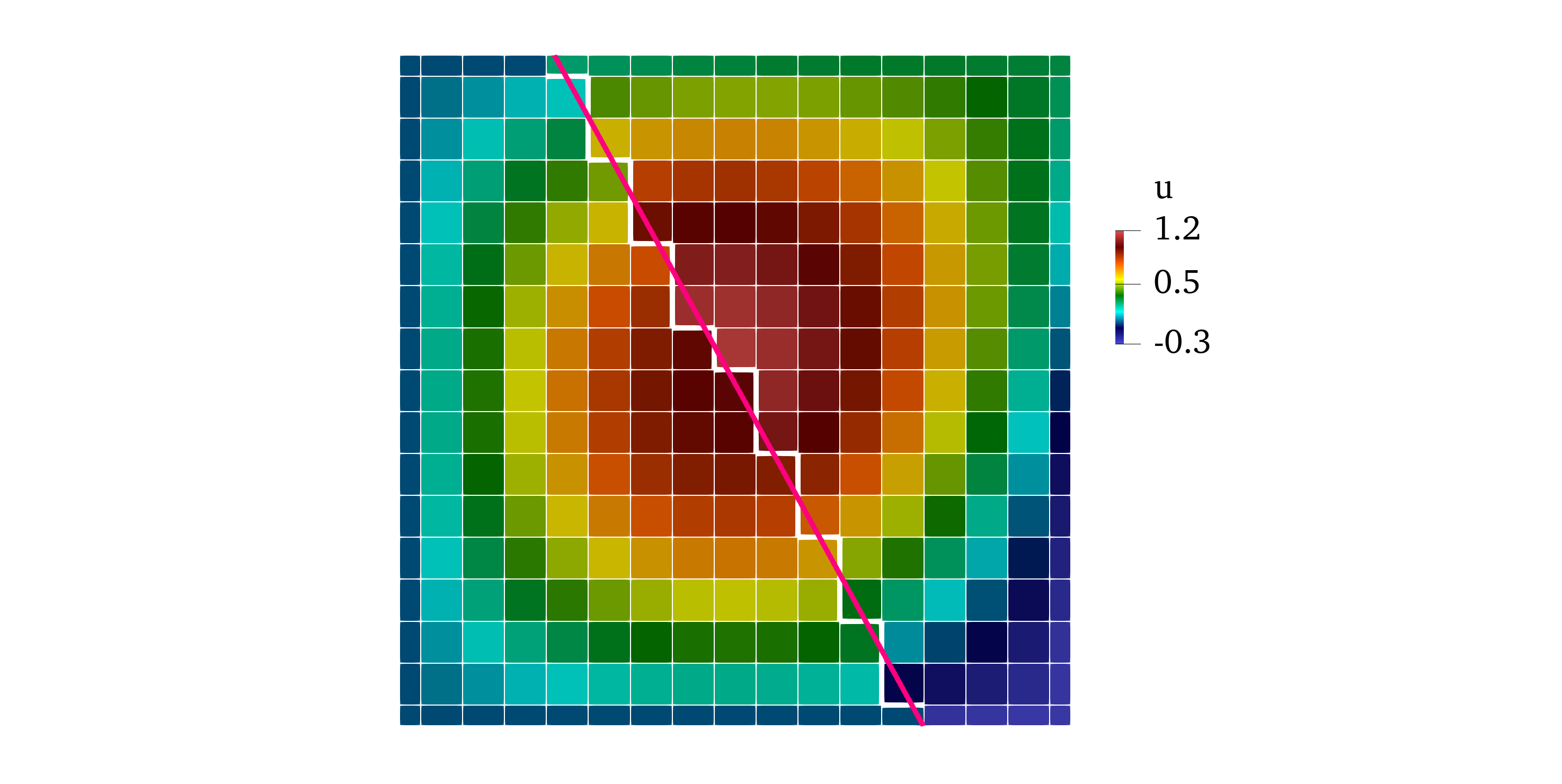}
  \caption{Computed bulk solution $u$ for the two-grain varying-jump benchmark in \eqnref{eq:two-grain-mms} at $n=16$ (Control-volume representation) (\secref{sec:res-twograin}).}
  \label{fig:bulk-visualizations-control-volume}
\end{figure}

We refine the $(n+1)^2$ grid over $n\in\{32,64,128,256,512\}$. \tabref{tab:two-grain-convergence} and \figref{fig:two-grain-convergence} show observed second-order spatial convergence in both $E_{L^2}$ and $\EHone$. Both measures evaluate nodal errors, so this result shows that the surrogate offset does not reduce the bulk convergence rate although the jump varies along the oblique interface; the error in the reconstructed jump itself is not measured separately. \figref{fig:bulk-visualizations-control-volume} displays the grainwise field on the dual control volumes at $n=16$.

\begin{table}[!htbp]
\centering
\caption{Spatial convergence for the two-grain varying-jump benchmark in \eqnref{eq:two-grain-mms} (\secref{sec:res-twograin}). The table reports the volume-normalized errors $E_{L^2}$ and $\EHone$ and the convergence rates at each refinement level of the $(n+1)^2$ nodal grid.}
\label{tab:two-grain-convergence}
\begin{filecontents*}{table_two_grain_convergence.csv}
n,l2_error,l2_order,h1_error,h1_order
32,5.872044325739e-04,,3.252535488846e-03,
64,1.280346814974e-04,2.1973282042130724,6.559025577826e-04,2.3100113922989900
128,2.975017425902e-05,2.1055646303262954,1.452449503183e-04,2.1749934942394540
256,7.191828870598e-06,2.0484675214259846,3.414919598012e-05,2.0885644900725162
512,1.768391160176e-06,2.0239212646789682,8.283608247647e-06,2.0435203799673642
\end{filecontents*}
\pgfplotstabletypeset[
  col sep=comma,
  columns={n,l2_error,l2_order,h1_error,h1_order},
  columns/n/.style={column name={$n$},fixed,precision=0},
  columns/l2_error/.style={column name={$E_{L^2}$},sci,sci zerofill,precision=3},
  columns/l2_order/.style={column name={$p_{L^2}$},fixed,zerofill,precision=2},
  columns/h1_error/.style={column name={$\EHone$},sci,sci zerofill,precision=3},
  columns/h1_order/.style={column name={$p_{H^1}$},fixed,zerofill,precision=2},
  empty cells with={--},
  every head row/.style={before row=\toprule,after row=\midrule},
  every last row/.style={after row=\bottomrule},
]{table_two_grain_convergence.csv}
\end{table}

% ----------------------------------------------------------------------------
\subsection{Oblique bicrystal with zero flux offset} \label{sec:res-homogeneous}
% ----------------------------------------------------------------------------

To test whether spatial accuracy is maintained for a Robin interface condition with zero flux offset ($q_0=0$), we construct a manufactured solution on the two-grain domain with $k_0=0.4$, $k_1=4$, and $c_{\mathrm{gap}}=10$. Letting $\eta(\vect x)\coloneqq(\vect x-x_{\G})\cdot\ntrue$ denote the signed normal distance to $\G$ ($\eta=0$ on $\G$), $\psi(s)=0.2\cos(2.3s)$, and $\ell(s)=0.8+0.25\sin(4s)$, we define
\begin{equation}
  u_0=\psi(s)+\frac{\ell(s)}{2c_{\mathrm{gap}}}-\frac{\eta\ell(s)}{k_0},
  \qquad
  u_1=\psi(s)-\frac{\ell(s)}{2c_{\mathrm{gap}}}-\frac{\eta\ell(s)}{k_1}.
  \label{eq:homogeneous-robin-mms}
\end{equation}
Because $-k_g\partial_\eta u_g=\ell(s)$, the normal flux is continuous across $\G$. The exact jump $\ljump{u}|_{\eta=0}=\ell(s)/c_{\mathrm{gap}}$ satisfies \eqnref{eq:model-robin-law} with $q_0=0$ across a conductivity contrast of $k_1/k_0=10$. We refine the $(n+1)^2$ grid over $n\in\{32,64,128,256,512\}$.

\begin{table}[!htbp]
\centering
\caption{Spatial convergence for the zero-flux-offset bicrystal benchmark in \eqnref{eq:homogeneous-robin-mms} (\secref{sec:res-homogeneous}). The table reports the volume-normalized nodal $L^2$ error $E_{L^2}$, the restricted volume-normalized discrete $H^1$-type error $\EHone$, and the convergence rates $p$ at each refinement level of the $(n+1)^2$ nodal grid.}
\label{tab:homogeneous-robin-convergence}
\begin{filecontents*}{table_homogeneous_robin_convergence.csv}
n,l2_error,l2_order,h1_error,h1_order
32,7.753552814081805e-05,,0.0006229140346126949,
64,1.4332746898442655e-05,2.435542398725246,0.00011725739362569433,2.4093541832808674
128,3.0610122361308072e-06,2.227234414334176,2.4248251866563178e-05,2.273726246564513
256,7.113528733589022e-07,2.105371506805694,5.414990981819884e-06,2.162849902314876
512,1.7178265616778878e-07,2.0499810161715826,1.2734913532276012e-06,2.0881697711458584
\end{filecontents*}
\pgfplotstabletypeset[
  col sep=comma,
  columns={n,l2_error,l2_order,h1_error,h1_order},
  columns/n/.style={column name={$n$},fixed,precision=0},
  columns/l2_error/.style={column name={$E_{L^2}$},sci,sci zerofill,precision=3},
  columns/l2_order/.style={column name={$p_{L^2}$},fixed,zerofill,precision=2},
  columns/h1_error/.style={column name={$\EHone$},sci,sci zerofill,precision=3},
  columns/h1_order/.style={column name={$p_{H^1}$},fixed,zerofill,precision=2},
  empty cells with={--},
  every head row/.style={before row=\toprule,after row=\midrule},
  every last row/.style={after row=\bottomrule},
]{table_homogeneous_robin_convergence.csv}
\end{table}

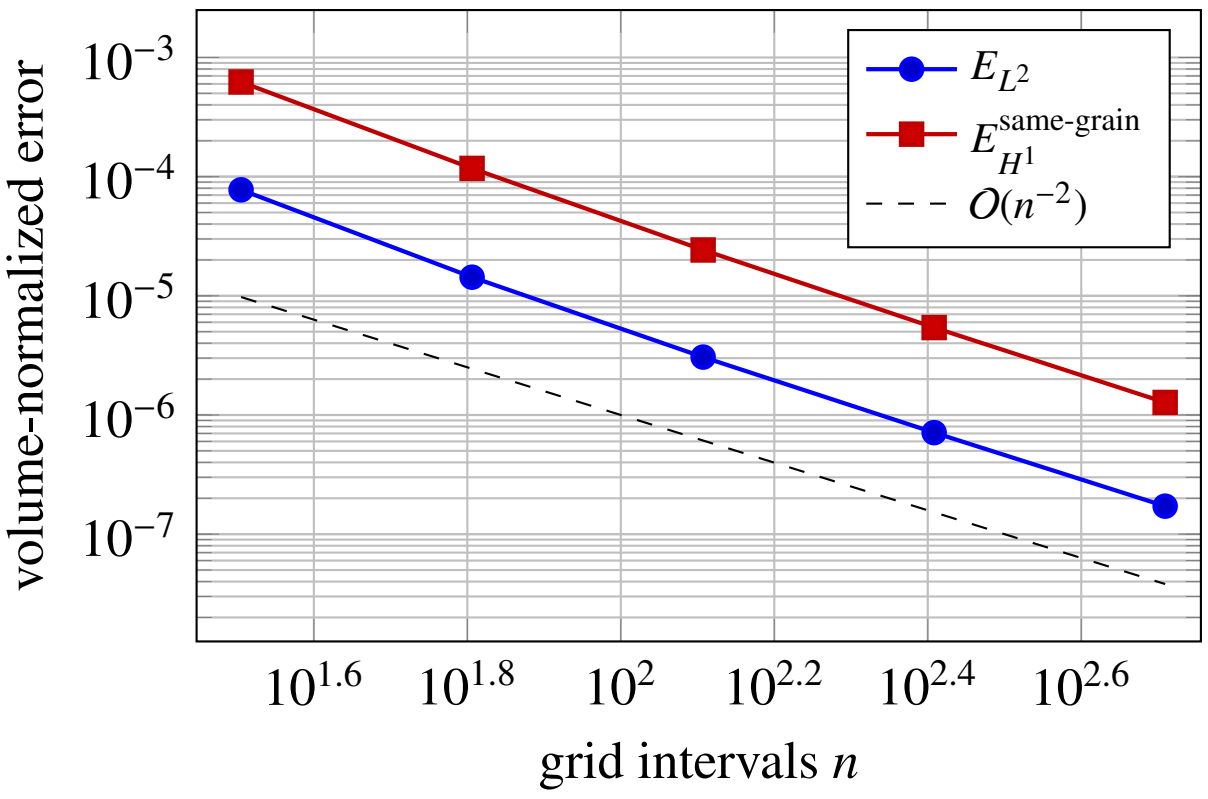
\begin{figure}[!htbp]
\centering
\begin{tikzpicture}
\begin{loglogaxis}[
  width=0.50\linewidth,
  height=0.35\linewidth,
  xlabel={grid intervals $n$},
  ylabel={volume-normalized error},
  xmin=28,xmax=570,
  ymax=2.5e-3,
  grid=both,
  legend pos=north east,
  legend style={font=\footnotesize},
  legend cell align=left]
\addplot+[blue,thick,mark=*] table[x=n,y=l2_error,col sep=comma] {homogeneous_robin_convergence.csv};
\addlegendentry{$E_{L^2}$}
\addplot+[red!75!black,thick,mark=square*] table[x=n,y=h1_error,col sep=comma] {homogeneous_robin_convergence.csv};
\addlegendentry{$\EHone$}
\addplot+[black,dashed,mark=none,domain=32:512,samples=2] {0.01*x^(-2)};
\addlegendentry{$\bigO(n^{-2})$}
\end{loglogaxis}
\end{tikzpicture}
\caption{Spatial convergence for the zero-flux-offset bicrystal benchmark in \eqnref{eq:homogeneous-robin-mms} (\secref{sec:res-homogeneous}). The method uses quadratic ($P_2$) reconstruction with $q_0=0$, conductivity contrast $k_1/k_0=10$, and $c_{\mathrm{gap}}=10$. Both volume-normalized errors $E_{L^2}$ and $\EHone$ approach the dashed $\bigO(n^{-2})$ reference under refinement of the $(n+1)^2$ nodal grid.}
\label{fig:homogeneous-robin-convergence}
\end{figure}

\begin{figure}[!htbp]
  \centering
  \includegraphics[width=0.49\linewidth,trim=420 45 300 45,clip]{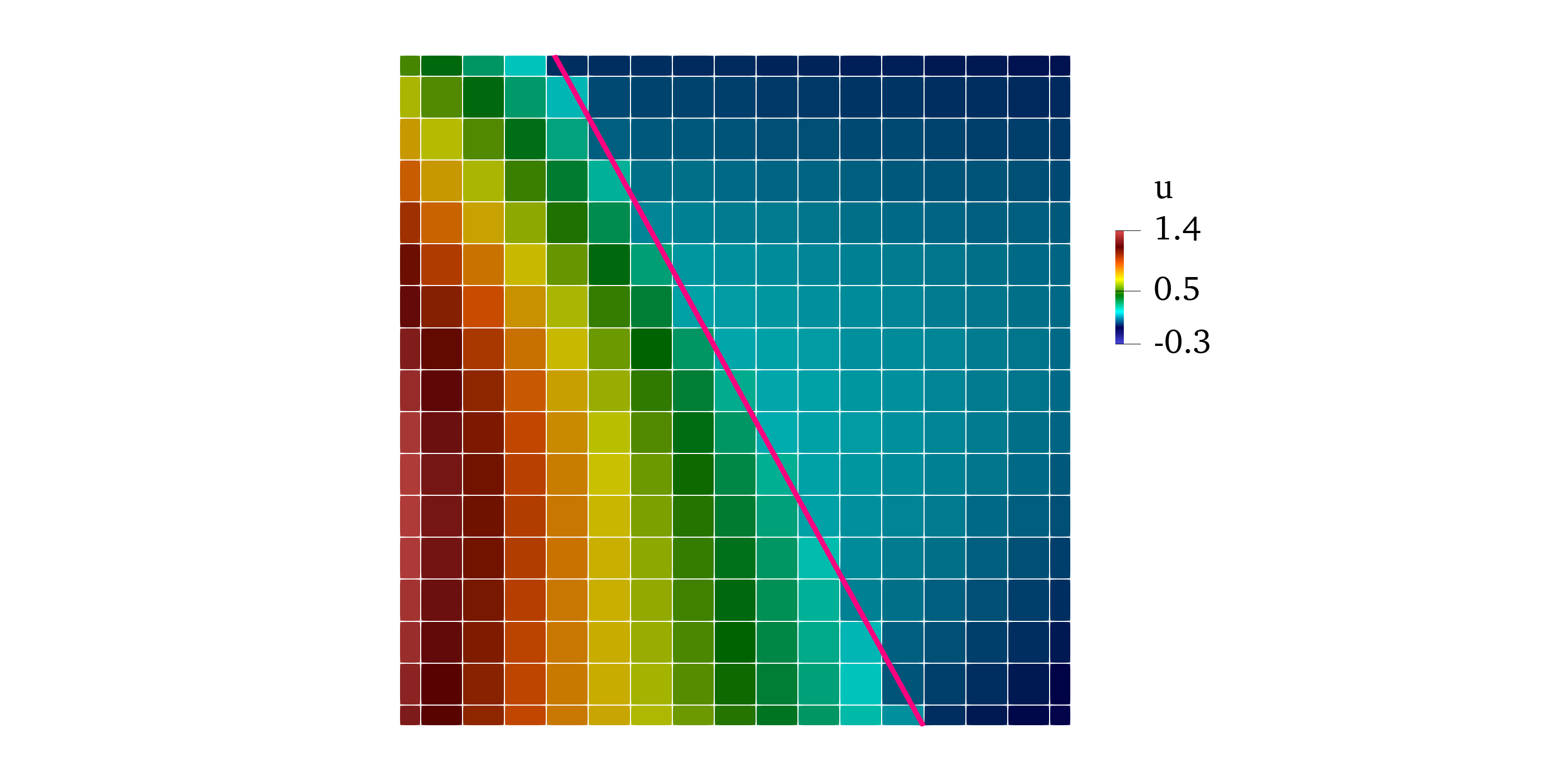}
  \caption{Computed bulk solution $u$ for the zero-flux-offset bicrystal benchmark of \eqnref{eq:homogeneous-robin-mms} at $n=16$ (Control-volume representation) (\secref{sec:res-homogeneous}).}
  \label{fig:homogeneous-robin-control-volume}
\end{figure}

\figref{fig:homogeneous-robin-control-volume} displays the computed field at $n=16$. In this $q_0=0$ test, where the interface jump varies over $\ljump{u}(s)=\ell(s)/c_{\mathrm{gap}}\in[0.055,0.105]$, \tabref{tab:homogeneous-robin-convergence} and \figref{fig:homogeneous-robin-convergence} show that the nodal errors $E_{L^2}$ and $\EHone$ reach $1.72\times10^{-7}$ and $1.27\times10^{-6}$ at $n=512$ and approach second-order spatial convergence without requiring a compensating flux offset.

% ----------------------------------------------------------------------------
\subsection{Voronoi polycrystal network with triple junctions}
\label{sec:res-polycrystal}
% ----------------------------------------------------------------------------

\begin{figure}[!htbp]
\definecolor{grain0}{RGB}{228,26,28}    % red
\definecolor{grain1}{RGB}{255,127,0}    % orange
\definecolor{grain2}{RGB}{255,215,0}    % yellow
\definecolor{grain3}{RGB}{77,175,74}    % green
\definecolor{grain4}{RGB}{0,190,190}    % cyan
\definecolor{grain5}{RGB}{55,126,184}   % blue
\definecolor{grain6}{RGB}{75,0,130}     % indigo
\definecolor{grain7}{RGB}{152,78,163}   % violet
\definecolor{grain8}{RGB}{255,0,180}    % magenta

\begin{tikzpicture}[
  x=6.2cm,
  y=6.2cm,
  line join=round,
  line cap=round
]

% ------------------------------------------------------------------
% Voronoi grains
% Seed numbering: g = 3i+j
% ------------------------------------------------------------------

% g = 0
\filldraw[
  fill=grain0,
  draw=white,
  line width=0.8pt
]
(0.328350,0.335115) --
(0.302895,0.357831) --
(0.000000,0.322235) --
(0.000000,0.000000) --
(0.382524,0.000000) -- cycle;

% g = 1
\filldraw[
  fill=grain1,
  draw=white,
  line width=0.8pt
]
(0.302895,0.357831) --
(0.320983,0.602577) --
(0.292968,0.647086) --
(0.000000,0.700913) --
(0.000000,0.322235) -- cycle;

% g = 2
\filldraw[
  fill=grain2,
  draw=white,
  line width=0.8pt
]
(0.292968,0.647086) --
(0.314390,1.000000) --
(0.000000,1.000000) --
(0.000000,0.700913) -- cycle;

% g = 3
\filldraw[
  fill=grain3,
  draw=white,
  line width=0.8pt
]
(0.328350,0.335115) --
(0.382524,0.000000) --
(0.716547,0.000000) --
(0.647484,0.364198) -- cycle;

% g = 4
\filldraw[
  fill=grain4,
  draw=white,
  line width=0.8pt
]
(0.647484,0.364198) --
(0.680010,0.393428) --
(0.731192,0.651369) --
(0.681545,0.709620) --
(0.320983,0.602577) --
(0.302895,0.357831) --
(0.328350,0.335115) -- cycle;

% g = 5
\filldraw[
  fill=grain5,
  draw=white,
  line width=0.8pt
]
(0.643230,1.000000) --
(0.314390,1.000000) --
(0.292968,0.647086) --
(0.320983,0.602577) --
(0.681545,0.709620) -- cycle;

% g = 6
\filldraw[
  fill=grain6,
  draw=white,
  line width=0.8pt
]
(1.000000,0.289521) --
(0.680010,0.393428) --
(0.647484,0.364198) --
(0.716547,0.000000) --
(1.000000,0.000000) -- cycle;

% g = 7
\filldraw[
  fill=grain7,
  draw=white,
  line width=0.8pt
]
(1.000000,0.642945) --
(0.731192,0.651369) --
(0.680010,0.393428) --
(1.000000,0.289521) -- cycle;

% g = 8
\filldraw[
  fill=grain8,
  draw=white,
  line width=0.8pt
]
(1.000000,0.642945) --
(1.000000,1.000000) --
(0.643230,1.000000) --
(0.681545,0.709620) --
(0.731192,0.651369) -- cycle;

% ------------------------------------------------------------------
% Outer boundary
% ------------------------------------------------------------------
\draw[black!80,line width=1.15pt]
  (0,0) rectangle (1,1);

% ------------------------------------------------------------------
% Grain labels
% ------------------------------------------------------------------
\tikzset{
  grainlabel/.style={
    font=\sffamily\bfseries\small,
    fill=white,
    fill opacity=0.78,
    text opacity=1,
    inner sep=1.4pt,
    rounded corners=1.5pt
  }
}

\node[grainlabel] at (0.1803,0.1660) {$g=0$};
\node[grainlabel] at (0.1484,0.5073) {$g=1$};
\node[grainlabel] at (0.1562,0.8384) {$g=2$};

\node[grainlabel] at (0.4700,0.1450) {$g=3$};
\node[grainlabel] at (0.5000,0.4400) {$g=4$};
\node[grainlabel] at (0.4743,0.8204) {$g=5$};

\node[grainlabel] at (0.8315,0.1450) {$g=6$};
\node[grainlabel] at (0.8500,0.5400) {$g=7$};
\node[grainlabel] at (0.7800,0.8450) {$g=8$};

% ------------------------------------------------------------------
% Seeds p_ij
% ------------------------------------------------------------------
\tikzset{
  seed/.style={
    circle,
    fill=white,
    draw=black!85,
    line width=0.45pt,
    inner sep=1.45pt
  }
}

\node[seed] at (0.158880,0.116400) {};
\node[seed] at (0.106831,0.559296) {};
\node[seed] at (0.150194,0.795307) {};

\node[seed] at (0.558100,0.180937) {};
\node[seed] at (0.526446,0.528283) {};
\node[seed] at (0.452622,0.776949) {};

\node[seed] at (0.797754,0.226383) {};
\node[seed] at (0.873430,0.459433) {};
\node[seed] at (0.885169,0.834023) {};

% ------------------------------------------------------------------
% Axes
% ------------------------------------------------------------------
\foreach \x/\lab in {0/0,0.5/{0.5},1/1}
{
  \draw[black!65,line width=0.45pt]
    (\x,0) -- ++(0,-0.012);
  \node[
    anchor=north,
    font=\scriptsize
  ] at (\x,-0.020) {\lab};
}

\foreach \y/\lab in {0/0,0.5/{0.5},1/1}
{
  \draw[black!65,line width=0.45pt]
    (0,\y) -- ++(-0.012,0);
  \node[
    anchor=east,
    font=\scriptsize
  ] at (-0.020,\y) {\lab};
}

\node[
  font=\normalsize
] at (0.5,-0.095) {$x$};

\node[
  font=\normalsize,
  rotate=90
] at (-0.180,0.5) {$y$};

% ------------------------------------------------------------------
% Conductivity legend
% ------------------------------------------------------------------
\node[
  anchor=west,
  font=\sffamily\bfseries\small
] at (1.10,0.965)
  {Conductivity $k_g$};

\node[
  anchor=west,
  font=\scriptsize,
  text=black!60
] at (1.10,0.920)
  {$k_g=0.4(12.5)^{g/8}$};

\foreach \g/\k/\col/\yy in {
  0/0.400/grain0/0.845,
  1/0.548/grain1/0.755,
  2/0.752/grain2/0.665,
  3/1.031/grain3/0.575,
  4/1.414/grain4/0.485,
  5/1.939/grain5/0.395,
  6/2.659/grain6/0.305,
  7/3.646/grain7/0.215,
  8/5.000/grain8/0.125
}{
  \filldraw[
    fill=\col,
    draw=black!30,
    line width=0.3pt,
    rounded corners=0.6pt
  ]
  (1.10,\yy) rectangle +(0.060,0.048);

  \node[
    anchor=west,
    font=\scriptsize
  ] at (1.18,\yy+0.024)
  {$g=\g\quad k_g=\k$};
}

% seed legend
\node[seed] at (1.125,0.047) {};
\node[
  anchor=west,
  font=\scriptsize
] at (1.18,0.047)
  {seed $\vect p_{ij}$};
\end{tikzpicture}
\caption{Nine-grain Voronoi polycrystal geometry and heterogeneous conductivity distribution on $\Om=[0,1]^2$ (\secref{sec:res-polycrystal}). White circles indicate the perturbed seed coordinates $\vect p_{ij}$ generating the Voronoi partition, labels $g\in\{0,\dots,8\}$ identify the nine grains, and the color scale reflects the conductivity range $k_g\in[0.4,5.0]$. The resulting network contains multiple triple junctions and oblique interface cuts.}
\label{fig:polycrystal-geometry}
\end{figure}
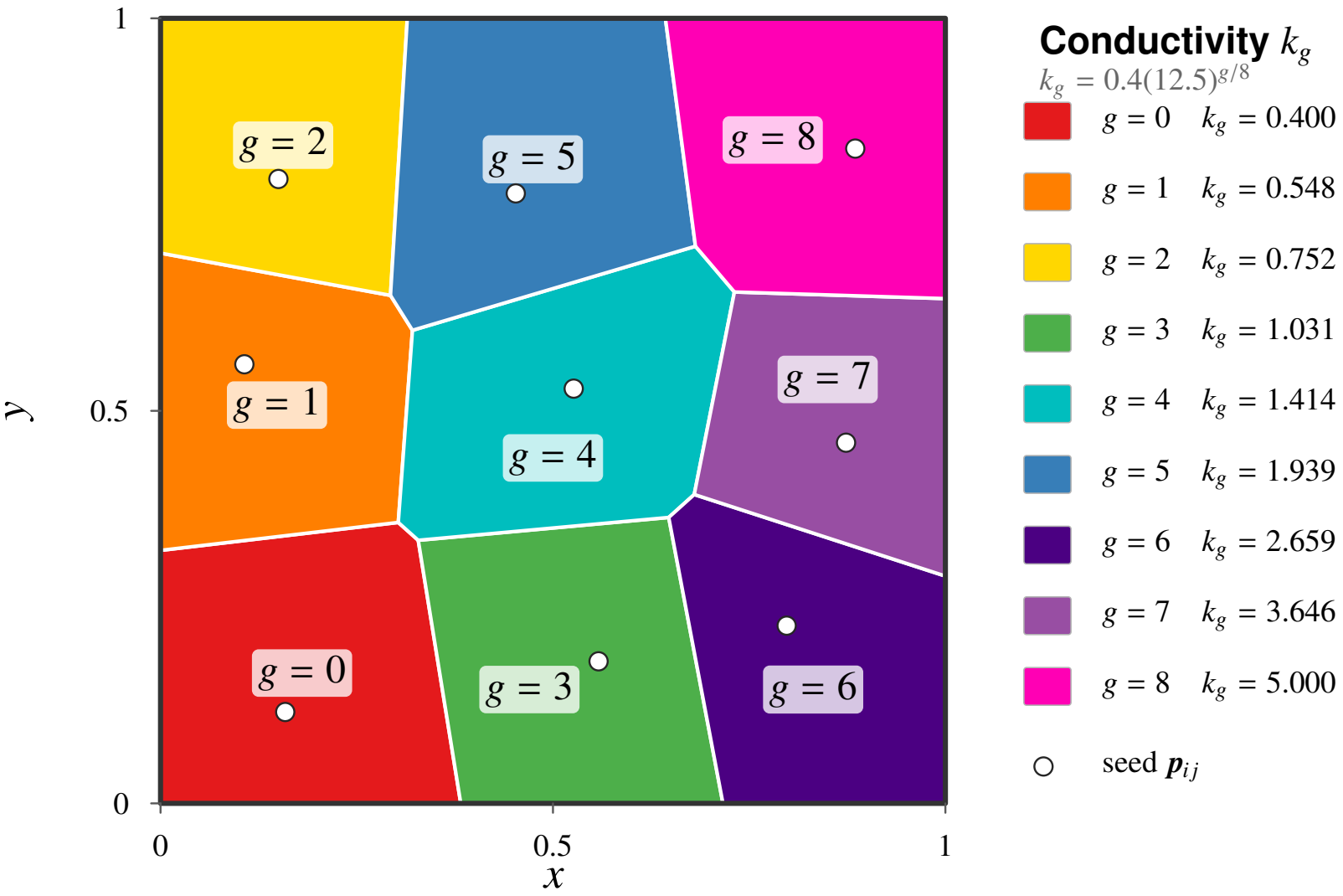

We next evaluate whether second-order accuracy persists across an interface network featuring multiple triple junctions and heterogeneous conductivity. As shown in \figref{fig:polycrystal-geometry}, the domain $\Om=[0,1]^2$ is partitioned into a nine-grain Voronoi polycrystal generated from a perturbed $3\times3$ grid of seeds $\vect p_{ij}$. Each grain $g\in\{0,\dots,8\}$ is assigned a distinct conductivity $k_g=0.4(12.5)^{g/8}\in[0.4,5.0]$, with grain-specific offsets $a_g=g/8$ and interface parameter $c_{\mathrm{gap}}=10$. With $b(x,y)=\sin(\pi x)\sin(\pi y)$, the exact manufactured field in each grain is
\begin{equation}
  u_g(x,y)=\frac{\sin(\pi x)\sin(\pi y)}{k_g}+a_g.
  \label{eq:polycrystal-mms}
\end{equation}
This field preserves normal flux continuity across all interfaces while producing a non-polynomial jump $\ljump{u}=(1/k^- -1/k^+)b+a^- -a^+$. Boundary Dirichlet data and the prescribed flux offset $q_0$ are evaluated from the exact solution. We evaluate spatial convergence on $(n+1)^2$ grids with $n\in\{32,64,128,256,512,1024\}$ using quadratic ($P_2$) interface reconstructions (\secref{sec:surrogate-flux}) and the FFT--Woodbury solver (\secref{sec:impl-woodbury}).

\begin{table}[!htbp]
\centering
\caption{Spatial convergence for the nine-grain prescribed-source problem in \eqnref{eq:polycrystal-mms} with $k_g\in[0.4,5.0]$ (\secref{sec:res-polycrystal}). The table reports the FFT--Woodbury SIM volume-normalized nodal $L^2$ error $E_{L^2}$, the restricted volume-normalized discrete $H^1$-type error $\EHone$, and the convergence rates at each refinement level of the $(n+1)^2$ nodal grid.}
\label{tab:polycrystal-convergence}
\begin{filecontents*}{table_polycrystal_convergence.csv}
n,l2_error,l2_order,h1_error,h1_order
32,3.4548508853582112e-04,,3.7363265582470414e-03,
64,8.2052760205409276e-05,2.0739996728108854,6.6950363318317690e-04,2.4804567636508801
128,1.6497300202209304e-05,2.3143219204806003,1.2493096933758436e-04,2.4219607313589626
256,4.4494373806576277e-06,1.8905351176345877,2.7470777984253157e-05,2.1851614794094583
512,1.2399915667566184e-06,1.8432926139134109,6.7258017307951735e-06,2.0301196131887229
1024,3.0138429186952487e-07,2.0406541779730000,1.5675976015246904e-06,2.1011509797510000
\end{filecontents*}
\pgfplotstabletypeset[
  col sep=comma,
  columns={n,l2_error,l2_order,h1_error,h1_order},
  columns/n/.style={column name={$n$},fixed,precision=0},
  columns/l2_error/.style={column name={$E_{L^2}$},sci,sci zerofill,precision=3},
  columns/l2_order/.style={column name={$p_{L^2}$},fixed,zerofill,precision=2},
  columns/h1_error/.style={column name={$\EHone$},sci,sci zerofill,precision=3},
  columns/h1_order/.style={column name={$p_{H^1}$},fixed,zerofill,precision=2},
  empty cells with={--},
  every head row/.style={before row=\toprule,after row=\midrule},
  every last row/.style={after row=\bottomrule},
]{table_polycrystal_convergence.csv}
\end{table}

\begin{figure}[!htbp]
\centering
\begin{tikzpicture}
\begin{loglogaxis}[
  width=0.50\linewidth,
  height=0.33\linewidth,
  xlabel={grid intervals $n$},
  ylabel={volume-normalized error},
  xmin=28,xmax=1150,
  grid=both,
  legend pos=north east,
  legend cell align=left]
\addplot+[blue,thick,mark=*] table[x=n,y=l2_error,col sep=comma] {polycrystal_convergence.csv};
\addlegendentry{$E_{L^2}$}
\addplot+[red!75!black,thick,mark=square*] table[x=n,y=h1_error,col sep=comma] {polycrystal_convergence.csv};
\addlegendentry{$\EHone$}
\addplot+[black,dashed,mark=none,domain=32:1024,samples=2] {0.2*x^(-2)};
\addlegendentry{$\bigO(n^{-2})$}
\end{loglogaxis}
\end{tikzpicture}
\caption{Mesh convergence for the nine-grain prescribed-source problem in \eqnref{eq:polycrystal-mms} with $k_g\in[0.4,5.0]$ (\secref{sec:res-polycrystal}). Both volume-normalized errors $E_{L^2}$ and $\EHone$ follow the dashed $\bigO(n^{-2})$ reference under refinement of the $(n+1)^2$ nodal grid; \tabref{tab:polycrystal-convergence} gives the complete errors and successive rates.}
\label{fig:polycrystal-convergence}
\end{figure}

\begin{figure}[!htbp]
  \centering
  \includegraphics[width=0.49\linewidth,trim=420 45 300 45,clip]{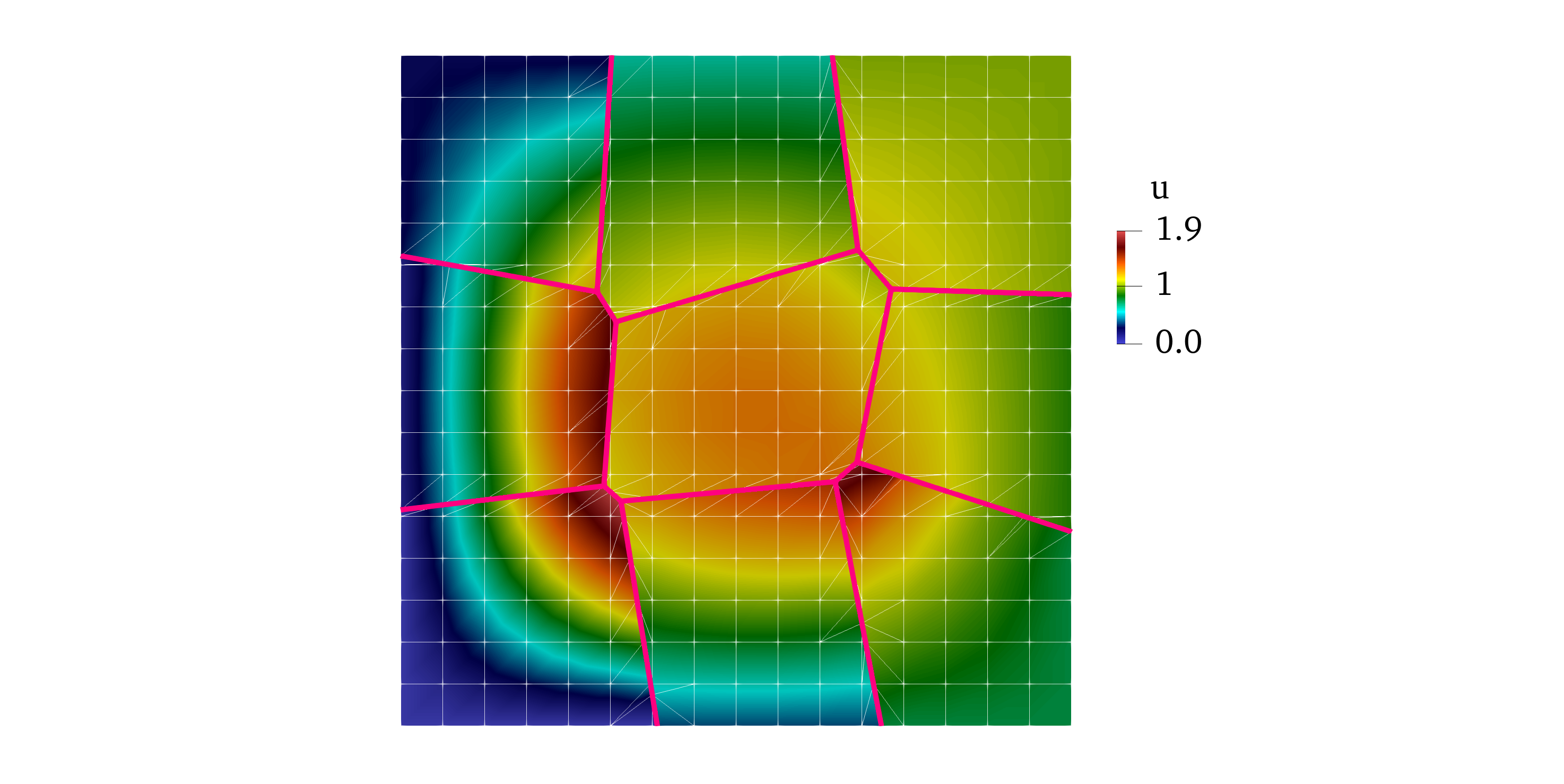}
  \caption{Computed bulk solution $u$ for the nine-grain prescribed-source problem in \eqnref{eq:polycrystal-mms} at $n=16$ with $k_g\in[0.4,5.0]$ (\secref{sec:res-polycrystal}). The interface-conforming postprocessing mesh displays the field separately in each grain, preserving the interface jump (\appendixref{app:visualization}).}
  \label{fig:polycrystal-visualizations-conforming}
\end{figure}

\tabref{tab:polycrystal-convergence} and \figref{fig:polycrystal-convergence} give least-squares spatial rates of 2.02 for $E_{L^2}$ and 2.23 for $\EHone$ over $n=32,\ldots,1024$. The successive $E_{L^2}$ rate falls to 1.89 and 1.84 on the two intermediate refinements, then returns to 2.04 on the finest refinement; the corresponding finest $\EHone$ rate is 2.10. Thus, for this smooth prescribed-source problem with oblique cuts, triple junctions, and heterogeneous conductivity, both errors decrease at an observed rate close to two over the tested grids. \figref{fig:polycrystal-visualizations-conforming} shows the grainwise field at $n=16$ on the interface-conforming postprocessing mesh described in \appendixref{app:visualization}.

% ----------------------------------------------------------------------------
\subsection{Three-dimensional bicrystal verification} \label{sec:res-three-dimensional}
% ----------------------------------------------------------------------------

We extend verification to three dimensions on $\Om=[0,1]^3$ partitioned by two Voronoi seeds $\vect p_0=(0.28,0.38,0.45)$ and $\vect p_1=(0.73,0.62,0.58)$ (\figref{fig:three-dimensional-geometry}). The interface plane $\G$ has unit normal $\ntrue=(\vect p_1-\vect p_0)/\|\vect p_1-\vect p_0\|_2$, pointing from grain 0 to grain 1. Because every unit vector orthogonal to $\ntrue$ is tangent to $\G$, we fix the tangent direction as the horizontal unit vector $\vect t\coloneqq\ntrue\times(0,0,1)/\|\ntrue\times(0,0,1)\|_2=(8,-15,0)/17$. With $k=1$, $c_{\mathrm{gap}}=8$, and $b=\sin(\pi x)\sin(\pi y)\sin(\pi z)$, the exact solution branches are $u_0=b$ and $u_1=b+0.3\exp(\vect t\cdot\vect x)$. We evaluate the Cartesian SIM with quadratic ($P_2$) interface reconstructions on $(n+1)^3$ nodal grids with spacing $h=1/n$, over $n\in\{8,16,32,64,128\}$. For each $n$, Gmsh generates an independent interface-fitted tetrahedral IFM mesh with target edge length $1/n$. We evaluate the fitted solution at the Cartesian nodes to compare both fields using the volume-normalized nodal error $E_{L^2}$; the interface-adjacent RMS error $E_{\G,\mathrm{node}}$ measures the SIM error at nodes bordering cross-grain edges.

\begin{figure}[!htbp]
\centering
\begin{subfigure}[t]{0.48\linewidth}
\centering
\begin{tikzpicture}[x=0.82cm,y=0.82cm,>=Latex,font=\scriptsize]
  \coordinate (A) at (0,0); \coordinate (B) at (4.7,0); \coordinate (C) at (6.2,1.5); \coordinate (D) at (1.5,1.5);
  \coordinate (E) at (0,4.7); \coordinate (F) at (4.7,4.7); \coordinate (G) at (6.2,6.2); \coordinate (H) at (1.5,6.2);
  \fill[blue!8] (A)--(B)--(F)--(E)--cycle;
  \fill[orange!12] (B)--(C)--(G)--(F)--cycle;
  \fill[cyan!20,opacity=0.72] (1.75,0)--(4.32,4.7)--(5.82,6.2)--(3.25,1.5)--cycle;
  \foreach \p in {0.2,0.4,0.6,0.8} {\draw[black!18] ($(A)!\p!(B)$)--($(E)!\p!(F)$); \draw[black!18] ($(A)!\p!(E)$)--($(B)!\p!(F)$);}
  \draw[thick] (A)--(B)--(C)--(D)--cycle (E)--(F)--(G)--(H)--cycle (A)--(E) (B)--(F) (C)--(G) (D)--(H);
  \draw[cyan!65!black,very thick] (1.75,0)--(4.32,4.7)--(5.82,6.2)--(3.25,1.5)--cycle;
  \draw[red!75!black,very thick,dashed] (1.88,0)--(1.88,4.7) (2.82,0)--(2.82,4.7) (3.76,0)--(3.76,4.7);
  \fill[blue!80!black] (1.65,2.55) circle (2.2pt) node[left] {$\vect p_0$};
  \fill[orange!85!black] (4.45,3.55) circle (2.2pt) node[right] {$\vect p_1$};
  \draw[->,very thick] (3.8,3.2)--(4.8,2.65) node[right] {$\ntrue$};
  \draw[->,very thick] (3.8,3.2)--(3.25,2.65) node[below] {$\vect t$};
  \node[cyan!50!black,fill=white,inner sep=1pt] at (3.3,5.25) {true $\G$};
  \node[red!75!black,fill=white,inner sep=1pt,align=center] at (1.55,-0.55) {cut Cartesian\\facets};
  \node at (0.1,-0.35) {$[0,1]^3$};
\end{tikzpicture}
\caption{Bicrystal geometry and surrogate cuts.}
\label{fig:three-dimensional-geometry}
\end{subfigure}\hfill
\begin{subfigure}[t]{0.48\linewidth}
\centering
\begin{tikzpicture}
\begin{loglogaxis}[
  width=\linewidth,
  height=0.78\linewidth,
  xlabel={grid intervals $n$},
  ylabel={$E_{L^2}$},
  xmin=7,xmax=145,
  grid=both,
  legend style={at={(0.5,1.03)},anchor=south,legend columns=-1,font=\scriptsize,/tikz/every even column/.append style={column sep=4pt}},
  legend cell align=left]
\addplot+[blue,thick,mark=*] table[x=n,y=p2_l2_error,col sep=comma] {three_dimensional_convergence.csv};
\addlegendentry{FFT--Woodbury SIM}
\addplot+[red!75!black,thick,mark=square*] table[x=n,y=l2_error,col sep=comma] {three_dimensional_fitted.csv};
\addlegendentry{IFM}
\addplot+[black,dashed,mark=none,domain=8:128,samples=2] {0.2*x^(-2)};
\addlegendentry{$\bigO(n^{-2})$}
\end{loglogaxis}
\end{tikzpicture}
\caption{Volume-normalized nodal $L^2$ error over all five levels.}
\label{fig:three-dimensional-error}
\end{subfigure}
\caption{Planar three-dimensional bicrystal verification (\secref{sec:res-three-dimensional}). The seeds $\vect p_0$ and $\vect p_1$ define the true Voronoi plane $\G$; Cartesian facets whose endpoints have different grain labels form the surrogate interface. The normal $\ntrue$ points from grain 0 to grain 1, and $\vect t$ defines the tangentially varying manufactured jump. The refinement plot compares FFT--Woodbury SIM with the IFM baseline at the same Cartesian nodes over $n=8$--$128$. The dashed $\bigO(n^{-2})$ line provides a second-order slope reference; both methods exhibit second-order spatial convergence, with IFM achieving an overall order of 1.98.}
\label{fig:three-dimensional-bicrystal}
\end{figure}

\begin{table}[!htbp]
\centering
\caption{Three-dimensional bicrystal refinement (\secref{sec:res-three-dimensional}). $E_{L^2}$ is the volume-normalized nodal $L^2$ error, and $E_{\G,\mathrm{node}}$ is the RMS error over Cartesian nodes that are endpoints of at least one cross-grain edge. FFT--Woodbury SIM denotes the proposed Cartesian finite-volume scheme with quadratic one-sided reconstructions, IFM is the interface-fitted baseline, and $p_{L^2}$ is the convergence rate of $E_{L^2}$ at each refinement level. The interface-adjacent diagnostic applies only to the Cartesian discretization.}
\label{tab:three-dimensional-convergence}
\begin{filecontents*}{table_three_dimensional_convergence.csv}
method,n,l2_error,l2_order,edge_gradient_rms,interface_node_rms
FFT--Woodbury SIM,8,0.013665549634934993,,0.05161362188419374,0.02093993053261275
FFT--Woodbury SIM,16,0.002302581748678851,2.569219204496735,0.009651633556255139,0.0039871296642243976
FFT--Woodbury SIM,32,0.00043254794865577853,2.4123204054435567,0.0016790669673539436,0.0007338053414141178
FFT--Woodbury SIM,64,9.030301331853682e-05,2.2600140318768354,0.00030210236015173423,0.0001430509061703077
FFT--Woodbury SIM,128,2.0304662886689615e-05,2.1529630550057046,5.743484134112161e-05,3.026720464151802e-05
Fitted CG1,8,0.02150924892610108,,,
Fitted CG1,16,0.005897042021993082,1.8668937688061096,,
Fitted CG1,32,0.001460602439256072,2.0134279297236204,,
Fitted CG1,64,0.0003638197818573977,2.0052676516036154,,
Fitted CG1,128,9.016686759872536e-05,2.0125546800175904,,
\end{filecontents*}
\pgfplotstabletypeset[
  col sep=comma,
  columns={method,n,l2_error,l2_order,interface_node_rms},
  columns/method/.style={column name={Method},string type,string replace={Fitted CG1}{IFM}},
  columns/n/.style={column name={$n$},fixed,precision=0},
  columns/l2_error/.style={column name={$E_{L^2}$},sci,sci zerofill,precision=3},
  columns/l2_order/.style={column name={$p_{L^2}$},fixed,zerofill,precision=2},
  columns/interface_node_rms/.style={column name={$E_{\G,\mathrm{node}}$},sci,sci zerofill,precision=3},
  empty cells with={--},
  every head row/.style={before row=\toprule,after row=\midrule},
  every last row/.style={after row=\bottomrule},
]{table_three_dimensional_convergence.csv}
\end{table}

\begin{figure}[!htbp]
\centering
\begin{subfigure}[t]{0.49\linewidth}
  \centering
  \includegraphics[width=\linewidth,trim=450 60 640 50,clip]{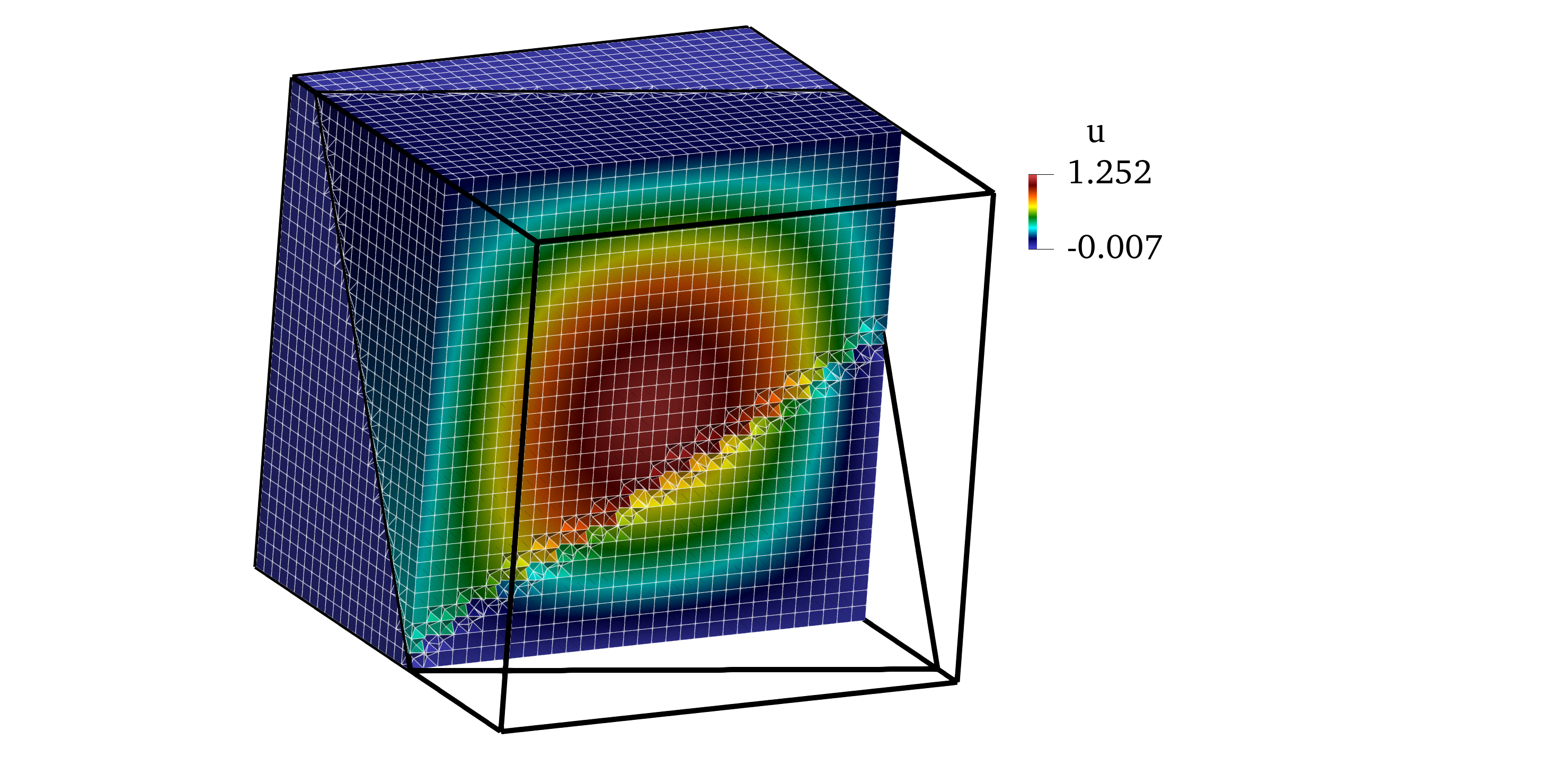}
  \caption{FFT--Woodbury SIM solution on the interface-conforming mesh.}
  \label{fig:three-dimensional-bicrystal-field-cartesian}
\end{subfigure}\hfill
\begin{subfigure}[t]{0.49\linewidth}
  \centering
  \includegraphics[width=\linewidth,trim=450 60 640 50,clip]{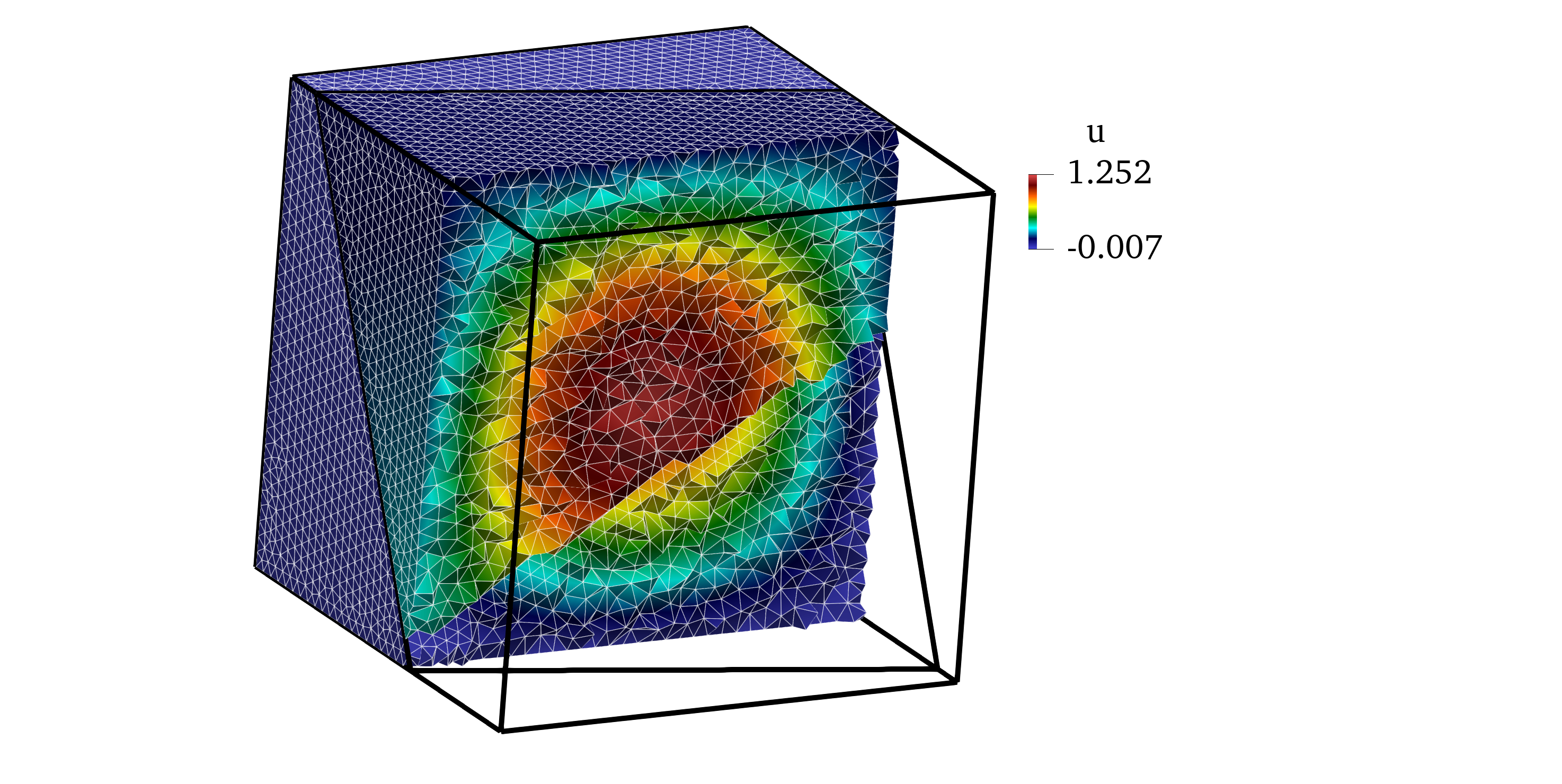}
  \caption{IFM solution on the interface-fitted mesh.}
  \label{fig:three-dimensional-bicrystal-field-conforming}
\end{subfigure}
\caption{Computed fields for the planar three-dimensional bicrystal at $n=32$ (\secref{sec:res-three-dimensional}). Panel (a) displays the FFT--Woodbury SIM solution on an interface-conforming postprocessing mesh (\appendixref{app:visualization}); panel (b) displays the IFM solution on its fitted tetrahedral mesh. Both panels use the same color range and preserve the manufactured jump while resolving the smooth variation within each grain.}
\label{fig:three-dimensional-bicrystal-field}
\end{figure}

As shown in \tabref{tab:three-dimensional-convergence} and \figref{fig:three-dimensional-error}, FFT--Woodbury SIM achieves an overall spatial order of 2.35, matching the second-order convergence of IFM (overall order 1.98). At $n=128$, FFT--Woodbury SIM achieves $E_{L^2}=2.03\times10^{-5}$, which is $4.4\times$ lower than IFM ($9.02\times10^{-5}$). The interface-adjacent error $E_{\G,\mathrm{node}}$ decreases at the same rate, confirming that the surrogate shift does not degrade local accuracy. \figref{fig:three-dimensional-bicrystal-field} compares the computed three-dimensional fields at $n=32$ on the interface-conforming visualization mesh (\figref{fig:three-dimensional-bicrystal-field-cartesian}; \appendixref{app:visualization}) and the interface-fitted mesh (\figref{fig:three-dimensional-bicrystal-field-conforming}).

% ----------------------------------------------------------------------------
\subsection{Complex three-dimensional fifteen-grain polycrystal} \label{sec:res-three-dimensional-realistic}
% ----------------------------------------------------------------------------

Having verified design-order convergence on the planar bicrystal, we assess agreement with an independent fitted discretization on a fully three-dimensional polycrystal featuring oblique planar interfaces, spatial triple lines, and multi-grain vertices under Cartesian grid refinement. Because this benchmark has no analytical solution, we also examine how refining the fitted reference affects the measured discrepancy.

The microstructure consists of 15 irregular grains separated by 42 planar grain-boundary facets (represented as triangulated surface patches) within a rectangular domain $\Om=[-450,450]\times[-750,750]\times[-150,150]$. The boundary-only triangulated surface mesh defines the true interface geometry for Cartesian node labeling, grain-pair interface projections, and true-interface normals. Each grain in this clipped Voronoi geometry is a closed convex polyhedron, and each Cartesian node is assigned to its containing grain. We solve the source-free bulk conduction problem with conductivity $k=1$ in every grain and impose the Robin interface condition with $c_{\mathrm{gap}}\in\{10,0.01\}$ and $q_0=0$. All six external domain boundaries carry the Dirichlet data
\begin{equation}
  u_D(x,y,z)=\sin\!\left(\pi\frac{x+450}{900}\right)\cos\!\left(\pi\frac{y+750}{1500}\right)\sin\!\left(\pi\frac{z+150}{300}\right),
  \label{eq:realistic-dirichlet-data}
\end{equation}
which drives non-uniform fluxes across the interior grain network. We refine the Cartesian grid across five levels: $h\in\{30, 15, 10, 7.5, 5\}$. As $h$ decreases from $30$ to $5$, the grid size grows from $30\times50\times10$ (17,391 bulk unknowns with reduced dimension $r=3{,}352$) to $180\times300\times60$ (3,323,341 bulk unknowns with $r=143{,}539$).

We compare each $c_{\mathrm{gap}}$ case with an independent IFM reference on 18,501,632 tetrahedra and 3,296,047 degrees of freedom (DOFs). This finest reference is obtained by two uniform refinements of the imported 289,088-tetrahedron mesh. We describe fitted resolution by $h_{\Omega}\coloneqq(|\Om|/N_{\mathrm{tet}})^{1/3}$, where $N_{\mathrm{tet}}$ is the number of tetrahedra. This is the cube root of the mean tetrahedron volume. The finest reference has $h_{\Omega}=2.80$; an intermediate reference on 2,312,704 tetrahedra and 439,231 DOFs has $h_{\Omega}=5.59$. Comparing the fixed $h=5$ SIM field with both references measures sensitivity to fitted resolution.

All Cartesian solutions and the fitted candidates in \secref{sec:performance-three-dimensional} use the $c_{\mathrm{gap}}$-specific finest reference to evaluate $\Delta_{\mathrm{ref}}$. Integration uses degree-four tetrahedral quadrature for SIM fields and exact elementwise integration for nested IFM fields (\appendixref{app:reference-error}).

\begin{figure}[!htbp]
\centering
\begin{subfigure}[t]{0.38\linewidth}
  \centering
  \includegraphics[width=\linewidth,trim=80 20 50 140,clip]{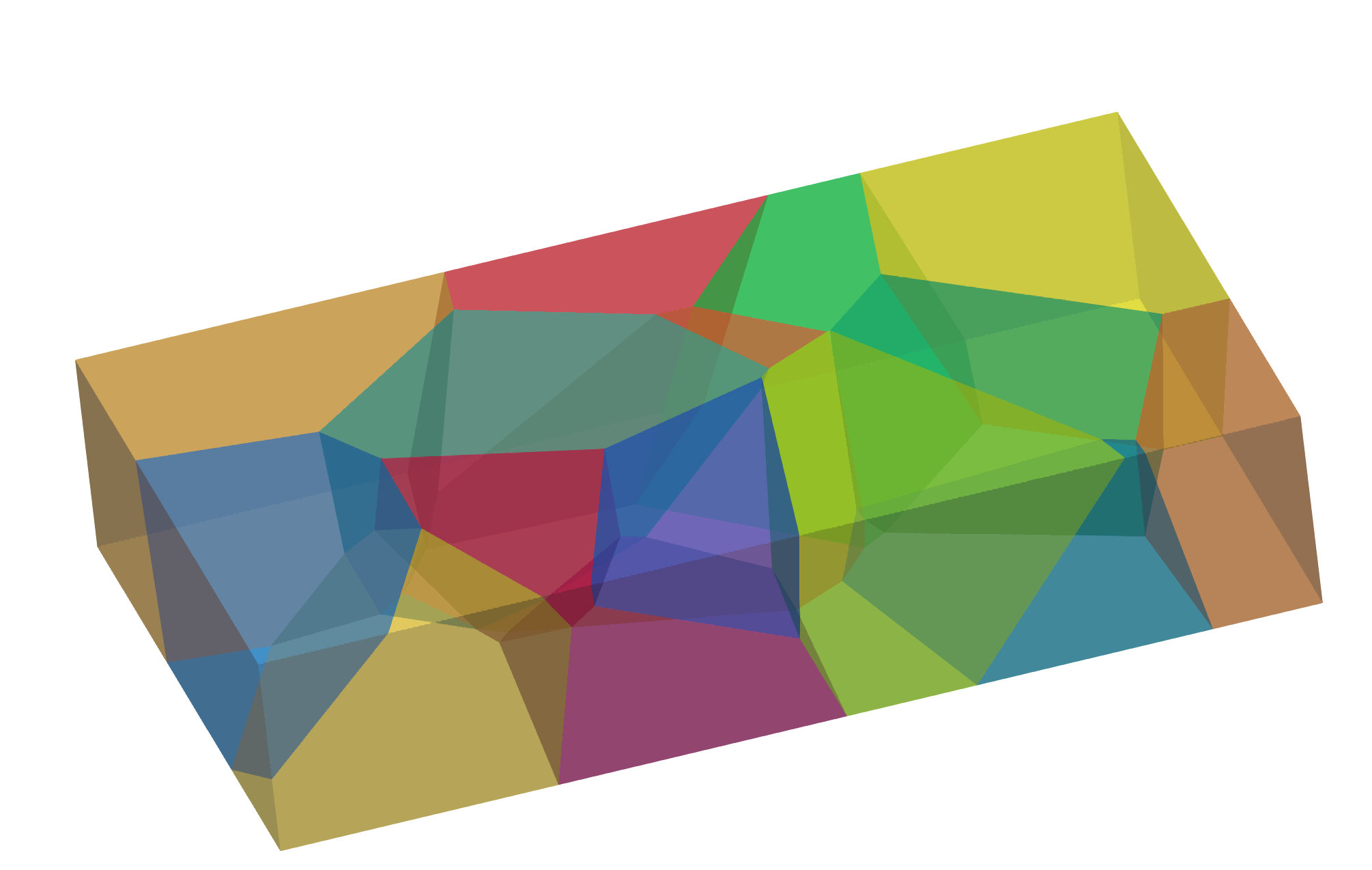}
  \caption{15-grain geometry.}
  \label{fig:realistic-three-dimensional-geometry}
\end{subfigure}

\medskip
\begin{minipage}[c]{0.86\linewidth}
  \begin{subfigure}[t]{0.49\linewidth}
    \centering
    \includegraphics[width=\linewidth,trim=280 80 510 65,clip]{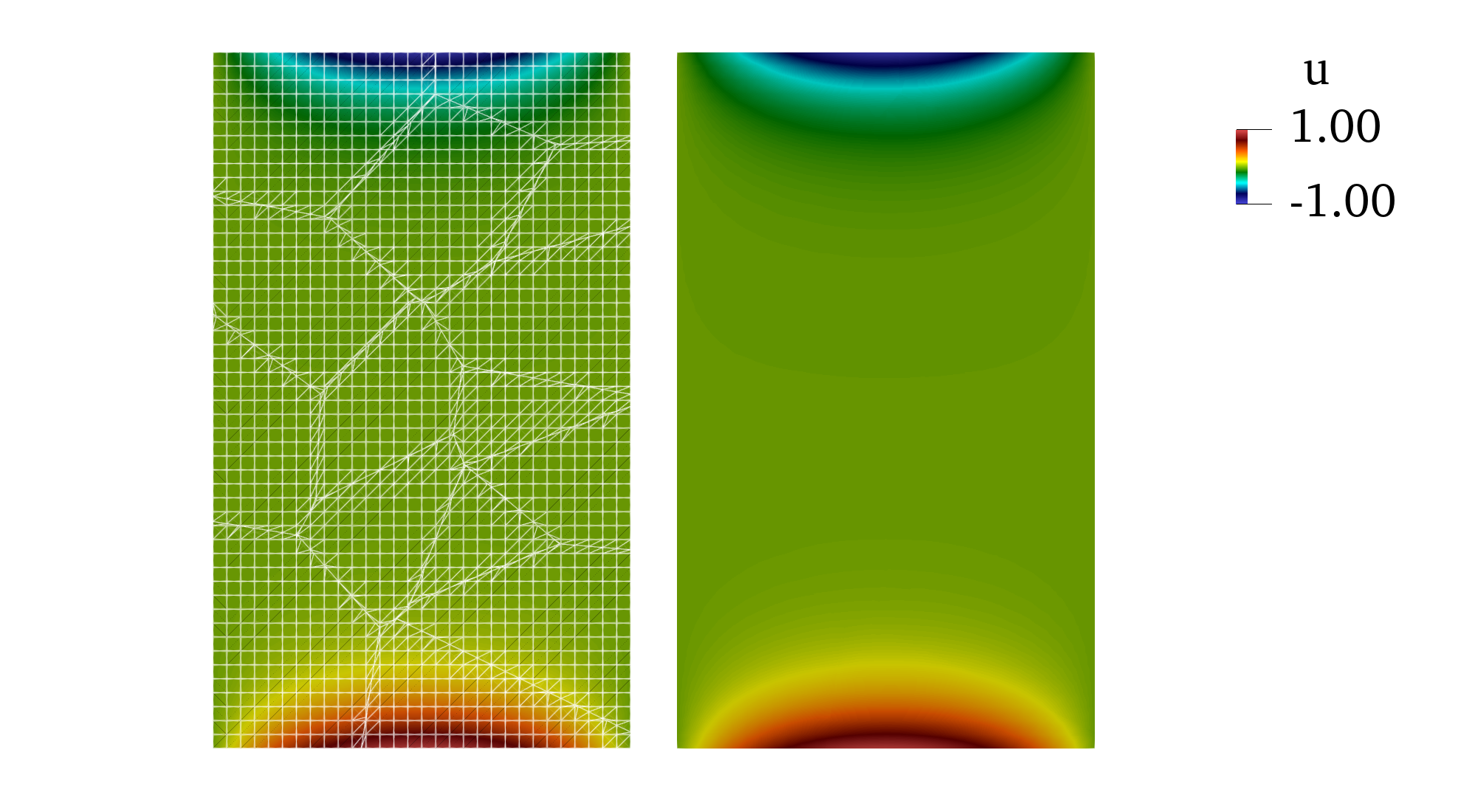}
    \caption{SIM, $c_{\mathrm{gap}}=10$, $h=30$.}
    \label{fig:realistic-three-dimensional-field-fft-cgap-10}
  \end{subfigure}\hfill
  \begin{subfigure}[t]{0.49\linewidth}
    \centering
    \includegraphics[width=\linewidth,trim=280 80 510 65,clip]{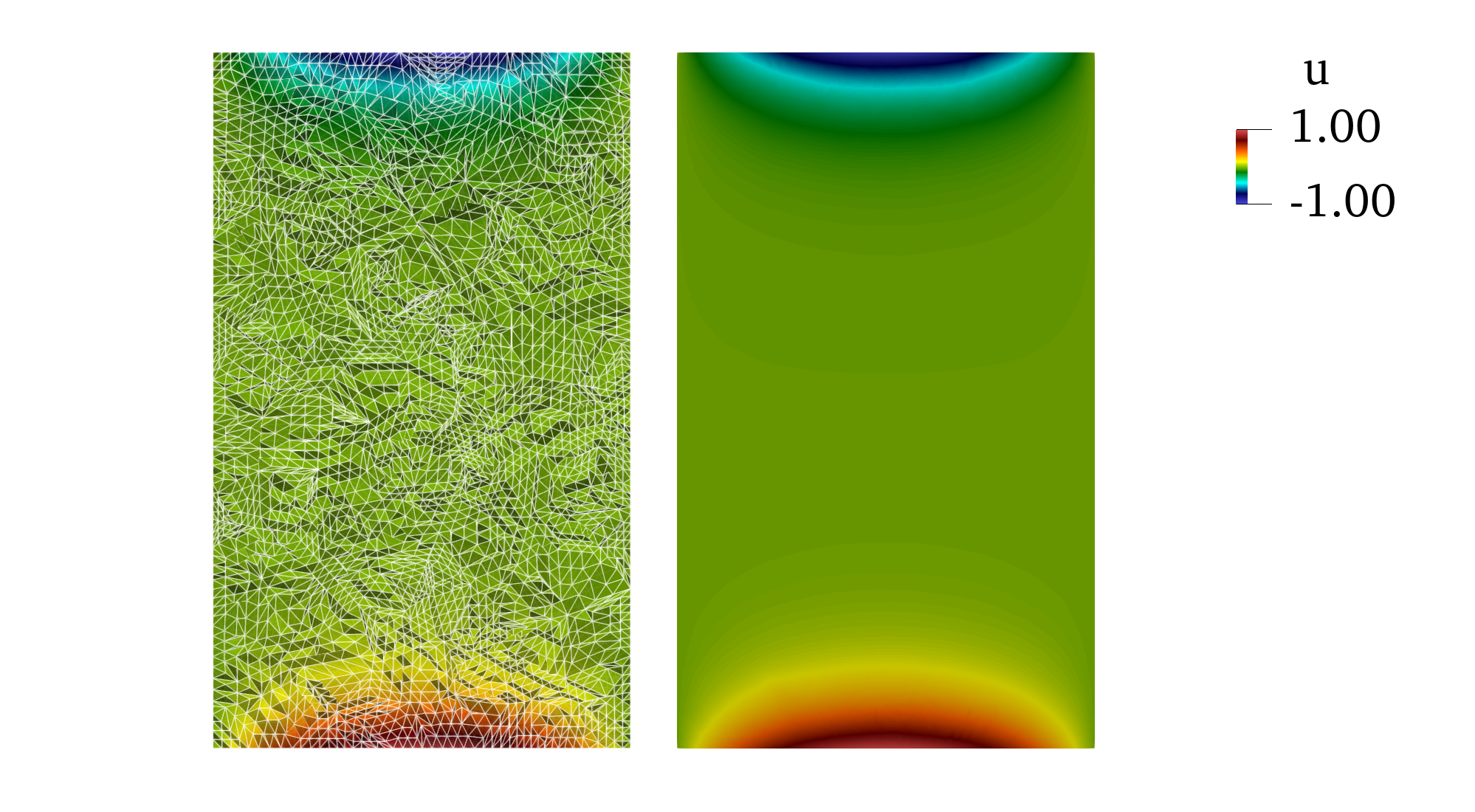}
    \caption{IFM, $c_{\mathrm{gap}}=10$, $h_{\Omega}=11.19$.}
    \label{fig:realistic-three-dimensional-field-fitted-cgap-10}
  \end{subfigure}

  \medskip
  \begin{subfigure}[t]{0.49\linewidth}
    \centering
    \includegraphics[width=\linewidth,trim=280 80 510 65,clip]{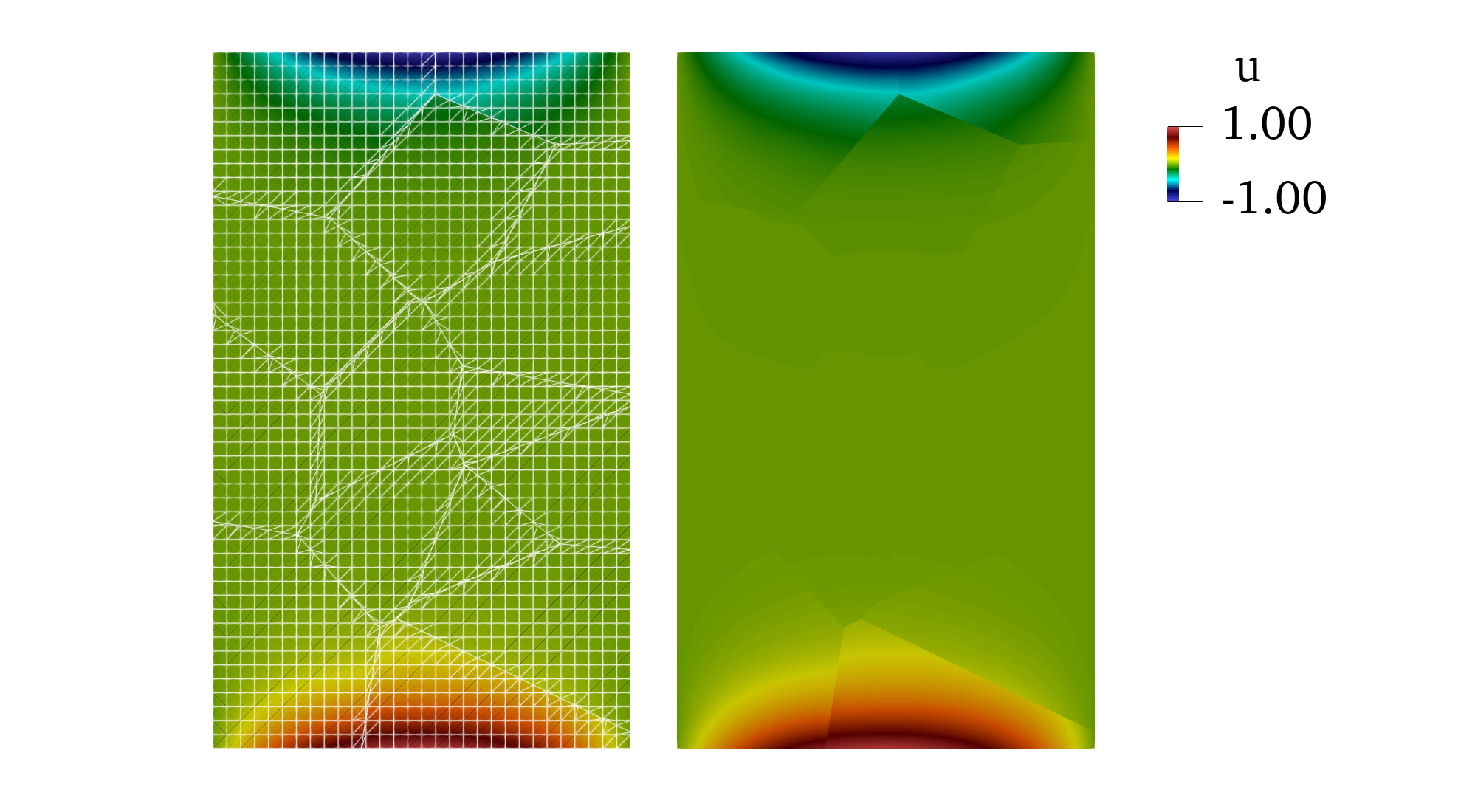}
    \caption{SIM, $c_{\mathrm{gap}}=0.01$, $h=30$.}
    \label{fig:realistic-three-dimensional-field-fft-cgap-0p01}
  \end{subfigure}\hfill
  \begin{subfigure}[t]{0.49\linewidth}
    \centering
    \includegraphics[width=\linewidth,trim=280 80 510 65,clip]{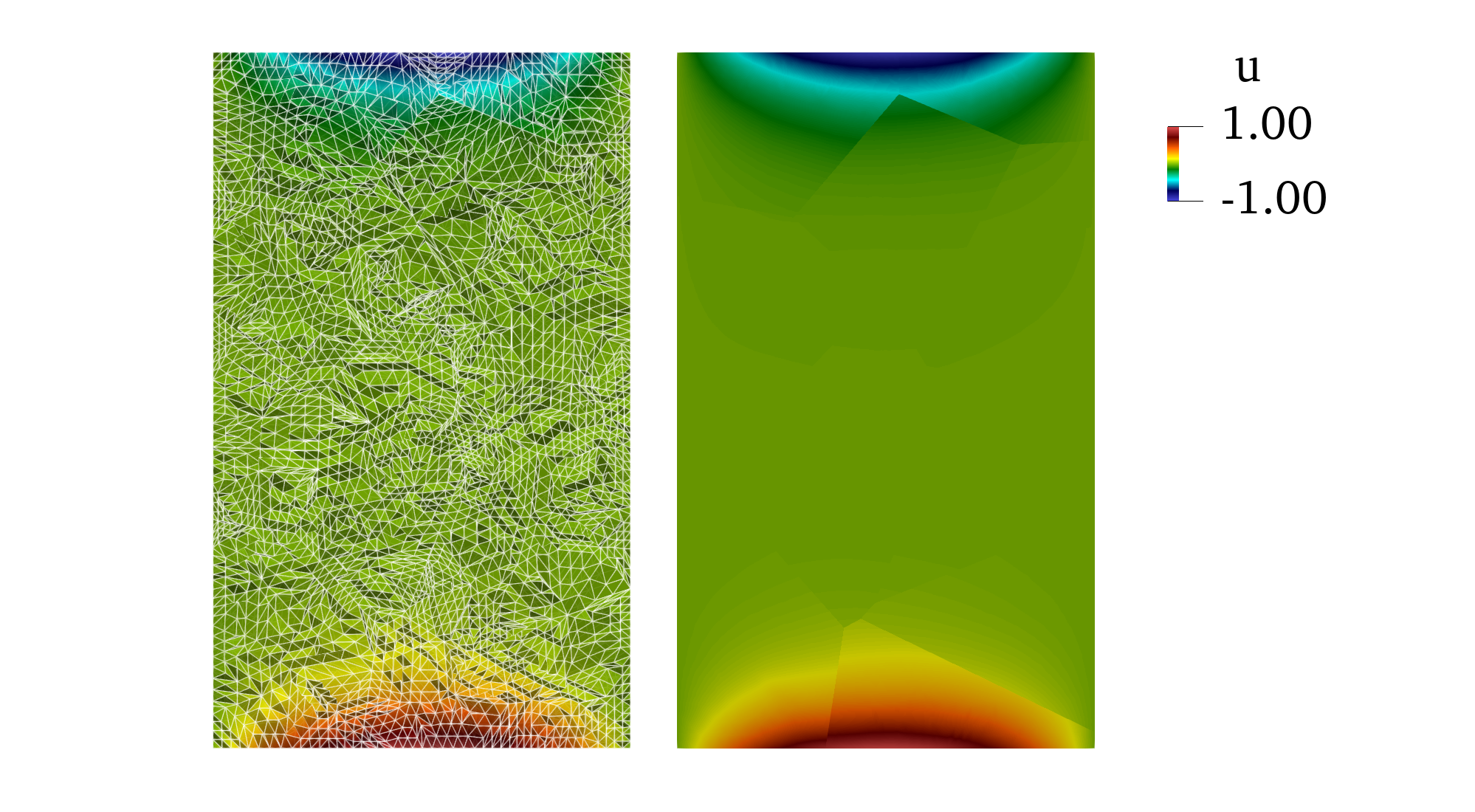}
    \caption{IFM, $c_{\mathrm{gap}}=0.01$, $h_{\Omega}=11.19$.}
    \label{fig:realistic-three-dimensional-field-fitted-cgap-0p01}
  \end{subfigure}
\end{minipage}\hfill
\begin{minipage}[c]{0.12\linewidth}
  \centering
  \includegraphics[width=\linewidth]{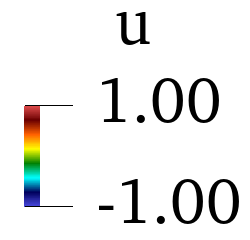}
\end{minipage}
\caption{Microstructure and central sections of the scalar solution $u$ for the 15-grain polycrystal with $k=1$, $c_{\mathrm{gap}}\in\{10,0.01\}$, and $q_0=0$ (\secref{sec:res-three-dimensional-realistic}). Panel (a) shows the 42 planar grain-boundary facets. Panels (b) and (c) compare the $c_{\mathrm{gap}}=10$ SIM solution at $h=30$ with the IFM solution on 289,088 tetrahedra ($h_{\Omega}=11.19$). Panels (d) and (e) show the corresponding comparison for $c_{\mathrm{gap}}=0.01$. In panels (b)--(e), the left subpanel displays the native grid overlaid on the solution, while the right subpanel displays the smooth field; all four field panels share the common color range $[-1,1]$ indicated by the single colorbar on the right. Quantitative discrepancies use the finer IFM references defined in the text.}
\label{fig:realistic-three-dimensional-fields}
\end{figure}

\figref{fig:realistic-three-dimensional-geometry} shows the microstructure. For $c_{\mathrm{gap}}=10$, \figref{fig:realistic-three-dimensional-field-fft-cgap-10} and \figref{fig:realistic-three-dimensional-field-fitted-cgap-10} compare the SIM field at $h=30$ with the fitted solution on the imported mesh ($h_{\Omega}=11.19$ and 61,967 DOFs). \figref{fig:realistic-three-dimensional-field-fft-cgap-0p01} and \figref{fig:realistic-three-dimensional-field-fitted-cgap-0p01} show the corresponding fields for $c_{\mathrm{gap}}=0.01$.

\begin{table}[!htbp]
\centering
\caption{Cartesian grid refinement for the 15-grain polycrystal with $k=1$ in every grain, $c_{\mathrm{gap}}\in\{10,0.01\}$, and $q_0=0$ (\secref{sec:res-three-dimensional-realistic}). The Cartesian grid, number of bulk unknowns, and reduced dimension $r$ are common to both $c_{\mathrm{gap}}$ values. The relative $L^2$ discrepancy $\Delta_{\mathrm{ref}}$ is evaluated against a separate 18,501,632-tetrahedron IFM reference ($h_{\Omega}=2.80$ and 3,296,047 DOFs) for each $c_{\mathrm{gap}}$ using degree-four tetrahedral quadrature (\appendixref{app:reference-error}). The successive slope $p_{\Delta}$ is computed via \eqnref{eq:observed-order} with $E=\Delta_{\mathrm{ref}}$.}
\label{tab:realistic-three-dimensional-refinement}
\begin{filecontents*}{table_realistic_three_dimensional.csv}
grid_step,unknowns,woodbury_rank,cgap_10_error_percent,cgap_10_slope,cgap_0p01_error_percent,cgap_0p01_slope
30.0,17391,3352,2.007864850139379,--,1.8736100772170547,--
15.0,129381,14912,0.3080899221856948,2.704,0.37672689602267473,2.314
10.0,425971,34695,0.1636891851574182,1.560,0.2182412214765758,1.346
7.5,997161,62744,0.14944917976407496,0.316,0.18506941073505545,0.573
5.0,3323341,143539,0.15047817418481677,-0.017,0.16762455935682435,0.244
\end{filecontents*}
\pgfplotstabletypeset[
  col sep=comma,
  columns={grid_step,unknowns,woodbury_rank,cgap_10_error_percent,cgap_10_slope,cgap_0p01_error_percent,cgap_0p01_slope},
  columns/grid_step/.style={column name={$h$},fixed,precision=1},
  columns/unknowns/.style={column name={Bulk unknowns},fixed,precision=0},
  columns/woodbury_rank/.style={column name={$r$},fixed,precision=0},
  columns/cgap_10_error_percent/.style={column name={$\Delta_{\mathrm{ref}}$ (\%)$^\dagger$},fixed,zerofill,precision=3},
  columns/cgap_10_slope/.style={column name={$p_{\Delta}$},string type},
  columns/cgap_0p01_error_percent/.style={column name={$\Delta_{\mathrm{ref}}$ (\%)$^\dagger$},fixed,zerofill,precision=3},
  columns/cgap_0p01_slope/.style={column name={$p_{\Delta}$},string type},
  every head row/.style={before row={\toprule & & & \multicolumn{2}{c}{$c_{\mathrm{gap}}=10$} & \multicolumn{2}{c}{$c_{\mathrm{gap}}=0.01$}\\ \cmidrule(lr){4-5}\cmidrule(lr){6-7}},after row=\midrule},
  every last row/.style={after row=\bottomrule},
]{table_realistic_three_dimensional.csv}
\vskip 2pt
\raggedright\footnotesize$^\dagger$These values measure cross-method discrepancies against $c_{\mathrm{gap}}$-specific discrete IFM references, not errors against an exact solution.
\end{table}

For both $c_{\mathrm{gap}}$ values, the FFT--Woodbury SIM solutions (\figref{fig:realistic-three-dimensional-field-fft-cgap-10}, \figref{fig:realistic-three-dimensional-field-fft-cgap-0p01}) show qualitative agreement with the independent IFM solutions (\figref{fig:realistic-three-dimensional-field-fitted-cgap-10}, \figref{fig:realistic-three-dimensional-field-fitted-cgap-0p01}) at $h=30$ and $h_{\Omega}=11.19$. Both methods resolve the positive and negative regions imposed by the boundary data, match the internal grain-boundary variations, and capture the steeper potential gradients near outer boundaries. On the finest $c_{\mathrm{gap}}=0.01$ IFM reference, degree-four true-interface quadrature gives a jump RMS of $0.03593$ and a sampled maximum magnitude of $0.20589$. Relative to the bulk field range $1.99969$, these are $1.797\%$ and $10.296\%$, respectively, confirming that the weak-interface comparison contains a resolved interface discontinuity rather than an effectively continuous field.

\tabref{tab:realistic-three-dimensional-refinement} shows that the $c_{\mathrm{gap}}=10$ discrepancy decreases from $2.008\%$ at $h=30$ to $0.164\%$ at $h=10$, then remains near $0.150\%$. For $c_{\mathrm{gap}}=0.01$, it decreases from $1.874\%$ to $0.218\%$ over the same levels and reaches $0.168\%$ at $h=5$. The successive discrepancy slopes for $c_{\mathrm{gap}}=0.01$ fall from $2.314$ to $0.244$.

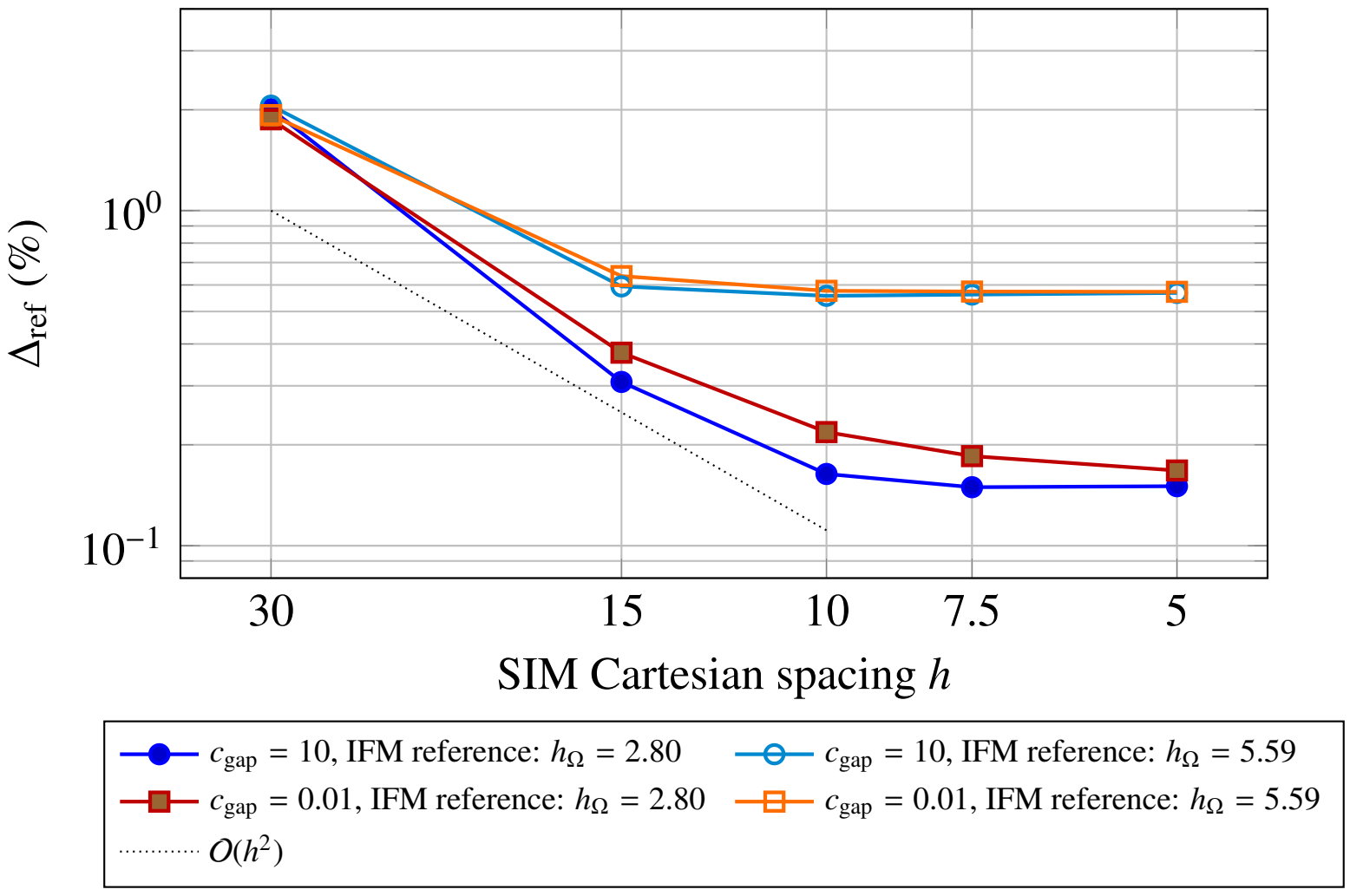
\begin{figure}[!htbp]
\centering
\begin{tikzpicture}
\begin{loglogaxis}[
  width=0.60\linewidth,
  height=0.36\linewidth,
  xlabel={SIM Cartesian spacing $h$},
  ylabel={$\Delta_{\mathrm{ref}}$ (\%)},
  x dir=reverse,
  xtick={5,7.5,10,15,30},
  xticklabels={5,7.5,10,15,30},
  ymin=0.08,ymax=4,
  grid=both,
  legend columns=2,
  legend style={at={(0.5,-0.25)},anchor=north,font=\scriptsize,/tikz/every even column/.append style={column sep=4pt}},
  legend cell align=left]
\addplot+[blue,thick,mark=*] table[x=grid_step,y=cgap_10_fine_error_percent,col sep=comma] {realistic_three_dimensional_refinement.csv};
\addlegendentry{$c_{\mathrm{gap}}=10$, IFM reference: $h_{\Omega}=2.80$}
\addplot+[cyan!70!blue,thick,mark=o,unbounded coords=discard] table[x=grid_step,y=cgap_10_coarse_error_percent,col sep=comma] {realistic_three_dimensional_refinement.csv};
\addlegendentry{$c_{\mathrm{gap}}=10$, IFM reference: $h_{\Omega}=5.59$}
\addplot+[red!75!black,thick,mark=square*] table[x=grid_step,y=cgap_0p01_fine_error_percent,col sep=comma] {realistic_three_dimensional_refinement.csv};
\addlegendentry{$c_{\mathrm{gap}}=0.01$, IFM reference: $h_{\Omega}=2.80$}
\addplot+[orange!85!red,thick,mark=square,unbounded coords=discard] table[x=grid_step,y=cgap_0p01_coarse_error_percent,col sep=comma] {realistic_three_dimensional_refinement.csv};
\addlegendentry{$c_{\mathrm{gap}}=0.01$, IFM reference: $h_{\Omega}=5.59$}
\addplot+[black,densely dotted,no marks,unbounded coords=jump] table[x=grid_step,y=quadratic_guide_percent,col sep=comma] {realistic_three_dimensional_refinement.csv};
\addlegendentry{$\bigO(h^2)$}
\end{loglogaxis}
\end{tikzpicture}
\caption{Relative $L^2$ discrepancy under SIM Cartesian-grid refinement for the 15-grain polycrystal with $k=1$, $c_{\mathrm{gap}}\in\{10,0.01\}$, and $q_0=0$ (\secref{sec:res-three-dimensional-realistic}). Dark curves use the $c_{\mathrm{gap}}$-specific finest IFM references at $h_{\Omega}=2.80$; light curves use the intermediate references at $h_{\Omega}=5.59$. Every curve contains $h\in\{30,15,10,7.5,5\}$ and uses degree-four quadrature on the finest fitted integration mesh. At $h=5$, refining the IFM reference lowers the discrepancy from $0.568\%$ to $0.150\%$ for $c_{\mathrm{gap}}=10$ and from $0.572\%$ to $0.168\%$ for $c_{\mathrm{gap}}=0.01$ (\tabref{tab:realistic-reference-sensitivity}). The dotted $\bigO(h^2)$ line is a coarse-grid slope guide, not an asymptotic error rate.}
\label{fig:realistic-three-dimensional-refinement}
\end{figure}

To determine whether this flattening reflects the available reference resolution, \figref{fig:realistic-three-dimensional-refinement} compares the full SIM sequence against the intermediate and finest IFM references. \tabref{tab:realistic-reference-sensitivity} holds the SIM field fixed at $h=5$. Refining the reference reduces its discrepancy from $0.568\%$ to $0.150\%$ for $c_{\mathrm{gap}}=10$, and from $0.572\%$ to $0.168\%$ for $c_{\mathrm{gap}}=0.01$. The corresponding IFM--IFM differences are $0.430\%$ and $0.427\%$, larger than the finest SIM--IFM discrepancies. The finest points therefore show agreement within the available reference resolution and do not establish an asymptotic SIM convergence order. Both $c_{\mathrm{gap}}$ cases agree with the finest reference within $0.218\%$ on every grid with $h\le10$.

\begin{table}[!htbp]
\centering
\caption{Sensitivity to fitted-reference resolution for the 15-grain polycrystal with $k=1$ in every grain, $c_{\mathrm{gap}}\in\{10,0.01\}$, and $q_0=0$ (\secref{sec:res-three-dimensional-realistic}). Top: relative difference between the fixed $h=5$ SIM field and two successive $c_{\mathrm{gap}}$-specific IFM references, evaluated on the 18,501,632-tetrahedron mesh with degree-four quadrature. Bottom: relative $L^2$ difference between the two IFM resolutions for each $c_{\mathrm{gap}}$, normalized by the finer field.}
\label{tab:realistic-reference-sensitivity}
\begin{filecontents*}{realistic_reference_sensitivity.csv}
cohesive_stiffness,quadrature_degree,integration_fitted_level,grid_step,fitted_level,fitted_h_Omega,fitted_tetrahedra,fitted_cg1_dofs,absolute_l2_difference,reference_l2_norm,relative_discrepancy_percent
10,4,2,5.0,1,5.594719583920921,2312704,439231,14.093015753610112,2481.036541821992,0.5680293504770656
10,4,2,5.0,2,2.7973597919604605,18501632,3296047,3.7244100700091125,2475.0500131898234,0.15047817418481677
0.01,4,2,5.0,1,5.594719583920921,2312704,439231,14.479871945846671,2529.547309069427,0.5724293787244307
0.01,4,2,5.0,2,2.7973597919604605,18501632,3296047,4.230083801157059,2523.5465598763667,0.16762455935682435
\end{filecontents*}
\pgfplotstabletypeset[
  col sep=comma,
  columns={cohesive_stiffness,fitted_tetrahedra,fitted_cg1_dofs,fitted_h_Omega,relative_discrepancy_percent},
  columns/cohesive_stiffness/.style={column name={$c_{\mathrm{gap}}$},fixed,precision=2},
  columns/fitted_tetrahedra/.style={column name={IFM tetrahedra},fixed,precision=0},
  columns/fitted_cg1_dofs/.style={column name={IFM DOFs},fixed,precision=0},
  columns/fitted_h_Omega/.style={column name={$h_{\Omega}$},fixed,zerofill,precision=2},
  columns/relative_discrepancy_percent/.style={column name={SIM--IFM difference (\%)},fixed,zerofill,precision=3},
  every head row/.style={before row=\toprule,after row=\midrule},
  every row 1/.style={after row=\midrule},
  every last row/.style={after row=\bottomrule},
]{realistic_reference_sensitivity.csv}
\par\medskip
\begin{filecontents*}{realistic_reference_refinement.csv}
cohesive_stiffness,quadrature_degree,integration_fitted_level,coarse_level,fine_level,coarse_h_Omega,fine_h_Omega,coarse_tetrahedra,fine_tetrahedra,absolute_l2_difference,fine_field_l2_norm,relative_difference_percent
10,4,2,1,2,5.594719583920921,2.7973597919604605,2312704,18501632,10.645941377401723,2475.0500131898234,0.43013035375722874
0.01,4,2,1,2,5.594719583920921,2.7973597919604605,2312704,18501632,10.767040768720282,2523.5465598763667,0.42666305190928516
\end{filecontents*}
\pgfplotstabletypeset[
  col sep=comma,
  columns={cohesive_stiffness,coarse_h_Omega,fine_h_Omega,relative_difference_percent},
  columns/cohesive_stiffness/.style={column name={$c_{\mathrm{gap}}$},fixed,precision=2},
  columns/coarse_h_Omega/.style={column name={Coarse $h_{\Omega}$},fixed,zerofill,precision=2},
  columns/fine_h_Omega/.style={column name={Fine $h_{\Omega}$},fixed,zerofill,precision=2},
  columns/relative_difference_percent/.style={column name={IFM--IFM difference (\%)},fixed,zerofill,precision=3},
  every head row/.style={before row=\toprule,after row=\midrule},
  every last row/.style={after row=\bottomrule},
]{realistic_reference_refinement.csv}
\end{table}
\FloatBarrier

% ----------------------------------------------------------------------------
\subsection{Reduced-system preconditioner effectiveness} \label{sec:capacitance-conditioning}
% ----------------------------------------------------------------------------

We next ask whether the radius-three near-field preconditioner reduces the time required to solve the reduced capacitance system. As defined in \secref{sec:impl-preconditioner}, $C_R$ retains interactions between modified rows separated by at most three grid intervals while GMRES continues to apply the exact operator $\mathcal C$.

We test the prescribed-source nine-grain problem from \secref{sec:res-polycrystal}, with the same Voronoi geometry, $k_g\in[0.4,5.0]$, $c_{\mathrm{gap}}=10$, quadratic reconstruction, and production per-facet elimination. At each grid level, we solve an identical reduced system and right-hand side at relative tolerance $10^{-10}$, first without $C_R$ and then with $C_R$. We count how many times the solver applies the capacitance operator $\mathcal C$ to a vector. The count includes one final application to check the residual after the timed solve. The tables report this count as $\mathcal C$ applications. The timing separates the one-time construction and sparse factorization of $C_R$ from the solve. For each repeat, we add setup and preconditioned-solve times and divide the unpreconditioned-solve time by that sum; the table reports the median of each resulting quantity over three repeats. Problem construction and sparse-correction assembly are excluded; the common three-run protocol is defined in \appendixref{app:computational-platform}.

\begin{table}[!htbp]
\centering
\setlength{\tabcolsep}{4pt}
\caption{Exact capacitance-operator work and wall time with and without the radius-three near-field preconditioner for the same nine-grain reduced systems (\secref{sec:capacitance-conditioning}). Both solves use an identical right-hand side and relative tolerance $10^{-10}$. The $\mathcal C$ applications columns count applications of the exact capacitance operator, including one residual check after the timed solve. Setup denotes the one-time construction and sparse factorization of $C_R$. For each of three repeats, total is setup plus preconditioned-solve time and the one-solve speedup is $S_t=t_{\mathrm{solve,no}\ C_R}/(t_{\mathrm{setup},C_R}+t_{\mathrm{solve},C_R})$; the table reports their separate medians, and $S_t>1$ is favorable. The common timing protocol is given in \appendixref{app:computational-platform}.}
\label{tab:capacitance-conditioning}
\begin{filecontents*}{capacitance_conditioning.csv}
n,bulk_unknowns,woodbury_dimension,capacitance_condition_2,preconditioned_condition_2,unpreconditioned_gmres_applications,preconditioned_gmres_applications,preconditioner_setup_seconds,unpreconditioned_gmres_seconds,preconditioned_gmres_seconds,preconditioned_setup_plus_solve_seconds,preconditioner_speedup,preconditioner_setup_seconds_samples,unpreconditioned_gmres_seconds_samples,preconditioned_gmres_seconds_samples,preconditioned_setup_plus_solve_seconds_samples,preconditioner_speedup_samples
24,625,166,12.15964110568694,14.761193861290918,32,16,0.001169125025626272,0.0033392499899491668,0.0013995000044815242,0.002533084014430642,1.3182547325417966,0.0026985830045305192;0.001169125025626272;0.0011063329875469208,0.004168332990957424;0.0033392499899491668;0.0033122079912573099,0.0014617500128224492;0.0013639589888043702;0.0013995000044815242,0.0041603330173529685;0.0025330840144306421;0.002505832992028445,1.0019229166441934;1.3182547325417966;1.3217991788734942
32,1089,226,17.086772469648086,30.006569507353362,36,17,0.0013675829977728426,0.004245291027473286,0.0016112080193124712,0.002978791017085314,1.4251724955271339,0.0013675829977728426;0.0013753329985775054;0.0013573329779319465,0.0042452910274732858;0.0042682499915827066;0.0042412079928908497,0.0016112080193124712;0.0016295000095851719;0.0016056250024121255,0.0029787910170853138;0.0030048330081626773;0.002962957980344072,1.4251724955271339;1.4204616296439558;1.4314101047083838
48,2401,353,25.899202954993306,61.603334231998225,41,18,0.0019286250171717256,0.006181374978041276,0.002200958988396451,0.004133333975914866,1.48411248993843,0.0019070830021519214;0.0019323749875184149;0.0019286250171717256,0.0061945000197738409;0.0060568340122699738;0.0061813749780412763,0.0022667919984087348;0.0022009589883964509;0.0021906660113018006,0.0041738750005606562;0.0041333339759148657;0.0041192910284735262,1.4841124899384299;1.4653628396745664;1.5005919550995868
64,4225,474,34.70588005129842,98.74842517618471,46,20,0.0025822500174399465,0.008469833002891392,0.0031065829971339554,0.0056617920054122806,1.4959632912679977,0.0025822500174399465;0.0025345419999212027;0.0025884170026984066,0.0085431660118047148;0.0084610829944722354;0.0084698330028913915,0.0032212499936576933;0.0031065829971339554;0.003073375002713874,0.0058035000110976398;0.005641124997055158;0.0056617920054122806,1.4720713354817261;1.4998928403269176;1.4959632912679977
96,9409,724,50.386840822740524,177.19746930372787,56,23,0.003464167006313801,0.015573000011499971,0.005391084006987512,0.008855749998474494,1.7536255730372559,0.0034339169797021896;0.0034641670063138008;0.0034656669886317104,0.015599916980136186;0.015573000011499971;0.015456209017429501,0.0053910840069875121;0.0054162919986993074;0.0053900830098427832,0.0088250009866897017;0.0088804590050131083;0.0088557499984744936,1.7676957774469084;1.7536255730372559;1.7453303243759155
\end{filecontents*}
\pgfplotstabletypeset[
  col sep=comma,
  columns={n,woodbury_dimension,unpreconditioned_gmres_applications,preconditioned_gmres_applications,unpreconditioned_gmres_seconds,preconditioner_setup_seconds,preconditioned_gmres_seconds,preconditioned_setup_plus_solve_seconds,preconditioner_speedup},
  columns/n/.style={column name={$n$},fixed,precision=0},
  columns/woodbury_dimension/.style={column name={$r$},fixed,precision=0},
  columns/unpreconditioned_gmres_applications/.style={column name={$\mathcal C$ applications, no $C_R$},fixed,precision=0},
  columns/preconditioned_gmres_applications/.style={column name={$\mathcal C$ applications, $C_R$},fixed,precision=0},
  columns/unpreconditioned_gmres_seconds/.style={column name={No $C_R$ (s)},fixed,zerofill,precision=4},
  columns/preconditioner_setup_seconds/.style={column name={Setup (s)},fixed,zerofill,precision=4},
  columns/preconditioned_gmres_seconds/.style={column name={$C_R$ solve (s)},fixed,zerofill,precision=4},
  columns/preconditioned_setup_plus_solve_seconds/.style={column name={Total (s)},fixed,zerofill,precision=4},
  columns/preconditioner_speedup/.style={column name={$S_t$},fixed,zerofill,precision=2},
  every head row/.style={before row=\toprule,after row=\midrule},
  every last row/.style={after row=\bottomrule},
]{capacitance_conditioning.csv}
\end{table}

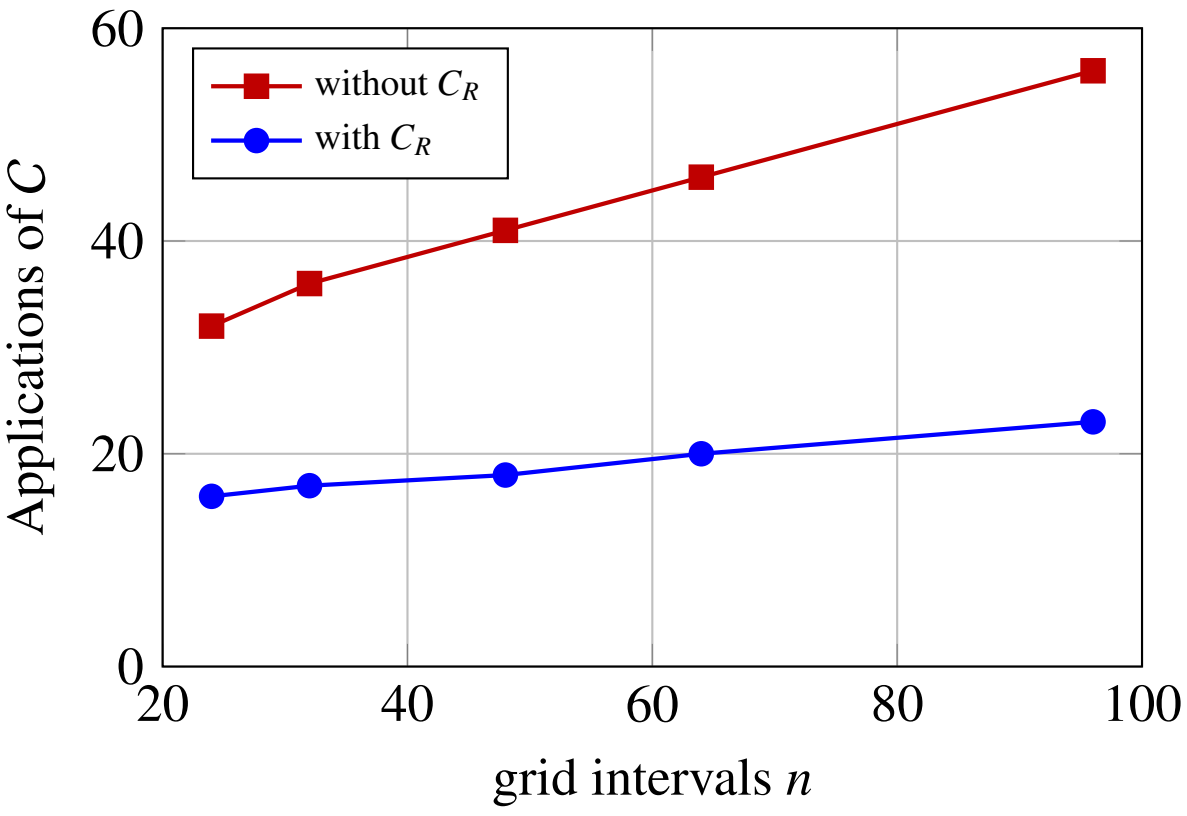
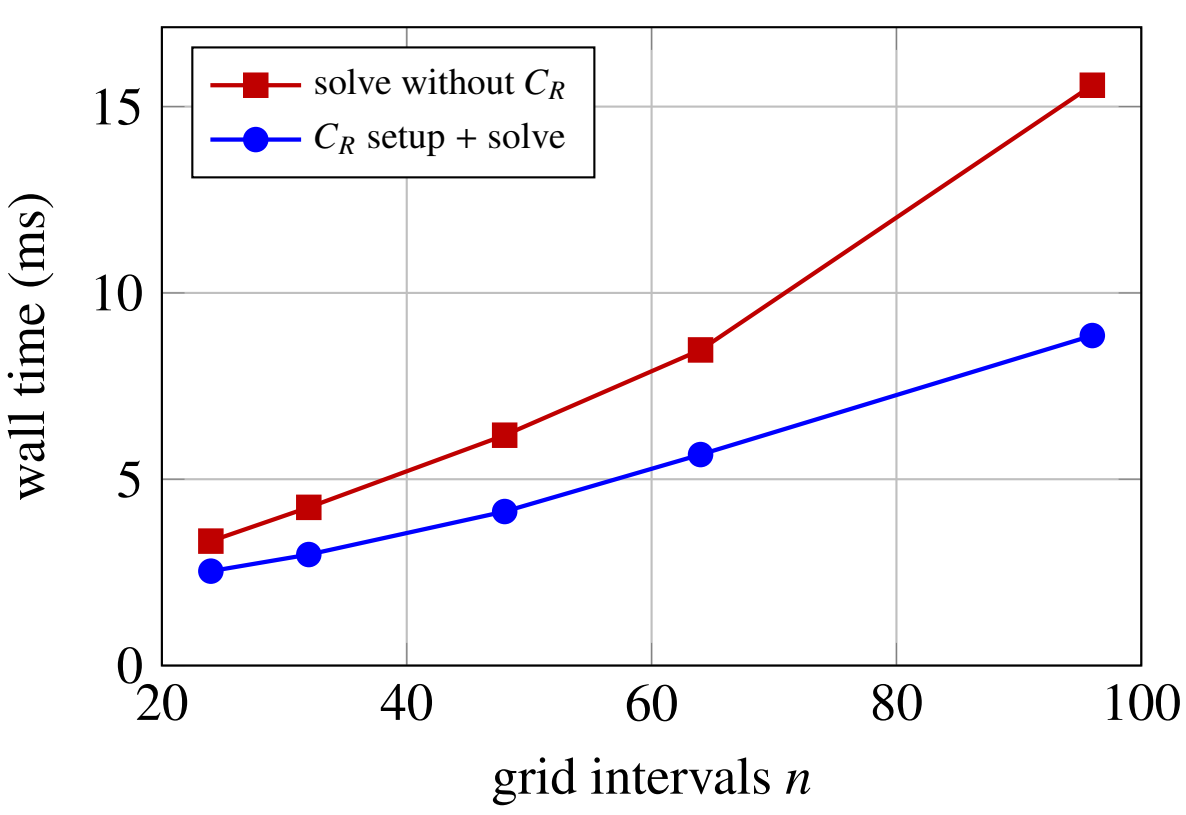
\begin{figure}[!htbp]
\centering
\begin{subfigure}[t]{0.49\linewidth}
\centering
\begin{tikzpicture}
\begin{axis}[
  width=\linewidth,
  height=0.72\linewidth,
  xlabel={grid intervals $n$},
  ylabel={Applications of $\mathcal C$},
  xmin=20,xmax=100,
  ymin=0,ymax=60,
  grid=both,
  legend style={at={(0.03,0.97)},anchor=north west,font=\scriptsize},
  legend cell align=left]
\addplot[red!75!black,thick,mark=square*,mark options={draw=red!75!black,fill=red!75!black}] table[x=n,y=unpreconditioned_gmres_applications,col sep=comma] {capacitance_conditioning.csv};
\addlegendentry{without $C_R$}
\addplot[blue,thick,mark=*,mark options={draw=blue,fill=blue}] table[x=n,y=preconditioned_gmres_applications,col sep=comma] {capacitance_conditioning.csv};
\addlegendentry{with $C_R$}
\end{axis}
\end{tikzpicture}
\caption{Number of applications of $\mathcal C$.}
\label{fig:capacitance-gmres-applications}
\end{subfigure}\hfill
\begin{subfigure}[t]{0.49\linewidth}
\centering
\begin{tikzpicture}
\begin{axis}[
  width=\linewidth,
  height=0.72\linewidth,
  xlabel={grid intervals $n$},
  ylabel={wall time (ms)},
  xmin=20,xmax=100,
  ymin=0,
  grid=both,
  legend style={at={(0.03,0.97)},anchor=north west,font=\scriptsize},
  legend cell align=left]
\addplot[red!75!black,thick,mark=square*,mark options={draw=red!75!black,fill=red!75!black}] table[x=n,y expr=1000*\thisrow{unpreconditioned_gmres_seconds},col sep=comma] {capacitance_conditioning.csv};
\addlegendentry{solve without $C_R$}
\addplot[blue,thick,mark=*,mark options={draw=blue,fill=blue}] table[x=n,y expr=1000*\thisrow{preconditioned_setup_plus_solve_seconds},col sep=comma] {capacitance_conditioning.csv};
\addlegendentry{$C_R$ setup + solve}
\end{axis}
\end{tikzpicture}
\caption{Total cost of one reduced solve.}
\label{fig:capacitance-gmres-time}
\end{subfigure}
\caption{Effect of the radius-three near-field preconditioner on the same nine-grain reduced systems and right-hand sides (\secref{sec:capacitance-conditioning}). Panel (a) shows that $C_R$ reduces applications of the exact operator. Panel (b) includes the one-time cost of constructing and factorizing $C_R$ and shows that the reduced work also lowers the total time for one solve at every tested level.}
\label{fig:capacitance-conditioning}
\end{figure}

\tabref{tab:capacitance-conditioning} and \figref{fig:capacitance-conditioning} show that $C_R$ reduces the number of applications of $\mathcal C$ from 32--56 to 16--23. At $n=96$, the median GMRES solve time decreases from $0.0156$ to $0.0054$~s; even with the $0.0035$~s preconditioner setup time (absent without preconditioning), the median paired total time is $0.0089$~s, and the median of the paired one-solve speedups is $S_t=1.75$. Across all five levels, $S_t=1.32$--$1.75$, confirming that the reduction in solve time consistently exceeds the preconditioner setup cost.

The complementary singular-value diagnostic is reported in \appendixref{app:capacitance-conditioning-diagnostic}; the application counts and wall times above provide the direct evidence for solver effectiveness.

% ----------------------------------------------------------------------------
\subsection{Two-dimensional accuracy--cost comparisons} \label{sec:performance-two-dimensional} \label{sec:res-cost}
% ----------------------------------------------------------------------------

We compare accuracy versus serial runtime for the same SIM discretization solved by FFT--Woodbury or sparse LU, and for IFM with BoomerAMG. The two SIM solutions have equal errors to the reported precision, so their timing difference measures the cost of the algebraic solution method.

For the two-grain and nine-grain problems (\secref{sec:res-twograin}, \secref{sec:res-polycrystal}), timings include assembly and solution. FFT--Woodbury SIM includes patch reconstruction, sparse correction assembly, preconditioner setup, and GMRES. Sparse-direct SIM includes full finite-volume assembly and sparse LU; IFM includes finite-element assembly, BoomerAMG setup, and CG. Both discretizations are evaluated at the same Cartesian nodes using $E_{L^2}$ in \eqnref{eq:discrete-l2-error}. For the IFM solutions on the grids in \tabref{tab:cg1-norm-comparison}, this nodal error differs by less than $2.5\%$ from the $L^2(\Om)$ error evaluated by quadrature on the fitted mesh (\appendixref{app:fitted-cg1-reference}).

\begin{table}[!htbp]
\centering
\caption{Representative assembly-plus-solve times, volume-normalized nodal errors $E_{L^2}$, and FFT--Woodbury applications of the exact capacitance operator $\mathcal C$ from the two-dimensional accuracy--cost trajectories (\secref{sec:performance-two-dimensional}). Each count includes one post-solve residual check. FFT--Woodbury and sparse-direct SIM solve the same finite-volume discretization, whereas IFM is the independent interface-fitted discretization. All errors are evaluated at the Cartesian nodes; the timing protocol is given in \appendixref{app:computational-platform}.}
\label{tab:two-grain-performance}
\begin{filecontents*}{table_two_dimensional_performance.csv}
problem,method,n,time_seconds,error,gmres_applications
Two grain,FFT--Woodbury SIM,512,1.886528e-01,1.768394e-06,29
Two grain,Sparse-direct SIM,512,4.359396e+00,1.768392e-06,
Two grain,FFT--Woodbury SIM,256,5.283813e-02,7.191825e-06,22
Two grain,Sparse-direct SIM,256,9.592712e-01,7.191829e-06,
Two grain,IFM,384,6.058287e-01,4.840740e-06,
Nine grain,FFT--Woodbury SIM,160,7.393504e-02,1.173201e-05,28
Nine grain,Sparse-direct SIM,160,1.249868e+00,1.173201e-05,
Nine grain,IFM,160,5.430514e-01,2.400329e-05,
\end{filecontents*}
\pgfplotstabletypeset[
  col sep=comma,
  columns={problem,method,n,time_seconds,error,gmres_applications},
  columns/problem/.style={column name={Problem},string type},
  columns/method/.style={column name={Method},string type},
  columns/n/.style={column name={$n$},fixed,precision=0},
  columns/time_seconds/.style={column name={Time (s)},fixed,zerofill,precision=3},
  columns/error/.style={column name={$E_{L^2}$},sci,sci zerofill,precision=3},
  columns/gmres_applications/.style={column name={$\mathcal C$ applications},fixed,precision=0},
  empty cells with={--},
  every head row/.style={before row=\toprule,after row=\midrule},
  every last row/.style={after row=\bottomrule},
]{table_two_dimensional_performance.csv}
\end{table}

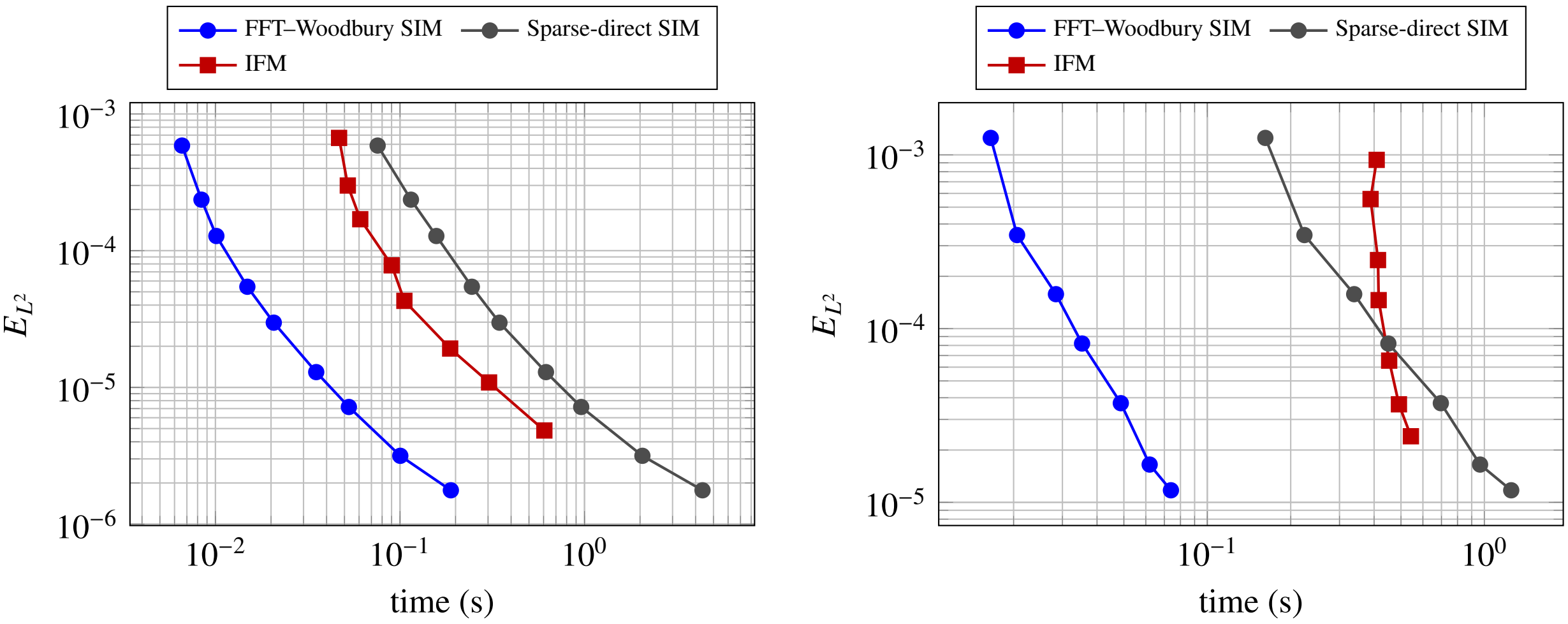
\begin{figure}[!htbp]
\centering
\begin{subfigure}[t]{0.49\linewidth}
\centering
\begin{tikzpicture}
\begin{loglogaxis}[
  width=\linewidth,
  height=0.74\linewidth,
  xlabel={time (s)},
  ylabel={$E_{L^2}$},
  unbounded coords=discard,
  grid=both,
  legend columns=2,
  legend style={at={(0.5,1.03)},anchor=south,font=\scriptsize,/tikz/every even column/.append style={column sep=3pt}},
  legend cell align=left]
\addplot+[blue,thick,mark=*,mark options={draw=blue,fill=blue}] table[x=fft_time,y=fft_error,col sep=comma] {error_time_two_grain.csv};
\addlegendentry{FFT--Woodbury SIM}
\addplot+[black!70,thick,mark=*,mark options={draw=black!70,fill=black!70}] table[x=direct_time,y=direct_error,col sep=comma] {error_time_two_grain.csv};
\addlegendentry{Sparse-direct SIM}
\addplot+[red!75!black,thick,mark=square*,mark options={draw=red!75!black,fill=red!75!black}] table[x=cg1_time,y=cg1_error,col sep=comma] {error_time_two_grain.csv};
\addlegendentry{IFM}
\end{loglogaxis}
\end{tikzpicture}
\caption{Two-grain varying-jump problem.}
\label{fig:error-time-two-grain}
\end{subfigure}\hfill
\begin{subfigure}[t]{0.49\linewidth}
\centering
\begin{tikzpicture}
\begin{loglogaxis}[
  width=\linewidth,
  height=0.74\linewidth,
  xlabel={time (s)},
  ylabel={$E_{L^2}$},
  unbounded coords=discard,
  grid=both,
  legend columns=2,
  legend style={at={(0.5,1.03)},anchor=south,font=\scriptsize,/tikz/every even column/.append style={column sep=3pt}},
  legend cell align=left]
\addplot+[blue,thick,mark=*,mark options={draw=blue,fill=blue}] table[x=fft_time,y=fft_error,col sep=comma] {error_time_polycrystal.csv};
\addlegendentry{FFT--Woodbury SIM}
\addplot+[black!70,thick,mark=*,mark options={draw=black!70,fill=black!70}] table[x=direct_time,y=direct_error,col sep=comma] {error_time_polycrystal.csv};
\addlegendentry{Sparse-direct SIM}
\addplot+[red!75!black,thick,mark=square*,mark options={draw=red!75!black,fill=red!75!black}] table[x=cg1_time,y=cg1_error,col sep=comma] {error_time_polycrystal.csv};
\addlegendentry{IFM}
\end{loglogaxis}
\end{tikzpicture}
\caption{Nine-grain Voronoi polycrystal.}
\label{fig:error-time-polycrystal}
\end{subfigure}
\caption{Volume-normalized nodal error $E_{L^2}$ versus serial assembly-plus-solve time for the two-dimensional benchmarks (\secref{sec:performance-two-dimensional}). Panels (a) and (b) compare FFT--Woodbury SIM, sparse-direct SIM, and IFM for the two-grain and nine-grain problems. All fields are evaluated at the same Cartesian nodes. The two SIM solvers give the same errors and differ in cost. Each point is the median of three serial runs, excluding meshing and postprocessing (\appendixref{app:computational-platform}).}
\label{fig:error-time}
\end{figure}

\tabref{tab:two-grain-performance} and \figref{fig:error-time} compare the measured accuracy and cost. At $n=512$, the two-grain SIM system has 263,169 bulk unknowns and $r=1022$ modified rows. FFT--Woodbury gives $E_{L^2}=1.77\times10^{-6}$ in $0.189$~s using 29 applications of $\mathcal C$, while sparse LU takes $4.359$~s for the same error. IFM at $n=384$ takes $0.606$~s and gives $E_{L^2}=4.84\times10^{-6}$ (172,487 DOFs).

For the nine-grain problem at $n=160$, FFT--Woodbury takes $0.074$~s using 28 applications of $\mathcal C$; sparse LU takes $1.250$~s for the same SIM error, $E_{L^2}=1.17\times10^{-5}$. At the same $n$, IFM takes $0.543$~s and gives $E_{L^2}=2.40\times10^{-5}$. The IFM time is $7.3$ times the FFT--Woodbury time in this comparison.

Across the full trajectories, FFT--Woodbury requires 10--29 applications of $\mathcal C$ for the two-grain problem and 16--28 for the nine-grain problem. The direct-SIM comparison measures the benefit of the algebraic solver; the IFM comparison includes differences in both discretization and solver cost.

% ----------------------------------------------------------------------------
\subsection{Three-dimensional accuracy--cost comparisons} \label{sec:performance-three-dimensional}
% ----------------------------------------------------------------------------

We evaluate three-dimensional scaling relative to IFM for the planar bicrystal (\secref{sec:res-three-dimensional}) and the 15-grain polycrystal (\secref{sec:res-three-dimensional-realistic}). Both tests use unpreconditioned GMRES, so that all three-dimensional timings share one solver configuration. For the 15-grain sequence, $C_R$ is also unavailable: the four finer reduced systems exceed the limit $r\le8192$ (\secref{sec:impl-preconditioner}), and no usable factorization was obtained for the coarsest system. The planar bicrystal requires 20--52 applications of $\mathcal C$ across the tested grids.

\begin{figure}[!htbp]
\centering
\begin{tikzpicture}
\begin{loglogaxis}[
  width=0.55\linewidth,
  height=0.38\linewidth,
  xlabel={assembly-plus-solve time (s)},
  ylabel={$E_{L^2}$},
  grid=both,
  legend style={at={(0.97,0.97)},anchor=north east,font=\scriptsize},
  legend cell align=left]
\addplot+[blue,thick,mark=*] table[x=p2_time,y=p2_l2_error,col sep=comma] {three_dimensional_convergence.csv};
\addlegendentry{FFT--Woodbury SIM}
\addplot+[red!75!black,thick,mark=square*,mark size=2.7pt] table[x=assemble_solve_seconds,y=l2_error,col sep=comma] {three_dimensional_fitted.csv};
\addlegendentry{IFM}
\end{loglogaxis}
\end{tikzpicture}
\caption{Volume-normalized nodal error $E_{L^2}$ versus serial assembly-plus-solve time for the planar three-dimensional bicrystal (\secref{sec:performance-three-dimensional}). FFT--Woodbury SIM uses unpreconditioned GMRES; IFM uses CG--BoomerAMG. Both fields are evaluated at Cartesian nodes. Each point is the median of three serial runs and excludes mesh generation and postprocessing. Across the tested grids, FFT--Woodbury SIM gives lower error at lower measured cost.}
\label{fig:three-dimensional-error-time}
\end{figure}
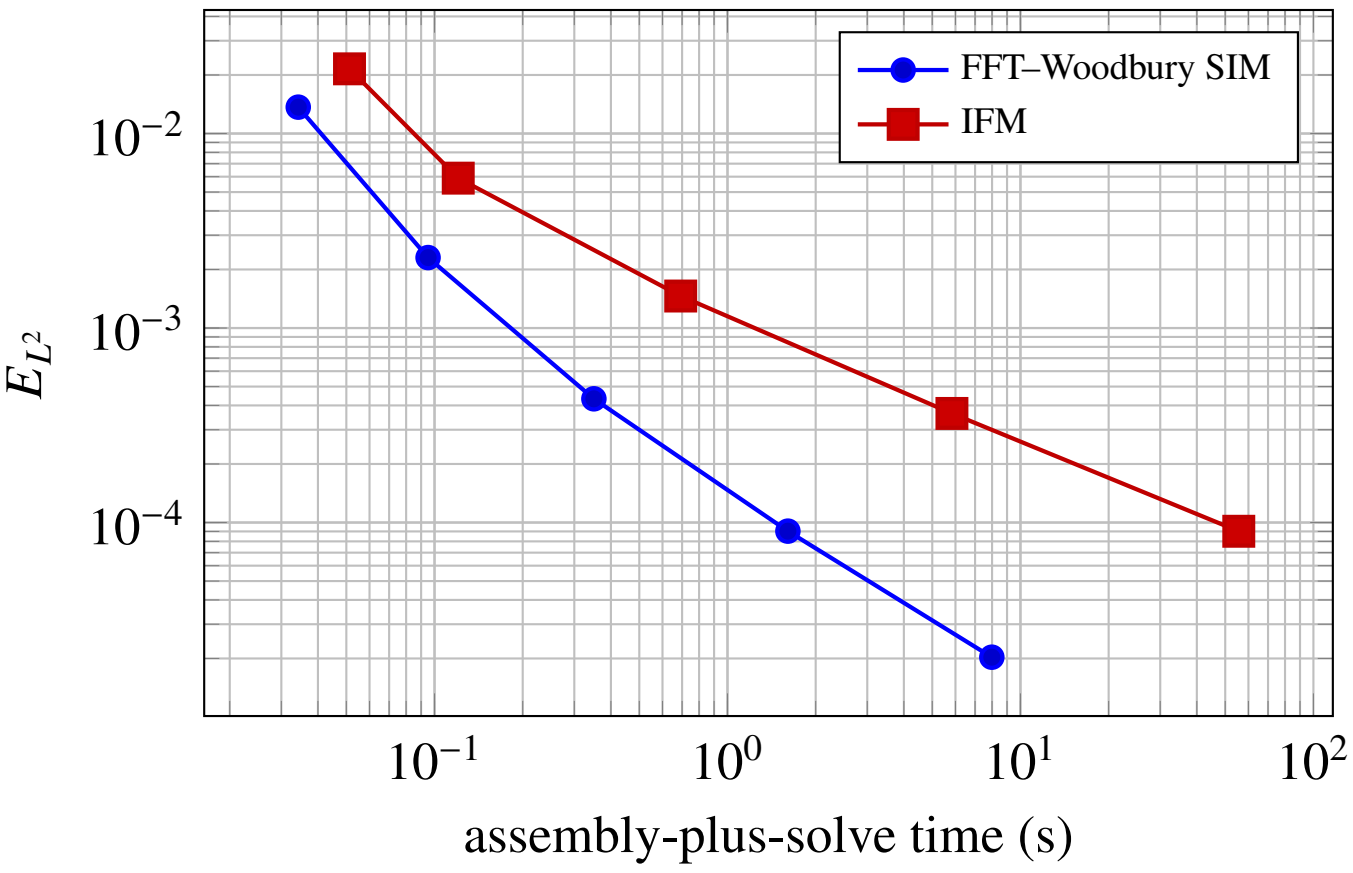

For the planar bicrystal (\figref{fig:three-dimensional-error-time}), FFT--Woodbury SIM delivers lower error at substantially lower wall-clock cost across all tested resolutions. At the finest tested levels, FFT--Woodbury SIM with $h=1/128$ solves in $7.99$~s with $E_{L^2}=2.03\times10^{-5}$, whereas IFM with $h_{\Omega}\approx4.744\times10^{-3}$ requires $55.62$~s ($7.0\times$ slower) and produces higher error ($9.02\times10^{-5}$).

For the 15-grain polycrystal, we use the geometry, boundary data, two $c_{\mathrm{gap}}$ values, and finest IFM references defined in \secref{sec:res-three-dimensional-realistic}. We compare unpreconditioned FFT--Woodbury SIM on the same five Cartesian grids with IFM on three meshes: $N_{\mathrm{tet}}\in\{4517, 36136, 289088\}$, corresponding to $h_{\Omega}\in\{44.76,22.38,11.19\}$.

\begin{table}[!htbp]
\centering
\caption{Serial assembly-plus-solve runtimes, problem dimensions, applications of the exact capacitance operator $\mathcal C$, and relative discrepancies $\Delta_{\mathrm{ref}}$ for the 15-grain polycrystal with $k=1$ in every grain, $c_{\mathrm{gap}}\in\{10,0.01\}$, and $q_0=0$ (\secref{sec:performance-three-dimensional}). Panels (a) and (b) report the unpreconditioned FFT--Woodbury SIM results separately for the two $c_{\mathrm{gap}}$ values; each count includes one post-solve residual check. Panel (c) reports IFM DOFs, total runtime, and discrepancy; assembly and solve are not timed separately for IFM. The timing protocol and exclusions are given in \appendixref{app:computational-platform}. Discrepancies are evaluated against the $c_{\mathrm{gap}}$-specific 18,501,632-tetrahedron IFM reference ($h_{\Omega}=2.80$ and 3,296,047 DOFs) using degree-four tetrahedral quadrature (\appendixref{app:reference-error}).}
\label{tab:realistic-three-dimensional-performance}
\small
\setlength{\tabcolsep}{3.5pt}
\textbf{(a) FFT--Woodbury SIM, $c_{\mathrm{gap}}=10$}\par\smallskip
\begin{filecontents*}{table_realistic_three_dimensional_performance.csv}
method,mesh,unknowns,woodbury_rank,cgap_10_assembly_seconds,cgap_10_solve_seconds,cgap_10_total_seconds,cgap_10_gmres_applications,cgap_10_discrepancy_percent,cgap_0p01_assembly_seconds,cgap_0p01_solve_seconds,cgap_0p01_total_seconds,cgap_0p01_gmres_applications,cgap_0p01_discrepancy_percent
FFT--Woodbury SIM,30,17391,3352,0.496,0.127,0.623,82,2.008,0.480,0.063,0.546,28,1.874
FFT--Woodbury SIM,15,129381,14912,2.122,0.774,2.895,117,0.308,2.126,0.302,2.429,37,0.377
FFT--Woodbury SIM,10,425971,34695,5.013,1.993,6.994,117,0.164,4.973,0.881,5.858,45,0.218
FFT--Woodbury SIM,7.5,997161,62744,9.146,4.326,13.489,124,0.149,8.981,1.980,10.964,51,0.185
FFT--Woodbury SIM,5,3323341,143539,21.023,16.569,37.601,159,0.150,21.191,6.955,28.111,62,0.168
IFM,44.76,1752,,,,0.994,,11.188,,,0.998,,11.063
IFM,22.38,9645,,,,1.268,,5.153,,,1.221,,5.072
IFM,11.19,61967,,,,3.515,,1.764,,,2.891,,1.741
\end{filecontents*}
\pgfplotstabletypeset[
  col sep=comma,
  skip rows between index={5}{8},
  columns={mesh,unknowns,woodbury_rank,cgap_10_assembly_seconds,cgap_10_solve_seconds,cgap_10_total_seconds,cgap_10_gmres_applications,cgap_10_discrepancy_percent},
  columns/mesh/.style={column name={$h$},string type},
  columns/unknowns/.style={column name={Bulk unknowns},fixed,precision=0},
  columns/woodbury_rank/.style={column name={$r$},fixed,precision=0},
  columns/cgap_10_assembly_seconds/.style={column name={Assembly (s)},fixed,zerofill,precision=3},
  columns/cgap_10_solve_seconds/.style={column name={Solve (s)},fixed,zerofill,precision=3},
  columns/cgap_10_total_seconds/.style={column name={Total (s)},fixed,zerofill,precision=3},
  columns/cgap_10_gmres_applications/.style={column name={$\mathcal C$ applications},fixed,precision=0},
  columns/cgap_10_discrepancy_percent/.style={column name={$\Delta_{\mathrm{ref}}$ (\%)},fixed,zerofill,precision=3},
  every head row/.style={before row=\toprule,after row=\midrule},
  every last row/.style={after row=\bottomrule},
]{table_realistic_three_dimensional_performance.csv}\par\medskip
\textbf{(b) FFT--Woodbury SIM, $c_{\mathrm{gap}}=0.01$}\par\smallskip
\pgfplotstabletypeset[
  col sep=comma,
  skip rows between index={5}{8},
  columns={mesh,unknowns,woodbury_rank,cgap_0p01_assembly_seconds,cgap_0p01_solve_seconds,cgap_0p01_total_seconds,cgap_0p01_gmres_applications,cgap_0p01_discrepancy_percent},
  columns/mesh/.style={column name={$h$},string type},
  columns/unknowns/.style={column name={Bulk unknowns},fixed,precision=0},
  columns/woodbury_rank/.style={column name={$r$},fixed,precision=0},
  columns/cgap_0p01_assembly_seconds/.style={column name={Assembly (s)},fixed,zerofill,precision=3},
  columns/cgap_0p01_solve_seconds/.style={column name={Solve (s)},fixed,zerofill,precision=3},
  columns/cgap_0p01_total_seconds/.style={column name={Total (s)},fixed,zerofill,precision=3},
  columns/cgap_0p01_gmres_applications/.style={column name={$\mathcal C$ applications},fixed,precision=0},
  columns/cgap_0p01_discrepancy_percent/.style={column name={$\Delta_{\mathrm{ref}}$ (\%)},fixed,zerofill,precision=3},
  every head row/.style={before row=\toprule,after row=\midrule},
  every last row/.style={after row=\bottomrule},
]{table_realistic_three_dimensional_performance.csv}\par\medskip
\textbf{(c) Interface-fitted method}\par\smallskip
\pgfplotstabletypeset[
  col sep=comma,
  skip rows between index={0}{5},
  columns={mesh,unknowns,cgap_10_total_seconds,cgap_10_discrepancy_percent,cgap_0p01_total_seconds,cgap_0p01_discrepancy_percent},
  columns/mesh/.style={column name={$h_{\Omega}$},string type},
  columns/unknowns/.style={column name={IFM DOFs},fixed,precision=0},
  columns/cgap_10_total_seconds/.style={column name={Total (s)},fixed,zerofill,precision=3},
  columns/cgap_10_discrepancy_percent/.style={column name={$\Delta_{\mathrm{ref}}$ (\%)},fixed,zerofill,precision=3},
  columns/cgap_0p01_total_seconds/.style={column name={Total (s)},fixed,zerofill,precision=3},
  columns/cgap_0p01_discrepancy_percent/.style={column name={$\Delta_{\mathrm{ref}}$ (\%)},fixed,zerofill,precision=3},
  every head row/.style={before row={\toprule & & \multicolumn{2}{c}{$c_{\mathrm{gap}}=10$} & \multicolumn{2}{c}{$c_{\mathrm{gap}}=0.01$}\\ \cmidrule(lr){3-4}\cmidrule(lr){5-6}},after row=\midrule},
  every last row/.style={after row=\bottomrule},
]{table_realistic_three_dimensional_performance.csv}
\end{table}

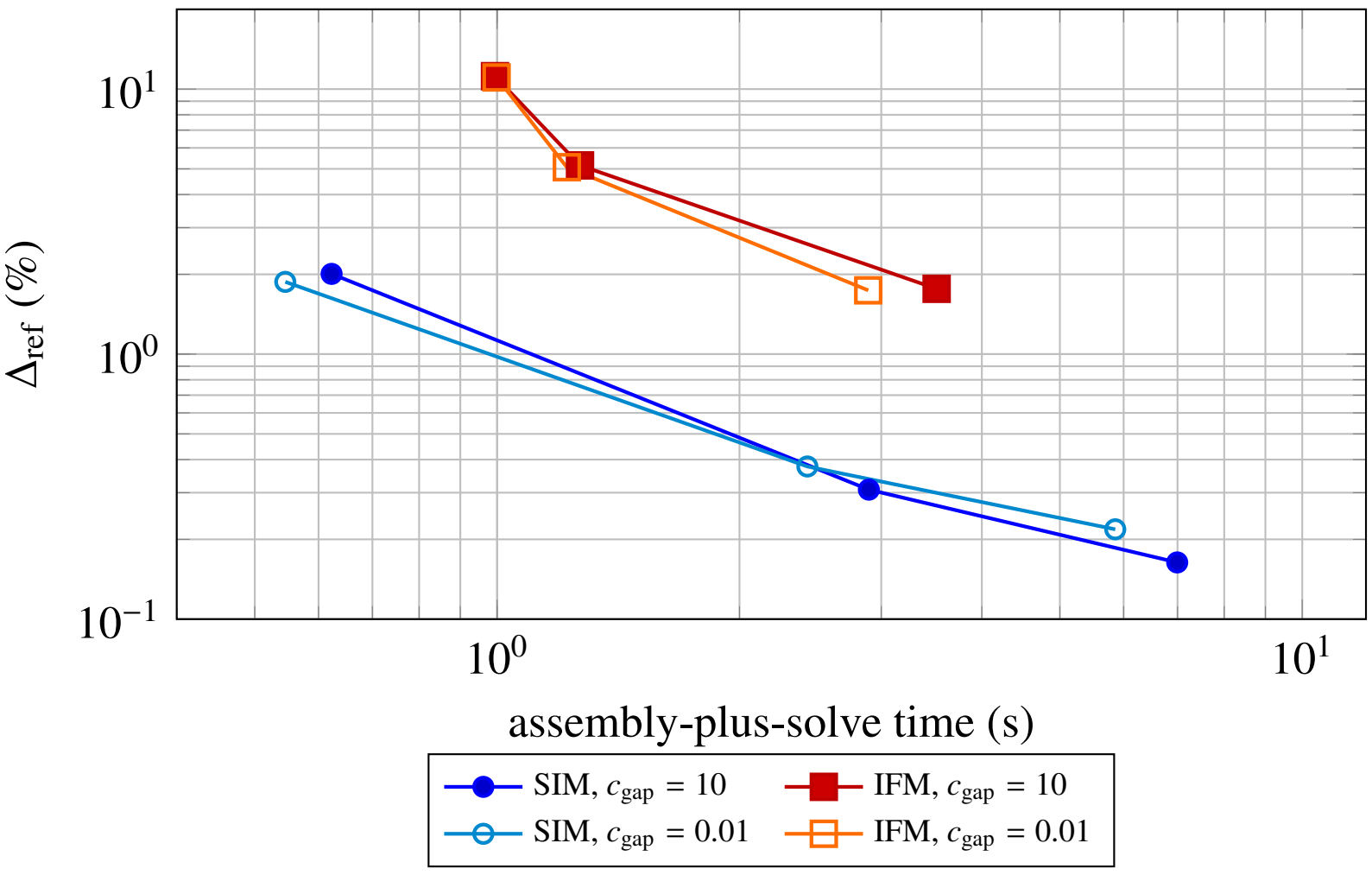
\begin{figure}[!htbp]
\centering
\begin{tikzpicture}
\begin{loglogaxis}[
  width=0.65\linewidth,
  height=0.38\linewidth,
  xlabel={assembly-plus-solve time (s)},
  ylabel={$\Delta_{\mathrm{ref}}$ (\%)},
  xmin=0.4,xmax=12,
  ymin=0.1,ymax=20,
  unbounded coords=discard,
  grid=both,
  legend style={at={(0.5,-0.22)},anchor=north,legend columns=2,font=\scriptsize,/tikz/every even column/.append style={column sep=5pt}},
  legend cell align=left]
\addplot+[blue,thick,mark=*] table[x=cgap_10_fft_total_seconds,y=cgap_10_fft_error_plot_percent,col sep=comma] {realistic_three_dimensional_accuracy_cost.csv};
\addlegendentry{SIM, $c_{\mathrm{gap}}=10$}
\addplot+[red!75!black,thick,mark=square*,mark size=2.7pt] table[x=cgap_10_fitted_total_seconds,y=cgap_10_fitted_error_percent,col sep=comma] {realistic_three_dimensional_accuracy_cost.csv};
\addlegendentry{IFM, $c_{\mathrm{gap}}=10$}
\addplot+[cyan!70!blue,thick,mark=o] table[x=cgap_0p01_fft_total_seconds,y=cgap_0p01_fft_error_plot_percent,col sep=comma] {realistic_three_dimensional_accuracy_cost.csv};
\addlegendentry{SIM, $c_{\mathrm{gap}}=0.01$}
\addplot+[orange!85!red,thick,mark=square,mark size=2.7pt] table[x=cgap_0p01_fitted_total_seconds,y=cgap_0p01_fitted_error_percent,col sep=comma] {realistic_three_dimensional_accuracy_cost.csv};
\addlegendentry{IFM, $c_{\mathrm{gap}}=0.01$}
\end{loglogaxis}
\end{tikzpicture}
\caption{Relative discrepancy versus serial assembly-plus-solve time for the 15-grain polycrystal with $k=1$ in every grain, $c_{\mathrm{gap}}\in\{10,0.01\}$, and $q_0=0$ (\secref{sec:performance-three-dimensional}). For each $c_{\mathrm{gap}}$, FFT--Woodbury SIM levels $h\in\{30,15,10\}$ are compared with IFM meshes at $h_{\Omega}\in\{44.76,22.38,11.19\}$ using the $c_{\mathrm{gap}}$-specific 18,501,632-tetrahedron reference at $h_{\Omega}=2.80$. Complete values for all five SIM levels are reported in \tabref{tab:realistic-three-dimensional-performance}, and the common timing protocol is given in \appendixref{app:computational-platform}. The curves show lower discrepancy for SIM at comparable measured cost for both $c_{\mathrm{gap}}$ values.}
\label{fig:realistic-three-dimensional-accuracy-cost}
\end{figure}

\tabref{tab:realistic-three-dimensional-performance} and \figref{fig:realistic-three-dimensional-accuracy-cost} compare the two $c_{\mathrm{gap}}$ cases. The plot uses only $h\ge10$, because the discrepancy stops decreasing on the two finer SIM grids, where it reflects the reference resolution rather than the SIM error (\tabref{tab:realistic-reference-sensitivity}).

For $c_{\mathrm{gap}}=10$, SIM at $h=15$ reaches a discrepancy of $0.308\%$ in $2.90$~s. IFM at $h_{\Omega}=11.19$ takes $3.52$~s and gives $1.764\%$. For $c_{\mathrm{gap}}=0.01$, SIM at $h=30$ gives $1.874\%$ in $0.546$~s, compared with $1.741\%$ in $2.891$~s for IFM at $h_{\Omega}=11.19$. The latter pair has similar discrepancies and a timing ratio of $5.30$.

For the finest SIM level with 3,323,341 unknowns, the total times are $37.60$~s for $c_{\mathrm{gap}}=10$ and $28.11$~s for $c_{\mathrm{gap}}=0.01$. Across all five levels, the corresponding unpreconditioned solves use 82--159 and 28--62 applications of $\mathcal C$, respectively. These results support the measured accuracy--cost comparison under the stated timing protocol; they do not establish an asymptotic runtime law.

% ============================================================================
\FloatBarrier
\section{Conclusions and Future Work} \label{sec:conclusions}
% ============================================================================

We develop a finite-volume Shifted Interface Method that represents Robin interface jumps at true off-grid interfaces while using one Cartesian bulk operator for all grains. Two constructions make this possible:
\begin{itemize}
  \item \textit{Two-stage one-sided reconstruction:} An unconstrained quadratic fit evaluates each one-sided trace and true-normal flux, which are combined into a shared weighted Robin flux (\eqnref{eq:weighted-flux}). The Robin relation enters through the weighted combination that defines the shared flux. On each side, the second quadratic fit matches the one-sided trace and the shared true-normal flux at $x_{\G}$ and gives the Cartesian-normal flux at $M_s$. This provides derivative compensation across surrogate offsets, giving numerically observed second-order spatial convergence across non-conforming cut cells without variational gap integrals, consistent with the principles of second-generation Shifted Boundary Methods \citep{atallah2020second}.
  \item \textit{Direct flux substitution and an FFT--Woodbury solve:} Substituting the flux maps and scaling the bulk rows gives a Cartesian Laplacian plus a correction confined to interface-adjacent equations. The reduced system therefore uses one fast-transform base operator shared by all grains.
\end{itemize}

The tested smooth manufactured solutions show second-order convergence in the volume-normalized nodal $L^2$ error for oblique interfaces, Voronoi networks with triple junctions, and heterogeneous conductivity. In the 15-grain polycrystal, both $c_{\mathrm{gap}}$ cases agree with their finest IFM references within $0.218\%$ for $h\le10$, with the finest Cartesian grid containing 3,323,341 unknowns. Reference refinement limits the interpretation of the finest discrepancies. Across the tested two- and three-dimensional benchmarks, FFT--Woodbury SIM achieves smaller errors or discrepancies at lower serial assembly-plus-solve cost than IFM with CG--BoomerAMG; these timings exclude mesh generation and postprocessing.

The present formulation is limited to a scalar elliptic model with isotropic grain conductivities, Cartesian grids, and static grain geometries, and the reported performance measurements use a single shared-memory processor. Addressing these limitations motivates several avenues for future work:
\begin{itemize}
  \item Extension to solid mechanics requires vector-valued one-sided reconstruction, traction-consistent interface laws, and a bulk operator for equilibrium. Anisotropic elasticity and crystal plasticity require a more general bulk operator than the scalar Laplacian used here. A whole-domain fast transform could then serve as a preconditioner while the shifted-interface construction enforces grain-boundary laws.

  \item The computational framework can be extended to large-scale GPU acceleration and distributed-memory implementations. Because surrogate-facet corrections are assembled independently once the required same-grain patches are available, the assembly is well suited to GPU streaming architectures. Combining GPU-accelerated local assembly with parallel multidimensional transforms and distributed Krylov solvers will enable large three-dimensional simulations; the resulting parallel scalability remains to be evaluated.

  \item The same formulation can be generalized to more complex interface and multiphysics problems in which discontinuous fields or interfacial constitutive laws must be represented on non-conforming grids. Such extensions would retain the central idea of separating a structured bulk operator from localized interface corrections.
\end{itemize}

\section*{CRediT authorship contribution statement}
\textbf{Cheng-Hau Yang:} Conceptualization, Methodology, Software, Validation, Formal analysis, Investigation, Data curation, Visualization, Writing -- original draft, Writing -- review \& editing. \textbf{Mark C. Messner:} Supervision, Funding acquisition, Writing -- review \& editing. \textbf{Tianchen Hu:} Conceptualization, Methodology, Writing -- review \& editing.

\section*{Declaration of competing interest}
The authors declare that they have no known competing financial interests or personal relationships that could have appeared to influence the work reported in this paper.

\section*{Declaration of generative AI and AI-assisted technologies in the manuscript preparation process}
During the preparation of this work the authors used Claude (Anthropic) to assist with developing the solver code, improving the language and readability of the manuscript, and \LaTeX{} formatting. After using this tool, the authors reviewed, tested, and edited the code and content as needed and take full responsibility for the content of the published article.

\section*{Data availability}
Data will be made available on request.

\section*{Acknowledgements}
This work was sponsored by the U.S. Department of Energy, under Contract No. DE-AC02-06CH11357 with Argonne National Laboratory, managed and operated by UChicago Argonne LLC.  Programmatic support was provided by the Nuclear Energy Advanced Modeling \& Simulation Program of the Department of Nuclear Energy. The authors gratefully acknowledge the support and direction of Ben Spencer, at Idaho National Laboratory, program director David Andersson, and Federal Manager Dave Henderson.

\bibliographystyle{elsarticle-num-names}
\bibliography{bibtex}

% ============================================================================
\clearpage
\appendix
\setcounter{figure}{0}
\setcounter{table}{0}
% ============================================================================

\section{Mathematical derivations and reference procedures} \label{app:derivations}

\subsection{Interface-fitted finite element method (IFM) reference implementation}
\label{app:fitted-cg1-reference}

The independent reference is implemented in DOLFINx rather than assembled through any FFT--Woodbury SIM code path. It is a conforming Galerkin discretization of the broken weak form \eqnref{eq:broken-weak-form}, with the spaces $\mathcal H$, $\mathcal H_0$, and $\mathcal H_{g_D}$ and the pairings defined in \secref{sec:weak-form}.

For the discrete reference, Gmsh generates an interface-fitted simplicial mesh whose internal facets coincide with the true grain interfaces $\G$, using triangles in two dimensions and tetrahedra in three dimensions. The manufactured-solution studies prescribe target edge length $1/n$, whereas the 15-grain study uses uniform tetrahedral refinements and reports the volume-based characteristic size $h_{\Omega}$. If $\mathcal T_h^g$ denotes the submesh of grain $g$, define $\mathcal H_h\coloneqq\prod_g \mathcal H_h^g\subset\mathcal H$, where $\mathcal H_h^g$ is the continuous piecewise-linear Lagrange space on $\mathcal T_h^g$, together with the homogeneous test space $\mathcal H_{h,0}\coloneqq\mathcal H_h\cap\mathcal H_0$. For general (possibly nonpolynomial) Dirichlet data $g_D$, the discrete trial space $\mathcal H_{h,g_D}$ imposes the nodal boundary interpolant $I_h^\partial g_D$ (or equivalent discrete boundary lifting) on $\partial\Om_h$ rather than the exact trace $g_D$ pointwise. Each grain owns its interface degrees of freedom independently, thereby preserving two independent traces across $\G$. Restricting the variational statement to these discrete spaces yields the IFM problem: find $u_h\in \mathcal H_{h,g_D}$ such that \eqnref{eq:broken-weak-form} holds for all $v_h\in \mathcal H_{h,0}$. Because the mesh facets coincide with $\G$, the fitted reference requires neither a surrogate-interface shift nor the reconstruction used by the proposed method.

Assembly uses a degree-two quadrature rule: four points per tetrahedron in three dimensions and three per triangle in two dimensions. This integrates the piecewise-constant-coefficient polynomial bilinear-form integrands on affine fitted elements exactly (while general nonpolynomial source or flux-offset terms $\int f v_h\,\mathrm dV$ and $\int_{\G} q_0 \ljump{v_h}\,\mathrm dS$ are approximated by quadrature). Postprocessing evaluates continuous $L^2$ errors with higher-degree rules: degree twelve, estimated by DOLFINx from the integrand, for the analytical-field comparison in \tabref{tab:cg1-norm-comparison}, and degree four for the reference discrepancy in \appendixref{app:reference-error}.

DOLFINx assembles the grainwise bulk and Robin interface terms into a PETSc matrix. Positive interface conductance $c_{\mathrm{gap}}$ and the outer Dirichlet conditions make this matrix symmetric positive definite. We solve it with conjugate gradients and the default \texttt{hypre} BoomerAMG preconditioner through \texttt{petsc4py}, setting \texttt{ksp.setType("cg")} and \texttt{ksp.getPC().setType("hypre")}. BoomerAMG uses a standard V-cycle, HMIS coarsening, symmetric point-relaxation smoothing, and strong threshold $\theta=0.25$, without parameter tuning. CG reaches the $10^{-12}$ residual tolerance in 9--10 iterations in the two-dimensional tests and 7--11 in the three-dimensional manufactured-solution tests and 26--44 for the 15-grain polycrystal. All solves start from zero and allow up to 200 iterations. \appendixref{app:computational-platform} gives the form-rebuilding and timing protocol.

\paragraph{Nodal sampling versus domain-integrated $L^2$ error} In the two-dimensional accuracy--cost benchmarks (\secref{sec:performance-two-dimensional}) as well as the three-dimensional bicrystal verification (\secref{sec:res-three-dimensional}), both FFT--Woodbury SIM and IFM are evaluated at the Cartesian nodes to report the volume-normalized nodal error $E_{L^2}$ (\eqnref{eq:discrete-l2-error}). To check how the choice of evaluation points affects the reported IFM error in the two-dimensional benchmarks, we also evaluate the continuous norm
\begin{equation}
  \lVert u_h - u_{\mathrm{exact}}\rVert_{L^2(\Om)} = \left(\int_{\Om} |u_h - u_{\mathrm{exact}}|^2\,\mathrm dV\right)^{1/2}
  \label{eq:ifm-continuous-l2}
\end{equation}
for the same IFM solution $u_h$, integrating on each fitted element with the degree-twelve rule. For $E_{L^2}$, we evaluate $u_h$ at each Cartesian node $x_i$ using the grain assigned to that node and set $e_i=u_h(x_i)-u_{\mathrm{exact}}(x_i)$ in \eqnref{eq:discrete-l2-error}, with the same nodes and weights as for SIM. Both benchmarks use the unit square, so $|\Om|=1$ and the two measures have the same volume normalization. In \tabref{tab:cg1-norm-comparison}, the largest relative difference between them is $2.37\%$ for the two-grain benchmark and $1.96\%$ for the nine-grain benchmark.

\begin{table}[!htbp]
\centering
\caption{Two error measures of the same IFM solution $u_h$ across grid refinement levels (\appendixref{app:fitted-cg1-reference}). The continuous norm $\lVert u_h-u_{\mathrm{exact}}\rVert_{L^2(\Om)}$ in \eqnref{eq:ifm-continuous-l2} is integrated on the fitted mesh with a degree-twelve rule, whereas $E_{L^2}$ in \eqnref{eq:discrete-l2-error} samples $u_h$ at the Cartesian nodes; because $|\Om|=1$, both use the same volume normalization. The relative difference is $\lvert\lVert u_h-u_{\mathrm{exact}}\rVert_{L^2(\Om)}-E_{L^2}\rvert/\lVert u_h-u_{\mathrm{exact}}\rVert_{L^2(\Om)}\times100\%$.}
\label{tab:cg1-norm-comparison}
\begin{filecontents*}{table_cg1_norm_comparison.csv}
n_2g,gauss_2g,l2n_2g,diff_2g,n_9g,gauss_9g,l2n_9g,diff_9g
32,6.828567e-04,6.680206e-04,2.17,24,9.447405e-04,9.356948e-04,0.96
48,3.068173e-04,2.995337e-04,2.37,32,5.596569e-04,5.568064e-04,0.51
64,1.715232e-04,1.698843e-04,0.96,48,2.529646e-04,2.480025e-04,1.96
96,7.710511e-05,7.815138e-05,1.36,64,1.446549e-04,1.458310e-04,0.81
128,4.321997e-05,4.295948e-05,0.60,96,6.590289e-05,6.541390e-05,0.74
192,1.935801e-05,1.924886e-05,0.56,128,3.693571e-05,3.666593e-05,0.73
256,1.089545e-05,1.086924e-05,0.24,160,2.382114e-05,2.400329e-05,0.76
384,4.845409e-06,4.840740e-06,0.10,,,,
\end{filecontents*}
\pgfplotstabletypeset[
  col sep=comma,
  columns={n_2g,gauss_2g,l2n_2g,diff_2g,n_9g,gauss_9g,l2n_9g,diff_9g},
  columns/n_2g/.style={column name={$n$},fixed,precision=0},
  columns/gauss_2g/.style={column name={$\lVert u_h-u_{\mathrm{exact}}\rVert_{L^2(\Om)}$},sci,sci zerofill,precision=2},
  columns/l2n_2g/.style={column name={$E_{L^2}$},sci,sci zerofill,precision=2},
  columns/diff_2g/.style={column name={Rel.\ diff.\ (\%)},fixed,zerofill,precision=2},
  columns/n_9g/.style={column name={$n$},fixed,precision=0},
  columns/gauss_9g/.style={column name={$\lVert u_h-u_{\mathrm{exact}}\rVert_{L^2(\Om)}$},sci,sci zerofill,precision=2},
  columns/l2n_9g/.style={column name={$E_{L^2}$},sci,sci zerofill,precision=2},
  columns/diff_9g/.style={column name={Rel.\ diff.\ (\%)},fixed,zerofill,precision=2},
  empty cells with={--},
  every head row/.style={
    before row={%
      \toprule
      & \multicolumn{3}{c}{Two-grain varying-jump problem} & & \multicolumn{3}{c}{Nine-grain Voronoi polycrystal} \\
      \cmidrule(lr){2-4} \cmidrule(lr){6-8}
    },
    after row=\midrule
  },
  every last row/.style={after row=\bottomrule},
]{table_cg1_norm_comparison.csv}
\end{table}

\subsection{Benchmarking environment and timing protocol} \label{app:computational-platform}

All wall-clock values reported from \secref{sec:capacitance-conditioning} through the end of the main Results section, and any wall-clock values reported in the appendices, use the profiling environment specified here. The benchmarks are performed on an Apple MacBook Pro with a 12-core Apple M4 Pro processor and 24~GB of unified memory under macOS~26.7.3. They use Python~3.11.15, NumPy~2.4.6, and SciPy~1.17.1 for FFT--Woodbury SIM, alongside DOLFINx~0.10.0, Gmsh, and PETSc for the interface-fitted reference. To ensure a strictly controlled comparison between FFT--Woodbury SIM and the serial fitted PETSc reference, all timing benchmarks use one MPI rank, one FFT worker, and one OpenMP, MKL, and OpenBLAS thread.

Both methods begin timing from preconstructed geometric state to isolate assembly and linear solution performance:
\begin{itemize}[leftmargin=*,itemsep=3pt,topsep=3pt]
  \item \textit{FFT--Woodbury SIM:} Cartesian coordinates, grain labels, and manufactured arrays are preconstructed. The timed execution encompasses discovering cut facets, evaluating the offset distances and true-interface normals from surrogate facets, assembling one-sided reconstruction maps and the sparse Woodbury correction, solving the reduced capacitance system with GMRES, and back-substituting via the inverse fast transform to recover the full bulk solution.
  \item \textit{IFM:} The conforming mesh, grain submeshes, function spaces, entity maps, and interface records are preconstructed. The timed execution encompasses rebuilding variational forms and boundary data, assembling system matrices and right-hand side vectors, setting up the linear solver and \texttt{hypre} BoomerAMG preconditioner, and solving.
\end{itemize}
Neither method reuses numerical solutions, assembled matrices, or preconditioners across consecutive calls or grid resolutions. Reported wall-clock times are medians of three repeated runs; the one-time just-in-time (JIT) form compilation in DOLFINx (via FFCx, FEniCS Form Compiler X) can fall in the first run, and the median excludes it. Mesh generation, error evaluation, fitted-field sampling, visualization, geometry checks, and the reference solve are excluded from the timed region.

\subsection{Reduced-system singular-value diagnostic} \label{app:capacitance-conditioning-diagnostic}

To complement the direct work and timing comparison in \secref{sec:capacitance-conditioning}, we explicitly form the reduced matrices only at the affordable dimensions $r=166$--724 and compute their singular values offline. The resulting 2-norm condition numbers are $\kappa_2(\mathcal C)=12.16$--$50.39$ without preconditioning and $\kappa_2(C_R^{-1}\mathcal C)=14.76$--$177.20$ with left preconditioning. The increase does not conflict with the observed decrease in exact-operator applications: $\mathcal C$ and $C_R^{-1}\mathcal C$ are generally nonsymmetric and nonnormal, so their 2-norm condition numbers alone do not predict GMRES convergence. Explicit matrix formation and singular value decomposition are used only for this diagnostic and are not part of the production solve.

\subsection{Grain-matched reference-error integration}
\label{app:reference-error}

To evaluate the reference-relative discrepancy $\Delta_{\mathrm{ref}}$ used in \secref{sec:res-three-dimensional-realistic} and \secref{sec:performance-three-dimensional}, we compute the relative $L^2$ difference against the reference solution $u_{\mathrm{ref}}$ via numerical quadrature over the finest interface-fitted tetrahedral mesh $\mathcal T_{\mathrm{ref}}$:
\begin{equation}
  \Delta_{\mathrm{ref}} \coloneqq \frac{\lVert \mathcal E_c - u_{\mathrm{ref}}\rVert_{L^2(\Om)}}{\lVert u_{\mathrm{ref}}\rVert_{L^2(\Om)}}
  \approx \left( \frac{\sum_{T\in\mathcal T_{\mathrm{ref}}} \sum_{j=1}^{N_q} J_T \varpi_j \left(\mathcal E_c(F_T(\hat{\vect x}_j), g_{\mathrm{ref}}(T)) - u_{\mathrm{ref}}|_T(F_T(\hat{\vect x}_j))\right)^2}{\sum_{T\in\mathcal T_{\mathrm{ref}}} \sum_{j=1}^{N_q} J_T \varpi_j \left(u_{\mathrm{ref}}|_T(F_T(\hat{\vect x}_j))\right)^2} \right)^{1/2},
  \label{eq:reference-error-quadrature}
\end{equation}
where $F_T:\hat T\to T$ is the affine map from reference tetrahedron $\hat T$ to physical tetrahedron $T$, $DF_T$ is the Jacobian matrix with constant determinant $J_T\coloneqq|\det DF_T|$, and $g_{\mathrm{ref}}(T)$ is the grain label of tetrahedron $T$. Here, $\{(\hat{\vect x}_j,\varpi_j)\}_{j=1}^{N_q}$ denotes a reference quadrature rule on $\hat T$. When evaluating $\mathcal E_{\mathrm{FFT}}$, the nearest same-grain anchor node can switch across Voronoi boundaries within a single fitted tetrahedron $T\in\mathcal T_{\mathrm{ref}}$. The squared discrepancy integrand is therefore piecewise polynomial on such elements. We adopt the degree-four tetrahedral rule of \citet{xiao2010numerical} with $N_q=11$ quadrature points per tetrahedron (as provided by Basix) as a high-accuracy composite quadrature approximation for \eqnref{eq:reference-error-quadrature}.

Because the fitted and Cartesian candidates have different representations, the grain-aware evaluator $\mathcal E_c(x,g)$ queries candidate fields as follows:
\begin{itemize}[leftmargin=*,itemsep=4pt,topsep=3pt]
  \item \textit{IFM:} The evaluator $\mathcal E_{\mathrm{fit}}(x,g)\coloneqq u_c|_g(x)$ uses standard barycentric interpolation in the fitted tetrahedron of grain $g$ that contains $x$.
  \item \textit{FFT--Woodbury SIM:} The evaluator $\mathcal E_{\mathrm{FFT}}(x,g)\coloneqq p_{P(x,g),g}\!\left(\frac{x-x_{P(x,g)}}{h}\right)$ identifies the nearest same-grain Cartesian anchor node $P(x,g)\coloneqq\arg\min_{P:\,g(P)=g}\lVert x_P-x\rVert_2$ and evaluates its local quadratic polynomial reconstruction. Here $p_{P,g}\in\mathbb P_2$ is a complete quadratic polynomial (10 monomials in three dimensions) obtained by unconstrained least-squares fitting over the same-grain Chebyshev patch surrounding anchor node $P$, using the patch-ladder and SVD thresholding criteria of \secref{sec:surrogate-flux} and \appendixref{app:reconstruction-acceptance}. Instead of switching between separate interpolation and extrapolation procedures, we evaluate this same patch polynomial across all quadrature points, selecting the nearest same-grain anchor to minimize evaluation distance.
\end{itemize}

For the polycrystal comparisons, the finest reference mesh contains $|\mathcal T_{\mathrm{ref}}|=18{,}501{,}632$ tetrahedra, which gives $203{,}517{,}952$ quadrature points for each SIM field. The imported 289,088-tetrahedron fitted mesh has mean and root-mean-square edge lengths $25.53$ and $26.76$, computed over all six edges of each tetrahedron; the main comparisons use the volume-based size $h_{\Omega}$. The reference-sensitivity comparisons in \tabref{tab:realistic-reference-sensitivity} evaluate both IFM solutions on the finest integration mesh and normalize each difference by its respective reference norm. For nested fitted candidates, the IFM--IFM difference is affine on each fine tetrahedron, so its squared norm is integrated exactly using the tetrahedral mass matrix. Every field evaluation uses the physical grain label and never averages across an interface.

\subsection{One-sided quadratic reconstruction maps}
\label{app:reconstruction-maps}

This subsection gives the coefficient maps for the two polynomial fits in \secref{sec:surrogate-flux}.

\paragraph{Unconstrained reconstruction}
On side $\sigma\in\{-,+\}$, let $\vect u_{\mathcal P}^\sigma\in\R^{m_\sigma}$ collect the values at the $m_\sigma$ nodes of an accepted same-grain patch $\mathcal P^\sigma$. To fit these values, we evaluate a complete quadratic monomial basis at each patch node. Let $\vect\alpha\coloneqq(\alpha_1,\dots,\alpha_d)\in\mathbb N_0^d$ be a multi-index with length $|\vect\alpha|\coloneqq\sum_{i=1}^d \alpha_i$, and denote the monomial $\vect\xi^{\vect\alpha}\coloneqq\xi_1^{\alpha_1}\cdots\xi_d^{\alpha_d}$. The basis contains the complete set of monomials of degree up to two:
\begin{equation}
  \mathcal A_2^d\coloneqq\{\vect\alpha\in\mathbb N_0^d:|\vect\alpha|\le2\},
  \qquad
  n_b\coloneqq\binom{d+2}{2},
\end{equation}
ordered with the constant term first, followed by the $d$ linear terms and the remaining quadratic terms ($n_b=6$ in two dimensions and $n_b=10$ in three). We center the coordinates at $x_{\G}$ and scale them by $h$, so the basis vector and patch design matrix are
\begin{equation}
  \vect\psi(\vect \xi)\coloneqq\left[\vect\xi^{\vect\alpha}\right]_{\vect\alpha\in\mathcal A_2^d}\in\R^{n_b},
  \qquad
  \vect \xi_m^\sigma\coloneqq\frac{x_m^\sigma-x_{\G}}{h},\qquad M^\sigma_{m:}\coloneqq\vect\psi(\vect \xi_m^\sigma)^{\mathsf T}\in\R^{1\times n_b}.
  \label{eq:p2-patch-design}
\end{equation}
Here $M^\sigma\in\R^{m_\sigma\times n_b}$ maps polynomial coefficients to values at the patch nodes. For an accepted patch, $M^\sigma$ has full column rank, so the least-squares fit in \eqnref{eq:unconstrained-p2-fit} has coefficients $\vect a^\sigma=(M^\sigma)^\dagger\vect u_{\mathcal P}^\sigma$. The symbol $\dagger$ denotes the Moore--Penrose pseudoinverse; for $M^\sigma$, we compute it by singular value decomposition (SVD) with relative singular-value threshold $10^{-12}$.

The fitted polynomial is $p_u^\sigma(\vect\xi)=\vect\psi(\vect\xi)^{\mathsf T}\vect a^\sigma$. Its value and true-normal derivative at $\vect\xi=\vect 0$ give the quantities needed by the interface law. The corresponding rows acting on the patch values are
\begin{equation}
\begin{aligned}
  \vect w_u^\sigma&=\vect e_0^{\mathsf T}(M^\sigma)^\dagger,
  &\qquad \vect e_0&\coloneqq[1,0,\ldots,0]^{\mathsf T}\in\R^{n_b},\\
  \vect w_n^\sigma&=-\frac{k^\sigma}{h}\ntrue\cdot\nabla_{\vect\xi}\vect\psi(\vect 0)^{\mathsf T}(M^\sigma)^\dagger.
\end{aligned}
  \label{eq:p2-trace-stable-map}
\end{equation}
Thus, $\hat u^\sigma=\vect w_u^\sigma\vect u_{\mathcal P}^\sigma$ and $\hat q_h^\sigma=\vect w_n^\sigma\vect u_{\mathcal P}^\sigma$. Both sides use the same true-interface normal $\ntrue$, oriented from $\Om^-$ to $\Om^+$. The factor $1/h$ converts derivatives in $\vect\xi$ to physical derivatives. The two traces and recovered fluxes determine the shared interface flux $\lambda_h$ through \eqnref{eq:weighted-flux}.

\paragraph{Constrained reconstruction}
The unconstrained fit does not generally have true-normal flux $\lambda_h$. We therefore fit a second polynomial, $p_q^\sigma(\vect\xi)=\vect\psi(\vect\xi)^{\mathsf T}\vect c_q^\sigma$, on the same patch. It preserves $\hat u^\sigma$ and imposes $\lambda_h$ at $x_{\G}$ while minimizing the patch residual. To express these two conditions in terms of the coefficients, we define $E^\sigma$ to evaluate the value and negative true-normal derivative with respect to $\vect\xi$ at the origin. The matrix $\Lambda^\sigma$ scales the prescribed flux to the same derivative units:
\begin{equation}
  E^\sigma\coloneqq
  \begin{bmatrix}
    \vect\psi(\vect 0)^{\mathsf T}\\
    -\ntrue\cdot\nabla_{\vect\xi}\vect\psi(\vect 0)^{\mathsf T}
  \end{bmatrix}\in\R^{2\times n_b},
  \qquad
  \Lambda^\sigma\coloneqq\operatorname{diag}\left(1,\frac{h}{k^\sigma}\right).
  \label{eq:p2-constraint-matrix}
\end{equation}
The two rows impose $p_q^\sigma(\vect 0)=\hat u^\sigma$ and $-(k^\sigma/h)\ntrue\cdot\nabla_{\vect\xi}p_q^\sigma(\vect 0)=\lambda_h$. The coefficient form of \eqnref{eq:p2-interface-constraints} is therefore
\begin{equation}
  \min_{\vect c_q^\sigma\in\R^{n_b}}\frac{1}{2}\lVert M^\sigma\vect c_q^\sigma-\vect u_{\mathcal P}^\sigma\rVert_2^2
  \quad\text{subject to}\quad
  E^\sigma\vect c_q^\sigma=\Lambda^\sigma\begin{bmatrix}\hat u^\sigma\\\lambda_h\end{bmatrix}.
  \label{eq:constrained-ls-formulation}
\end{equation}
Each side keeps its own trace, so the shared interface flux does not impose continuity of the field.

We solve this problem by first satisfying the two constraints, then adjusting the remaining coefficients to fit the patch data. For a unit normal, the rows of $E^\sigma$ are orthonormal, so $E^\sigma$ has rank two and $(E^\sigma)^\dagger=(E^\sigma)^{\mathsf T}$. Let $Z^\sigma\in\R^{n_b\times(n_b-2)}$ contain an orthonormal basis for its null space: $E^\sigma Z^\sigma=0$ and $(Z^\sigma)^{\mathsf T}Z^\sigma=I_{n_b-2}$. Changes of the form $Z^\sigma\vect z$ leave both constraints unchanged. Every coefficient vector satisfying the constraints can therefore be written as
\begin{equation}
  \vect c_q^\sigma=(E^\sigma)^\dagger \Lambda^\sigma\begin{bmatrix}\hat u^\sigma\\\lambda_h\end{bmatrix}+Z^\sigma\vect z,
  \label{eq:feasible-coeff-vector}
\end{equation}
where $\vect z\in\R^{n_b-2}$ contains the free coefficients. The first term supplies the prescribed trace and flux. We choose $\vect z$ so that the second term best fits the remaining patch residual. This is an unconstrained least-squares problem with matrix $M^\sigma Z^\sigma$, which has full column rank because $M^\sigma$ does. Its unique solution gives a linear map from the patch values and interface data to the constrained coefficients:
\begin{equation}
  \vect c_q^\sigma=C_u^\sigma\vect u_{\mathcal P}^\sigma+C_z^\sigma\begin{bmatrix}\hat u^\sigma\\\lambda_h\end{bmatrix},
  \label{eq:constrained-p2-coefficient-map}
\end{equation}
Here $C_u^\sigma\in\R^{n_b\times m_\sigma}$ maps the patch values to coefficients, and $C_z^\sigma\in\R^{n_b\times2}$ maps the prescribed trace and flux to coefficients. Solving for the free coefficients in \eqnref{eq:feasible-coeff-vector} gives the two matrices directly:
\begin{equation}
  C_u^\sigma\coloneqq Z^\sigma(M^\sigma Z^\sigma)^\dagger,
  \qquad
  C_z^\sigma\coloneqq(I_{n_b}-C_u^\sigma M^\sigma)(E^\sigma)^\dagger \Lambda^\sigma.
\end{equation}
We compute $(M^\sigma Z^\sigma)^\dagger$ by SVD with the same relative threshold as $(M^\sigma)^\dagger$. Patch acceptance checks the numerical rank and conditioning of both matrices, as detailed in \appendixref{app:reconstruction-acceptance}. This construction avoids normal equations and satisfies the constraints up to rounding errors.

\paragraph{Surrogate-flux evaluation}
To evaluate the surrogate flux in \eqnref{eq:quadratic-shifted-flux}, we define the row that differentiates the polynomial at $\vect\xi_s$ along $\tn$:
\begin{equation}
  (\vect s^\sigma)^{\mathsf T}
  \coloneqq-\frac{k^\sigma}{h}\tn\cdot\nabla_{\vect \xi}\vect\psi(\vect \xi_s)^{\mathsf T}.
  \label{eq:surrogate-flux-selector}
\end{equation}
Thus, $\surflux^\sigma=(\vect s^\sigma)^{\mathsf T}\vect c_q^\sigma$. Multiplying the coefficient maps in \eqnref{eq:constrained-p2-coefficient-map} by this row gives the weights in \eqnref{eq:surrogate-flux-linear-map}:
\begin{equation}
  \boxed{
  \vect w_q^\sigma=(\vect s^\sigma)^{\mathsf T}C_u^\sigma,
  \qquad
  \begin{bmatrix}w_{q,\hat u}^\sigma&w_{q,\lambda}^\sigma\end{bmatrix}=(\vect s^\sigma)^{\mathsf T}C_z^\sigma.}
  \label{eq:constrained-flux-weight-maps}
\end{equation}
These weights depend only on the scaled patch coordinates and surrogate offset, $k^\sigma/h$, and the two normals. They are computed once during setup.

The weights in \eqnref{eq:constrained-flux-weight-maps} are what the implementation uses, but they do not show how the second fit modifies the first. To make this relation explicit, let $\vect a^\sigma=(M^\sigma)^\dagger\vect u_{\mathcal P}^\sigma$ be the coefficients of the unconstrained polynomial $p_u^\sigma$, and define $H^\sigma\coloneqq I_{n_b}-C_u^\sigma M^\sigma$. The constrained coefficients equal the unconstrained coefficients plus a correction that depends only on the difference between the imposed shared flux $\lambda_h$ and the recovered true-normal flux $\hat q_h^\sigma$:
\begin{equation}
  \vect c_q^\sigma
  =
  \vect a^\sigma
  +
  H^\sigma(E^\sigma)^{\mathsf T}
  \begin{bmatrix}
    0 \\
    \frac{h}{k^\sigma}(\lambda_h-\hat q_h^\sigma)
  \end{bmatrix}.
  \label{eq:constrained-as-unconstrained-correction}
\end{equation}
The first entry of the correction vector is zero because $p_u^\sigma$ already has the prescribed trace, $p_u^\sigma(\vect 0)=\hat u^\sigma$; only the flux constraint changes the fit. We verify \eqnref{eq:constrained-as-unconstrained-correction} in three steps.
\begin{enumerate}[leftmargin=*,itemsep=2pt,topsep=3pt]
  \item \emph{The constrained fit sees the patch data only through the unconstrained fit.} Because $M^\sigma Z^\sigma$ has full column rank, $(M^\sigma Z^\sigma)^\dagger=\big((M^\sigma Z^\sigma)^{\mathsf T}M^\sigma Z^\sigma\big)^{-1}(Z^\sigma)^{\mathsf T}(M^\sigma)^{\mathsf T}$, so $C_u^\sigma=Z^\sigma(M^\sigma Z^\sigma)^\dagger$ acts on a vector only through its product with $(M^\sigma)^{\mathsf T}$. The normal equations of the unconstrained fit give $(M^\sigma)^{\mathsf T}\vect u_{\mathcal P}^\sigma=(M^\sigma)^{\mathsf T}M^\sigma\vect a^\sigma$. Hence $C_u^\sigma\vect u_{\mathcal P}^\sigma=C_u^\sigma M^\sigma\vect a^\sigma$: replacing the patch values by the values of $p_u^\sigma$ at the patch nodes does not change the constrained coefficients.
  \item \emph{Imposing the trace and flux of $p_u^\sigma$ returns $p_u^\sigma$.} Since the rows of $E^\sigma$ are orthonormal and the columns of $Z^\sigma$ form an orthonormal basis of its null space, $(E^\sigma)^{\mathsf T}E^\sigma=I_{n_b}-Z^\sigma(Z^\sigma)^{\mathsf T}$. Moreover, $H^\sigma Z^\sigma=Z^\sigma-Z^\sigma(M^\sigma Z^\sigma)^\dagger M^\sigma Z^\sigma=0$ because $(M^\sigma Z^\sigma)^\dagger M^\sigma Z^\sigma=I_{n_b-2}$. With step~1, these identities give $C_u^\sigma\vect u_{\mathcal P}^\sigma+H^\sigma(E^\sigma)^{\mathsf T}E^\sigma\vect a^\sigma=C_u^\sigma M^\sigma\vect a^\sigma+H^\sigma\vect a^\sigma=\vect a^\sigma$.
  \item \emph{Split the imposed data into the values of $p_u^\sigma$ and a flux mismatch.} By \eqnref{eq:p2-trace-stable-map}, the two rows of $E^\sigma$ applied to $\vect a^\sigma$ give $p_u^\sigma(\vect 0)=\hat u^\sigma$ and $-\ntrue\cdot\nabla_{\vect\xi}p_u^\sigma(\vect 0)=(h/k^\sigma)\hat q_h^\sigma$, that is, $E^\sigma\vect a^\sigma=\Lambda^\sigma[\hat u^\sigma,\ \hat q_h^\sigma]^{\mathsf T}$. Therefore $\Lambda^\sigma[\hat u^\sigma,\ \lambda_h]^{\mathsf T}=E^\sigma\vect a^\sigma+[0,\ (h/k^\sigma)(\lambda_h-\hat q_h^\sigma)]^{\mathsf T}$. Substituting this split into \eqnref{eq:constrained-p2-coefficient-map}, with $C_z^\sigma=H^\sigma(E^\sigma)^{\mathsf T}\Lambda^\sigma$, and applying step~2 to the first part yields \eqnref{eq:constrained-as-unconstrained-correction}.
\end{enumerate}
To obtain the corresponding surrogate flux, we multiply \eqnref{eq:constrained-as-unconstrained-correction} on the left by the surrogate-flux row $(\vect s^\sigma)^{\mathsf T}$ from \eqnref{eq:surrogate-flux-selector}. The factor multiplying $\lambda_h-\hat q_h^\sigma$ is $(\vect s^\sigma)^{\mathsf T}H^\sigma(E^\sigma)^{\mathsf T}[0,\ h/k^\sigma]^{\mathsf T}$, which is the second entry of $(\vect s^\sigma)^{\mathsf T}C_z^\sigma$ and hence equals $w_{q,\lambda}^\sigma$ in \eqnref{eq:constrained-flux-weight-maps}. Thus,
\begin{equation}
  \surflux^\sigma
  =
  \hat{\surflux}^\sigma
  +
  w_{q,\lambda}^\sigma\left(\lambda_h-\hat q_h^\sigma\right),
  \label{eq:surrogate-flux-correction-form}
\end{equation}
where $\hat{\surflux}^\sigma\coloneqq(\vect s^\sigma)^{\mathsf T}\vect a^\sigma$ is the surrogate flux evaluated at $M_s$ from the unconstrained polynomial $p_u^\sigma$. \eqnref{eq:surrogate-flux-correction-form} separates the roles of the two fits. The unconstrained fit alone determines $\hat{\surflux}^\sigma$. The constrained fit changes the surrogate flux only when the shared flux $\lambda_h$ differs from the recovered true-normal flux $\hat q_h^\sigma$, and the dimensionless weight $w_{q,\lambda}^\sigma$ converts this mismatch at $x_{\G}$ into a change of the flux on the surrogate facet at $M_s$. Two consequences follow. First, if $\lambda_h=\hat q_h^\sigma$, as for the piecewise-quadratic fields in \propref{prop:quadratic-reproduction}, the constrained fit leaves the surrogate flux unchanged. Second, $|w_{q,\lambda}^\sigma|$ measures how strongly a flux mismatch is amplified on the surrogate facet, which is why the amplification guard \eqnref{eq:reconstruction-amplification-guard} includes this term. The implementation still evaluates the weights in \eqnref{eq:constrained-flux-weight-maps}; \eqnref{eq:surrogate-flux-correction-form} is an equivalent representation that explains what they do.

With the conductivity weights $\omega^\pm$ from \eqnref{eq:weighted-flux-parameters}, define
\begin{equation}
  L^-\coloneqq(1-S_F)\omega^-\vect w_n^- + S_F c_{\mathrm{gap}}\vect w_u^-,
  \qquad
  L^+\coloneqq(1-S_F)\omega^+\vect w_n^+ - S_F c_{\mathrm{gap}}\vect w_u^+,
  \label{eq:composed-lambda-maps}
\end{equation}
so that $\lambda_h=L^-\vect u_{\mathcal P}^-+L^+\vect u_{\mathcal P}^++S_F q_0$, substituting $\hat u^\sigma=\vect w_u^\sigma\vect u_{\mathcal P}^\sigma$ and $\lambda_h$ into \eqnref{eq:surrogate-flux-linear-map} yields the composed bulk-to-flux coefficients in \eqnref{eq:surrogate-flux-bulk-map}:
\begin{equation}
  \vect c_{\sigma,\eta}=\delta_{\sigma\eta}\left(\vect w_q^\sigma+w_{q,\hat u}^\sigma\vect w_u^\sigma\right)+w_{q,\lambda}^\sigma L^\eta
  \quad(\sigma,\eta\in\{-,+\}),
  \qquad
  c_{\sigma,0}=S_F w_{q,\lambda}^\sigma,
  \label{eq:composed-bulk-to-flux-coeffs}
\end{equation}
where $\delta_{\sigma\eta}$ is the Kronecker delta. This completes the explicit coefficient assembly of $\Phi$ and $\vect r_q$ in \eqnref{eq:stacked-surrogate-flux-map}.

\subsection{Closed-form verification family}
\label{app:quadratic-patch-test}

To verify \propref{prop:quadratic-reproduction} numerically on arbitrarily oriented grids, we construct an explicit family of piecewise-linear and piecewise-quadratic solutions across a planar interface $\G=\{x\in\R^d:\eta(x)=0\}$ (a line in two dimensions or a plane in three dimensions). Let $\ntrue$ be the unit normal pointing from $\Om^-$ to $\Om^+$, let $x_0\in\G$ be a reference point, and let $\vect t\perp\ntrue$ be a unit tangent vector, defining the signed normal coordinate $\eta(x)\coloneqq(x-x_0)\cdot\ntrue$ and tangential coordinate $t(x)\coloneqq(x-x_0)\cdot\vect t$. For conductivities $k^-,k^+>0$, constant shared flux $\lambda_0\in\R$, and constant flux offset $q_0\in\R$, we define the two test states ($\sigma\in\{-,+\}$) by
\begin{equation}
  \bar u^\sigma(x)
  \coloneqq
  \begin{cases}
    u_0^\sigma - \dfrac{\lambda_0}{k^\sigma}\eta(x), & \text{linear state } (\bar f^\sigma=0), \\[8pt]
    u_0^\sigma - \dfrac{\lambda_0}{k^\sigma}\eta(x) + \alpha^\sigma \eta(x)^2 + \zeta_1 t(x) + \zeta_2 t(x)^2, & \text{quadratic state } \big(\bar f^\sigma = -2k^\sigma(\alpha^\sigma+\zeta_2)\big),
  \end{cases}
  \label{eq:quadratic-patch-test-family}
\end{equation}
with the constant jump chosen as $u_0^- - u_0^+ = (\lambda_0 - q_0)/c_{\mathrm{gap}}$, where $\alpha^-,\alpha^+\in\R$ are grainwise normal curvatures and $\zeta_1,\zeta_2\in\R$ are shared tangential coefficients.

On $\G$ ($\eta(x)=0$), the normal quadratic term $\alpha^\sigma\eta^2$ and its normal derivative $2\alpha^\sigma\eta$ both vanish, whereas the tangential terms $\zeta_1 t+\zeta_2 t^2$ match on both sides and cancel in $\ljump{\bar u}$. Both states therefore satisfy $-k^\sigma\nabla\bar u^\sigma\cdot\ntrue=\lambda_0$ and $c_{\mathrm{gap}}\ljump{\bar u}+q_0=\lambda_0$ at every point of $\G$ for arbitrary $k^-\neq k^+$ and $\alpha^-\neq\alpha^+$, including the zero-flux-offset case $q_0=0$ (where $u_0^--u_0^+=\lambda_0/c_{\mathrm{gap}}$). Within each grain, $-\nabla\cdot(k^\sigma\nabla\bar u^\sigma)=\bar f^\sigma$ holds with the constant source listed in \eqnref{eq:quadratic-patch-test-family}.

\begin{table}[!htbp]
\centering
\caption{Machine-precision verification of \propref{prop:quadratic-reproduction} on the oblique planar states in \eqnref{eq:quadratic-patch-test-family} in two and three dimensions (\appendixref{app:quadratic-patch-test}). Two-dimensional cases use $[0,1]^2$ at $n=32$ with $\ntrue=(\cos 37^\circ,\sin 37^\circ)$, $\vect t=(-\sin 37^\circ,\cos 37^\circ)$, $x_0=(0.513,0.487)$, and $(k^-,k^+)=(0.7,3.1)$; three-dimensional cases use $[0,1]^3$ at $n=10$ with $\ntrue=(1,0.43,-0.29)/\lVert(1,0.43,-0.29)\rVert_2$, $\vect t=(-0.43,1,0)/\lVert(-0.43,1,0)\rVert_2$, $x_0=(0.513,0.487,0.509)$, and $k^\pm=1.7$. All cases set $\lambda_0=1.35$ and $u_0^+=0.8$, with $(\alpha^-,\alpha^+,\zeta_1,\zeta_2)=(0.9,-0.35,0.6,-0.45)$ for the quadratic states. Against exact nodal samples $I_h u$, $E_{\mathrm{res}}\coloneqq h^2\lVert A_{\mathrm{SIM}}I_h u-\vect b_{\mathrm{SIM}}\rVert_\infty$ is the scaled maximum residual, $\lVert\vect u_{\mathrm{direct}}-I_h u\rVert_\infty$ is the maximum nodal error of a direct sparse solve of $A_{\mathrm{SIM}}\vect u_{\mathrm{direct}}=\vect b_{\mathrm{SIM}}$, and $\lVert\vect u_{\mathrm{Woodbury}}-I_h u\rVert_\infty$ and the $\mathcal C$ applications column give the maximum nodal error and the number of exact capacitance-operator applications, including one post-solve residual check, of FFT--Woodbury SIM at relative tolerance $10^{-13}$. Every residual and error remains at floating-point roundoff.}
\label{tab:quadratic-patch-test}
\small
\begin{filecontents*}{table_quadratic_patch_test.csv}
dim,state,cgap,q0,facets,res_scaled,err_direct,err_woodbury,gmres_mv
2,Linear,$0.5$,$0$,55,1.795632e-15,2.353673e-14,3.597123e-14,18
2,Linear,$8$,$0$,55,1.085058e-15,3.996803e-15,1.310063e-14,16
2,Linear,$10^4$,$0$,55,2.116186e-14,4.773959e-15,1.543210e-14,22
2,Linear,$8$,$-0.45$,55,1.516634e-15,4.662937e-15,1.376677e-14,16
2,Quadratic,$8$,$0$,55,1.964249e-15,3.774758e-15,1.365574e-14,16
2,Quadratic,$8$,$-0.45$,55,2.272596e-15,3.774758e-15,1.443290e-14,16
3,Linear,$8$,$0$,146,2.836713e-15,1.887379e-15,5.551115e-15,26
3,Quadratic,$8$,$0$,146,4.507505e-15,1.776357e-15,4.773959e-15,26
\end{filecontents*}
\pgfplotstabletypeset[
  col sep=comma,
  columns={dim,state,cgap,q0,facets,res_scaled,err_direct,err_woodbury,gmres_mv},
  columns/dim/.style={column name={$d$},string type,column type={c}},
  columns/state/.style={column name={State},string type,column type={l}},
  columns/cgap/.style={column name={$c_{\mathrm{gap}}$},string type,column type={r}},
  columns/q0/.style={column name={$q_0$},string type,column type={r}},
  columns/facets/.style={column name={$|\cutfaces|$},fixed,precision=0},
  columns/res_scaled/.style={column name={$E_{\mathrm{res}}$},sci,sci zerofill,precision=2},
  columns/err_direct/.style={column name={\shortstack{Direct solve\\$\lVert\vect u_{\mathrm{direct}}-I_h u\rVert_\infty$}},sci,sci zerofill,precision=2},
  columns/err_woodbury/.style={column name={\shortstack{FFT--Woodbury\\$\lVert\vect u_{\mathrm{Woodbury}}-I_h u\rVert_\infty$}},sci,sci zerofill,precision=2},
  columns/gmres_mv/.style={column name={$\mathcal C$ applications},fixed,precision=0},
  every head row/.style={before row=\toprule,after row=\midrule},
  every last row/.style={after row=\bottomrule},
]{table_quadratic_patch_test.csv}
\end{table}

\tabref{tab:quadratic-patch-test} evaluates \eqnref{eq:quadratic-patch-test-family} in double-precision floating-point arithmetic across soft, moderate, and stiff Robin conductances, zero and nonzero flux offsets, heterogeneous conductivities, and oblique two- and three-dimensional interfaces. Multiplying the pointwise residual $A_{\mathrm{SIM}}I_h u-\vect b_{\mathrm{SIM}}$ by $h^2$ removes the $1/h^2$ Laplacian scaling so that $E_{\mathrm{res}}$ has the scale of the field. Across all eight configurations, $E_{\mathrm{res}}$ and the direct-solve error remain at $10^{-15}$--$10^{-14}$. The FFT--Woodbury nodal error, which also contains the algebraic error of GMRES stopped at relative reduced-residual tolerance $10^{-13}$, remains between $5\times10^{-15}$ and $4\times10^{-14}$ after 16--26 operator applications; the tolerance controls the reduced residual, not this error. These results confirm that the two-stage patch reconstruction, conductivity-weighted Robin flux \eqnref{eq:weighted-flux}, diagonal row scaling, and Woodbury reduced solve reproduce piecewise-quadratic fields to within roundoff in implementation; accuracy outside $\mathbb P_2$ is evaluated separately by the non-polynomial convergence studies in \secref{sec:results}.

\clearpage
\section{Parameter and blending-regime sensitivity} \label{app:parameter-sensitivity}
\setcounter{figure}{0}
\setcounter{table}{0}

We first vary the penalty factor $\gamma_\lambda$ to test the fixed empirical value $\gamma_\lambda=5$ used in the main results: \appendixref{app:penalty-sensitivity} measures how the errors depend on $\gamma_\lambda$ inside the tested range, and \appendixref{app:penalty-limits} locates where the solves leave this range. We then vary $c_{\mathrm{gap}}/\beta_F$ to test the transition between the two terms in \eqnref{eq:weighted-flux}. The observations here are limited to the tested geometries, coefficients, and grid resolutions and do not establish optimal or universally stable parameter bounds.

\subsection{Sensitivity to the flux-penalty factor} \label{app:penalty-sensitivity}

We vary $\gamma_\lambda\in\{0.5,1,2,5,8,10,20\}$ with all other inputs fixed. The two-dimensional test uses the zero-flux-offset bicrystal from \secref{sec:res-homogeneous} ($n=64$, $k^-=0.4$, $k^+=4$, $c_{\mathrm{gap}}=10$). The three-dimensional test uses the planar bicrystal from \secref{sec:res-three-dimensional} ($n=8$, $k=1$, $c_{\mathrm{gap}}=8$). For both cases, we report $E_{L^2}$ normalized by its minimum sampled value and the number of applications of $\mathcal C$. For the three-dimensional system, we also assess operator conditioning after eliminating outer Dirichlet boundary nodes ($P\in\partial\Om_h$). Restricting $A_{\mathrm{SIM}}$ and the reference Laplacian $A_{\mathrm{FFT}}$ ($k=1$) to interior nodes yields $A_{\mathrm{SIM},\mathrm{int},\mathrm{int}}$ and the symmetric positive-definite matrix $A_{\mathrm{FFT},\mathrm{int},\mathrm{int}} = L_E L_E^{\mathsf T}$. We then form the energy-scaled operator $A_{\mathrm{scaled}}\coloneqq L_E^{-1}A_{\mathrm{SIM},\mathrm{int},\mathrm{int}}L_E^{-\mathsf T}$ and report its minimum singular value $\sigma_{\min,E}$ and condition number $\kappa_E\coloneqq\sigma_{\max,E}/\sigma_{\min,E}$.

\begin{table}[!htbp]
\centering
\caption{Penalty-factor results for the two-dimensional zero-flux-offset bicrystal at $n=64$ and the three-dimensional planar bicrystal at $n=8$ (\appendixref{app:penalty-sensitivity}). Each error is divided by the smallest error in its sweep; $\sigma_{\min,E}$ and $\kappa_E$ are reported for the three-dimensional system. All solves converged.}
\label{tab:penalty-sensitivity}
\small
\setlength{\tabcolsep}{3.5pt}
\begin{filecontents*}{penalty_sensitivity.csv}
gamma,l2_2d,l2_ratio_2d,gmres_2d,l2_3d,l2_ratio_3d,sigma_min_3d,condition_3d,gmres_3d
0.5,1.0119626457438512e-05,1.0000000000000000,13,1.0896147253271555e-02,1.0000000000000000,2.673204550828274e-01,3.8650123633091686,22
1.0,1.192465286381286e-05,1.1783757889878689,15,1.1681837690117497e-02,1.0721089993621236,3.4699563254934496e-01,2.9482450302436063,20
2.0,1.3356789130126972e-05,1.3198895235925817,14,1.2721356741097171e-02,1.1675096115135777,3.4769555820720943e-01,2.9570983736920950,20
5.0,1.4332746898442655e-05,1.4163316164607296,14,1.3665549634934993e-02,1.2541634503729682,3.4576310741505334e-01,3.0109804266313860,20
8.0,1.4588009339289050e-05,1.4415599574940740,14,1.3952547052838560e-02,1.2805035507882702,3.4472121066662016e-01,3.0384879833530003,20
10.0,1.4674015497941349e-05,1.4500529943675277,14,1.4053700095673149e-02,1.2897900892700228,3.4429878739312647e-01,3.0501543536664877,20
20.0,1.4847362736503746e-05,1.4671868407502537,14,1.4265017511904820e-02,1.3091599828478346,3.4331916688993150e-01,3.0792338679753970,20
\end{filecontents*}
\pgfplotstabletypeset[
  col sep=comma,
  columns={gamma,l2_ratio_2d,gmres_2d,l2_ratio_3d,sigma_min_3d,condition_3d,gmres_3d},
  columns/gamma/.style={column name={$\gamma_\lambda$},fixed,precision=1},
  columns/l2_ratio_2d/.style={column name={$E_{L^2}/E_{L^2,\min}$},fixed,zerofill,precision=2},
  columns/gmres_2d/.style={column name={$\mathcal C$ applications},fixed,precision=0},
  columns/l2_ratio_3d/.style={column name={$E_{L^2}/E_{L^2,\min}$},fixed,zerofill,precision=2},
  columns/sigma_min_3d/.style={column name={$\sigma_{\min,E}$},fixed,zerofill,precision=3},
  columns/condition_3d/.style={column name={$\kappa_E$},fixed,zerofill,precision=2},
  columns/gmres_3d/.style={column name={$\mathcal C$ applications},fixed,precision=0},
  every head row/.style={
    before row={%
      \toprule
      & \multicolumn{2}{c}{Two-dimensional} & \multicolumn{4}{c}{Three-dimensional} \\
      \cmidrule(lr){2-3} \cmidrule(lr){4-7}
    },
    after row=\midrule
  },
  every last row/.style={after row=\bottomrule},
]{penalty_sensitivity.csv}
\end{table}

\begin{figure}[!htbp]
\centering
\begin{subfigure}[t]{0.49\linewidth}
\centering
\begin{tikzpicture}
\begin{axis}[
  width=\linewidth,height=0.72\linewidth,
  xmode=log,log basis x=10,
  xlabel={$\gamma_\lambda$},ylabel={$E_{L^2}/E_{L^2,\min}$},
  xmin=0.4,xmax=25,ymin=0.95,ymax=1.55,
  grid=both,legend pos=south east,legend cell align=left]
\addplot+[blue,thick,mark=*] table[x=gamma,y=l2_ratio_2d,col sep=comma] {penalty_sensitivity.csv};
\addlegendentry{Two-dimensional}
\addplot+[red!75!black,thick,mark=square*] table[x=gamma,y=l2_ratio_3d,col sep=comma] {penalty_sensitivity.csv};
\addlegendentry{Three-dimensional}
\addplot[penaltyMark,very thick,dashed,forget plot] coordinates {(5,0.95) (5,1.55)};
\node[anchor=north east,font=\footnotesize,text=penaltyMark,fill=white,inner sep=1pt] at (axis cs:4.6,1.54) {$\gamma_\lambda=5$};
\end{axis}
\end{tikzpicture}
\caption{Error relative to the smallest sampled error.}
\label{subfig:penalty-sensitivity-error}
\end{subfigure}
\hfill
\begin{subfigure}[t]{0.49\linewidth}
\centering
\begin{tikzpicture}
\begin{axis}[
  width=\linewidth,height=0.72\linewidth,
  xmode=log,log basis x=10,
  xlabel={$\gamma_\lambda$},ylabel={three-dimensional $\kappa_E$},
  xmin=0.4,xmax=25,ymin=2.7,ymax=4.0,
  grid=both]
\addplot+[blue,thick,mark=*] table[x=gamma,y=condition_3d,col sep=comma] {penalty_sensitivity.csv};
\addplot[penaltyMark,very thick,dashed,forget plot] coordinates {(5,2.7) (5,4.0)};
\node[anchor=north east,font=\footnotesize,text=penaltyMark,fill=white,inner sep=1pt] at (axis cs:4.6,3.98) {$\gamma_\lambda=5$};
\end{axis}
\end{tikzpicture}
\caption{Energy-scaled condition number in three dimensions.}
\label{subfig:penalty-sensitivity-condition}
\end{subfigure}
\caption{Effect of the flux-penalty factor on the two- and three-dimensional bicrystal tests (\appendixref{app:penalty-sensitivity}). Panel~(a) compares each error with the smallest error in its seven-value sweep. Panel~(b) reports the energy-scaled condition number of the three-dimensional condensed operator. The labeled orange dashed line marks the value $\gamma_\lambda=5$ used throughout the main results.}
\label{fig:penalty-sensitivity}
\end{figure}
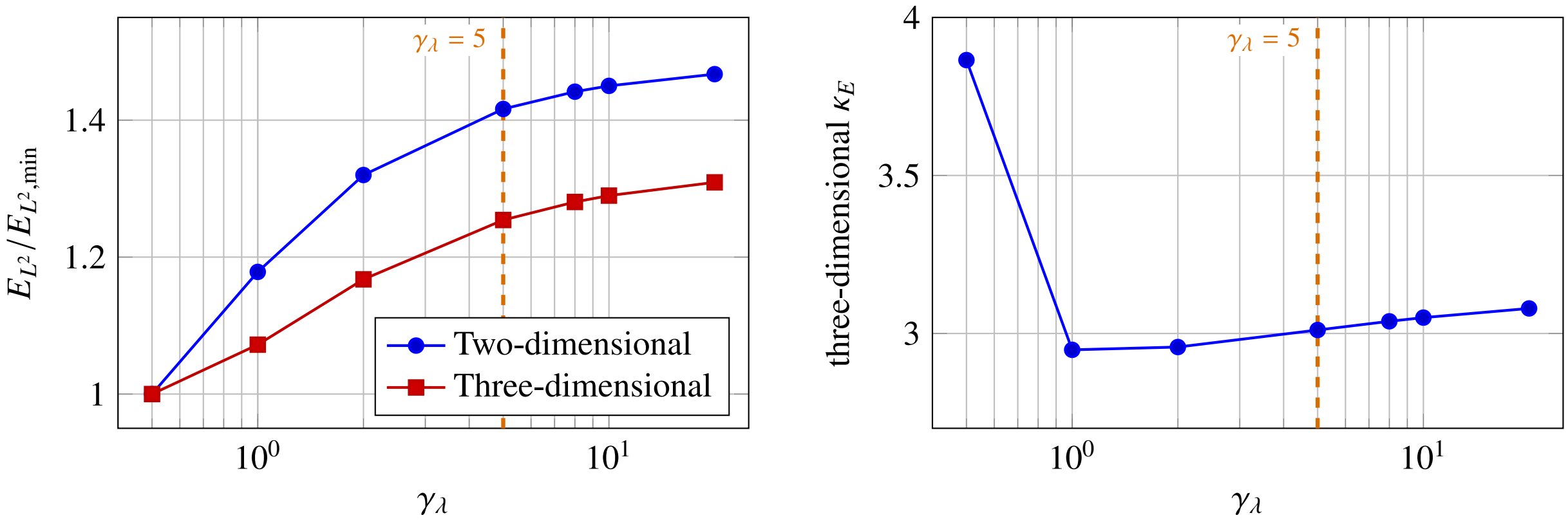

\tabref{tab:penalty-sensitivity} and \figref{fig:penalty-sensitivity} give the nodal errors and the number of applications of $\mathcal C$ for the two fixed grids. At $\gamma_\lambda=5$, the nodal errors are approximately 1.42 and 1.25 times their respective sampled minima in two and three dimensions, and the solves require 14 and 20 applications of $\mathcal C$, respectively. Across the seven sampled penalty factors, the count ranges from 13 to 15 in two dimensions and from 20 to 22 in three dimensions. On the three-dimensional grid, the energy-scaled condition number at $\gamma_\lambda=5$ is 3.01, within $2.2\%$ of its sampled minimum.

A single grid cannot show whether this dependence on $\gamma_\lambda$ persists under refinement. We therefore repeat the two-dimensional sweep for $\gamma_\lambda\in\{0.5,1,2,5,10,20\}$ on $n\in\{32,64,128,256\}$ for two problems: the zero-flux-offset bicrystal above ($k^-=0.4$, $k^+=4$, $c_{\mathrm{gap}}=10$) and the nine-grain prescribed-source polycrystal from \secref{sec:res-polycrystal} ($k_g\in[0.4,5.0]$, $c_{\mathrm{gap}}=10$). All solves use quadratic reconstruction and the production FFT--Woodbury solve at relative tolerance $10^{-10}$. On each grid, we divide $E_{L^2}$ from \eqnref{eq:discrete-l2-error} by the smallest of the six sampled errors on that grid, so a ratio of one marks the best sampled $\gamma_\lambda$ on that grid. We also report the observed order $p$ from \eqnref{eq:observed-order} between $n=128$ and $n=256$ for each $\gamma_\lambda$.

\begin{table}[!htbp]
\centering
\caption{Dependence of the nodal error on the flux-penalty factor under grid refinement for the zero-flux-offset bicrystal and the nine-grain prescribed-source polycrystal, both with $c_{\mathrm{gap}}=10$ (\appendixref{app:penalty-sensitivity}). On each grid $n$, $E_{L^2}$ is divided by the smallest of the six sampled errors on that grid; $p$ is the observed order from \eqnref{eq:observed-order} between $n=128$ and $n=256$. All solves converged.}
\label{tab:penalty-refinement}
\small
\setlength{\tabcolsep}{3.2pt}
\begin{filecontents*}{penalty_refinement.csv}
gamma,bi_32,bi_64,bi_128,bi_256,bi_order,nine_32,nine_64,nine_128,nine_256,nine_order
0.5,1.0,1.0,1.0,1.0,1.9803776837480198,1.6258558866504684,1.1105041512618474,1.026712199678524,1.0,1.9381724122255828
1.0,1.366951072985508,1.1783688769507445,1.083703881766185,1.0402939134913014,2.0393570934467045,1.1466102200042716,1.0139854156965151,1.0,1.0042663920652335,1.893998569574673
2.0,1.7281234865463944,1.3198895420007284,1.1397870552621523,1.0641538331257225,2.0794352761037933,1.0204728666961864,1.0,1.0008844965075905,1.0090144940516341,1.8884691758822187
5.0,1.9713892093470358,1.4163316164607296,1.1772730833412068,1.0795687995763938,2.105371506805694,1.0,1.0032587891479317,1.0059630073744055,1.0126830540420841,1.8905351176345877
10.0,2.055697727786457,1.4500550548637194,1.1903503067529777,1.0848827838660908,2.1142247136067502,1.003360214207749,1.0062731878923792,1.0084007940682929,1.0140407149703923,1.892094159331299
20.0,2.0983866878281208,1.4671848609184654,1.1969928613017962,1.0875720115083156,2.1186813025963946,1.0069739477249424,1.0081373455428286,1.0097576015802694,1.014744636756512,1.8930328713438125
\end{filecontents*}
\pgfplotstabletypeset[
  col sep=comma,
  columns={gamma,bi_32,bi_64,bi_128,bi_256,bi_order,nine_32,nine_64,nine_128,nine_256,nine_order},
  columns/gamma/.style={column name={$\gamma_\lambda$},fixed,precision=1},
  columns/bi_32/.style={column name={$32$},fixed,zerofill,precision=3},
  columns/bi_64/.style={column name={$64$},fixed,zerofill,precision=3},
  columns/bi_128/.style={column name={$128$},fixed,zerofill,precision=3},
  columns/bi_256/.style={column name={$256$},fixed,zerofill,precision=3},
  columns/bi_order/.style={column name={$p$},fixed,zerofill,precision=2},
  columns/nine_32/.style={column name={$32$},fixed,zerofill,precision=3},
  columns/nine_64/.style={column name={$64$},fixed,zerofill,precision=3},
  columns/nine_128/.style={column name={$128$},fixed,zerofill,precision=3},
  columns/nine_256/.style={column name={$256$},fixed,zerofill,precision=3},
  columns/nine_order/.style={column name={$p$},fixed,zerofill,precision=2},
  every head row/.style={
    before row={%
      \toprule
      & \multicolumn{5}{c}{Bicrystal: $E_{L^2}/E_{L^2,\min}$ at $n$} & \multicolumn{5}{c}{Nine-grain: $E_{L^2}/E_{L^2,\min}$ at $n$} \\
      \cmidrule(lr){2-6} \cmidrule(lr){7-11}
    },
    after row=\midrule
  },
  every last row/.style={after row=\bottomrule},
]{penalty_refinement.csv}
\end{table}

\begin{figure}[!htbp]
\centering
\begin{subfigure}[t]{0.49\linewidth}
\centering
\begin{tikzpicture}
\begin{axis}[
  width=\linewidth,height=0.72\linewidth,
  xmode=log,log basis x=10,
  xlabel={$\gamma_\lambda$},ylabel={$E_{L^2}/E_{L^2,\min}$},
  xmin=0.4,xmax=25,ymin=0.95,ymax=2.2,
  grid=both,legend cell align=left,
  legend style={at={(0.5,1.03)},anchor=south,legend columns=-1,font=\scriptsize,/tikz/every even column/.append style={column sep=4pt}}]
\addplot[blue!40,thick,mark=*] table[x=gamma,y=bi_32,col sep=comma] {penalty_refinement.csv};
\addlegendentry{$n=32$}
\addplot[blue!60,thick,mark=square*] table[x=gamma,y=bi_64,col sep=comma] {penalty_refinement.csv};
\addlegendentry{$n=64$}
\addplot[blue!80!black,thick,mark=triangle*] table[x=gamma,y=bi_128,col sep=comma] {penalty_refinement.csv};
\addlegendentry{$n=128$}
\addplot[blue!50!black,thick,mark=diamond*] table[x=gamma,y=bi_256,col sep=comma] {penalty_refinement.csv};
\addlegendentry{$n=256$}
\addplot[penaltyMark,very thick,dashed,forget plot] coordinates {(5,0.95) (5,2.2)};
\node[anchor=north east,font=\footnotesize,text=penaltyMark,fill=white,inner sep=1pt] at (axis cs:4.6,2.19) {$\gamma_\lambda=5$};
\end{axis}
\end{tikzpicture}
\caption{Zero-flux-offset bicrystal.}
\label{subfig:penalty-refinement-bicrystal}
\end{subfigure}
\hfill
\begin{subfigure}[t]{0.49\linewidth}
\centering
\begin{tikzpicture}
\begin{axis}[
  width=\linewidth,height=0.72\linewidth,
  xmode=log,log basis x=10,
  xlabel={$\gamma_\lambda$},ylabel={$E_{L^2}/E_{L^2,\min}$},
  xmin=0.4,xmax=25,ymin=0.95,ymax=1.7,
  grid=both,legend cell align=left,
  legend style={at={(0.5,1.03)},anchor=south,legend columns=-1,font=\scriptsize,/tikz/every even column/.append style={column sep=4pt}}]
\addplot[red!40,thick,mark=*] table[x=gamma,y=nine_32,col sep=comma] {penalty_refinement.csv};
\addlegendentry{$n=32$}
\addplot[red!60,thick,mark=square*] table[x=gamma,y=nine_64,col sep=comma] {penalty_refinement.csv};
\addlegendentry{$n=64$}
\addplot[red!80!black,thick,mark=triangle*] table[x=gamma,y=nine_128,col sep=comma] {penalty_refinement.csv};
\addlegendentry{$n=128$}
\addplot[red!50!black,thick,mark=diamond*] table[x=gamma,y=nine_256,col sep=comma] {penalty_refinement.csv};
\addlegendentry{$n=256$}
\addplot[penaltyMark,very thick,dashed,forget plot] coordinates {(5,0.95) (5,1.7)};
\node[anchor=north east,font=\footnotesize,text=penaltyMark,fill=white,inner sep=1pt] at (axis cs:4.6,1.69) {$\gamma_\lambda=5$};
\end{axis}
\end{tikzpicture}
\caption{Nine-grain prescribed-source polycrystal.}
\label{subfig:penalty-refinement-polycrystal}
\end{subfigure}
\caption{Dependence of the nodal error on the flux-penalty factor under grid refinement, both problems with $c_{\mathrm{gap}}=10$ (\appendixref{app:penalty-sensitivity}). Each curve divides $E_{L^2}$ on one grid by the smallest of the six sampled errors on that grid. Panel~(a) shows the zero-flux-offset bicrystal and panel~(b) the nine-grain prescribed-source polycrystal. The labeled orange dashed line marks $\gamma_\lambda=5$. On both problems, the curves flatten toward one as $n$ increases, so the choice of $\gamma_\lambda$ in this range affects the error less on finer grids.}
\label{fig:penalty-refinement}
\end{figure}
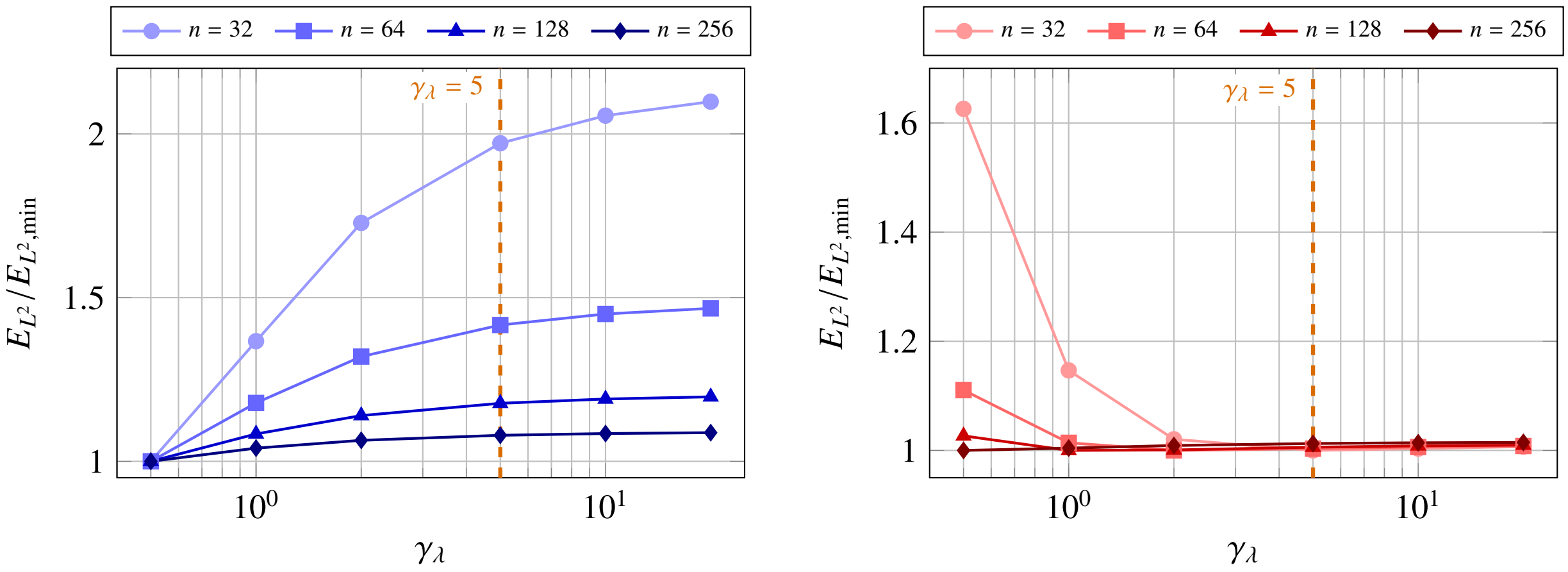

\tabref{tab:penalty-refinement} and \figref{fig:penalty-refinement} show that the spread of the error over $\gamma_\lambda\in[0.5,20]$ shrinks under refinement on both problems. For the bicrystal, the largest ratio decreases from 2.10 at $n=32$ to 1.47, 1.20, and 1.09 at $n=64$, 128, and 256; at $\gamma_\lambda=5$ the ratio decreases from 1.97 to 1.08. The excess over one decreases by a factor of approximately 2.3 per refinement. For the nine-grain polycrystal, the largest ratio decreases from 1.63 at $n=32$ to 1.015 at $n=256$, and the ratio at $\gamma_\lambda=5$ stays within 1.013 for $n\ge 64$. The best sampled value differs between the problems and moves with $n$: it is $\gamma_\lambda=0.5$ on every bicrystal grid, whereas for the nine-grain problem it moves from $\gamma_\lambda=5$ at $n=32$ to $\gamma_\lambda=0.5$ at $n=256$. The observed orders between $n=128$ and $n=256$ lie between 1.98 and 2.12 for the bicrystal and between 1.89 and 1.94 for the nine-grain problem for every sampled $\gamma_\lambda$.

The consistency identity \eqnref{eq:lambda-consistency-identity} explains this behavior. Both $\langle\hat q_h\rangle_F$ and $c_{\mathrm{gap}}J_h+q_0$ are consistent estimates of $\lambda$, and $\gamma_\lambda$ changes only the weight $S_F$ that blends them. For fixed finite $c_{\mathrm{gap}}$, the weight on the flux average satisfies $1-S_F\le c_{\mathrm{gap}}h/(\gamma_\lambda k_F)$ (\secref{sec:consistency}), so $S_F\to1$ under refinement for every $\gamma_\lambda>0$ and the two estimates contribute in the same proportion regardless of $\gamma_\lambda$. The $\gamma_\lambda$-dependent part of the error therefore decreases faster than the error itself, which agrees with the observed reduction of the excess ratio by a factor of approximately 2.3 per refinement. On a fixed grid, which end of the range gives the smaller error depends on which of the two estimates is more accurate for the problem at hand, which is why the best sampled $\gamma_\lambda$ differs between the bicrystal and the polycrystal.

For moderate cohesive stiffness, the error does not single out a preferred $\gamma_\lambda$ within $[0.5,20]$: every sampled value retains the same observed order, and the remaining differences shrink under refinement. The choice of $\gamma_\lambda$ is therefore determined by the limits at which the coupling weakens or the assembled matrix degrades, which \appendixref{app:penalty-limits} locates.

\subsection{Limits of the flux-penalty factor} \label{app:penalty-limits}

This subsection locates the values of $\gamma_\lambda$ below which the interface coupling weakens and above which the assembled matrix degrades, and it tests whether these limits depend on the cohesive stiffness. We use the zero-flux-offset bicrystal from \secref{sec:res-homogeneous} ($k^-=0.4$, $k^+=4$, $q_0=0$) with $c_{\mathrm{gap}}\in\{10,10^4,10^6\}$ and thirteen values of $\gamma_\lambda$ between 0.05 and 100, listed in \tabref{tab:penalty-limits-spectrum}; each $c_{\mathrm{gap}}$ value uses its corresponding exact solution. At $n=64$, $c_{\mathrm{gap}}h/k_F\approx0.21$, $215$, and $2.15\times10^4$. Because $c_{\mathrm{gap}}/\beta_F=c_{\mathrm{gap}}h/(\gamma_\lambda k_F)$, the case $c_{\mathrm{gap}}=10$ has $c_{\mathrm{gap}}/\beta_F\le0.43$ for $\gamma_\lambda\ge0.5$ and lies toward the compliant regime of \eqnref{eq:weighted-flux-limits}, whereas $c_{\mathrm{gap}}=10^4$ and $10^6$ have $c_{\mathrm{gap}}/\beta_F\ge43$ for $\gamma_\lambda\le5$ and lie in the stiff regime. At $n=64$, we form the energy-scaled operator $A_{\mathrm{scaled}}$ defined in \appendixref{app:penalty-sensitivity}, now with the two-dimensional base operator $A_{\mathrm{FFT}}$ ($k_{\mathrm{ref}}=0.4$) as reference, by dense Cholesky factorization. We report its smallest singular value $\sigma_{\min,E}$ and the smallest real part $\mu_{\min,E}$ of its eigenvalues. A negative $\mu_{\min,E}$ means that an eigenvalue has crossed into the left half-plane. At $n=256$, we solve each case with the production FFT--Woodbury solve at relative tolerance $10^{-10}$ and report the number of applications of $\mathcal C$ and $E_{L^2}$ divided by its smallest value over the thirteen sampled $\gamma_\lambda$ for that $c_{\mathrm{gap}}$. Every solve reached the tolerance without a failed patch fit.

\begin{table}[!htbp]
\centering
\caption{Energy-scaled spectrum of the condensed operator for the zero-flux-offset bicrystal at $n=64$ as the flux-penalty factor varies, for one compliant and two stiff interfaces (\appendixref{app:penalty-limits}). $\sigma_{\min,E}$ is the smallest singular value and $\mu_{\min,E}$ the smallest real part of the eigenvalues of $A_{\mathrm{scaled}}$. \textcolor{green!42!black}{Green:} $\sigma_{\min,E}\ge0.15$ or $\mu_{\min,E}\ge0.37$, values attained by the stiff cases on the plateau. \textcolor{red!75!black}{Red:} small singular values ($\sigma_{\min,E}<0.01$) or an eigenvalue in the left half-plane ($\mu_{\min,E}<0$).}
\label{tab:penalty-limits-spectrum}
\small
\setlength{\tabcolsep}{4pt}
\begin{filecontents*}{penalty_limits.csv}
gamma,sigma_c10,min_real_c10,gmres_c10,l2_ratio_c10,sigma_c1e4,min_real_c1e4,gmres_c1e4,l2_ratio_c1e4,sigma_c1e6,min_real_c1e6,gmres_c1e6,l2_ratio_c1e6
0.05,0.028216035566992755,0.03534639709018883,22,2.0045142751105427,0.02839510306767169,0.03908846368750748,21,2.9406725302583534,0.02839504970520246,0.0390930752824257,21,2.944980170118168
0.1,0.050190475806324936,0.059243976537181324,23,1.1603623729841583,0.05720315003111191,0.0781878936840945,15,1.6789212267051692,0.05721066333897702,0.07821487328264252,15,1.6814752572578986
0.2,0.07818373068964443,0.08941941096020317,24,1.0,0.10835591273042562,0.15656763611996888,13,1.1958943476557558,0.10839729999177299,0.15669316754527277,13,1.1976148937486608
0.5,0.10735958389404537,0.12837006902986822,22,1.054952556522151,0.15987292351841412,0.3750471595004695,12,1.0434328873298255,0.15991801952084664,0.37546854389312817,12,1.0446672166214284
1.0,0.11879012335014046,0.1498839766514484,22,1.0974607235720817,0.16651436311271398,0.4701959842278895,12,1.0247861773333309,0.1665275893214646,0.47036112564557386,12,1.0257565322128288
2.0,0.12454236210602676,0.16345881754103314,22,1.1226318067888272,0.1668206532635979,0.4648701759552185,13,1.016096205458691,0.16681350045014307,0.46484408386423604,13,1.0166043306290813
5.0,0.1279547211531868,0.17278403377389884,22,1.1388938650546663,0.16476655996969874,0.3980321219185158,15,1.0,0.1646397412246645,0.39545618499599117,15,1.0
10.0,0.12908147800185127,0.17611931985600066,22,1.1444998663664006,0.0885199565741521,0.26227376214856335,19,1.0090100854863537,0.08112932767505311,0.25010263864066323,23,1.0446572894319148
15.0,0.12945565792411365,0.1772581345230908,22,1.1463887016381369,0.027020770480731874,0.12306251270266866,27,1.1430348284622023,0.01899876238586274,0.09463442991845236,42,1.9980373563051086
20.0,0.12964247052842312,0.17783274195624474,22,1.1473368739426357,0.0014056578442422883,-0.012509569410182086,41,1.8927060412944268,0.000674231769022762,-0.06325164807832978,101,2.883606135336887
30.0,0.12982909417979038,0.17841085490414987,22,1.148287539955648,0.0064044034250839025,-0.2694424453707587,101,3.185367020839172,0.008557717461155396,-0.3815611682793953,112,1.1555286208992162
50.0,0.1299782550236487,0.17887588901033383,22,1.1490498662159356,0.005480714393663029,-0.7280691554701164,105,1.2730459641490108,0.00036347816954956707,-1.0209758714479256,270,255648.7084389503
100.0,0.1300900440992565,0.17922615841429151,22,1.1496226529610867,0.0008571497357185024,-1.6229097440202753,126,1.0172085008157743,0.00029369866208311826,-2.618876868872455,266,249430.398509782
\end{filecontents*}
\pgfplotstabletypeset[
  col sep=comma,
  columns={gamma,sigma_c10,min_real_c10,sigma_c1e4,min_real_c1e4,sigma_c1e6,min_real_c1e6},
  columns/gamma/.style={column name={$\gamma_\lambda$},fixed,precision=2},
  columns/sigma_c10/.style={column name={$\sigma_{\min,E}$},sci,sci zerofill,precision=2,penalty cell colors={>=0.15}{<0.01}},
  columns/min_real_c10/.style={column name={$\mu_{\min,E}$},fixed,zerofill,precision=3,penalty cell colors={>=0.37}{<0}},
  columns/sigma_c1e4/.style={column name={$\sigma_{\min,E}$},sci,sci zerofill,precision=2,penalty cell colors={>=0.15}{<0.01}},
  columns/min_real_c1e4/.style={column name={$\mu_{\min,E}$},fixed,zerofill,precision=3,penalty cell colors={>=0.37}{<0}},
  columns/sigma_c1e6/.style={column name={$\sigma_{\min,E}$},sci,sci zerofill,precision=2,penalty cell colors={>=0.15}{<0.01}},
  columns/min_real_c1e6/.style={column name={$\mu_{\min,E}$},fixed,zerofill,precision=3,penalty cell colors={>=0.37}{<0}},
  every head row/.style={
    before row={%
      \toprule
      & \multicolumn{2}{c}{$c_{\mathrm{gap}}=10$} & \multicolumn{2}{c}{$c_{\mathrm{gap}}=10^4$} & \multicolumn{2}{c}{$c_{\mathrm{gap}}=10^6$} \\
      \cmidrule(lr){2-3} \cmidrule(lr){4-5} \cmidrule(lr){6-7}
    },
    after row=\midrule
  },
  every last row/.style={after row=\bottomrule},
]{penalty_limits.csv}
\end{table}

\begin{table}[!htbp]
\centering
\caption{Solver work and nodal error for the zero-flux-offset bicrystal at $n=256$ as the flux-penalty factor varies, for one compliant and two stiff interfaces (\appendixref{app:penalty-limits}). $\mathcal C$ applications count applications of the exact capacitance operator at relative tolerance $10^{-10}$; $E_{L^2}$ is divided by its smallest value over the thirteen sampled $\gamma_\lambda$ for the same $c_{\mathrm{gap}}$. All solves reached the tolerance. \textcolor{green!42!black}{Green:} at most 15 applications in the work columns or an error within $14\%$ of the sampled minimum in the error columns. \textcolor{red!75!black}{Red:} at least 41 applications or an error ratio above $10^5$, respectively.}
\label{tab:penalty-limits-solve}
\small
\setlength{\tabcolsep}{4pt}
\pgfplotstabletypeset[
  col sep=comma,
  columns={gamma,gmres_c10,l2_ratio_c10,gmres_c1e4,l2_ratio_c1e4,gmres_c1e6,l2_ratio_c1e6},
  columns/gamma/.style={column name={$\gamma_\lambda$},fixed,precision=2},
  columns/gmres_c10/.style={column name={$\mathcal C$ appl.},fixed,precision=0,penalty cell colors={<=15}{>=41}},
  columns/l2_ratio_c10/.style={column name={$E_{L^2}/E_{L^2,\min}$},std,zerofill,precision=3,penalty cell colors={<=1.14}{>100000}},
  columns/gmres_c1e4/.style={column name={$\mathcal C$ appl.},fixed,precision=0,penalty cell colors={<=15}{>=41}},
  columns/l2_ratio_c1e4/.style={column name={$E_{L^2}/E_{L^2,\min}$},std,zerofill,precision=3,penalty cell colors={<=1.14}{>100000}},
  columns/gmres_c1e6/.style={column name={$\mathcal C$ appl.},fixed,precision=0,penalty cell colors={<=15}{>=41}},
  columns/l2_ratio_c1e6/.style={column name={$E_{L^2}/E_{L^2,\min}$},std,zerofill,precision=3,penalty cell colors={<=1.14}{>100000}},
  every head row/.style={
    before row={%
      \toprule
      & \multicolumn{2}{c}{$c_{\mathrm{gap}}=10$} & \multicolumn{2}{c}{$c_{\mathrm{gap}}=10^4$} & \multicolumn{2}{c}{$c_{\mathrm{gap}}=10^6$} \\
      \cmidrule(lr){2-3} \cmidrule(lr){4-5} \cmidrule(lr){6-7}
    },
    after row=\midrule
  },
  every last row/.style={after row=\bottomrule},
]{penalty_limits.csv}
\end{table}

\begin{figure}[!htbp]
\centering
\pgfplotslegendfromname{penaltylimitslegend}\par\smallskip
\begin{subfigure}[t]{0.49\linewidth}
\centering
\begin{tikzpicture}
\begin{axis}[width=\linewidth,height=0.72\linewidth,xmode=log,log basis x=10,xmin=0.035,xmax=140,xlabel={$\gamma_\lambda$},grid=major,ymode=log,ymin=1e-4,ymax=1,ylabel={$\sigma_{\min,E}$ ($n=64$)},
  legend columns=-1,legend to name=penaltylimitslegend,
  legend style={font=\scriptsize,/tikz/every even column/.append style={column sep=6pt}}]
\fill[green!22!white] (axis cs:0.38,0.134) rectangle (axis cs:6.4,0.21);
\fill[red!18!white] (axis cs:17,0.00020) rectangle (axis cs:123,0.011);
\addplot[black!65,thick,mark=*] table[x=gamma,y=sigma_c10,col sep=comma] {penalty_limits.csv};
\addlegendentry{$c_{\mathrm{gap}}=10$}
\addplot[blue!70!black,thick,mark=square*] table[x=gamma,y=sigma_c1e4,col sep=comma] {penalty_limits.csv};
\addlegendentry{$c_{\mathrm{gap}}=10^4$}
\addplot[violet,thick,mark=triangle*] table[x=gamma,y=sigma_c1e6,col sep=comma] {penalty_limits.csv};
\addlegendentry{$c_{\mathrm{gap}}=10^6$}
\addplot[black!55,thick,densely dotted,forget plot] coordinates {(0.5,1e-4) (0.5,1)};
\addplot[penaltyMark,very thick,dashed,forget plot] coordinates {(5,1e-4) (5,1)};
\addplot[black!55,thick,densely dotted,forget plot] coordinates {(10,1e-4) (10,1)};
\node[anchor=north east,font=\footnotesize,text=penaltyMark,fill=white,inner sep=1pt] at (axis cs:4.6,0.95) {$\gamma_\lambda=5$};
\end{axis}
\end{tikzpicture}
\caption{Smallest energy-scaled singular value.}
\label{subfig:penalty-limits-sigma}
\end{subfigure}
\hfill
\begin{subfigure}[t]{0.49\linewidth}
\centering
\begin{tikzpicture}
\begin{axis}[width=\linewidth,height=0.72\linewidth,xmode=log,log basis x=10,xmin=0.035,xmax=140,xlabel={$\gamma_\lambda$},grid=major,ymin=-2.8,ymax=1.0,ylabel={$\mu_{\min,E}$ ($n=64$)}]
\fill[green!22!white] (axis cs:0.38,0.29) rectangle (axis cs:6.4,0.56);
\fill[red!18!white] (axis cs:17,-2.75) rectangle (axis cs:123,0);
\addplot[black!65,thick,mark=*] table[x=gamma,y=min_real_c10,col sep=comma] {penalty_limits.csv};
\addplot[blue!70!black,thick,mark=square*] table[x=gamma,y=min_real_c1e4,col sep=comma] {penalty_limits.csv};
\addplot[violet,thick,mark=triangle*] table[x=gamma,y=min_real_c1e6,col sep=comma] {penalty_limits.csv};
\addplot[gray,thin,forget plot] coordinates {(0.035,0) (140,0)};
\addplot[black!55,thick,densely dotted,forget plot] coordinates {(0.5,-2.8) (0.5,1.0)};
\addplot[penaltyMark,very thick,dashed,forget plot] coordinates {(5,-2.8) (5,1.0)};
\addplot[black!55,thick,densely dotted,forget plot] coordinates {(10,-2.8) (10,1.0)};
\node[anchor=north east,font=\footnotesize,text=penaltyMark,fill=white,inner sep=1pt] at (axis cs:4.6,0.98) {$\gamma_\lambda=5$};
\end{axis}
\end{tikzpicture}
\caption{Smallest real part of the eigenvalues.}
\label{subfig:penalty-limits-eigenvalue}
\end{subfigure}

\medskip
\begin{subfigure}[t]{0.49\linewidth}
\centering
\begin{tikzpicture}
\begin{axis}[width=\linewidth,height=0.72\linewidth,xmode=log,log basis x=10,xmin=0.035,xmax=140,xlabel={$\gamma_\lambda$},grid=major,ymode=log,ymin=8,ymax=400,ylabel={$\mathcal C$ applications ($n=256$)}]
\fill[green!22!white] (axis cs:0.38,9.5) rectangle (axis cs:6.4,18);
\fill[red!18!white] (axis cs:17,33) rectangle (axis cs:123,340);
\addplot[black!65,thick,mark=*] table[x=gamma,y=gmres_c10,col sep=comma] {penalty_limits.csv};
\addplot[blue!70!black,thick,mark=square*] table[x=gamma,y=gmres_c1e4,col sep=comma] {penalty_limits.csv};
\addplot[violet,thick,mark=triangle*] table[x=gamma,y=gmres_c1e6,col sep=comma] {penalty_limits.csv};
\addplot[black!55,thick,densely dotted,forget plot] coordinates {(0.5,8) (0.5,400)};
\addplot[penaltyMark,very thick,dashed,forget plot] coordinates {(5,8) (5,400)};
\addplot[black!55,thick,densely dotted,forget plot] coordinates {(10,8) (10,400)};
\node[anchor=north east,font=\footnotesize,text=penaltyMark,fill=white,inner sep=1pt] at (axis cs:4.6,380) {$\gamma_\lambda=5$};
\end{axis}
\end{tikzpicture}
\caption{Applications of the exact capacitance operator.}
\label{subfig:penalty-limits-work}
\end{subfigure}
\hfill
\begin{subfigure}[t]{0.49\linewidth}
\centering
\begin{tikzpicture}
\begin{axis}[width=\linewidth,height=0.72\linewidth,xmode=log,log basis x=10,xmin=0.035,xmax=140,xlabel={$\gamma_\lambda$},grid=major,ymode=log,ymin=0.7,ymax=1e6,ylabel={$E_{L^2}/E_{L^2,\min}$ ($n=256$)}]
\fill[green!22!white] (axis cs:0.38,0.71) rectangle (axis cs:6.4,1.65);
\fill[red!18!white] (axis cs:41,1.55e5) rectangle (axis cs:123,4.2e5);
\addplot[black!65,thick,mark=*] table[x=gamma,y=l2_ratio_c10,col sep=comma] {penalty_limits.csv};
\addplot[blue!70!black,thick,mark=square*] table[x=gamma,y=l2_ratio_c1e4,col sep=comma] {penalty_limits.csv};
\addplot[violet,thick,mark=triangle*] table[x=gamma,y=l2_ratio_c1e6,col sep=comma] {penalty_limits.csv};
\addplot[black!55,thick,densely dotted,forget plot] coordinates {(0.5,0.7) (0.5,1e6)};
\addplot[penaltyMark,very thick,dashed,forget plot] coordinates {(5,0.7) (5,1e6)};
\addplot[black!55,thick,densely dotted,forget plot] coordinates {(10,0.7) (10,1e6)};
\node[anchor=north east,font=\footnotesize,text=penaltyMark,fill=white,inner sep=1pt] at (axis cs:4.6,7e5) {$\gamma_\lambda=5$};
\end{axis}
\end{tikzpicture}
\caption{Error relative to the smallest sampled error.}
\label{subfig:penalty-limits-error}
\end{subfigure}
\caption{Limits of the flux-penalty factor for the zero-flux-offset bicrystal with one compliant ($c_{\mathrm{gap}}=10$) and two stiff ($c_{\mathrm{gap}}=10^4,10^6$) interfaces (\appendixref{app:penalty-limits}). \textcolor{green!42!black}{Green:} at $\gamma_\lambda=0.5,1,2,5$, both stiff interfaces have a smallest energy-scaled singular value near $0.16$ in~(a) and a positive minimum eigenvalue real part in~(b) ($n=64$). At $n=256$, the same cases require 12--15 applications of $\mathcal C$ in~(c), and all three cases lie within $14\%$ of their respective minimum sampled nodal errors in~(d). \textcolor{red!75!black}{Red:} for the stiff cases at sampled penalties from $20$ to $100$ in~(a)--(c), $\sigma_{\min,E}<0.01$, $\mu_{\min,E}<0$, and the solves require 41--270 applications. The red box in~(d) marks the two largest error ratios, both about $2.5\times10^5$, at $c_{\mathrm{gap}}=10^6$ and $\gamma_\lambda=50,100$. The orange dashed line marks the adopted $\gamma_\lambda=5$.}
\label{fig:penalty-limits}
\end{figure}
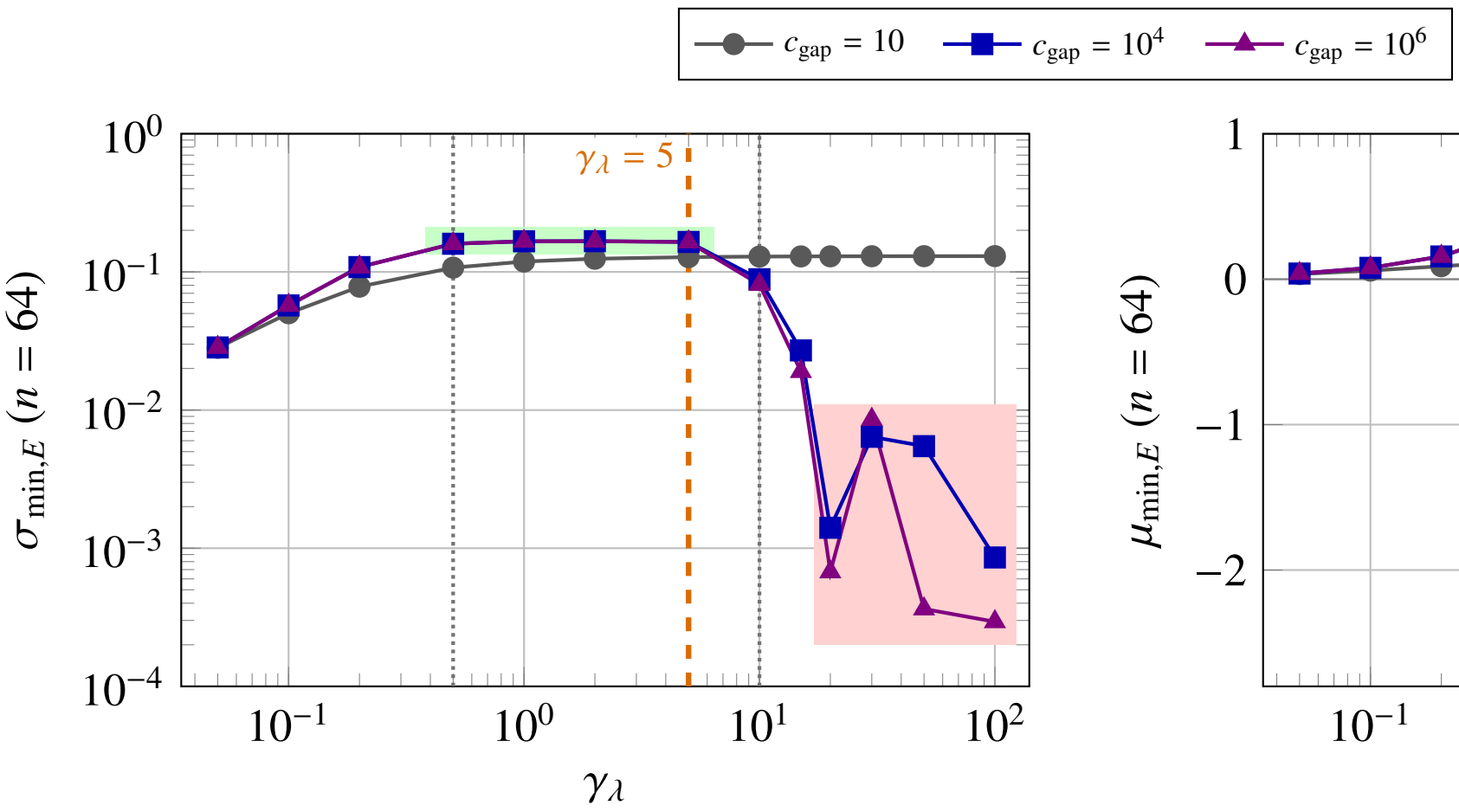
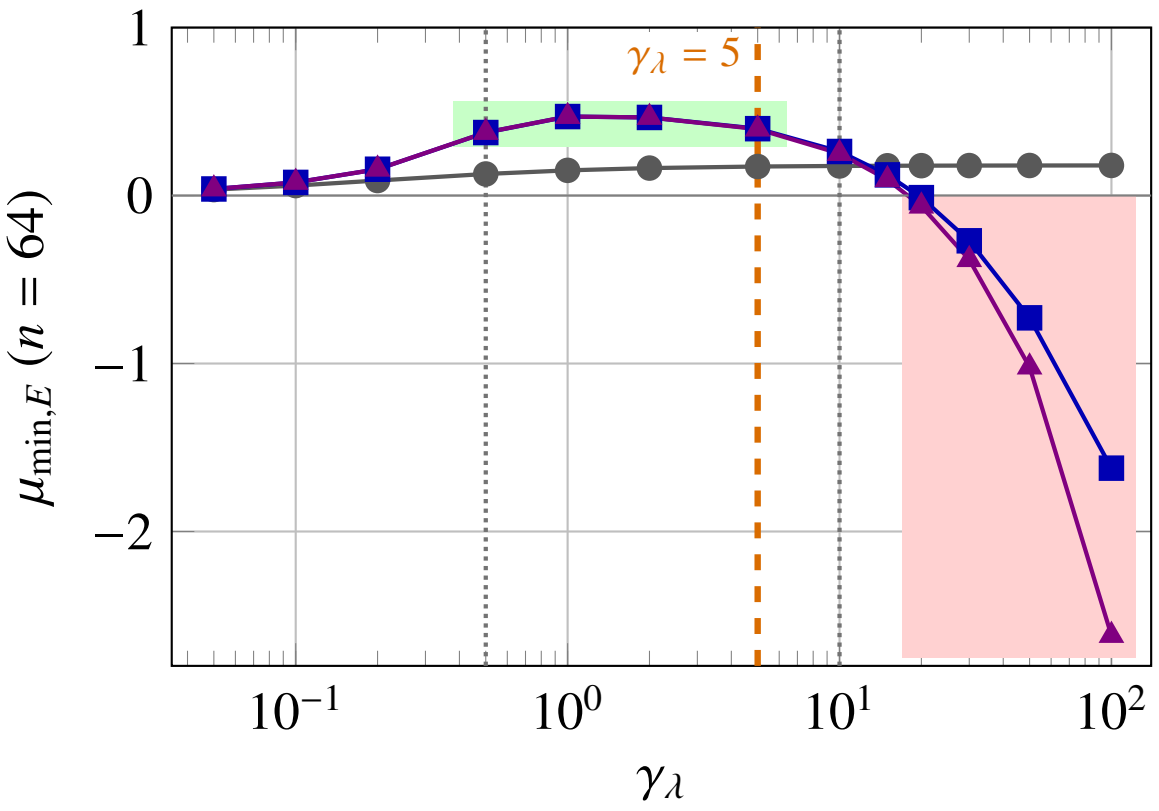
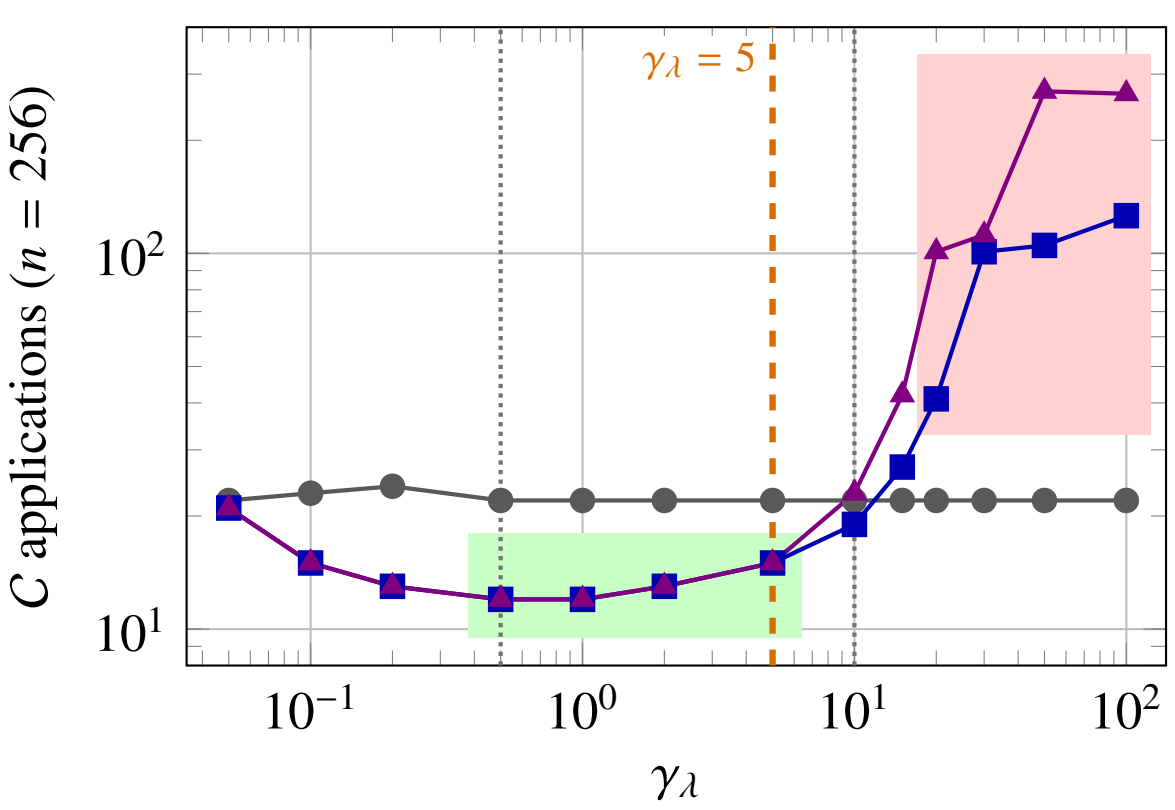
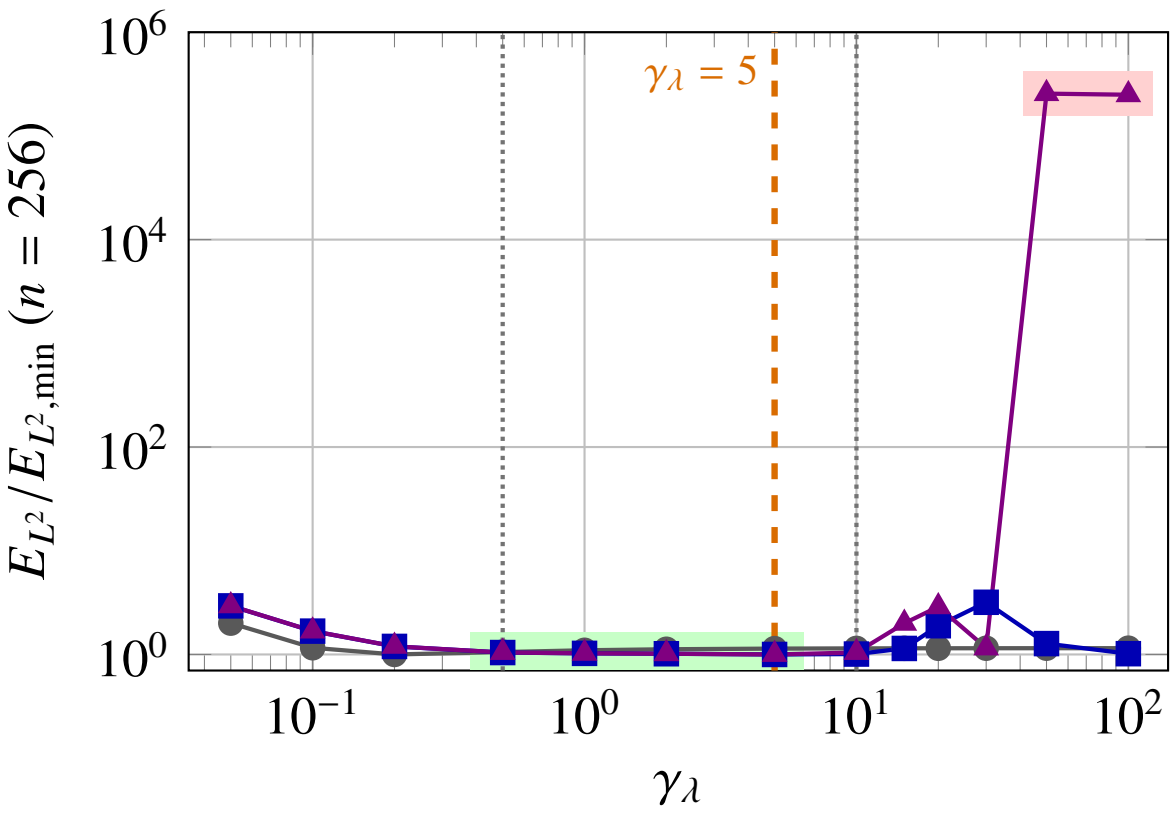

\tabref{tab:penalty-limits-spectrum}, \tabref{tab:penalty-limits-solve}, and \figref{fig:penalty-limits} show three ranges of $\gamma_\lambda$:
\begin{itemize}[leftmargin=*,itemsep=2pt,topsep=3pt]
  \item \textbf{Plateau ($0.5\le\gamma_\lambda\le5$):} $\sigma_{\min,E}$ lies between 0.107 and 0.128 for $c_{\mathrm{gap}}=10$ and between 0.160 and 0.167 for the two stiff interfaces, and $\mu_{\min,E}\ge0.128$ and $\mu_{\min,E}\ge0.375$, respectively. The solves require 22 applications of $\mathcal C$ for $c_{\mathrm{gap}}=10$ and 12--15 for the stiff interfaces. The error stays within $14\%$ of its sampled minimum for $c_{\mathrm{gap}}=10$ and within $4.5\%$ for the stiff interfaces, for which the minimum occurs at $\gamma_\lambda=5$.
  \item \textbf{Below the plateau ($\gamma_\lambda<0.5$):} $\sigma_{\min,E}$ decreases for every $c_{\mathrm{gap}}$ and reaches $0.028$ at $\gamma_\lambda=0.05$ for all three. The error at $\gamma_\lambda=0.05$ is 2.00 times its sampled minimum for $c_{\mathrm{gap}}=10$ and 2.94 times for the stiff interfaces, and the stiff solves require 21 applications of $\mathcal C$ instead of 12.
  \item \textbf{Above the plateau ($\gamma_\lambda\ge10$):} For $c_{\mathrm{gap}}=10$, all four quantities remain flat up to $\gamma_\lambda=100$: $\sigma_{\min,E}$ increases to 0.130, the solves require 22 applications of $\mathcal C$, and the error ratio stays between 1.14 and 1.15. For the stiff interfaces, $\sigma_{\min,E}$ falls to about half of its plateau value at $\gamma_\lambda=10$ (0.089 and 0.081), and $\mu_{\min,E}$ decreases from about 0.40 at $\gamma_\lambda=5$ to 0.26 and 0.25. Between $\gamma_\lambda=15$ and $20$, $\mu_{\min,E}$ becomes negative, $\sigma_{\min,E}$ drops below $1.5\times10^{-3}$, and the solves require 41 and 101 applications of $\mathcal C$ at $\gamma_\lambda=20$. For larger $\gamma_\lambda$, $\mu_{\min,E}$ decreases to $-1.62$ and $-2.62$ at $\gamma_\lambda=100$, the solves require 101--270 applications, and the error no longer varies systematically: for $c_{\mathrm{gap}}=10^6$ at $\gamma_\lambda\ge50$ it exceeds its sampled minimum by a factor of $2.5\times10^5$.
\end{itemize}
The onset for the stiff interfaces appears in the same range of $\gamma_\lambda$ at $n=64$ and $n=256$, consistent with the scaling $\beta_F=\gamma_\lambda k_F/h$, which already accounts for the grid spacing.

The weighted flux \eqnref{eq:weighted-flux-jump-form} explains both limits through the jump coefficient $S_Fc_{\mathrm{gap}}$, the only term that couples $\lambda_h$ to the trace difference $J_h$. At the lower limit, \eqnref{eq:stiff-limit-weight} gives $S_Fc_{\mathrm{gap}}\le\beta_F=\gamma_\lambda k_F/h$, so the jump coefficient vanishes as $\gamma_\lambda\to0$ for every $c_{\mathrm{gap}}$ and $\lambda_h$ approaches $\langle\hat q_h\rangle_F$. The flux average contains no information about the Robin law, so the discrete system loses the equation that determines the interface jump, and $\sigma_{\min,E}$ decreases toward zero. At $\gamma_\lambda=0.05$ and $n=64$, $\beta_F\approx2.3$ is smaller than every sampled $c_{\mathrm{gap}}$, so the jump coefficient is close to $\beta_F$ in all three cases, which is why $\sigma_{\min,E}$ coincides for all three. At the upper limit, the two regimes differ. For $c_{\mathrm{gap}}=10$, $S_Fc_{\mathrm{gap}}\le c_{\mathrm{gap}}$ bounds the jump coefficient independently of $\gamma_\lambda$, so increasing $\gamma_\lambda$ only moves $S_F$ toward one and the operator does not degrade. For $c_{\mathrm{gap}}\gg\beta_F$, by contrast, $S_Fc_{\mathrm{gap}}\approx\beta_F$, so the jump term $\beta_F(J_h+q_0/c_{\mathrm{gap}})$ grows linearly with $\gamma_\lambda$. The traces in $J_h$ are extrapolated from the one-sided quadratic patch fits, whose weights generally take both signs, so the rows of $A_{\mathrm{FV}}$ near the interface can contain positive off-diagonal entries and fail to be diagonally dominant (\secref{sec:consistency}). Hence, this term is not guaranteed to shift the spectrum toward the right half-plane. The observed $\mu_{\min,E}$ decreases approximately linearly in $\gamma_\lambda$ for $\gamma_\lambda\ge10$, which agrees with a term proportional to $\gamma_\lambda$ that contributes eigenvalues with negative real parts. Once such an eigenvalue crosses zero, the operator passes close to singularity, which explains the collapse of $\sigma_{\min,E}$, the increase in GMRES work, and the uncontrolled error.

The bicrystal data support several choices of $\gamma_\lambda$. At $n=256$, both stiff interfaces attain their smallest sampled nodal $L^2$ error at $\gamma_\lambda=5$ (\tabref{tab:penalty-limits-solve}). At $\gamma_\lambda=2$, the errors are only $1.6$--$1.7\%$ larger and both solves require 13 applications of $\mathcal C$, compared with 15 at $\gamma_\lambda=5$. For $c_{\mathrm{gap}}=10$ on the same grid, reducing $\gamma_\lambda$ from $5$ to $2$ slightly decreases the error, with 22 applications in both cases. We use $\gamma_\lambda=5$ as a common empirical choice across the main results. The small differences between $2$ and $5$ on this grid leave room to choose either value, whereas the increase in solver work at larger penalties is substantial for the stiff interfaces (\figref{subfig:penalty-limits-work}).

\subsection{Response across interface Robin regimes} \label{app:stiffness-regimes}

We use the zero-flux-offset bicrystal from \secref{sec:res-homogeneous} at $n=128$, with $k^-=0.4$, $k^+=4$, $\gamma_\lambda=5$, and $q_0=0$. Here $\beta_F=465.45$ on every interface facet. Varying $c_{\mathrm{gap}}$ from 0.1 to 1000 gives $c_{\mathrm{gap}}/\beta_F\in[2.15\times10^{-4},2.15]$ and $S_F\in[0.318,1.000]$. This range covers the transition between the two terms in \eqnref{eq:weighted-flux}. Each $c_{\mathrm{gap}}$ value uses its corresponding exact solution.

\begin{table}[!htbp]
\centering
\caption{Response of the zero-flux-offset bicrystal at $n=128$ as $c_{\mathrm{gap}}/\beta_F$ varies (\appendixref{app:stiffness-regimes}). Here $\beta_F=465.45$ on every interface facet, and each $c_{\mathrm{gap}}$ value has a different exact solution. All solves converged.}
\label{tab:stiffness-regimes}
\begin{filecontents*}{stiffness_regime_sensitivity.csv}
c_gap,beta,chi,S,l2_error,h1_error,gmres_matvecs
0.1,465.4545454545455,0.00021484375,0.9997852023979222,2.0582340344255295e-05,1.3992707724467816e-04,23
1.0,465.4545454545455,0.00214843750,0.9978561683882284,4.5892689851560540e-06,4.3997901906114224e-05,22
10.0,465.4545454545455,0.02148437500,0.9789674952198852,3.0610122361308072e-06,2.4248251866563178e-05,17
100.0,465.4545454545455,0.21484375000,0.8231511254019293,2.6231270705218670e-06,1.8934678792537030e-05,13
1000.0,465.4545454545455,2.14843750000,0.3176178660049628,2.5016974237999042e-06,2.1035441665439420e-05,16
\end{filecontents*}
\pgfplotstabletypeset[
  col sep=comma,
  columns={c_gap,chi,S,l2_error,h1_error,gmres_matvecs},
  columns/c_gap/.style={column name={$c_{\mathrm{gap}}$},fixed,precision=1},
  columns/chi/.style={column name={$c_{\mathrm{gap}}/\beta_F$},sci,sci zerofill,precision=2},
  columns/S/.style={column name={$S_F$},fixed,zerofill,precision=3},
  columns/l2_error/.style={column name={$E_{L^2}$},sci,sci zerofill,precision=2},
  columns/h1_error/.style={column name={$\EHone$},sci,sci zerofill,precision=2},
  columns/gmres_matvecs/.style={column name={$\mathcal C$ applications},fixed,precision=0},
  every head row/.style={before row=\toprule,after row=\midrule},
  every last row/.style={after row=\bottomrule},
]{stiffness_regime_sensitivity.csv}
\end{table}

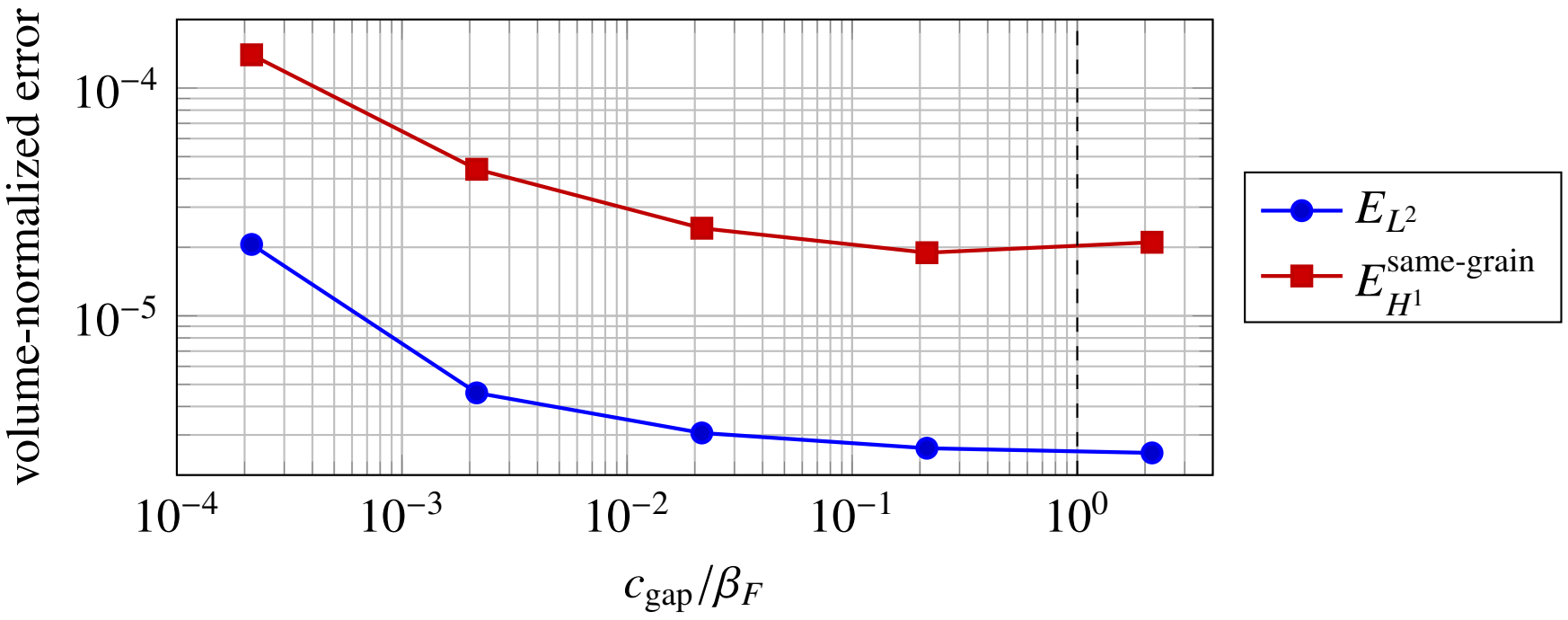
\begin{figure}[!htbp]
\centering
\begin{tikzpicture}
\begin{axis}[
  width=0.56\linewidth,height=0.30\linewidth,
  xmode=log,log basis x=10,ymode=log,log basis y=10,
  xlabel={$c_{\mathrm{gap}}/\beta_F$},ylabel={volume-normalized error},
  xmin=1e-4,xmax=4,ymin=2e-6,ymax=2e-4,
  grid=both,legend style={at={(1.03,0.5)},anchor=west},legend cell align=left]
\addplot+[blue,thick,mark=*] table[x=chi,y=l2_error,col sep=comma] {stiffness_regime_sensitivity.csv};
\addlegendentry{$E_{L^2}$}
\addplot+[red!75!black,thick,mark=square*] table[x=chi,y=h1_error,col sep=comma] {stiffness_regime_sensitivity.csv};
\addlegendentry{$\EHone$}
\addplot+[black,dashed,mark=none] coordinates {(1,2e-6) (1,2e-4)};
\end{axis}
\end{tikzpicture}
\caption{Volume-normalized errors for the zero-flux-offset bicrystal at $n=128$ as $c_{\mathrm{gap}}/\beta_F$ varies (\appendixref{app:stiffness-regimes}). Each point uses the exact solution for that $c_{\mathrm{gap}}$ value. The dashed line marks $c_{\mathrm{gap}}=\beta_F$, where the two weights in \eqnref{eq:weighted-flux} are equal. All cases reach the $10^{-10}$ residual tolerance with 13--23 applications of $\mathcal C$.}
\label{fig:stiffness-regimes}
\end{figure}

\tabref{tab:stiffness-regimes} and \figref{fig:stiffness-regimes} show that all five cases reach the $10^{-10}$ residual tolerance with 13--23 applications of $\mathcal C$. The errors remain below $2.1\times10^{-5}$ in $E_{L^2}$ and $1.4\times10^{-4}$ in $\EHone$. Because the exact solution changes with $c_{\mathrm{gap}}$, these errors should not be used to rank the physical $c_{\mathrm{gap}}$ values. They show that the same formula works across the sampled transition.

\clearpage
\section{Two-sided surrogate-flux difference under grid refinement} \label{app:flux-balance-diagnostic}
\setcounter{figure}{0}
\setcounter{table}{0}

In a conventional finite-volume scheme, the two cells that share a facet use the same facet flux, so summing the cell balances cancels every interior flux. In the present method, each cross-grain surrogate facet $\tF\in\cutfaces$ carries two fluxes: $\surflux^-_{\tF}$ enters the balance of $P^-$, and $\surflux^+_{\tF}$ enters the balance of $P^+$. Both are evaluated at $M_s$ along the Cartesian-facet normal $\tn$, but they are reconstructed from separate grainwise patches. This appendix asks how their difference behaves under grid refinement and what controls it. We first split the difference into a part set by the exact solution and a part set by the reconstruction, then give an example in which the difference does not decrease, and finally measure it for two periodic problems in which the exact part vanishes.

For a cross-grain facet with endpoints $P^\sigma$ in grain $g^\sigma$, $\sigma\in\{-,+\}$, let $\bar{\vect q}^\sigma\coloneqq-k^\sigma\nabla\bar u_{g^\sigma}$ denote the extended flux vector of grain $g^\sigma$, and let $\bar q^\sigma\coloneqq\bar{\vect q}^\sigma(M_s)\cdot\tn$ denote the exact surrogate flux that $\surflux^\sigma$ approximates in \propref{prop:local-approx}. Adding and subtracting $\bar q^\sigma$ splits the two-sided difference into an exact part and the two one-sided errors:
\begin{equation}
  \surflux^-_{\tF}-\surflux^+_{\tF}
  =
  \underbrace{\left(\bar q^--\bar q^+\right)}_{\text{exact part}}
  +\left(\surflux^-_{\tF}-\bar q^-\right)
  -\left(\surflux^+_{\tF}-\bar q^+\right).
  \label{eq:surrogate-difference-split}
\end{equation}
For exact nodal samples, \propref{prop:local-approx} bounds each one-sided error by $\bigO(h^2)$. The exact part, in contrast, is a property of the solution and the facet orientation, not of the reconstruction. The flux equilibrium \eqnref{eq:model-flux-equilibrium} fixes only the true-normal component, $(\bar{\vect q}^--\bar{\vect q}^+)(x_{\G})\cdot\ntrue=0$, whereas the Cartesian-facet normal $\tn$ generally has a component along the interface. Because $M_s-x_{\G}=\bigO(h)$ by \conditionref{cond:separation} in \assumpref{assump:resolved}, the exact part satisfies
\begin{equation}
  \bar q^--\bar q^+
  =
  \left(\bar{\vect q}^--\bar{\vect q}^+\right)(x_{\G})\cdot\left(\tn-(\ntrue\cdot\tn)\ntrue\right)+\bigO(h).
  \label{eq:exact-surrogate-difference}
\end{equation}
The leading term is the projection of the tangential flux jump at $x_{\G}$ onto the Cartesian-facet normal $\tn$. For $k^-=k^+=k$, this projection equals $-k\,\gradGamma\ljump{u}\cdot\tn$. It vanishes when the tangential flux is continuous or when its jump is perpendicular to $\tn$. For an oblique interface, refinement reduces the offset $M_s-x_{\G}$, but the projected jump can remain finite.

A linear example shows that the exact part can persist on every grid. Take $k^-=k^+=1$, $f=0$, a straight interface with $\ntrue=(1,1)/\sqrt2$ and tangent $\vect t=(1,-1)/\sqrt2$, and the grainwise fields $u^-=\vect t\cdot\vect x$ and $u^+=0$, with Dirichlet data taken from these fields. Both true-normal fluxes vanish, so \eqnref{eq:model-flux-equilibrium} holds with $\lambda=0$, and \eqnref{eq:model-robin-law} holds with $q_0=-c_{\mathrm{gap}}\vect t\cdot\vect x$ on $\G$. Because both fields are linear, \propref{prop:quadratic-reproduction} implies that, for accepted patches and nonsingular $A_{\mathrm{SIM}}$, the discrete solution equals the nodal samples and every surrogate flux is exact, $\surflux^\sigma=\bar q^\sigma$. On a facet with $\tn=(1,0)$, $\surflux^-=-\vect t\cdot\tn=-1/\sqrt2$ and $\surflux^+=0$, so $|\surflux^--\surflux^+|=1/\sqrt2$ for every $h$. This difference is not a reconstruction error: each one-sided flux is exact, and the difference is the tangential flux jump $-\vect t$ projected onto $\tn$.

We now measure the difference for two problems in which the exact part vanishes identically, so that \eqnref{eq:surrogate-difference-split} gives the difference of the two one-sided errors directly. Both problems are posed on the unit square with periodic boundary conditions and periodic Voronoi grains; each node takes the label of its nearest seed under the periodic distance. The two-grain problem uses seeds $(0.23,0.47)$ and $(0.71,0.54)$ with conductivities $0.8$ and $2.4$. The nine-grain problem uses a deterministically perturbed $3\times3$ seed lattice with geometrically spaced conductivities from $0.4$ to $5.0$. With $b(\vect x)=\sin(2\pi x)\sin(2\pi y)$, the manufactured fields are
\begin{equation}
  u_g=\frac{b}{k_g}+a_g,
  \qquad
  f=-\Delta b,
  \label{eq:periodic-flux-mms}
\end{equation}
with grain constants $a_g$ equal to $(-0.17,0.23)$ for two grains and equally spaced in $[0,1]$ for nine grains. The source $f$ is the same in every grain, the trace jump $\ljump{u}=(1/k^--1/k^+)b+a^--a^+$ varies along every interface, and $q_0$ follows from \eqnref{eq:model-robin-law} with $c_{\mathrm{gap}}=10$. The property that matters here is $\bar{\vect q}^\sigma=-k_g\nabla\bar u_g=-\nabla b$ in every grain: the extended flux vectors of all grains coincide everywhere, so the tangential flux is continuous and the exact part $\bar q^--\bar q^+$ is zero on every surrogate facet. These fields are therefore a favorable case. They isolate the difference between the two one-sided errors.

Each periodic grid has $n$ nodes per direction with $h=1/n$, and we use $n=36,48,64,96,128$ with the quadratic reconstruction. The periodic base Laplacian is diagonalized by a real discrete Fourier transform instead of the DST-I. A uniform shift of all nodal values changes no flux and no trace jump, so $A_{\mathrm{SIM}}\vect 1=\vect 0$. In the periodic tests we impose a zero mean by solving the bordered system
\begin{equation}
  \begin{bmatrix}A_{\mathrm{SIM}}&\vect 1\\ \vect 1^{\mathsf T}&0\end{bmatrix}
  \begin{bmatrix}\vect u\\ \nu\end{bmatrix}
  =
  \begin{bmatrix}\vect b_{\mathrm{SIM}}\\ 0\end{bmatrix},
  \label{eq:periodic-bordered-system}
\end{equation}
where $\nu$ is a uniform correction to the row-scaled right-hand side: $A_{\mathrm{SIM}}\vect u=\vect b_{\mathrm{SIM}}-\nu\vect 1$. Undoing the row scaling in \eqnref{eq:scaled-sim-system} gives a correction $\nu D^{-1}\vect 1$ to the original balances, with value $\nu\,k_g/k_{\mathrm{ref}}$ in grain $g$. The flux differences measured below are independent of the additive constant in $\vect u$.

We measure the difference on each facet and summarize it over all cross-grain facets by its root-mean-square and maximum values:
\begin{equation}
  \delta q_{\tF}\coloneqq\left|\surflux^-_{\tF}-\surflux^+_{\tF}\right|,
  \qquad
  \delta q_{\mathrm{RMS}}\coloneqq\left(\frac{1}{|\cutfaces|}\sum_{\tF\in\cutfaces}\delta q_{\tF}^2\right)^{1/2},
  \qquad
  \delta q_{\max}\coloneqq\max_{\tF\in\cutfaces}\delta q_{\tF}.
  \label{eq:surrogate-flux-balance-defect}
\end{equation}
Both quantities are computed after the solve and do not enter it.

\begin{table}[!htbp]
\centering
\caption{Two-sided surrogate-flux difference for the periodic two- and nine-grain problems with the manufactured fields in \eqnref{eq:periodic-flux-mms}, for which the exact surrogate fluxes coincide on both sides of every facet (\appendixref{app:flux-balance-diagnostic}). The quantities are defined by \eqnref{eq:surrogate-flux-balance-defect}, $|\cutfaces|$ is the number of cross-grain facets, and $p_{\mathrm{RMS}}$ and $p_{\max}$ are successive spatial orders between consecutive grids. Because the exact part in \eqnref{eq:surrogate-difference-split} vanishes for these fields, the values measure the difference between the two one-sided errors.}
\label{tab:flux-balance-diagnostic}
\small
\begin{filecontents*}{flux_balance_diagnostic.csv}
geometry,geometry_id,level,n,faces,rms,rms_order,maximum,maximum_order,order_two_reference
Two-grain,0,1,36,92,8.406701835446430e-02,,1.8701238108210294e-01,,6.000000000000000e-02
Two-grain,0,2,48,120,4.569279452840008e-02,2.119262061034934,1.2097608223011669e-01,1.514108826481826,3.375000000000000e-02
Two-grain,0,3,64,162,2.5379709817334124e-02,2.043890266749773,6.259571201625835e-02,2.290361979478490,1.898437500000000e-02
Two-grain,0,4,96,242,1.1148492519014496e-02,2.028894036936131,2.9224719602338745e-02,1.878538620262791,8.437500000000000e-03
Two-grain,0,5,128,322,6.287558170028247e-03,1.990848775242915,1.4961234117810251e-02,2.327404149694595,4.746093750000000e-03
Nine-grain,1,1,36,249,7.384556701210328e-02,,2.9805729143064236e-01,,
Nine-grain,1,2,48,331,5.0604744796968124e-02,1.313709382195588,3.9457584362976483e-01,-0.975123860912905,
Nine-grain,1,3,64,441,2.4802787633161065e-02,2.478740802629794,1.8120289055948557e-01,2.705048743308327,
Nine-grain,1,4,96,662,9.284616170718435e-03,2.423382866881908,4.443073538030906e-02,3.466847946814403,
Nine-grain,1,5,128,886,5.4201771276423194e-03,1.870920754386099,2.193951658458637e-02,2.452853739366240,
\end{filecontents*}
\pgfplotstabletypeset[
  col sep=comma,
  columns={geometry,n,faces,rms,rms_order,maximum,maximum_order},
  columns/geometry/.style={column name={Problem},string type},
  columns/n/.style={column name={$n$},fixed,precision=0},
  columns/faces/.style={column name={$|\cutfaces|$},fixed,precision=0},
  columns/rms/.style={column name={$\delta q_{\mathrm{RMS}}$},sci,sci zerofill,precision=2},
  columns/rms_order/.style={column name={$p_{\mathrm{RMS}}$},fixed,zerofill,precision=2},
  columns/maximum/.style={column name={$\delta q_{\max}$},sci,sci zerofill,precision=2},
  columns/maximum_order/.style={column name={$p_{\max}$},fixed,zerofill,precision=2},
  empty cells with={--},
  every head row/.style={before row=\toprule,after row=\midrule},
  every last row/.style={after row=\bottomrule},
]{flux_balance_diagnostic.csv}
\end{table}

\begin{figure}[!htbp]
\centering
\begin{tikzpicture}
\begin{semilogyaxis}[
  width=0.58\linewidth,height=0.33\linewidth,
  log basis y=10,
  xlabel={grid intervals $n$},ylabel={$\delta q_{\mathrm{RMS}}$, $\delta q_{\max}$},
  xmin=0.7,xmax=5.3,xtick={1,2,3,4,5},xticklabels={36,48,64,96,128},ymin=4e-3,ymax=5e-1,
  grid=both,legend style={at={(1.02,0.5)},anchor=west},legend cell align=left]
\addplot+[blue,thick,mark=*] table[x=level,y=rms,col sep=comma,restrict expr to domain={\thisrow{geometry_id}}{0:0}] {flux_balance_diagnostic.csv};
\addlegendentry{Two-grain $\delta q_{\mathrm{RMS}}$}
\addplot+[blue,dashed,thick,mark=triangle*] table[x=level,y=maximum,col sep=comma,restrict expr to domain={\thisrow{geometry_id}}{0:0}] {flux_balance_diagnostic.csv};
\addlegendentry{Two-grain $\delta q_{\max}$}
\addplot+[red!75!black,thick,mark=square*] table[x=level,y=rms,col sep=comma,restrict expr to domain={\thisrow{geometry_id}}{1:1}] {flux_balance_diagnostic.csv};
\addlegendentry{Nine-grain $\delta q_{\mathrm{RMS}}$}
\addplot+[red!75!black,dashed,thick,mark=diamond*] table[x=level,y=maximum,col sep=comma,restrict expr to domain={\thisrow{geometry_id}}{1:1}] {flux_balance_diagnostic.csv};
\addlegendentry{Nine-grain $\delta q_{\max}$}
\addplot+[black,densely dotted,mark=none] table[x=level,y=order_two_reference,col sep=comma,restrict expr to domain={\thisrow{geometry_id}}{0:0}] {flux_balance_diagnostic.csv};
\addlegendentry{$\bigO(h^2)$}
\end{semilogyaxis}
\end{tikzpicture}
\caption{Grid refinement of the two-sided surrogate-flux difference for the periodic two- and nine-grain problems with the manufactured fields in \eqnref{eq:periodic-flux-mms}, for which the exact surrogate fluxes coincide on both sides of every facet (\appendixref{app:flux-balance-diagnostic}). Solid and dashed lines show $\delta q_{\mathrm{RMS}}$ and $\delta q_{\max}$ from \eqnref{eq:surrogate-flux-balance-defect} for $n=36,48,64,96,128$, and the dotted line is an $\bigO(h^2)$ reference evaluated at the same grids. For these fields, both norms of the flux difference decrease at approximately second order between the coarsest and finest grids.}
\label{fig:flux-balance-diagnostic}
\end{figure}

\tabref{tab:flux-balance-diagnostic} and \figref{fig:flux-balance-diagnostic} show that both norms decrease at approximately second order for both problems. For two grains, $\delta q_{\mathrm{RMS}}$ decreases from $8.41\times10^{-2}$ at $n=36$ to $6.29\times10^{-3}$ at $n=128$, with successive orders between 1.99 and 2.12 and an endpoint order of 2.04 between $n=36$ and $128$; $\delta q_{\max}$ reaches $1.50\times10^{-2}$ at $n=128$ with an endpoint order of 1.99. For nine grains, $\delta q_{\mathrm{RMS}}$ reaches $5.42\times10^{-3}$ with successive orders between 1.31 and 2.48 and an endpoint order of 2.06, and $\delta q_{\max}$ reaches $2.19\times10^{-2}$ with an endpoint order of 2.06. The maxima are less regular: the two-grain successive orders range from 1.51 to 2.33, and the nine-grain maximum increases from $n=36$ to $48$ before decreasing at successive orders between 2.45 and 3.47. Each maximum is attained on a single facet, and the cut configuration of the worst facet changes from grid to grid, so $\delta q_{\max}$ fluctuates more than $\delta q_{\mathrm{RMS}}$.

Because the exact part vanishes for these fields, \eqnref{eq:surrogate-difference-split} reduces to the difference of the two one-sided errors. These errors combine the reconstruction error, which is $\bigO(h^2)$ for exact samples by \propref{prop:local-approx}, with the effect of the discrete solution error on the patch values, so the observed second-order decrease is consistent with the local analysis. The two errors can cancel, so these measurements do not establish a convergence rate for either one-sided flux separately. The linear example shows why the distinction matters: a nonzero projected tangential flux jump can give a persistent difference across a surrogate facet even when both one-sided fluxes are exact.

\FloatBarrier
\clearpage

% ============================================================================
\section{Implementation and postprocessing details} \label{app:implementation-details}
\setcounter{table}{0}
% ============================================================================

This appendix gives the reconstruction acceptance checks and visualization procedure.

\subsection{Reconstruction acceptance and setup policy} \label{app:reconstruction-acceptance}

For each radius $\rho$, the candidate patch is $\mathcal P_\rho^\sigma=\{m:\lVert x_m-x_{P^\sigma}\rVert_\infty\le\rho h,\ g(m)=g(P^\sigma)\}$. Its design matrix $M^\sigma$ is defined by \eqnref{eq:p2-patch-design}. We compute the reconstruction maps when the patch has at least $n_b$ nodes and accept it only if all five guards in \tabref{tab:reconstruction-acceptance} pass.

\begin{table}[!htbp]
\centering
\caption{Reconstruction acceptance criteria used for every one-sided patch (\appendixref{app:reconstruction-acceptance}). Here $n_b$ is the number of quadratic basis terms ($6$ in two dimensions and $10$ in three). A candidate is accepted only when every listed guard passes.}
\label{tab:reconstruction-acceptance}
\begin{filecontents*}{table_reconstruction_acceptance.csv}
guard,criterion,failure_prevented
Population,$|\mathcal P_\rho^\sigma|\ge n_b$,basis undersampled
Numerical rank,relative SVD tol $10^{-12}$,missing polynomial modes
Conditioning,$\le 10^8$,unstable patch system
Polynomial reproduction,$\le 10^{-10}$,inconsistent quadratic fit
Amplification,$\le 100$,magnified nodal error
\end{filecontents*}
\pgfplotstabletypeset[
  col sep=comma,
  columns={guard,criterion,failure_prevented},
  columns/guard/.style={column name={Guard},string type,column type={@{}l}},
  columns/criterion/.style={column name={Acceptance criterion},string type,column type={l}},
  columns/failure_prevented/.style={column name={Failure prevented},string type,column type={l@{}}},
  every head row/.style={before row=\toprule,after row=\midrule},
  every last row/.style={after row=\bottomrule},
]{table_reconstruction_acceptance.csv}
\end{table}

\tabref{tab:reconstruction-acceptance} summarizes the five acceptance criteria and the failure each one prevents. The condition estimate is $\max\{\kappa_2(M^\sigma),\kappa_2(M^\sigma Z^\sigma)\}$, where each condition number is the ratio of the largest to the smallest retained singular value. The trace reproduction residual is $\|\vect w_u^\sigma M^\sigma-\vect e_0^{\mathsf T}\|_\infty$. To define the flux residual, let $\bar E^\sigma\coloneqq\operatorname{diag}(1,k^\sigma/h)E^\sigma$ denote the constraint selector in physical flux units and let $(\vect s^\sigma)^{\mathsf T}$ be given by \eqnref{eq:surrogate-flux-selector}. The dimensionless flux reproduction residual is
\begin{equation}
  \frac{h}{k^\sigma}\left\|\vect w_q^\sigma M^\sigma+\begin{bmatrix}w_{q,\hat u}^\sigma&w_{q,\lambda}^\sigma\end{bmatrix}\bar E^\sigma-(\vect s^\sigma)^{\mathsf T}\right\|_\infty.
  \label{eq:reconstruction-reproduction-guard}
\end{equation}
The reproduction guard accepts the patch when both residuals are at most $10^{-10}$. The amplification guard uses $\|\vect w_u^\sigma\|_1$ for the trace and the dimensionless flux measure
\begin{equation}
  \frac{h}{k^\sigma}\left(\|\vect w_q^\sigma\|_1+|w_{q,\hat u}^\sigma|\right)+|w_{q,\lambda}^\sigma|
  \le 100.
  \label{eq:reconstruction-amplification-guard}
\end{equation}
Candidate window radii are evaluated in increasing order: $\mathcal R=(2,3,4,5,6,7)$ in two dimensions and $\mathcal R=(2,3,4,5,6)$ in three dimensions. A failed guard advances the search to the next candidate radius. If every candidate fails at least one acceptance criterion, setup stops and reports the rejection reasons. The setup record retains the selected radius, condition estimate, rejection reasons, reproduction residuals, and amplification measures for each side. These patch guards prevent individual facets from using ill-conditioned stencils, serving as local quality controls rather than a formal proof of global discrete stability for $A_{\mathrm{SIM}}$. Together with the bounded radius sequence, the rank and conditioning guards give the uniform bound on $\|(M^\sigma)^\dagger\|_2$ required by \conditionref{cond:patches} in \assumpref{assump:resolved}; this bound controls the local reconstruction error but not the stability of $A_{\mathrm{SIM}}$.

\subsection{Interface-conforming visualization} \label{app:visualization}

We display discontinuous fields on an interface-conforming postprocessing mesh to avoid staircase boundaries and interpolation across grain interfaces \citep{yang2026shifteda}.

We split cut Cartesian cells into triangles, or tetrahedra in three dimensions, fitted to the true interface. Uncut cells remain Cartesian. Interface vertices are duplicated for each adjacent grain so that the displayed field can jump. We assign vertex values within each grain as follows:
\begin{itemize}[leftmargin=*,itemsep=2pt,topsep=3pt]
  \item At an original grid node, copy the computed nodal value.
  \item Inside a same-grain Cartesian element, interpolate with its shape functions.
  \item Outside those elements, including at the true interface, use one-sided Taylor extrapolation from neighboring same-grain nodes.
\end{itemize}
This mesh is used only for visualization and does not change the solver or its degrees of freedom.

% ============================================================================
\clearpage
\section{Principal notation} \label{app:principal-notation}
\setcounter{table}{0}
% ============================================================================

\begin{table}[H]
\centering
\caption{Core symbols used in the physical model, one-sided reconstruction, FFT--Woodbury solve, and error measures (\appendixref{app:principal-notation}). All symbols are defined where they first enter the formulation or numerical results; notation used only in local derivations is omitted.}
\label{tab:supplementary-nomenclature}
\footnotesize
\setlength{\tabcolsep}{4pt}
\renewcommand{\arraystretch}{1.0}
\begin{tabular}{@{}L{0.13\linewidth}L{0.34\linewidth}L{0.13\linewidth}L{0.34\linewidth}@{}}
\toprule
Symbol & Meaning & Symbol & Meaning \\
\midrule
\multicolumn{4}{@{}l}{\textit{Physical model and geometry}} \\
$\Om,\Om_g$ & Physical domain and open grain-$g$ subdomain & $u_g,u^\pm$ & Grainwise field and one-sided true-interface traces \\
$\G_{gg'},\G$ & Grain-pair interface and union of internal interfaces & $\ntrue$ & True-interface unit normal, directed from $-$ to $+$ \\
$k_g,k^\pm,f,g_D$ & Grain conductivity, conductivities of the minus and plus grains, bulk source, and prescribed Dirichlet value & $\ljump{u}$ & True-interface jump $u^- -u^+$ \\
$c_{\mathrm{gap}},q_0$ & Interface Robin parameter and prescribed flux offset & $\lambda$ & Shared oriented true-normal flux \\
$h,E_{PQ},M_{PQ}$ & Cartesian grid spacing, bond joining neighboring nodes, and bond midpoint & $F_{PQ},\tF$ & Cartesian dual facet and its cross-grain designation \\
$h_{\Omega}$ & Volume-based fitted-mesh size $(|\Om|/N_{\mathrm{tet}})^{1/d}$ & $N_{\mathrm{tet}}$ & Number of tetrahedral elements \\ $n,\partial\Om_h$ & Grid intervals per direction and set of boundary nodes & &  \\
$x_{\G},M_s$ & True-interface point and surrogate-facet midpoint & $\tn$ & Axis-aligned surrogate normal, directed from $P^-$ to $P^+$ \\
$\vect d$ & Offset $x_{\G}-M_s$ & $\mathcal V_P$ & Nodal dual control volume \\
$\cutfaces$ & Set of cross-grain surrogate facets & $\sigma$ & Interface-side index in $\{-,+\}$ \\
\addlinespace[2pt]
\multicolumn{4}{@{}l}{\textit{One-sided reconstruction}} \\
$\mathcal P^\sigma$ & Accepted same-grain patch on side $\sigma$ & $\lambda_h$ & Shared reconstructed interface flux at $x_{\G}$ \\
$p_u^\sigma$ & Unconstrained quadratic fit for trace and true-normal flux & $p_q^\sigma$ & Quadratic fit constrained by trace and shared interface flux \\
$\hat u^\sigma$ & Reconstructed trace at $x_{\G}$ & $\hat q_h^\sigma$ & True-normal flux reconstructed at $x_{\G}$ \\
$\surflux^\sigma$ & Directional flux evaluated at $M_s$ along $\tn$ & $J_h$ & Reconstructed jump $\hat u^- -\hat u^+$ \\
$\gamma_\lambda,k_F$ & Dimensionless flux-penalty factor and harmonic mean conductivity & $\beta_F,S_F$ & Facet penalty scale and Robin weight \\ $\omega^\pm$ & Conductivity weights of the two true-normal fluxes & &  \\
\addlinespace[2pt]
\multicolumn{4}{@{}l}{\textit{FFT--Woodbury solve}} \\
$N,\vect u$ & Bulk unknown count and bulk nodal vector & $\vect q$ & Global two-sided surrogate-flux vector \\
$\Phi,\vect r_q$ & Bulk-to-surrogate-flux map and prescribed flux-offset part & $D,k_{\mathrm{ref}}$ & Diagonal bulk row-scaling matrix and reference conductivity $\min_g k_g$ \\
$A_{uu},A_{uq}$ & Finite-volume balance blocks acting on $\vect u$ and $\vect q$ & $\vect f$ & Finite-volume source and Dirichlet data \\
$A_{\mathrm{FV}},\vect b_{\mathrm{FV}}$ & Finite-volume SIM operator and right-hand side & $A_{\mathrm{SIM}},\vect b_{\mathrm{SIM}}$ & Row-scaled SIM operator and right-hand side \\
$A_{\mathrm{FFT}}$ & Cartesian base operator, inverted by DST-I & $W$ & Cross-grain two-point terms of $A_{\mathrm{FFT}}$ omitted from $DA_{uu}$ \\
$\Delta A,\mathcal I,r$ & Operator correction, modified-row set, and reduced dimension & $U,V$ & Boolean scatter and sparse correction-evaluation operators \\
$\mathcal C$ & Reduced capacitance operator $I_r+VA_{\mathrm{FFT}}^{-1}U$ & $\vect y,\vect g$ & Reduced unknowns $V\vect u$ and reduced right-hand side \\
$C_R,R,\tilde{\mathcal B}$ & Sparse near-field preconditioner, interaction radius of $C_R$, and translation-invariant approximation of $A_{\mathrm{FFT}}^{-1}$ & $\vect r_{\mathcal C}^{(m)}$ & GMRES residual of the capacitance system \\
\addlinespace[2pt]
\multicolumn{4}{@{}l}{\textit{Error measures}} \\
$E_{L^2}$ & Volume-normalized nodal $L^2$ error & $\EHone$ & Restricted volume-normalized discrete $H^1$-type error \\
$\Ssamegrain$ & Interior nodes whose axis-aligned neighbors share their grain & $E(h)$ & Generic error measure on grid spacing $h$ \\
$E_{\mathrm{node}}(\mathcal S)$ & Root-mean-square error over a Cartesian-node subset & $E_{\G,\mathrm{node}}$ & Interface-adjacent Cartesian-node RMS error \\
$\Delta_{\mathrm{ref}}$ & Relative $L^2$ discrepancy from the fitted reference & $p$ & Observed spatial order between two grid spacings \\
\bottomrule
\end{tabular}
\end{table}

\end{document}